\documentclass[11pt]{amsart}
\usepackage[margin=25mm]{geometry}
\usepackage{amsmath,amssymb,amsthm,graphicx,booktabs,array,enumitem,tikz,float,placeins}
\usepackage[colorlinks,linkcolor=blue!60!black,citecolor=blue!60!black]{hyperref}
\newtheorem{theorem}{Theorem}[section]
\newtheorem{proposition}[theorem]{Proposition}
\newtheorem{lemma}[theorem]{Lemma}
\newtheorem{corollary}[theorem]{Corollary}

\theoremstyle{definition}
\newtheorem{definition}[theorem]{Definition}
\newtheorem{example}[theorem]{Example}
\newtheorem{remark}[theorem]{Remark}

\newcommand{\M}{\mathcal M}
\newcommand{\W}{\mathsf W}
\newcommand{\Nmat}{\mathsf N}
\newcommand{\Hk}{\mathsf H}
\newcommand{\one}{\mathbf 1}
\newcommand{\cvec}{\mathbf{c}}
\newcommand{\crs}{\operatorname{cr}}
\newcommand{\dsj}{\operatorname{dj}}
\newcommand{\sw}{\mathsf{sw}}
\newcommand{\cuspL}{\mathsf{cusp}_{\mathrm L}}
\newcommand{\cuspR}{\mathsf{cusp}_{\mathrm R}}
\newcommand{\tb}{\mathsf{tb}}
\newcommand{\ZZ}{\mathbb Z}
\newcommand{\QQ}{\mathbb Q}

\newcommand{\T}[1]{\mathsf T_{#1}}
\newcommand{\TopT}[1]{T_{#1}}
\newcommand{\upstrand}[1]{\mathord{\nearrow}\,#1}
\newcommand{\downstrand}[1]{\mathord{\searrow}\,#1}
\newcommand{\BaseRing}{\mathcal B}
\newcommand{\Ng}{\operatorname{Res}}
\newcommand{\rot}{\operatorname{Rot}}
\newcommand{\flip}{\operatorname{Flip}}

\newcommand{\LegL}{\mathsf L}
\newcommand{\LegT}{\mathsf T}
\newcommand{\LegB}{\mathsf B}
\newcommand{\LegC}{\mathsf C}
\newcommand{\LegVertex}{\mathsf V}
\newcommand{\Rpoly}{R}
\newcommand{\Rul}{\mathbf R}
\newcommand{\Skein}{\mathcal S}
\newcommand{\Kfield}{\mathcal K}
\newcommand{\KauffmanDisk}[2][1]{%
  \begingroup
  \ifnum#1=1\relax
    \def\KauffmanUnit{4.5mm}%
  \else
    \def\KauffmanUnit{3.2mm}%
  \fi
  \begin{tikzpicture}[x=\KauffmanUnit,y=\KauffmanUnit,
      baseline={([yshift=-0.55ex]current bounding box.center)}]
    \ifnum#1=1\relax
      \path[use as bounding box] (-1.55,-1.55) rectangle (1.55,1.55);
      \draw[gray!55,line width=0.3pt] (0,0) circle[radius=1.414214];
    \else
      \path[use as bounding box] (-1.1,-1.1) rectangle (1.1,1.1);
    \fi
    #2
    \ifnum#1=1\relax
      \foreach \x/\y/\endpointlabel in {-1.28/1.28/1,1.28/1.28/2,1.28/-1.28/3,-1.28/-1.28/4}{%
        \node[font=\fontsize{7}{8}\selectfont,inner sep=0pt]
          at (\x,\y) {\endpointlabel};
      }
    \fi
  \end{tikzpicture}%
  \endgroup
}
\newcommand{\KauffmanI}[1][1]{\KauffmanDisk[#1]{%
  \draw[line width=0.7pt] (-1,-1)
    .. controls (-0.6,-0.6) and (0.6,-0.6) .. (1,-1);
  \draw[line width=0.7pt] (-1,1)
    .. controls (-0.6,0.6) and (0.6,0.6) .. (1,1);
}}
\newcommand{\KauffmanH}[1][1]{\KauffmanDisk[#1]{%
  \draw[line width=0.7pt] (-1,-1)
    .. controls (-0.6,-0.6) and (-0.6,0.6) .. (-1,1);
  \draw[line width=0.7pt] (1,-1)
    .. controls (0.6,-0.6) and (0.6,0.6) .. (1,1);
}}
\newcommand{\KauffmanX}[1][1]{\KauffmanDisk[#1]{%
  \draw[line width=0.7pt] (-1,-1)--(1,1) (-1,1)--(1,-1);
  \draw[white,line width=4pt] (-0.3,0.3)--(0.3,-0.3);
  \draw[line width=0.7pt] (-0.3,0.3)--(0.3,-0.3);
}}
\newcommand{\KauffmanXprime}[1][1]{\KauffmanDisk[#1]{%
  \draw[line width=0.7pt] (-1,-1)--(1,1) (-1,1)--(1,-1);
  \draw[white,line width=4pt] (-0.3,-0.3)--(0.3,0.3);
  \draw[line width=0.7pt] (-0.3,-0.3)--(0.3,0.3);
}}
\newcommand{\KauffmanVertex}[1][0]{\KauffmanDisk[#1]{%
  \draw[line width=0.7pt] (-1,-1)--(1,1) (-1,1)--(1,-1);
  \fill (0,0) circle[radius=1.35pt];
}}

\newcommand{\KauffmanCurl}[1]{%
  \begin{tikzpicture}[x=5.2mm,y=5.2mm,
      baseline={([yshift=-0.55ex]current bounding box.center)}]
    \path[use as bounding box] (-0.8,-0.75) rectangle (0.8,0.75);
    \draw[line width=0.7pt]
      (-0.65,0.65)--(0.25,-0.25)
      .. controls (0.75,-0.75) and (-0.75,-0.75) .. (-0.25,-0.25)
      --(0.65,0.65);
    \ifnum#1=1\relax
      \draw[white,line width=4pt] (-0.2,0.2)--(0.2,-0.2);
      \draw[line width=0.7pt] (-0.2,0.2)--(0.2,-0.2);
    \else
      \draw[white,line width=4pt] (-0.2,-0.2)--(0.2,0.2);
      \draw[line width=0.7pt] (-0.2,-0.2)--(0.2,0.2);
    \fi
  \end{tikzpicture}%
}
\newcommand{\KauffmanArc}{%
  \begin{tikzpicture}[x=5.2mm,y=5.2mm,
      baseline={([yshift=-0.55ex]current bounding box.center)}]
    \path[use as bounding box] (-0.8,-0.75) rectangle (0.8,0.75);
    \draw[line width=0.7pt] (-0.65,0.65)
      .. controls (-0.25,0.25) and (-0.55,-0.55) .. (0,-0.55)
      .. controls (0.55,-0.55) and (0.25,0.25) .. (0.65,0.65);
  \end{tikzpicture}%
}

\providecommand{\SmoothRIIIGapWidth}{3.0pt}
\providecommand{\SmoothRIIIPaths}[1]{%
  \ifnum#1=1\relax
    \draw (0.866025404,0.500000000)--(0.831384388,0.480000000)
      .. controls (0.779422864,0.450000000) and (0.689861339,0.485125110) .. (0.605379307,0.471452283)
      .. controls (0.070326436,0.384857707) and (-0.368459769,0.131524374) .. (-0.710979307,-0.288547717)
      .. controls (-0.765061339,-0.354874890) and (-0.779422864,-0.450000000) .. (-0.831384388,-0.480000000)--(-0.866025404,-0.500000000);
    \draw (0.000000000,1.000000000)--(0.000000000,0.960000000)
      .. controls (0.000000000,0.900000000) and (0.075200000,0.840000000) .. (0.105600000,0.760000000)
      .. controls (0.298133333,0.253333333) and (0.298133333,-0.253333333) .. (0.105600000,-0.760000000)
      .. controls (0.075200000,-0.840000000) and (0.000000000,-0.900000000) .. (0.000000000,-0.960000000)--(0.000000000,-1.000000000);
    \draw (-0.866025404,0.500000000)--(-0.831384388,0.480000000)
      .. controls (-0.779422864,0.450000000) and (-0.765061339,0.354874890) .. (-0.710979307,0.288547717)
      .. controls (-0.368459769,-0.131524374) and (0.070326436,-0.384857707) .. (0.605379307,-0.471452283)
      .. controls (0.689861339,-0.485125110) and (0.779422864,-0.450000000) .. (0.831384388,-0.480000000)--(0.866025404,-0.500000000);
    \draw[white,line width=\SmoothRIIIGapWidth,line cap=butt]
      (0.116842353,-0.335272495) .. controls (0.181546409,-0.361868449) and (0.248053132,-0.385342093) .. (0.316362521,-0.405693426);
    \draw (0.116842353,-0.335272495) .. controls (0.181546409,-0.361868449) and (0.248053132,-0.385342093) .. (0.316362521,-0.405693426);
    \draw[white,line width=\SmoothRIIIGapWidth,line cap=butt]
      (-0.509522074,0.071131267) .. controls (-0.457742607,0.022149267) and (-0.404160474,-0.023710422) .. (-0.348775674,-0.066447801);
    \draw (-0.509522074,0.071131267) .. controls (-0.457742607,0.022149267) and (-0.404160474,-0.023710422) .. (-0.348775674,-0.066447801);
    \draw[white,line width=\SmoothRIIIGapWidth,line cap=butt]
      (0.193159553,0.476824693) .. controls (0.209689476,0.407491360) and (0.222614065,0.338158027) .. (0.231933321,0.268824693);
    \draw (0.193159553,0.476824693) .. controls (0.209689476,0.407491360) and (0.222614065,0.338158027) .. (0.231933321,0.268824693);
  \else
    \draw (0.866025404,0.500000000)--(0.831384388,0.480000000)
      .. controls (0.779422864,0.450000000) and (0.765061339,0.354874890) .. (0.710979307,0.288547717)
      .. controls (0.368459769,-0.131524374) and (-0.070326436,-0.384857707) .. (-0.605379307,-0.471452283)
      .. controls (-0.689861339,-0.485125110) and (-0.779422864,-0.450000000) .. (-0.831384388,-0.480000000)--(-0.866025404,-0.500000000);
    \draw (0.000000000,1.000000000)--(0.000000000,0.960000000)
      .. controls (0.000000000,0.900000000) and (-0.075200000,0.840000000) .. (-0.105600000,0.760000000)
      .. controls (-0.298133333,0.253333333) and (-0.298133333,-0.253333333) .. (-0.105600000,-0.760000000)
      .. controls (-0.075200000,-0.840000000) and (0.000000000,-0.900000000) .. (0.000000000,-0.960000000)--(0.000000000,-1.000000000);
    \draw (-0.866025404,0.500000000)--(-0.831384388,0.480000000)
      .. controls (-0.779422864,0.450000000) and (-0.689861339,0.485125110) .. (-0.605379307,0.471452283)
      .. controls (-0.070326436,0.384857707) and (0.368459769,0.131524374) .. (0.710979307,-0.288547717)
      .. controls (0.765061339,-0.354874890) and (0.779422864,-0.450000000) .. (0.831384388,-0.480000000)--(0.866025404,-0.500000000);
    \draw[white,line width=\SmoothRIIIGapWidth,line cap=butt]
      (-0.316362521,0.405693426) .. controls (-0.248053132,0.385342093) and (-0.181546409,0.361868449) .. (-0.116842353,0.335272495);
    \draw (-0.316362521,0.405693426) .. controls (-0.248053132,0.385342093) and (-0.181546409,0.361868449) .. (-0.116842353,0.335272495);
    \draw[white,line width=\SmoothRIIIGapWidth,line cap=butt]
      (0.348775674,0.066447801) .. controls (0.404160474,0.023710422) and (0.457742607,-0.022149267) .. (0.509522074,-0.071131267);
    \draw (0.348775674,0.066447801) .. controls (0.404160474,0.023710422) and (0.457742607,-0.022149267) .. (0.509522074,-0.071131267);
    \draw[white,line width=\SmoothRIIIGapWidth,line cap=butt]
      (-0.231933321,-0.268824693) .. controls (-0.222614065,-0.338158027) and (-0.209689476,-0.407491360) .. (-0.193159553,-0.476824693);
    \draw (-0.231933321,-0.268824693) .. controls (-0.222614065,-0.338158027) and (-0.209689476,-0.407491360) .. (-0.193159553,-0.476824693);
  \fi
}

\title[Ruling polynomials and Kauffman invariants]{Ruling polynomials and Kauffman invariants of even-valent rigid-vertex spatial graphs}
\author{Byung Hee An}
\address{Department of Mathematics Education, Kyungpook National University, Daegu 41566, Korea}
\email{anbyhee@knu.ac.kr}
\author{Hyoungjun Kim}
\address{Department of Mathematics Education, Kyungpook National University, Daegu 41566, Korea}
\email{kimhjun@knu.ac.kr}
\date{\today}
\begin{document}
\raggedbottom

\begin{abstract}
We construct a two-variable Kauffman-type invariant of unframed rigid-vertex spatial graphs of arbitrary positive even valency, extending the Kauffman--Vogel specialization $(A,B)=(z-1,-1)$. It is invariant under all rigid-vertex Reidemeister moves, including vertex turnovers. For closed Legendrian fronts whose vertices have types $(0,2n_v)$, the coefficient at the Rutherford degree bound of its $z^{-1}$-shifted evaluation on Ng's resolution is the ungraded ruling polynomial.

The main algebraic result is a state basis of the Kauffman tangle module indexed by perfect matchings. The change of basis from resolved fan fronts is defined over $\ZZ[z]$, and rotation and spatial flip act by the corresponding permutations of matchings. We establish this integral equivariance using polynomiality of the rotation matrix, a reflected closure pairing, and reflection of fan fronts. The sum of the state-basis elements gives a compatible vertex resolution in every even valency, without averaging.

The fan coefficients are signed generating polynomials of admissible edge subsets determined by the matching. We obtain alternating signs, coefficient bounds, and exact degrees for matchings without nested pairs. Among resolutions with $a$-independent fan coordinates, the ruling-coefficient condition on reflected fan closures uniquely determines the vertex resolution. Closed bouquet examples realize the degree bound in every even valency at least four.
\end{abstract}

\maketitle

\section{Introduction}\label{sec:intro}

Normal rulings encode the geometry of a Legendrian front through pairings of its strands. Their weighted counts define ruling polynomials, introduced by Chekanov and Pushkar' \cite[Section~11.4]{ChP}. Rutherford \cite[Theorem~3.1]{Rut06} related these Legendrian invariants to a topological link polynomial: the ungraded ruling polynomial $\Rpoly^1(\LegL)$ is the coefficient of $a^{-\tb(\LegL)-1}$ in the shifted Kauffman (Dubrovnik) polynomial $z^{-1}F_{\rm K}$, with the component-wise normalization used in this paper.

Kauffman and Vogel \cite[Section~5, pp.~89--90]{KV92} extended the Dubrovnik evaluation to $4$-valent rigid-vertex graphs using variables $A,B,a$, with $z=A-B$, and the local vertex relations







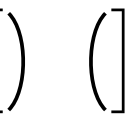
\[
\begin{aligned}
\left[\KauffmanVertex\right]
&=\left[\KauffmanX[0]\right]
-A\left[\KauffmanI[0]\right]
-B\left[\KauffmanH[0]\right],\\[3pt]
\left[\KauffmanVertex\right]
&=\left[\KauffmanXprime[0]\right]
-B\left[\KauffmanI[0]\right]
-A\left[\KauffmanH[0]\right].
\end{aligned}
\]
Here the central dot is a graph vertex, and the brackets denote evaluations of closed diagrams that agree outside the displayed local disk. Resolving all vertices by these rules and applying the Dubrovnik link evaluation defines the graph evaluation underlying the Kauffman--Vogel polynomial; our writhe-normalization convention is recalled in Section~\ref{sec:kauffman-prelim}. An, Bae and K\'alm\'an \cite[Theorem~4.29]{ABK22} extended Rutherford's identity to $4$-valent Legendrian graphs using this polynomial at $(A,B)=(z-1,-1)$. They asked whether an analogous two-variable topological invariant exists in arbitrary even valency \cite[Question~4.31]{ABK22}, and noted a partial answer for valency at most six.

We construct such an invariant for unframed rigid-vertex spatial graphs of arbitrary positive even valencies. It is invariant under all rigid-vertex Reidemeister moves RI--RV, including turnovers, and does not require distinguished vertex faces. For closed Legendrian fronts whose vertices have types $(0,2n_v)$, with the valency allowed to vary, its coefficient at the Rutherford degree bound recovers the ungraded ruling polynomial after multiplication by $z^{-1}$. Theorem~\ref{thm:topcoeff} gives the precise statement.

The main issue is to pass from a local replacement that preserves ruling polynomials to a well-defined topological vertex resolution. The replacement must be independent of both the first incident edge and the visible vertex face. We prove this by constructing a state basis of the Kauffman tangle module in which boundary rotation and spatial flip act by permutations of perfect matchings. The change of basis is defined over $\ZZ[z]$, so these symmetries hold integrally, without averaging or enlarging the coefficient ring.

Here RI introduces or removes a curl, RII creates or cancels a bigon, and RIII passes a strand across a crossing. RIV passes a strand over or under a rigid vertex disk and its incident edges; RV turns the disk over with these edges. Section~\ref{sec:spatial} gives the conventions and pictures of all five spatial moves.

Related coefficient identities arise from Legendrian satellites. Leverson and Rutherford \cite{LR20} relate satellite rulings to DGA representation numbers and recover the $2$-graded colored ruling polynomial from the colored HOMFLY--PT polynomial. Murray and Rutherford \cite[Theorem~3.9]{MR20} obtain the ungraded colored ruling polynomial from the colored Kauffman polynomial, using a Legendrian BMW algebra \cite[Sections~2.2--2.4 and~3.2--3.4]{MR20}. Our construction concerns local even-valent vertices and the action of their boundary symmetries on a tangle skein module.

We fix the local diagram notation used below. For $n\ge2$, let $V_{2n}$ be the diagram in a disk with one central graph vertex joined by radial edges to $2n$ equally spaced boundary points labelled clockwise. For four boundary points, labelled $1,2,3,4$ from the upper left in clockwise order, set
\[
V_4:=\KauffmanVertex[1],\qquad
X:=\KauffmanX,\qquad X':=\KauffmanXprime,\qquad
I:=\KauffmanI,\qquad H:=\KauffmanH.
\]
The central dot of $V_4$ is a graph vertex. In $X$, the arc joining $1$ to $3$ passes over the arc joining $2$ to $4$; $X'$ has the opposite crossing. The tangles $I$ and $H$ have pairings $(12)(34)$ and $(14)(23)$, respectively. A clockwise quarter-turn sends $I$ to $H$ and $X$ to $X'$. These local pictures will also denote their insertions into larger diagrams.

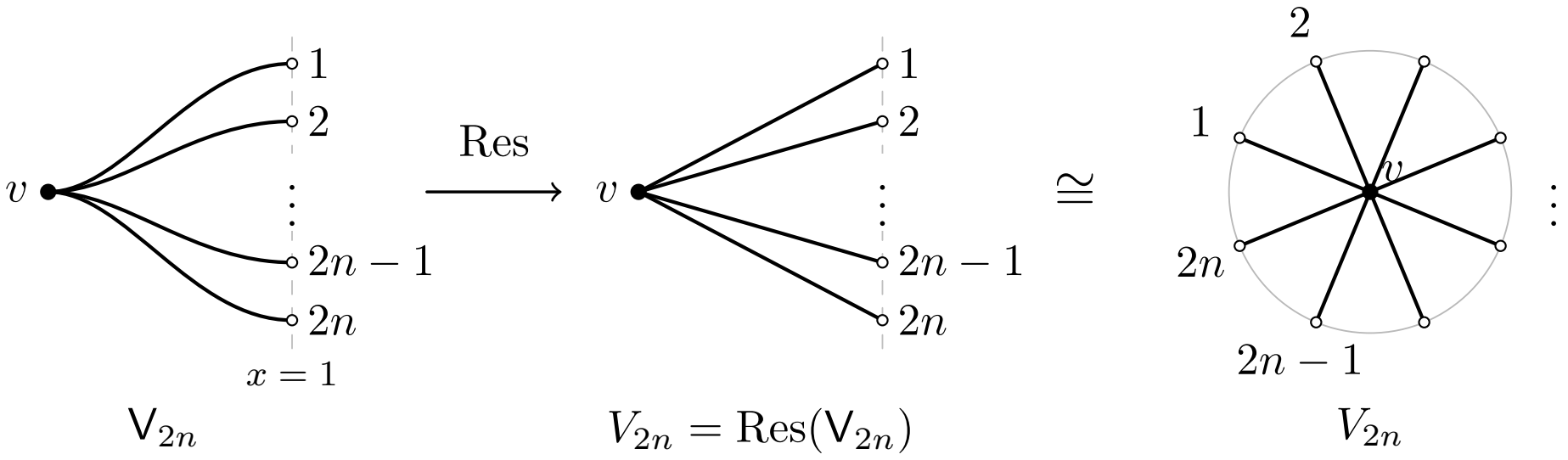
\begin{figure}[ht]\centering
\begin{tikzpicture}[x=10mm,y=10mm,line width=0.8pt,
    line cap=round,every node/.style={font=\small}]
  \draw[gray!50,dashed,line width=0.35pt] (1.9,-1.22)--(1.9,1.22);
  \foreach \height/\lab in {1/1,0.55/2,-0.55/{2n-1},-1/{2n}}{%
    \draw (0,0) .. controls (0.60,0) and (1.12,\height)
      .. (1.9,\height);
    \filldraw[fill=white,draw=black,line width=0.4pt]
      (1.9,\height) circle[radius=1.15pt];
    \node[right,inner sep=3pt] at (1.9,\height) {$\lab$};
  }
  \node[fill=white,inner sep=1pt] at (1.9,0) {$\vdots$};
  \fill (0,0) circle[radius=1.8pt];
  \node[left,inner sep=4pt] at (0,0) {$v$};
  \node[below,inner sep=2pt,font=\scriptsize] at (1.9,-1.24) {$x=1$};
  \node[below,inner sep=2pt] at (0.90,-1.60) {$\LegVertex_{2n}$};
  \draw[->,line width=0.65pt] (2.95,0)--(4.00,0)
    node[midway,above=4pt] {$\Ng$};
  \begin{scope}[shift={(4.6,0)}]
    \draw[gray!50,dashed,line width=0.35pt] (1.9,-1.22)--(1.9,1.22);
    \foreach \height/\lab in {1/1,0.55/2,-0.55/{2n-1},-1/{2n}}{%
      \draw (0,0)--(1.9,\height);
      \filldraw[fill=white,draw=black,line width=0.4pt]
        (1.9,\height) circle[radius=1.15pt];
      \node[right,inner sep=3pt] at (1.9,\height) {$\lab$};
    }
    \node[fill=white,inner sep=1pt] at (1.9,0) {$\vdots$};
    \fill (0,0) circle[radius=1.8pt];
    \node[left,inner sep=4pt] at (0,0) {$v$};
    \node[below,inner sep=2pt] at (0.95,-1.60)
      {$V_{2n}=\Ng(\LegVertex_{2n})$};
  \end{scope}
  \node[font=\large] at (8.00,0) {$\cong$};
  \begin{scope}[shift={(10.3,0)}]
    \draw[gray!55,line width=0.35pt] (0,0) circle[radius=1.10];
    \foreach \angle in {157.5,112.5,67.5,22.5,-22.5,-67.5,-112.5,-157.5}{%
      \draw (0,0)--(\angle:1.10);
      \filldraw[fill=white,draw=black,line width=0.4pt]
        (\angle:1.10) circle[radius=1.15pt];
    }
    \foreach \angle/\lab in {157.5/1,112.5/2,-112.5/{2n-1},-157.5/{2n}}{%
      \node[inner sep=1pt] at (\angle:1.43) {$\lab$};
    }
    \node[inner sep=0pt] at (1.43,0) {$\vdots$};
    \fill (0,0) circle[radius=1.8pt];
    \node[above right,inner sep=2pt] at (0,0) {$v$};
    \node[below,inner sep=2pt] at (0,-1.60) {$V_{2n}$};
  \end{scope}
\end{tikzpicture}


\caption{The vertex $\LegVertex_{2n}$ and its Ng resolution $V_{2n}$. The front branches share a tangent at $v$; the resolved edges are radial, with no half-twist because the left block is empty. The last two pictures present the same topological tangle: $\cong$ denotes an orientation-preserving disk reparametrization carrying endpoint $i$ to $p_i^{(2n)}$ of \eqref{eq:marked-points}. The circular view is schematic; its $2n$ marked points are equally spaced, with labels increasing clockwise.}\label{fig:vertex-zero}
\end{figure}

The construction replaces a vertex by a linear combination of tangles indexed by perfect matchings, preserving ruling polynomials under closure. Let $\M_{2n}$ be the set of perfect matchings of $\{1,\dots,2n\}$. To $\varphi\in\M_{2n}$ we associate a vertex-free Legendrian tangle $\T\varphi$, called a \emph{fan front}, with one left cusp for each pair of the matching. Write $\LegVertex_{2n}$ for the vertex of type $(0,2n)$, whose half-edges all leave to the right in the front projection (Figure~\ref{fig:vertex-zero}). We construct coefficients $c_\varphi\in\ZZ[z]$, independent of the exterior front, such that for every compatible Legendrian closure $\LegC$,
\begin{equation}\label{eq:res}
\Rpoly^1(\LegVertex_{2n}\circ\LegC)
=\sum_{\varphi\in\M_{2n}}c_\varphi\,
  \Rpoly^1(\T\varphi\circ\LegC).
\end{equation}
Here $\LegC$ has $2n$ endpoints on its left boundary and no other boundary endpoints, and $\LegT\circ\LegC$ denotes placing $\LegC$ to the right of $\LegT$ and gluing corresponding endpoint labels. Equation~\eqref{eq:res} states that the local vertex replacement preserves the ungraded ruling polynomial in every such closure.

Ng's resolution for graphs $\Ng$ \cite[Definition~4.2]{ABK22} sends the one-sided Legendrian vertex to the topological vertex $V_{2n}=\Ng(\LegVertex_{2n})$, as shown in Figure~\ref{fig:vertex-zero}. For $n=1$, $V_2$ is understood as the arc obtained by bivalent smoothing. For each matching $\varphi\in\M_{2n}$, write $\TopT\varphi:=\Ng(\T\varphi)$ for the resolved fan diagram. Using the same coefficients, we prescribe the fan value of this vertex in the vertex-free Kauffman tangle module:
\[
[V_{2n}]:=\sum_{\varphi\in\M_{2n}}c_\varphi\,[\TopT\varphi]
\in\Skein_{2n}.
\]
For vertex-free bordered diagrams, brackets denote skein classes, extended linearly. Thus the prescribed value $[V_{2n}]$ is represented by the formal sum $\widetilde V_{2n}:=\sum_\varphi c_\varphi\TopT\varphi$. Imposing the vertex-resolving relation $V_{2n}-\widetilde V_{2n}$ identifies this value with the class of the vertex in the extended skein quotient (Proposition~\ref{prop:valency-resolution}). The required rotation and flip symmetries, together with virtual self-writhe normalization, produce the unframed graph invariant.

We work over
\[
\BaseRing=\ZZ[a^{\pm1},z^{\pm1}],
\qquad \delta:=1+\frac{a-a^{-1}}z\in\BaseRing.
\]
The ruling matrices and fan coefficients lie in $\ZZ[z]\subset\BaseRing$. Their coefficient and degree statements, and their congruences modulo powers of $z$, are taken in this smaller ring. For a Laurent polynomial $f(u)=\sum_j f_j u^j$, we write $[u^k]f=f_k$, with absent coefficients understood to be zero. We use this notation for $u=z$ or $a$ and apply it entrywise to vectors and matrices; in particular, $[z^1]f$ is the coefficient of $z$.

We use ordinary letters for topological diagrams and operators, sans-serif letters for Legendrian fronts and matrices, and calligraphic letters for coefficient rings and modules. The ruling polynomial $\Rpoly^1$ is in ordinary math italic, the ruling set $\Rul^1$ is bold, and number systems retain their blackboard-bold notation.

\subsection*{Main results}
The first result gives the graph invariant and its relation to the ruling polynomial.

\begin{theorem}[graph invariant and ruling coefficient]\label{thm:topcoeff}
Let $\mathbf{V}=([V_{2n}])_{n\ge2}$ be the family of prescribed fan values. For a nonempty closed diagram $D$ of a rigid-vertex spatial graph with arbitrary positive even valencies, let $[D]_{\mathbf{V}}$ be its Kauffman evaluation after replacing each vertex by $\widetilde V_{2n}$ of the corresponding valency. This evaluation depends only on the prescribed skein values. Let $w(D)$ be the component-wise self-writhe of its virtual resolution (Definition~\ref{def:virtual-writhe}). The shifted invariant
\[
\widehat F_{\mathbf{V}}(D):=a^{-w(D)}z^{-1}[D]_{\mathbf{V}}
\]
is an invariant of unframed rigid-vertex spatial graphs under RI--RV, without a choice of vertex faces. For every nonempty closed Legendrian graph $\LegL$ whose vertices $v$ have types $(0,2n_v)$, allowing different $n_v\ge2$, put $F(\LegL)=\widehat F_{\mathbf{V}}(\Ng(\LegL))$ and $\tb(\LegL)=w(\Ng(\LegL))$. Then $\deg_aF(\LegL)\le-1-\tb(\LegL)$ and $[a^{-1-\tb(\LegL)}]F(\LegL)=\Rpoly^1(\LegL)$. The specified coefficient is zero when the bound is not sharp.
\end{theorem}

The coefficient identity is stated for the indicated one-sided vertex types; Remark~\ref{rem:vertex-types-degree} discusses this convention. In valency four, the vertex element is
\[
[V_4]=[X]+(1-z)[I]+[H],
\]
the Kauffman--Vogel resolution at $(A,B)=(z-1,-1)$, with the local tangles fixed above. Its skein and normalization conventions are recalled in Section~\ref{sec:kauffman-prelim}.

Let $\W=(w_{\psi\varphi})$ be the ruling matrix: its $\varphi$-column records the weighted normal rulings of $\T\varphi$ with each boundary pairing $\psi$. The vertex $\LegVertex_{2n}$ admits every boundary pairing with weight $1$, so its ruling-compatible resolution is governed by $\W\cvec=\one$. Unitriangularity determines this vector, but does not by itself imply that the corresponding skein element is rotation-symmetric.

Let $\rot$ be clockwise rotation by $2\pi/(2n)$ in the equally spaced boundary model, and let $\flip$ be the spatial half-turn that reverses the visible face of the disk and acts on endpoint labels by $\tau(i)=2n+1-i$. We use the row-input rotation matrix in the fan basis $\{[\TopT\varphi]\}_{\varphi\in\M_{2n}}$ of $\Skein_{2n}$, as in Definition~\ref{def:fanbasis}.

\begin{theorem}[integral dihedral equivariance]\label{thm:B}
For every $n\ge1$, the rotation matrix has entries in $\ZZ[z]$ and satisfies
\[
\mathsf{M}_{\mathrm{rot}}^{t}=\W_{2n}^{-1}\mathsf{P}_{\mathrm{rot}}\W_{2n},
\]
where $\mathsf{P}_{\mathrm{rot}}$ permutes matching coordinates by $\varphi\mapsto\rot\varphi$. The elements
\[
e_\psi:=\sum_{\varphi\in\M_{2n}}(\W_{2n}^{-1})_{\varphi\psi}[\TopT\varphi]\in\Skein_{2n}
\]
form a $\BaseRing$-basis of $\Skein_{2n}$, called the \emph{state basis}, and satisfy $\rot e_\psi=e_{\rot\psi}$ and $\flip e_\psi=e_{\tau\psi}$. In particular,
\[
[V_{2n}]=\sum_{\psi\in\M_{2n}}e_\psi
\]
is fixed by both rotation and spatial flip.
\end{theorem}

First, a descending-diagram argument proves that the rotation matrix lies in $\ZZ[z]$ (Theorem~\ref{thm:Mr}). Next, the reflected closure pairing has Gram matrix $\mathsf{G}$ with
\[
[a^n]\mathsf{G}=z^{-n}\W^{t}\W
\]
and is preserved by rotation (Lemma~\ref{lem:rotation-gram}). These facts imply that $\mathsf{Q}=\W\mathsf{M}_{\mathrm{rot}}^{t}\W^{-1}$ is a polynomial matrix with $\mathsf{Q}^{t}\mathsf{Q}=\mathsf{I}$. A sum-of-squares argument forces $\mathsf{Q}$ to be constant; its value at $z=0$ is $\mathsf{P}_{\mathrm{rot}}$. This proves the equivariance identity in the full skein module. Reflection of fan fronts gives the spatial flip action on the fan basis (Proposition~\ref{prop:fanflip}) and hence on the state basis (Corollary~\ref{cor:flipstate}).

Once a rotation-symmetric vertex element is given, resolving vertices identifies the bounded-valency skein quotients with the ordinary Kauffman tangle module (Proposition~\ref{prop:valency-resolution}). The two-sided rule uses $v$ and $\flip v$ on the two visible faces; virtual self-writhe normalization gives RI--RV invariance (Theorem~\ref{thm:RV}). For $[V_{2n}]$ the flip symmetry removes the choice of vertex faces. Thus these general constructions apply to the distinguished element supplied by Theorem~\ref{thm:B}.

We also express the coefficients directly from the matching, without computing the inverse ruling matrix. The admissibility condition retains the endpoint order of its pairs; the abstract disjointness graph alone does not determine the coefficients.

\begin{theorem}[fan-front resolution]\label{thm:A}
The fan-front resolution has the following properties.
\begin{enumerate}
\item $\W$ is unitriangular with respect to the number of interlaced pairs, hence $\W\in\mathrm{GL}_{(2n-1)!!}(\ZZ[z])$, and the system $\W\cvec=\one$ has a unique solution $\cvec\in\ZZ[z]^{\M_{2n}}$. For every bordered Legendrian graph containing a $(0,2n)$ vertex, replacing the vertex by $\sum_\varphi c_\varphi\T\varphi$ does not change the ungraded ruling polynomial.
\item For $\varphi\in\M_{2n}$, let $d=\dsj(\varphi)$ count its disjoint pairs of pairs (Definition~\ref{def:matchings}), and let $\mathbf A(\varphi)$ be the admissible edge subsets of Definition~\ref{def:admissibleedges}. Then
\[
c_\varphi(z)=\sum_{\mathcal{E}\in\mathbf A(\varphi)}(-z)^{|\mathcal{E}|},\qquad
0\le(-1)^k[z^k]c_\varphi\le\binom dk\quad(k\ge0).
\]
This formula depends only on the original matching (Theorem~\ref{thm:edgeformula}). In particular $\deg_zc_\varphi\le d$; if $\varphi$ has no nested pairs, then $\deg_zc_\varphi=d$ and $[z^d]c_\varphi=(-1)^d$ (Corollary~\ref{cor:nonnesteddegree}).
\end{enumerate}
\end{theorem}

Theorem~\ref{thm:unique} reformulates $\W\cvec=\one$ as a coefficient characterization. Among vertex resolutions whose fan coordinates lie in $\QQ(z)$, the ruling-coefficient condition for the $|\M_{2n}|$ reflected fan closures determines $[V_{2n}]$ uniquely; no rotation-invariance hypothesis is needed. The restriction to $a$-independent fan coordinates is essential.

The state-basis sums over cyclic and dihedral matching orbits form $\BaseRing$-bases of the respective invariant submodules (Proposition~\ref{prop:dof} and Corollary~\ref{cor:flipstate}). Closed bouquet fronts realize the Rutherford degree bound in every even valency at least four. Explicit six-valent calculations illustrate the fan coefficients and their conversion to rotation-orbit coordinates.

\subsection*{Organization} Section~\ref{sec:prelim} fixes the spatial and Legendrian diagram conventions and recalls the classical coefficient theorem. Section~\ref{sec:fan} constructs the ruling matrix and the vertex coefficients. Section~\ref{sec:top} develops the general skein construction, while Section~\ref{sec:fan-skein} proves integral equivariance and recovers the ruling polynomial. These arguments use the ruling matrix and its boundary-state interpretation but do not require the explicit coefficient formula, which is established in Section~\ref{sec:edgeformula}. Section~\ref{sec:examples} gives closed graph examples and the six-valent coefficient table. Appendix~\ref{sec:minimal-families} studies minimal rotation-closed diagram families; Appendix~\ref{app:six-calculations} records the six-valent matrices and direct skein calculations. Neither appendix is needed for the construction or the coefficient theorem.

\section{Preliminaries}\label{sec:prelim}
We first recall rigid-vertex spatial graphs and their classical polynomial invariants, then introduce Legendrian fronts and normal rulings. Ng's resolution provides the link between these two settings.

\subsection{Rigid-vertex spatial graphs and diagram moves}\label{sec:spatial}

A \emph{rigid-vertex spatial graph} is an unoriented graph embedded in three-space, with a small rigid disk at each vertex and the incident edges attached to its boundary in cyclic order. During isotopy the disk moves as a whole; its attachment sites cannot be interchanged independently. Reading the attachments from a chosen face gives an oriented cyclic order. Looking from the other face reverses this order, and no first attachment is distinguished. Unless a co-orientation is specified below, the vertex disk has no distinguished face. We allow positive even vertex valencies, suppress unlabelled bivalent vertices, and exclude isolated vertices of valency zero. Closed link components are allowed.

\begin{figure}[ht]\centering
\definecolor{exblue}{RGB}{35,95,155}
\definecolor{exorange}{RGB}{190,90,20}
\definecolor{eyeone}{RGB}{35,95,155}
\definecolor{eyetwo}{RGB}{190,90,20}
\definecolor{eyethree}{RGB}{40,140,60}
\definecolor{eyefour}{RGB}{130,60,160}
\definecolor{eyefive}{RGB}{110,110,110}
\begin{tikzpicture}[x=7mm,y=7mm,line width=0.75pt,line cap=round,line join=round]
\path[use as bounding box] (-0.9,-3.75) rectangle (6.5,4.0);
\draw[exblue] (0,1.75) -- (1.3,3.5);
\draw[exblue] (0,1.75) -- (1.3,2.8);
\draw[exblue] (0,1.75) -- (1.3,2.1);
\draw[exblue] (0,1.75) -- (1.3,1.4);
\draw[exblue] (0,1.75) -- (1.3,0.7);
\draw[exblue] (0,1.75) -- (1.3,0.0);
\draw[exblue] (0,-2.05) -- (1.3,-1.0);
\draw[exorange] (0,-2.05) -- (1.3,-1.7);
\draw[exblue] (0,-2.05) -- (1.3,-2.4);
\draw[exorange] (0,-2.05) -- (1.3,-3.1);
\draw[exblue] (1.3,3.5)--(1.8,3.5);
\draw[exblue] (1.3,2.8)--(1.8,2.8);
\draw[exblue] (1.3,2.1)--(1.8,2.1);
\draw[exblue] (1.3,1.4)--(1.8,1.4);
\draw[exblue] (1.3,0.7)--(1.8,0.7);
\draw[exblue] (1.3,0.0)--(1.8,0.0);
\draw[exblue] (1.3,-1.0)--(1.8,-1.0);
\draw[exorange] (1.3,-1.7)--(1.8,-1.7);
\draw[exblue] (1.3,-2.4)--(1.8,-2.4);
\draw[exorange] (1.3,-3.1)--(1.8,-3.1);
\draw[exblue] (1.8,3.5)--(2.6,3.5);
\draw[exblue] (1.8,1.4)--(2.6,1.4);
\draw[exblue] (1.8,0.7)--(2.6,0.7);
\draw[exblue] (1.8,0.0)--(2.6,0.0);
\draw[exblue] (1.8,-1.0)--(2.6,-1.0);
\draw[exorange] (1.8,-3.1)--(2.6,-3.1);
\draw[exblue] (1.80,2.10) .. controls (2.20,2.10) and (2.20,2.80) .. (2.60,2.80);
\draw[exblue,preaction={draw=white,line width=3.4pt,line cap=butt}] (1.80,2.80) .. controls (2.20,2.80) and (2.20,2.10) .. (2.60,2.10);
\draw[exblue] (1.80,-2.40) .. controls (2.20,-2.40) and (2.20,-1.70) .. (2.60,-1.70);
\draw[exorange,preaction={draw=white,line width=3.4pt,line cap=butt}] (1.80,-1.70) .. controls (2.20,-1.70) and (2.20,-2.40) .. (2.60,-2.40);
\draw[exblue] (2.6,3.5)--(3.1,3.5);
\draw[exblue] (2.6,2.1)--(3.1,2.1);
\draw[exblue] (2.6,2.8)--(3.1,2.8);
\draw[exblue] (2.6,1.4)--(3.1,1.4);
\draw[exblue] (2.6,0.7)--(3.1,0.7);
\draw[exblue] (2.6,0.0)--(3.1,0.0);
\draw[exblue] (2.6,-1.0)--(3.1,-1.0);
\draw[exorange] (2.6,-2.4)--(3.1,-2.4);
\draw[exblue] (2.6,-1.7)--(3.1,-1.7);
\draw[exorange] (2.6,-3.1)--(3.1,-3.1);
\draw[exblue] (3.1,3.5)--(3.9,3.5);
\draw[exblue] (3.1,2.1)--(3.9,2.1);
\draw[exblue] (3.1,2.8)--(3.9,2.8);
\draw[exblue] (3.1,1.4)--(3.9,1.4);
\draw[exblue] (3.1,0.7)--(3.9,0.7);
\draw[exorange] (3.1,-2.4)--(3.9,-2.4);
\draw[exblue] (3.1,-1.7)--(3.9,-1.7);
\draw[exorange] (3.1,-3.1)--(3.9,-3.1);
\draw[exblue] (3.10,-1.00) .. controls (3.50,-1.00) and (3.50,0.00) .. (3.90,0.00);
\draw[exblue,preaction={draw=white,line width=3.4pt,line cap=butt}] (3.10,0.00) .. controls (3.50,0.00) and (3.50,-1.00) .. (3.90,-1.00);
\draw[exblue] (3.9,3.5)--(4.7,3.5);
\draw[exblue] (3.9,2.1)--(4.7,2.1);
\draw[exblue] (3.9,2.8)--(4.7,2.8);
\draw[exblue] (3.9,1.4)--(4.7,1.4);
\draw[exblue] (3.9,0.7)--(4.7,0.7);
\draw[exblue] (3.9,-1.0)--(4.7,-1.0);
\draw[exblue] (3.9,0.0)--(4.7,0.0);
\draw[exorange] (3.9,-2.4)--(4.7,-2.4);
\draw[exblue] (3.9,-1.7)--(4.7,-1.7);
\draw[exorange] (3.9,-3.1)--(4.7,-3.1);
\draw[exblue] (4.70,2.80)--(5.18,3.28) .. controls (5.55,3.65) and (5.55,2.65) .. (5.18,3.02)--(4.70,3.50);
\draw[exblue,preaction={draw=white,line width=3.4pt,line cap=butt}] (5.17,3.03)--(4.93,3.27);
\draw[exblue] (4.70,1.40)--(5.18,1.88) .. controls (5.55,2.25) and (5.55,1.25) .. (5.18,1.62)--(4.70,2.10);
\draw[exblue,preaction={draw=white,line width=3.4pt,line cap=butt}] (5.17,1.63)--(4.93,1.87);
\draw[exblue] (4.70,0.00)--(5.18,0.48) .. controls (5.55,0.85) and (5.55,-0.15) .. (5.18,0.22)--(4.70,0.70);
\draw[exblue,preaction={draw=white,line width=3.4pt,line cap=butt}] (5.17,0.23)--(4.93,0.47);
\draw[exblue] (4.70,-1.70)--(5.18,-1.22) .. controls (5.55,-0.85) and (5.55,-1.85) .. (5.18,-1.48)--(4.70,-1.00);
\draw[exblue,preaction={draw=white,line width=3.4pt,line cap=butt}] (5.17,-1.47)--(4.93,-1.23);
\draw[exorange] (4.70,-3.10)--(5.18,-2.62) .. controls (5.55,-2.25) and (5.55,-3.25) .. (5.18,-2.88)--(4.70,-2.40);
\draw[exorange,preaction={draw=white,line width=3.4pt,line cap=butt}] (5.17,-2.87)--(4.93,-2.63);
\node[font=\scriptsize] at (2.20,2.87) {$c_{2}$};
\node[font=\scriptsize] at (3.50,0.05) {$c_{6}$};
\node[font=\scriptsize] at (2.20,-1.63) {$c_{8}$};
\node[font=\scriptsize] at (6.00,3.15) {$\kappa_{1}$};
\node[font=\scriptsize] at (6.00,1.75) {$\kappa_{2}$};
\node[font=\scriptsize] at (6.00,0.35) {$\kappa_{3}$};
\node[font=\scriptsize] at (6.00,-1.35) {$\kappa_{4}$};
\node[font=\scriptsize] at (6.00,-2.75) {$\kappa_{5}$};
\node[above,font=\small,text=exblue,inner sep=2pt] at (3.70,3.50) {$K_1$};
\node[below,font=\small,text=exorange,inner sep=2pt] at (3.70,-3.10) {$K_2$};
\fill (0,1.75) circle[radius=1.6pt];
\fill (0,-2.05) circle[radius=1.6pt];
\node[left,font=\small,inner sep=3pt] at (0,1.75) {$v$};
\node[left,font=\small,inner sep=3pt] at (0,-2.05) {$w$};
\node[font=\scriptsize,inner sep=1pt,fill=white] at (1.05,3.50) {1};
\node[font=\scriptsize,inner sep=1pt,fill=white] at (1.05,2.80) {2};
\node[font=\scriptsize,inner sep=1pt,fill=white] at (1.05,2.10) {3};
\node[font=\scriptsize,inner sep=1pt,fill=white] at (1.05,1.40) {4};
\node[font=\scriptsize,inner sep=1pt,fill=white] at (1.05,0.70) {5};
\node[font=\scriptsize,inner sep=1pt,fill=white] at (1.05,0.00) {6};
\node[font=\scriptsize,inner sep=1pt,fill=white] at (1.05,-1.00) {7};
\node[font=\scriptsize,inner sep=1pt,fill=white] at (1.05,-1.70) {8};
\node[font=\scriptsize,inner sep=1pt,fill=white] at (1.05,-2.40) {9};
\node[font=\scriptsize,inner sep=1pt,fill=white] at (1.05,-3.10) {10};
\end{tikzpicture}
\caption{The running example $D$: a rigid-vertex spatial graph with a six-valent vertex $v$ and a four-valent vertex $w$. Half-edges are labelled clockwise from the top at each vertex, crossings are $c_2,c_6,c_8$ and curls are $\kappa_1,\dots,\kappa_5$. Blue and orange mark the virtual components $K_1$ and $K_2$, respectively.}\label{fig:ex-spatial}
\end{figure}
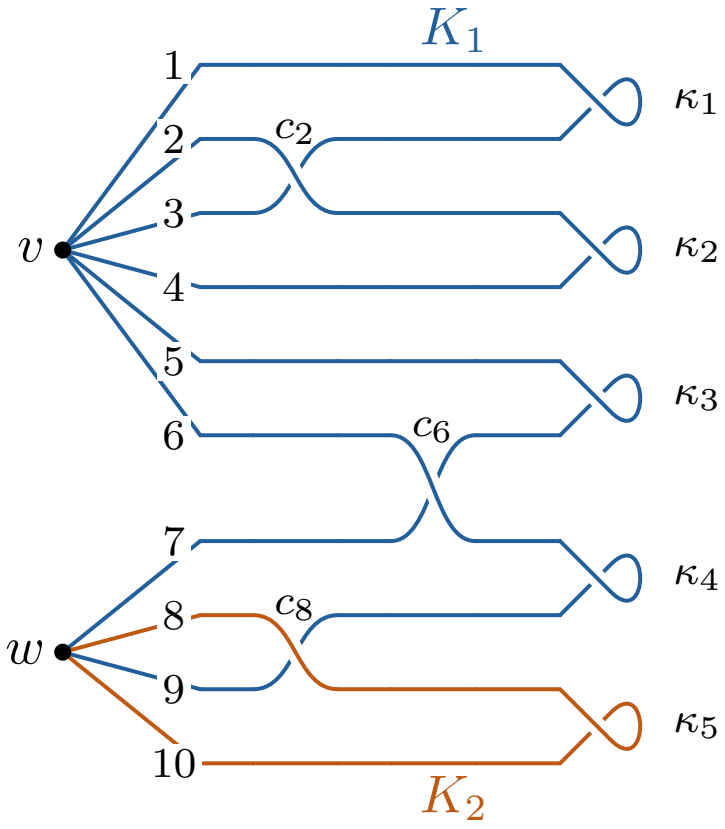

\begin{example}[running example]\label{ex:running}
Figure~\ref{fig:ex-spatial} shows the diagram $D$ of a rigid-vertex spatial graph that accompanies the whole paper. It has a six-valent vertex $v$ and a four-valent vertex $w$, whose incident half-edges are labelled $1,\dots,6$ and $7,\dots,10$. All half-edges leave the vertex disks to the right, so these labels are the clockwise orders at $v$ and at $w$, read from the top. The diagram has three ordinary crossings $c_2,c_6,c_8$ and five curls $\kappa_1,\dots,\kappa_5$; the curls are the kinks that Ng's resolution attaches to right cusps, as explained in Section~\ref{sec:Ng}. The edges of $D$ are $\{1,3\}$, $\{2,4\}$, $\{5,7\}$, $\{6,9\}$ and $\{8,10\}$: two loops at $v$, one loop at $w$, and two edges joining $v$ to $w$. The two colours anticipate the virtual resolution of Definition~\ref{def:virtual-writhe}.
\end{example}

A diagram is a generic planar projection with over/under information at ordinary crossings. Such a crossing is not a graph vertex. An \emph{edge framing} is a ribbon thickening along the edge, with its attachment data at the vertex disks. In a diagram the \emph{blackboard framing} is the ribbon obtained by a small parallel displacement in the projection plane. An RI curl changes this framing by one twist. We retain these framing changes in the skein calculations and later normalize the evaluation to obtain an unframed invariant.

For local diagrams with $2n$ endpoints, $n\ge1$, equip the oriented unit disk $D^2$ with the equally spaced marked points
\begin{equation}\label{eq:marked-points}
p_i^{(2n)}=(\cos\theta_i,\sin\theta_i),\qquad
\theta_i=\pi-\frac{(2i-1)\pi}{2n},\qquad 1\le i\le2n.
\end{equation}
For $n=0$ there are no marked points. The labels increase clockwise and specify fixed boundary positions. The horizontal diameter passes through the gaps between $p_{2n}^{(2n)},p_1^{(2n)}$ and between $p_n^{(2n)},p_{n+1}^{(2n)}$. We omit the superscript when the boundary size is understood. Local planar isotopies fix the boundary pointwise. Rectangular drawings are presentations obtained by orientation-preserving reparametrization, with labels transported accordingly; their sides need not carry the same number of endpoints.

The spatial diagram moves RI, RII and RIII are the usual Reidemeister moves on edges. The sign of an RI curl is the sign of its sole crossing after orienting the strand, independent of reversing that orientation. RII introduces or removes two cancelling crossings, and RIII passes a strand across a crossing. We use the local versions obtained by exchanging all over/under information as well.

\begin{figure}[ht]\centering
\begingroup
\providecommand{\SmoothRIIIGapWidth}{3.0pt}
\providecommand{\SmoothRIIIPaths}[1]{%
  \ifnum#1=1\relax
    \draw (0.866025404,0.500000000)--(0.831384388,0.480000000)
      .. controls (0.779422864,0.450000000) and (0.689861339,0.485125110) .. (0.605379307,0.471452283)
      .. controls (0.070326436,0.384857707) and (-0.368459769,0.131524374) .. (-0.710979307,-0.288547717)
      .. controls (-0.765061339,-0.354874890) and (-0.779422864,-0.450000000) .. (-0.831384388,-0.480000000)--(-0.866025404,-0.500000000);
    \draw (0.000000000,1.000000000)--(0.000000000,0.960000000)
      .. controls (0.000000000,0.900000000) and (0.075200000,0.840000000) .. (0.105600000,0.760000000)
      .. controls (0.298133333,0.253333333) and (0.298133333,-0.253333333) .. (0.105600000,-0.760000000)
      .. controls (0.075200000,-0.840000000) and (0.000000000,-0.900000000) .. (0.000000000,-0.960000000)--(0.000000000,-1.000000000);
    \draw (-0.866025404,0.500000000)--(-0.831384388,0.480000000)
      .. controls (-0.779422864,0.450000000) and (-0.765061339,0.354874890) .. (-0.710979307,0.288547717)
      .. controls (-0.368459769,-0.131524374) and (0.070326436,-0.384857707) .. (0.605379307,-0.471452283)
      .. controls (0.689861339,-0.485125110) and (0.779422864,-0.450000000) .. (0.831384388,-0.480000000)--(0.866025404,-0.500000000);
    \draw[white,line width=\SmoothRIIIGapWidth,line cap=butt]
      (0.116842353,-0.335272495) .. controls (0.181546409,-0.361868449) and (0.248053132,-0.385342093) .. (0.316362521,-0.405693426);
    \draw (0.116842353,-0.335272495) .. controls (0.181546409,-0.361868449) and (0.248053132,-0.385342093) .. (0.316362521,-0.405693426);
    \draw[white,line width=\SmoothRIIIGapWidth,line cap=butt]
      (-0.509522074,0.071131267) .. controls (-0.457742607,0.022149267) and (-0.404160474,-0.023710422) .. (-0.348775674,-0.066447801);
    \draw (-0.509522074,0.071131267) .. controls (-0.457742607,0.022149267) and (-0.404160474,-0.023710422) .. (-0.348775674,-0.066447801);
    \draw[white,line width=\SmoothRIIIGapWidth,line cap=butt]
      (0.193159553,0.476824693) .. controls (0.209689476,0.407491360) and (0.222614065,0.338158027) .. (0.231933321,0.268824693);
    \draw (0.193159553,0.476824693) .. controls (0.209689476,0.407491360) and (0.222614065,0.338158027) .. (0.231933321,0.268824693);
  \else
    \draw (0.866025404,0.500000000)--(0.831384388,0.480000000)
      .. controls (0.779422864,0.450000000) and (0.765061339,0.354874890) .. (0.710979307,0.288547717)
      .. controls (0.368459769,-0.131524374) and (-0.070326436,-0.384857707) .. (-0.605379307,-0.471452283)
      .. controls (-0.689861339,-0.485125110) and (-0.779422864,-0.450000000) .. (-0.831384388,-0.480000000)--(-0.866025404,-0.500000000);
    \draw (0.000000000,1.000000000)--(0.000000000,0.960000000)
      .. controls (0.000000000,0.900000000) and (-0.075200000,0.840000000) .. (-0.105600000,0.760000000)
      .. controls (-0.298133333,0.253333333) and (-0.298133333,-0.253333333) .. (-0.105600000,-0.760000000)
      .. controls (-0.075200000,-0.840000000) and (0.000000000,-0.900000000) .. (0.000000000,-0.960000000)--(0.000000000,-1.000000000);
    \draw (-0.866025404,0.500000000)--(-0.831384388,0.480000000)
      .. controls (-0.779422864,0.450000000) and (-0.689861339,0.485125110) .. (-0.605379307,0.471452283)
      .. controls (-0.070326436,0.384857707) and (0.368459769,0.131524374) .. (0.710979307,-0.288547717)
      .. controls (0.765061339,-0.354874890) and (0.779422864,-0.450000000) .. (0.831384388,-0.480000000)--(0.866025404,-0.500000000);
    \draw[white,line width=\SmoothRIIIGapWidth,line cap=butt]
      (-0.316362521,0.405693426) .. controls (-0.248053132,0.385342093) and (-0.181546409,0.361868449) .. (-0.116842353,0.335272495);
    \draw (-0.316362521,0.405693426) .. controls (-0.248053132,0.385342093) and (-0.181546409,0.361868449) .. (-0.116842353,0.335272495);
    \draw[white,line width=\SmoothRIIIGapWidth,line cap=butt]
      (0.348775674,0.066447801) .. controls (0.404160474,0.023710422) and (0.457742607,-0.022149267) .. (0.509522074,-0.071131267);
    \draw (0.348775674,0.066447801) .. controls (0.404160474,0.023710422) and (0.457742607,-0.022149267) .. (0.509522074,-0.071131267);
    \draw[white,line width=\SmoothRIIIGapWidth,line cap=butt]
      (-0.231933321,-0.268824693) .. controls (-0.222614065,-0.338158027) and (-0.209689476,-0.407491360) .. (-0.193159553,-0.476824693);
    \draw (-0.231933321,-0.268824693) .. controls (-0.222614065,-0.338158027) and (-0.209689476,-0.407491360) .. (-0.193159553,-0.476824693);
  \fi
}


\renewcommand{\SmoothRIIIGapWidth}{3.2pt}
\newcommand{\SpatialMoveBoundary}[1]{%
  \draw[gray!55,line width=0.35pt] (0,0) circle[radius=1];
  \foreach \j in {1,...,#1}{%
    \pgfmathsetmacro{\SpatialMoveAngle}{180-(2*\j-1)*180/#1}%
    \fill (\SpatialMoveAngle:1) circle[radius=0.85pt];
  }
}
\newcommand{\SpatialMoveCurl}[1]{%
  \ifnum#1=1\relax
    \draw (0,1)--(0,0.94)
      .. controls (0,0.75) and (-0.55,0.55) .. (-0.3,0.3)
      --(-0.09,0.09);
    \draw (0.09,-0.09)--(0.2,-0.2)
      .. controls (0.7,-0.7) and (0.7,0.7) .. (0.2,0.2)
      --(-0.3,-0.3)
      .. controls (-0.55,-0.55) and (0,-0.75) .. (0,-0.94)
      --(0,-1);
  \else
    \draw (0,1)--(0,0.94)
      .. controls (0,0.75) and (-0.55,0.55) .. (-0.3,0.3)
      --(0.2,-0.2)
      .. controls (0.7,-0.7) and (0.7,0.7) .. (0.2,0.2)
      --(0.09,0.09);
    \draw (-0.09,-0.09)--(-0.3,-0.3)
      .. controls (-0.55,-0.55) and (0,-0.75) .. (0,-0.94)
      --(0,-1);
  \fi
  \SpatialMoveBoundary{2}
}
\newcommand{\SpatialMoveBigon}[1]{%
  \ifnum#1=1\relax
    \draw (0.707106781,0.707106781)--(0.65,0.65)
      .. controls (0.55,0.55) and (-0.42,0.35) .. (-0.42,0)
      .. controls (-0.42,-0.35) and (0.55,-0.55) .. (0.65,-0.65)
      --(0.707106781,-0.707106781);
    \draw[preaction={draw=white,line width=3.2pt},line cap=butt]
      (-0.707106781,0.707106781)--(-0.65,0.65)
      .. controls (-0.55,0.55) and (0.42,0.35) .. (0.42,0)
      .. controls (0.42,-0.35) and (-0.55,-0.55) .. (-0.65,-0.65)
      --(-0.707106781,-0.707106781);
  \else
    \foreach \sign in {-1,1}{%
      \draw (\sign*0.707106781,0.707106781)--(\sign*0.65,0.65)
        .. controls (\sign*0.4,0.4) and (\sign*0.4,-0.4)
        .. (\sign*0.65,-0.65)--(\sign*0.707106781,-0.707106781);
    }
  \fi
  \SpatialMoveBoundary{4}
}
\begin{tikzpicture}[x=7.5mm,y=7.5mm,line width=0.75pt,
    line cap=round,line join=round,every node/.style={font=\small}]
  \path[use as bounding box] (-1.2,-5.35) rectangle (11.7,1.25);
  \begin{scope}[shift={(2.0,0)}]\SpatialMoveCurl{1}\end{scope}
  \draw[<->,line width=0.6pt] (3.20,0)--(4.10,0)
    node[midway,above=3pt] {$\mathrm{RI}_{+}$};
  \begin{scope}[shift={(5.3,0)}]
    \draw (0,1)--(0,-1);
    \SpatialMoveBoundary{2}
  \end{scope}
  \draw[<->,line width=0.6pt] (6.50,0)--(7.40,0)
    node[midway,above=3pt] {$\mathrm{RI}_{-}$};
  \begin{scope}[shift={(8.6,0)}]\SpatialMoveCurl{0}\end{scope}
  \node at (5.3,-1.55) {(a) $\mathrm{RI}_{\pm}$};

  \begin{scope}[shift={(0,-3.65)}]\SpatialMoveBigon{1}\end{scope}
  \draw[<->,line width=0.6pt] (1.20,-3.65)--(1.90,-3.65);
  \begin{scope}[shift={(3.1,-3.65)}]\SpatialMoveBigon{0}\end{scope}
  \node at (1.55,-5.20) {(b) $\mathrm{RII}$};

  \begin{scope}[shift={(7.4,-3.65)}]
    \SmoothRIIIPaths{1}\SpatialMoveBoundary{6}
  \end{scope}
  \draw[<->,line width=0.6pt] (8.60,-3.65)--(9.30,-3.65);
  \begin{scope}[shift={(10.5,-3.65)}]
    \SmoothRIIIPaths{2}\SpatialMoveBoundary{6}
  \end{scope}
  \node at (8.95,-5.20) {(c) $\mathrm{RIII}$};
\end{tikzpicture}
\endgroup


\caption{The edge moves RI--RIII, drawn in marked disks. The signs in RI record the signs of the curls, not the direction of the move. The arrows denote geometric moves, without skein coefficients.}\label{fig:spatial-moves}
\end{figure}
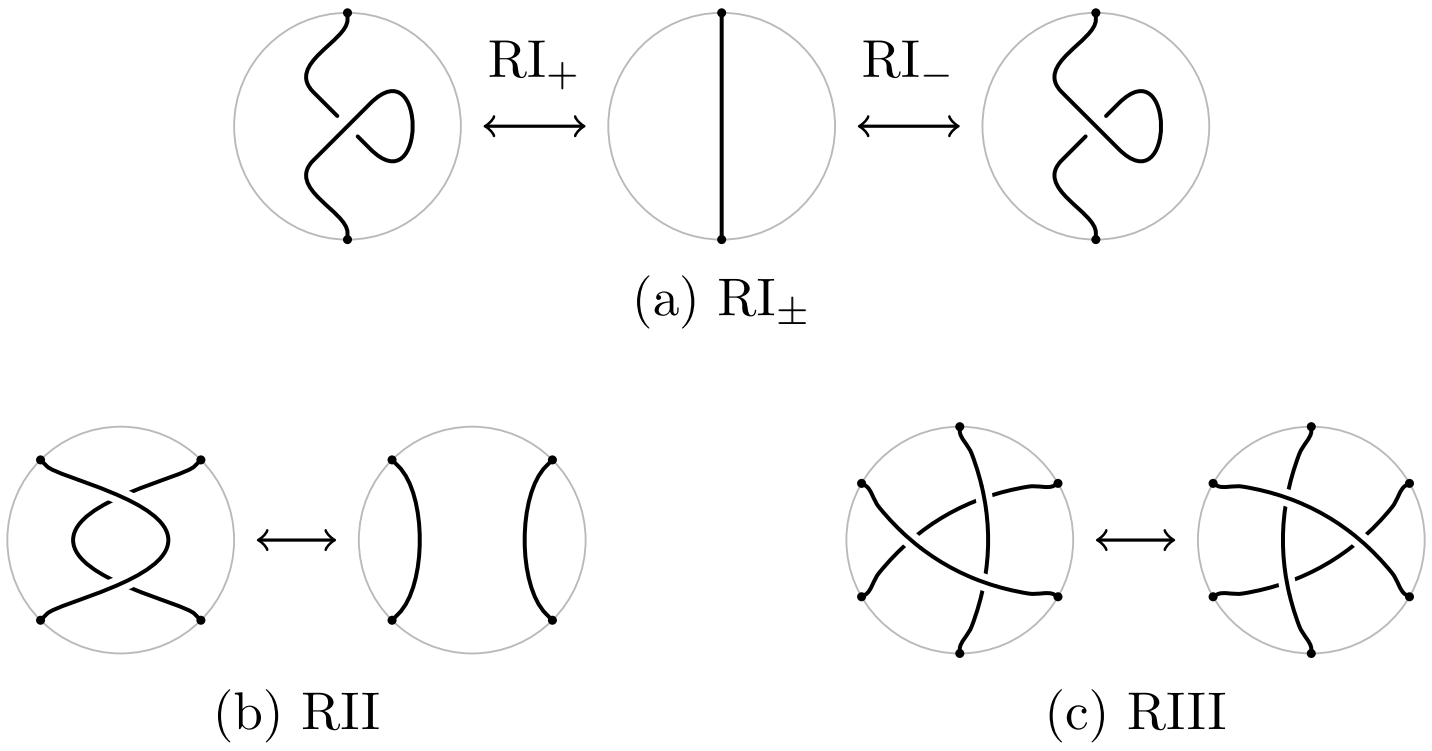

The move RIV passes an edge over or under a vertex disk and all its incident strands. For a $(2m-2)$-valent vertex, write these two local versions as $\mathrm{RIV}^{(2m-2)}_+$ and $\mathrm{RIV}^{(2m-2)}_-$. The subscript $+$ means an overpass and $-$ an underpass; these subscripts are not oriented crossing signs. The local disk has $2m$ boundary endpoints, including the two ends of the passing edge.

\begin{figure}[ht]\centering
\begingroup
\newcommand{\SpatialRIVPicture}[2]{%
  \begin{scope}[rotate=22.5]
    \def\SpatialRIVArc{%
      (0,1)--(0,0.94)
      .. controls (0,0.82) and ({#2*0.50},0.82) .. ({#2*0.50},0.64)
      --({#2*0.50},-0.64)
      .. controls ({#2*0.50},-0.82) and (0,-0.82) .. (0,-0.94)
      --(0,-1)%
    }%
    \ifnum#1=1\relax
      \foreach \j in {1,2,3,5,6,7}{%
        \draw (0,0)--({90-45*\j}:1);
      }
      \draw[preaction={draw=white,line width=3.2pt},line cap=butt]
        \SpatialRIVArc;
    \else
      \draw \SpatialRIVArc;
      \foreach \j in {1,2,3,5,6,7}{%
        \draw[preaction={draw=white,line width=3.2pt},line cap=butt]
          (0,0)--({90-45*\j}:1);
      }
    \fi
    \foreach \j in {1,2,3,5,6,7}{%
      \draw (0,0)--({90-45*\j}:0.20);
    }
    \fill (0,0) circle[radius=1.35pt];
  \end{scope}
  \draw[gray!55,line width=0.35pt] (0,0) circle[radius=1];
  \foreach \j in {1,...,8}{%
    \pgfmathsetmacro{\SpatialRIVAngle}{180-(2*\j-1)*180/8}%
    \fill (\SpatialRIVAngle:1) circle[radius=0.85pt];
  }
}
\begin{tikzpicture}[x=8mm,y=8mm,line width=0.75pt,
    line cap=round,line join=round,every node/.style={font=\small}]
  \path[use as bounding box] (-1.2,-1.95) rectangle (11.9,1.25);
  \begin{scope}\SpatialRIVPicture{1}{-1}\end{scope}
  \draw[<->,line width=0.6pt] (1.20,0)--(2.00,0);
  \begin{scope}[shift={(3.2,0)}]\SpatialRIVPicture{1}{1}\end{scope}
  \node at (1.6,-1.65) {(a) $\mathrm{RIV}^{(6)}_{+}$: overpass};

  \begin{scope}[shift={(7.5,0)}]\SpatialRIVPicture{0}{-1}\end{scope}
  \draw[<->,line width=0.6pt] (8.70,0)--(9.50,0);
  \begin{scope}[shift={(10.7,0)}]\SpatialRIVPicture{0}{1}\end{scope}
  \node at (9.1,-1.65) {(b) $\mathrm{RIV}^{(6)}_{-}$: underpass};
\end{tikzpicture}
\endgroup


\caption{The two RIV moves, illustrated at a six-valent vertex. At every crossing the passing strand lies over the incident edge in (a) and under it in (b). Each disk has eight equally spaced marked endpoints.}\label{fig:spatial-riv}
\end{figure}
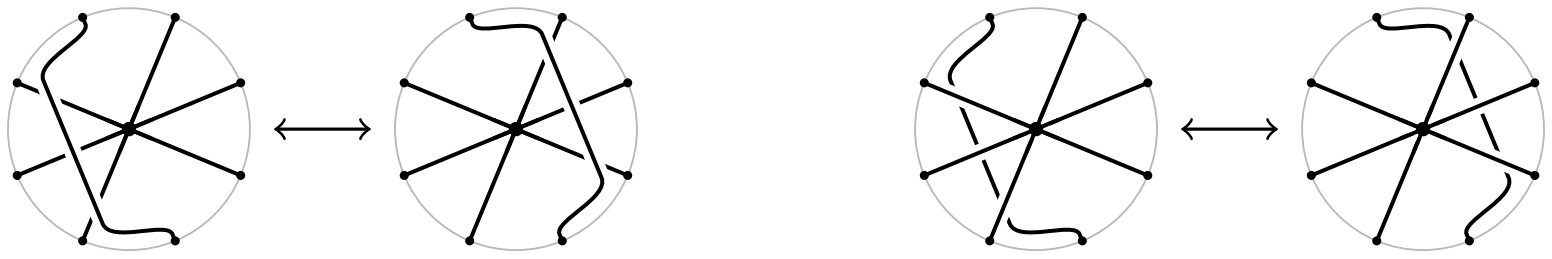

\begin{definition}[rigid-vertex turnover]\label{def:RV}
The move $\mathrm{RV}$ turns a rigid vertex disk through $\pi$ in space and drags its incident edges while fixing the exterior. This is the rigid turnover denoted $V^*$ in \cite[Section~III, Figure~9]{Kau89}, whose braiding comes from moving the disk as a whole. It is distinct from an arbitrary twist of two adjacent edges at a nonrigid vertex.

A vertex is \emph{co-oriented} if one of its faces is distinguished. Its diagram has a front or back face bit according to whether this face points towards or away from the viewer. The co-orientation is transported during isotopy: RV toggles the displayed face bit rather than changing the distinguished face.
\end{definition}

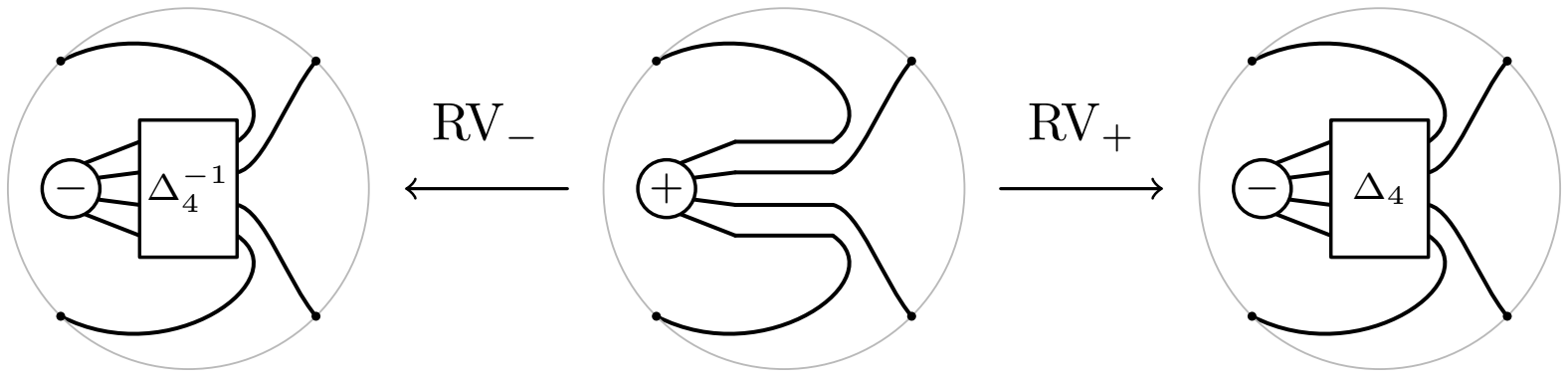
\begin{figure}[ht]\centering
\begingroup
\newcommand{\TurnoverDiskBoundary}{%
  \draw[gray!55,line width=0.35pt] (0,0) circle[radius=1];
  \foreach \ang in {135,45,-45,-135}{\fill (\ang:1) circle[radius=0.85pt];}
}
\newcommand{\TurnoverVertex}[1]{%
  \draw[fill=white,line width=0.65pt] (-0.65,0) circle[radius=0.16];
  \node[inner sep=0pt,font=\scriptsize] at (-0.65,0) {$#1$};
}
\newcommand{\TurnoverLegs}{%
  \draw (-0.575,0.141)--(-0.27,0.26);
  \draw (-0.502,0.060)--(-0.27,0.09);
  \draw (-0.502,-0.060)--(-0.27,-0.09);
  \draw (-0.575,-0.141)--(-0.27,-0.26);
}
\newcommand{\TurnoverTails}{%
  \draw (0.27,0.26) .. controls (0.62,0.50) and (-0.10,1.02) .. (135:1);
  \draw (0.27,0.09) .. controls (0.42,0.12) and (0.55,0.52) .. (45:1);
  \draw (0.27,-0.09) .. controls (0.42,-0.12) and (0.55,-0.52) .. (-45:1);
  \draw (0.27,-0.26) .. controls (0.62,-0.50) and (-0.10,-1.02) .. (-135:1);
}
\newcommand{\TurnoverCoupon}[1]{%
  \draw[fill=white,line width=0.65pt] (-0.27,-0.38) rectangle (0.27,0.38);
  \node[inner sep=0pt,font=\tiny] at (0,0) {$#1$};
}
\newcommand{\TurnoverPlain}{%
  \TurnoverLegs
  \foreach \y in {0.26,0.09,-0.09,-0.26}{\draw (-0.27,\y)--(0.27,\y);}
  \TurnoverTails
  \TurnoverVertex{+}
  \TurnoverDiskBoundary
}
\newcommand{\TurnoverTurned}[1]{%
  \TurnoverLegs
  \TurnoverTails
  \TurnoverCoupon{#1}
  \TurnoverVertex{-}
  \TurnoverDiskBoundary
}
\newcommand{\TurnoverCrossing}[3]{%
  \pgfmathsetmacro{\ytop}{1.05-0.7*(#2-1)}%
  \pgfmathsetmacro{\ybot}{\ytop-0.7}%
  \foreach \lev in {1,2,3,4}{%
    \ifnum\lev=#2\relax\else\ifnum\lev=\numexpr#2+1\relax\else
      \pgfmathsetmacro{\yy}{1.05-0.7*(\lev-1)}%
      \draw (#1,\yy)--(#1+0.7,\yy);
    \fi\fi
  }
  \ifnum#3=1\relax
    \draw (#1,\ytop) .. controls (#1+0.35,\ytop) and (#1+0.35,\ybot) .. (#1+0.7,\ybot);
    \draw[preaction={draw=white,line width=3.4pt,line cap=butt}]
      (#1,\ybot) .. controls (#1+0.35,\ybot) and (#1+0.35,\ytop) .. (#1+0.7,\ytop);
  \else
    \draw (#1,\ybot) .. controls (#1+0.35,\ybot) and (#1+0.35,\ytop) .. (#1+0.7,\ytop);
    \draw[preaction={draw=white,line width=3.4pt,line cap=butt}]
      (#1,\ytop) .. controls (#1+0.35,\ytop) and (#1+0.35,\ybot) .. (#1+0.7,\ybot);
  \fi
}
\newcommand{\TurnoverBraid}[1]{%
  \foreach \lev in {1.05,0.35,-0.35,-1.05}{\draw (-0.2,\lev)--(0,\lev) (4.2,\lev)--(4.4,\lev);}
  \TurnoverCrossing{0}{1}{#1}
  \TurnoverCrossing{0.7}{2}{#1}
  \TurnoverCrossing{1.4}{3}{#1}
  \TurnoverCrossing{2.1}{1}{#1}
  \TurnoverCrossing{2.8}{2}{#1}
  \TurnoverCrossing{3.5}{1}{#1}
}
\begin{tikzpicture}[x=12mm,y=12mm,line width=0.75pt,
    line cap=round,line join=round,every node/.style={font=\small}]
  \path[use as bounding box] (-0.3,-3.65) rectangle (10.9,1.2);
  \begin{scope}[shift={(2.0,0)}]\TurnoverTurned{\Delta_4^{-1}}\end{scope}
  \draw[<-,line width=0.6pt] (3.20,0)--(4.10,0)
    node[midway,above=3pt] {$\mathrm{RV}_{-}$};
  \begin{scope}[shift={(5.3,0)}]\TurnoverPlain\end{scope}
  \draw[->,line width=0.6pt] (6.50,0)--(7.40,0)
    node[midway,above=3pt] {$\mathrm{RV}_{+}$};
  \begin{scope}[shift={(8.6,0)}]\TurnoverTurned{\Delta_4}\end{scope}
  \node at (5.3,-1.55) {(a) $\mathrm{RV}_{\pm}$ in the one-sided presentation};
  \begin{scope}[shift={(1.15,-2.75)},x=7mm,y=5mm,line width=0.65pt]
    \TurnoverBraid{1}
    \node[font=\small] at (2.1,1.6) {$\Delta_4$};
  \end{scope}
  \begin{scope}[shift={(6.55,-2.75)},x=7mm,y=5mm,line width=0.65pt]
    \TurnoverBraid{0}
    \node[font=\small] at (2.1,1.6) {$\Delta_4^{-1}$};
  \end{scope}
  \node at (5.3,-3.5) {(b) The half twists, read from the vertex side (left) to the boundary side (right)};
\end{tikzpicture}
\endgroup

\caption{The one-sided rigid turnover for a four-valent vertex, drawn in marked disks. (a) All incident strands leave the vertex disk on its right side. The arrows show $\mathrm{RV}_{-}$ and $\mathrm{RV}_{+}$ from the central diagram to the left and right diagrams, respectively. Each turnover changes the visible face from $+$ to $-$, reverses the order of the attachments, and inserts the collar half twist $\Delta_4^{\pm1}$ shown as a coupon. The inverse moves have the opposite signs. The signs inside the vertex disks indicate the visible face; they are not crossing signs. All four outer endpoints remain fixed. (b) The half twists themselves; in $\Delta_4$ the ascending strand passes over at every crossing, and $\Delta_4^{-1}$ exchanges all crossings. The direction $s$ is calibrated so that a two-ended cap acquires a curl of sign $s$.}\label{fig:one-sided-turnover}
\end{figure}

Figure~\ref{fig:one-sided-turnover} uses a one-sided presentation of RV: all incident strands meet the right boundary of an auxiliary vertex coupon, and the collar acquires a half twist after the turnover. This is a choice of presentation, not a relocation of the attachment sites on the rigid disk. Write $\Delta_{2n}$ for the half-twist braid on the $2n$ incident strands and $\Delta_{2n}^{-1}$ for its inverse. We write $s=\pm1$ for the two directions, calibrated by requiring that the two-strand version turn an untwisted cap into a cap with a curl of sign $s$; the collar braid is $\Delta_{2n}^{s}$. Section~\ref{sec:vertex-turnovers} explains the reduction to this presentation and its framing correction.

A general turnover may have $\ell$ incident strands on the left and $m$ on the right of the vertex disk, with the disk turned over about any axis through its centre. Rotation invariance of the resolutions makes the axis immaterial, and Lemma~\ref{lem:one-sided-RV} shows that every such turnover is a composition of $\mathrm{RV}_{\pm}$ in the one-sided presentation with RI--RIV. Planar isotopy and RI--RV generate unframed rigid-vertex isotopy \cite[Section~III]{Kau89}. In particular, forgetting edge framings does not permit arbitrary exchanges of vertex attachments. The \emph{Legendrian} vertex move $\mathsf V$ introduced in Section~\ref{sec:fronts} is a different front move and should not be identified with this spatial turnover.

\begin{definition}[virtual resolution and self-writhe]\label{def:virtual-writhe}
At a $2n$-valent vertex, number the incident half-edges cyclically and pair $i$ with $i+n$, with indices modulo $2n$. Here \emph{opposite} means separated by $n$ positions in the cyclic order, rather than opposite geometric tangent directions. These pairs are independent of the first label and of the choice of face. Connecting them formally at every vertex gives the \emph{virtual resolution} of a graph diagram. Crossings needed to draw these local connections are declared virtual and carry no over/under information.

For a closed diagram $D$, choose an orientation on each virtual component. Define the \emph{component-wise self-writhe} $w(D)$ as the sum of the signs of the genuine crossings whose two branches lie on the same virtual component. Virtual crossings and genuine crossings between different components are excluded. Reversing one component reverses both tangent directions at each of its self-crossings, so this sum is independent of the chosen orientations. For a link diagram this is the sum of the self-writhes of its components. This extends the component-wise convention of \cite[Definitions~4.17 and~4.25]{ABK22} from links and four-valent graphs to the virtual resolution above in arbitrary even valency.
\end{definition}

Distinct pairs at one vertex can belong to the same global virtual component; their genuine crossings are then included in $w(D)$. This distinction is needed in the turnover calculation of Section~\ref{sec:vertex-turnovers}.

\begin{example}[self-writhe of the running example]\label{ex:writhe}
In Figure~\ref{fig:ex-spatial} the virtual resolution pairs $1$ with $4$, $2$ with $5$ and $3$ with $6$ at $v$, and $7$ with $9$ and $8$ with $10$ at $w$. Following the edges and these virtual pairs alternately, starting from half-edge $1$, gives
\[
1\xrightarrow{\ \kappa_1\ }3\xrightarrow{\ v\ }6\xrightarrow{\ \kappa_4\ }9\xrightarrow{\ w\ }7\xrightarrow{\ \kappa_3\ }5\xrightarrow{\ v\ }2\xrightarrow{\ \kappa_2\ }4\xrightarrow{\ v\ }1 ,
\]
a virtual component $K_1$ (blue) through the four edges $\{1,3\},\{6,9\},\{5,7\},\{2,4\}$, and a second component $K_2$ (orange) through the loop $\{8,10\}$ and the virtual pair $8$--$10$ at $w$. Orient $K_1$ so that half-edge $1$ points away from $v$; then $1,2,6,7$ point away from their vertices and $3,4,5,9$ towards them. The crossings $c_2$ (strand $2$ over strand $3$) and $c_6$ (strand $6$ over strand $7$) are self-crossings of $K_1$; at $c_2$ the overcrossing strand runs to the lower right and the undercrossing strand to the lower left, so its sign is $-1$. At $c_6$, both strands point away from their vertices: the overcrossing strand runs to the lower right and the undercrossing strand to the upper right, so its sign is $+1$. The crossing $c_8$ joins strand $8$ of $K_2$ to strand $9$ of $K_1$ and is not counted, and the three virtual crossings at $v$ and the one at $w$ carry no sign. The curls $\kappa_1,\dots,\kappa_4$ lie on $K_1$ and $\kappa_5$ on $K_2$; each is a negative kink. Hence
\[
w(K_1)=-1+1-4=-4,\qquad w(K_2)=-1,\qquad w(D)=-5 .
\]
Reversing the orientation of $K_1$ or of $K_2$ changes none of these signs.
\end{example}


\subsection{The Dubrovnik polynomial and the Kauffman--Vogel extension}\label{sec:kauffman-prelim}
The classical polynomial supplies the vertex-free evaluation used in Section~\ref{sec:top}. We fix its local pictures and normalization before introducing the Legendrian theory.

We use the Dubrovnik version of the Kauffman polynomial \cite[Section~VII]{Kau90}, with the local tangles $X,X',I,H$ fixed in Section~\ref{sec:intro}. The regular-isotopy relations, applied inside a larger diagram, are








\begin{equation}\label{eq:dubrovnik}
\begin{aligned}
\left[\KauffmanX[0]\right]-\left[\KauffmanXprime[0]\right]
&=z\left(\left[\KauffmanI[0]\right]-\left[\KauffmanH[0]\right]\right),\\[3pt]
\left[\KauffmanCurl{1}\right]&=a\left[\KauffmanArc\right],\qquad
\left[\KauffmanCurl{0}\right]=a^{-1}\left[\KauffmanArc\right],\\[3pt]
[L\sqcup\bigcirc]&=\delta[L],\qquad
\delta=1+\frac{a-a^{-1}}z.
\end{aligned}
\end{equation}
For nonempty closed diagrams we use the scalar normalization $[\bigcirc]=1$; the loop formula is then applied with $L$ nonempty. The degree-zero skein module instead has empty diagram $1$ and circle $\delta$. Its evaluation $E(L)$ of a nonempty closed diagram satisfies $E(L)=\delta[L]$. Indeed, descending-diagram recursion terminates in terms $a^k\delta^b$ with $b\ge1$, so $E(L)$ is divisible by $\delta$ in $\BaseRing$ and the normalized value $[L]$ already lies in $\BaseRing$. No inverse of $\delta$ is needed. The two normalizations must not be imposed simultaneously on the empty diagram.

For a nonempty unoriented link diagram $D$, use the component-wise self-writhe of Definition~\ref{def:virtual-writhe}; there are no virtual crossings in this case. The ambient-isotopy invariant is
\[
F_{\rm K}(D)=a^{-w(D)}[D].
\]
The curl relations in \eqref{eq:dubrovnik} are the weighted Kauffman relations $\mathrm{KI}_{\pm}$: a curl contributes $a^{\pm1}$. They differ from the unweighted diagram moves $\mathrm{RI}_{\pm}$ of Section~\ref{sec:spatial}. Writhe normalization cancels these factors, rather than imposing an unweighted curl relation on the framed evaluation.

For $4$-valent rigid-vertex spatial graphs, the Kauffman--Vogel relation \cite[Section~5]{KV92}, with the smoothing names fixed above, is




\begin{equation}\label{eq:KV}
\left[\KauffmanVertex\right]
=\left[\KauffmanX[0]\right]
-A\left[\KauffmanI[0]\right]
-B\left[\KauffmanH[0]\right],\qquad A-B=z.
\end{equation}
The signs agree with \cite[Definition~4.23]{ABK22}. One may work over a coefficient extension of $\BaseRing$ containing $A,B$ with $A-B=z$; the specialization used here is $(A,B)=(z-1,-1)$, giving $[X]+(1-z)[I]+[H]$. Applying this vertex rule and the Dubrovnik relations defines the scalar evaluation on nonempty four-valent diagrams. Its writhe normalization $F_{\rm KV}(D):=a^{-w(D)}[D]$, with $w$ as in Definition~\ref{def:virtual-writhe}, is the Kauffman--Vogel invariant in the component-wise normalization of \cite[Definitions~4.25 and~4.27]{ABK22}. Kauffman and Vogel use the total oriented writhe in \cite[Section~5]{KV92}. Section~\ref{sec:top} gives the general vertex-resolution construction, and Section~\ref{sec:fan-skein} provides the fan-front extension to arbitrary even valencies.


\subsection{Legendrian graphs and fronts}\label{sec:fronts}
\begin{figure}[ht]\centering
\begin{tikzpicture}[x=14mm,y=10.5mm,line width=0.8pt,
    line cap=round,every node/.style={font=\small}]
  \foreach \side in {-1,1}{%
    \draw[gray!50,dashed,line width=0.35pt]
      ({2.2*\side},-1.22)--({2.2*\side},1.22);
    \foreach \height in {-1,-0.55,0.55,1}{%
      \draw (0,0) .. controls ({0.68*\side},0)
        and ({1.30*\side},\height) .. ({2.2*\side},\height);
      \filldraw[fill=white,draw=black,line width=0.4pt]
        ({2.2*\side},\height) circle[radius=1.15pt];
    }
    \node[fill=white,inner sep=1pt] at ({2.2*\side},0) {$\vdots$};
  }
  \foreach \height/\lab in {1/{r+1},0.55/{r+2},-0.55/{r+\ell-1},-1/{r+\ell}}{%
    \node[left,inner sep=3pt] at (-2.2,\height) {$\lab$};
  }
  \foreach \height/\lab in {1/1,0.55/2,-0.55/{r-1},-1/r}{%
    \node[right,inner sep=3pt] at (2.2,\height) {$\lab$};
  }
  \fill (0,0) circle[radius=1.8pt];
  \node[below,inner sep=2pt] at (0,-0.12) {$v$};
  \node[below,inner sep=2pt] at (-1.25,-1.24) {$\ell$ left half-edges};
  \node[below,inner sep=2pt] at (1.25,-1.24) {$r$ right half-edges};
\end{tikzpicture}


\caption{A Legendrian vertex $v$ of type $(\ell,r)$: $\ell$ half-edges leave to the left and $r$ to the right. The right labels are $1,\dots,r$ and the left labels are $r+1,\dots,r+\ell$, both increasing from top to bottom. All branches have the same front tangent at $v$.}\label{fig:vertex-type}
\end{figure}
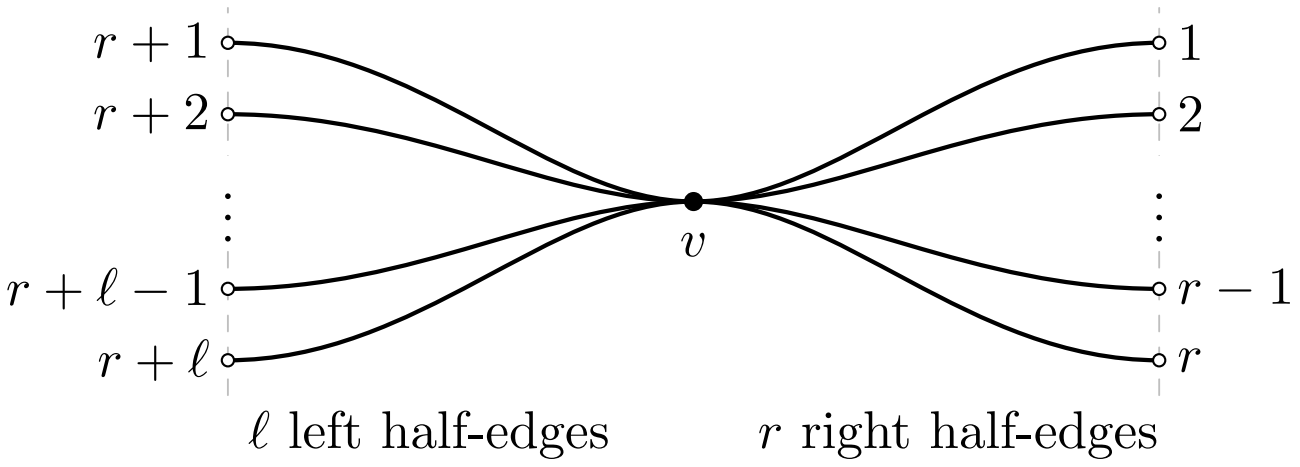

We work in $\mathbb R^3$ with the standard contact structure $\xi=\ker(dz-y\,dx)$ and use front projections to the $xz$-plane. A Legendrian graph is a spatial graph whose edges are Legendrian and which is smooth away from the vertices; at a vertex all edges are tangent to the contact plane. In the front, a vertex of type $(\ell,r)$ has $\ell$ half-edges leaving to the left and $r$ to the right. We label the right half-edges $1,\dots,r$ and the left half-edges $r+1,\dots,r+\ell$, in each case from top to bottom (the right-block-first convention of \cite[Section~2.2]{ABK22}). These are the labels before Ng's resolution; its left half-twist induces the clockwise order at the resolved vertex described in Section~\ref{sec:Ng}. We use the move labels of \cite[Figure~1]{ABK22}: (0a)--(0f), $\mathsf I$, $\mathsf{II}$, $\mathsf{III}$, and the vertex moves $\mathsf{IV}$ and $\mathsf V$. See also \cite[Figure~3]{OP} for the corresponding front moves, with different numbering. These are front moves, distinct from the topological moves of Section~\ref{sec:spatial}. In particular, Legendrian move $\mathsf V$ is not the rigid turnover RV. Move $\mathsf{IV}$ passes a strand across a vertex, while move $\mathsf V$ moves a half-edge from one side of a vertex to the other with the adjacent cusp. Consequently every vertex is Legendrian isotopic to one of type $(0,\ell+r)$, and a vertex of type $(0,2n)$ is denoted $\LegVertex_{2n}$. Figure~\ref{fig:vertex-type} depicts the general local model.

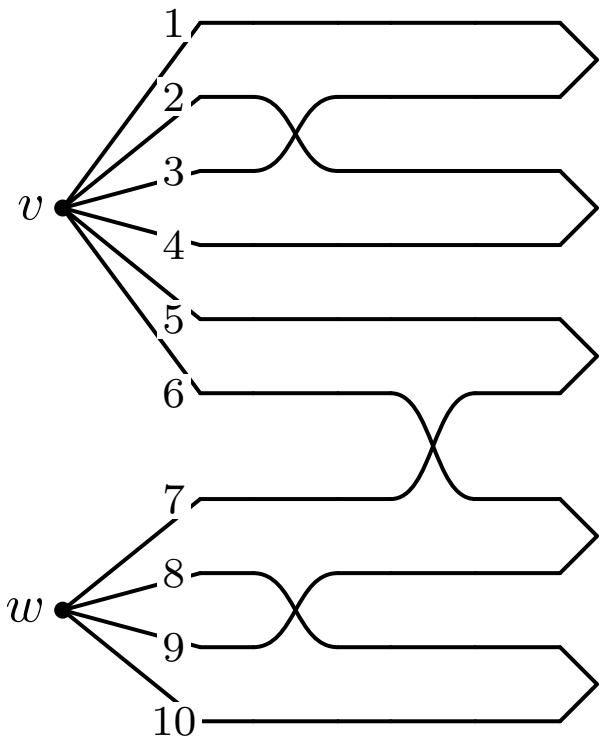
\begin{figure}[ht]\centering
\begin{tikzpicture}[x=7mm,y=7mm,line width=0.75pt,line cap=round,line join=round]
\path[use as bounding box] (-0.9,-3.75) rectangle (6.5,4.0);
\draw[black] (0,1.75) -- (1.3,3.5);
\draw[black] (0,1.75) -- (1.3,2.8);
\draw[black] (0,1.75) -- (1.3,2.1);
\draw[black] (0,1.75) -- (1.3,1.4);
\draw[black] (0,1.75) -- (1.3,0.7);
\draw[black] (0,1.75) -- (1.3,0.0);
\draw[black] (0,-2.05) -- (1.3,-1.0);
\draw[black] (0,-2.05) -- (1.3,-1.7);
\draw[black] (0,-2.05) -- (1.3,-2.4);
\draw[black] (0,-2.05) -- (1.3,-3.1);
\draw[black] (1.3,3.5)--(1.8,3.5);
\draw[black] (1.3,2.8)--(1.8,2.8);
\draw[black] (1.3,2.1)--(1.8,2.1);
\draw[black] (1.3,1.4)--(1.8,1.4);
\draw[black] (1.3,0.7)--(1.8,0.7);
\draw[black] (1.3,0.0)--(1.8,0.0);
\draw[black] (1.3,-1.0)--(1.8,-1.0);
\draw[black] (1.3,-1.7)--(1.8,-1.7);
\draw[black] (1.3,-2.4)--(1.8,-2.4);
\draw[black] (1.3,-3.1)--(1.8,-3.1);
\draw[black] (1.8,3.5)--(2.6,3.5);
\draw[black] (1.8,1.4)--(2.6,1.4);
\draw[black] (1.8,0.7)--(2.6,0.7);
\draw[black] (1.8,0.0)--(2.6,0.0);
\draw[black] (1.8,-1.0)--(2.6,-1.0);
\draw[black] (1.8,-3.1)--(2.6,-3.1);
\draw[black] (1.80,2.10) .. controls (2.20,2.10) and (2.20,2.80) .. (2.60,2.80);
\draw[black] (1.80,2.80) .. controls (2.20,2.80) and (2.20,2.10) .. (2.60,2.10);
\draw[black] (1.80,-2.40) .. controls (2.20,-2.40) and (2.20,-1.70) .. (2.60,-1.70);
\draw[black] (1.80,-1.70) .. controls (2.20,-1.70) and (2.20,-2.40) .. (2.60,-2.40);
\draw[black] (2.6,3.5)--(3.1,3.5);
\draw[black] (2.6,2.1)--(3.1,2.1);
\draw[black] (2.6,2.8)--(3.1,2.8);
\draw[black] (2.6,1.4)--(3.1,1.4);
\draw[black] (2.6,0.7)--(3.1,0.7);
\draw[black] (2.6,0.0)--(3.1,0.0);
\draw[black] (2.6,-1.0)--(3.1,-1.0);
\draw[black] (2.6,-2.4)--(3.1,-2.4);
\draw[black] (2.6,-1.7)--(3.1,-1.7);
\draw[black] (2.6,-3.1)--(3.1,-3.1);
\draw[black] (3.1,3.5)--(3.9,3.5);
\draw[black] (3.1,2.1)--(3.9,2.1);
\draw[black] (3.1,2.8)--(3.9,2.8);
\draw[black] (3.1,1.4)--(3.9,1.4);
\draw[black] (3.1,0.7)--(3.9,0.7);
\draw[black] (3.1,-2.4)--(3.9,-2.4);
\draw[black] (3.1,-1.7)--(3.9,-1.7);
\draw[black] (3.1,-3.1)--(3.9,-3.1);
\draw[black] (3.10,-1.00) .. controls (3.50,-1.00) and (3.50,0.00) .. (3.90,0.00);
\draw[black] (3.10,0.00) .. controls (3.50,0.00) and (3.50,-1.00) .. (3.90,-1.00);
\draw[black] (3.9,3.5)--(4.7,3.5);
\draw[black] (3.9,2.1)--(4.7,2.1);
\draw[black] (3.9,2.8)--(4.7,2.8);
\draw[black] (3.9,1.4)--(4.7,1.4);
\draw[black] (3.9,0.7)--(4.7,0.7);
\draw[black] (3.9,-1.0)--(4.7,-1.0);
\draw[black] (3.9,0.0)--(4.7,0.0);
\draw[black] (3.9,-2.4)--(4.7,-2.4);
\draw[black] (3.9,-1.7)--(4.7,-1.7);
\draw[black] (3.9,-3.1)--(4.7,-3.1);
\draw[black] (4.70,2.80)--(5.05,3.15)--(4.70,3.50);
\draw[black] (4.70,1.40)--(5.05,1.75)--(4.70,2.10);
\draw[black] (4.70,0.00)--(5.05,0.35)--(4.70,0.70);
\draw[black] (4.70,-1.70)--(5.05,-1.35)--(4.70,-1.00);
\draw[black] (4.70,-3.10)--(5.05,-2.75)--(4.70,-2.40);
\fill (0,1.75) circle[radius=1.6pt];
\fill (0,-2.05) circle[radius=1.6pt];
\node[left,font=\small,inner sep=3pt] at (0,1.75) {$v$};
\node[left,font=\small,inner sep=3pt] at (0,-2.05) {$w$};
\node[font=\scriptsize,inner sep=1pt,fill=white] at (1.05,3.50) {1};
\node[font=\scriptsize,inner sep=1pt,fill=white] at (1.05,2.80) {2};
\node[font=\scriptsize,inner sep=1pt,fill=white] at (1.05,2.10) {3};
\node[font=\scriptsize,inner sep=1pt,fill=white] at (1.05,1.40) {4};
\node[font=\scriptsize,inner sep=1pt,fill=white] at (1.05,0.70) {5};
\node[font=\scriptsize,inner sep=1pt,fill=white] at (1.05,0.00) {6};
\node[font=\scriptsize,inner sep=1pt,fill=white] at (1.05,-1.00) {7};
\node[font=\scriptsize,inner sep=1pt,fill=white] at (1.05,-1.70) {8};
\node[font=\scriptsize,inner sep=1pt,fill=white] at (1.05,-2.40) {9};
\node[font=\scriptsize,inner sep=1pt,fill=white] at (1.05,-3.10) {10};
\end{tikzpicture}
\caption{The running example as a Legendrian front $\LegL$, with vertices of types $(0,6)$ and $(0,4)$ at the left end. Right cusps are drawn as corners, as in Remark~\ref{rem:corner}; the crossings are $c_2,c_6,c_8$ from top to bottom, with $c_6$ in the second column.}\label{fig:ex-front}
\end{figure}

\begin{example}[the running example as a Legendrian graph]\label{ex:front}
Figure~\ref{fig:ex-front} shows a Legendrian graph front $\LegL$ with a vertex $v$ of type $(0,6)$ and a vertex $w$ of type $(0,4)$, both at the left end of the front; their half-edges are labelled $1,\dots,6$ and $7,\dots,10$ from top to bottom. The front has three crossings $c_2,c_6,c_8$, five right cusps $\kappa_1,\dots,\kappa_5$ and no left cusps. Strands $2$ and $3$ cross at $c_2$, strands $6$ and $7$ at $c_6$ and strands $8$ and $9$ at $c_8$; the right cusps then join the strands in adjacent positions, so the edges of $\LegL$ are $\{1,3\},\{2,4\},\{5,7\},\{6,9\},\{8,10\}$, as for the spatial graph $D$ of Example~\ref{ex:running}. Section~\ref{sec:Ng} shows that $D$ is Ng's resolution of $\LegL$.
\end{example}

A \emph{bordered} front is a front in a strip $[x_0,x_1]\times\mathbb R$ meeting the two vertical boundary lines transversely. Our diagrams allow transverse boundary intersections; when applying the convention of \cite[Definition~2.1]{ABK22}, we straighten the boundary collars to make the intersections perpendicular, without adding crossings or cusps. We shall only need bordered fronts with no strand meeting the left boundary and $2n$ endpoints on the right boundary $x=1$, labelled $1,\dots,2n$ from top to bottom. Two bordered fronts are equivalent if, after this collar adjustment, they are related by Reidemeister moves in the interior of the strip.

Pairings of these endpoints are encoded by \emph{perfect matchings}, that is, partitions of $\{1,\dots,2n\}$ into $n$ unordered pairs. We denote their set by $\M_{2n}$; thus $|\M_{2n}|=(2n-1)!!$. We identify a matching with the fixed-point-free involution that exchanges the endpoints of each pair, and write it in disjoint cycle notation: for example, $\varphi=(13)(24)$. We write the smaller endpoint first in each cycle and order the cycles by their smaller endpoints. When using membership or set operations, we also regard a matching as its set of unordered pairs. In a free module spanned by matchings, the same symbol $\varphi$ denotes the corresponding basis vector; the empty matching $\varnothing$ likewise denotes the basis vector on no endpoints.

\begin{definition}[matchings]\label{def:matchings}
For $\varphi\in\M_{2n}$, two distinct pairs $(i,j),(k,l)\in\varphi$, written with $i<j$ and $k<l$, are \emph{interlaced} if $i<k<j<l$ or $k<i<l<j$, \emph{nested} if $i<k<l<j$ or $k<i<j<l$, and \emph{disjoint} otherwise. We write $\crs(\varphi)$ and $\dsj(\varphi)$ for the numbers of unordered pairs of pairs of $\varphi$ that are interlaced and disjoint, respectively. The left and right endpoints of a pair mean its smaller and larger labels in this ordered set, regardless of their physical positions in a front.
\end{definition}

\begin{figure}[ht]\centering
\begingroup
\newcommand{\FanCatalogue}[3]{%
  \begin{tikzpicture}[scale=0.45,baseline=(current bounding box.center)]
    \path[use as bounding box] ({1.3-#1/2},{-#1-1.6}) rectangle (1.65,-0.6);
    \foreach \i/\j in {#2}{%
      \draw[black,line width=0.65pt]
        (1,{-\i}) -- ({1-(\j-\i)/2},{-(\i+\j)/2}) -- (1,{-\j});
    }
    \foreach \i in {1,...,#1}{%
      \node[anchor=west,font=\fontsize{7}{8}\selectfont,inner sep=1pt]
        at (1,{-\i}) {\i};
    }
    \node[anchor=center,font=\small,inner sep=0pt]
      at ({1.475-#1/4},{-#1-1.15}) {$\LegT_{#3}$};
  \end{tikzpicture}%
}
\centering
\begin{tabular}{@{}c@{\hspace{2cm}}c@{\hspace{2cm}}c@{}}
\FanCatalogue{4}{1/2,3/4}{(12)(34)} &
\FanCatalogue{4}{1/3,2/4}{(13)(24)} &
\FanCatalogue{4}{1/4,2/3}{(14)(23)}
\end{tabular}
\par\smallskip
{\small (a) $2n=4$\par}
\medskip
\begin{tabular}{@{}c@{\hspace{1.35cm}}c@{\hspace{1.35cm}}c@{\hspace{1.35cm}}c@{\hspace{1.35cm}}c@{}}
\FanCatalogue{6}{1/2,3/4,5/6}{(12)(34)(56)} &
\FanCatalogue{6}{1/2,3/5,4/6}{(12)(35)(46)} &
\FanCatalogue{6}{1/2,3/6,4/5}{(12)(36)(45)} &
\FanCatalogue{6}{1/3,2/4,5/6}{(13)(24)(56)} &
\FanCatalogue{6}{1/3,2/5,4/6}{(13)(25)(46)} \\[0.25cm]
\FanCatalogue{6}{1/3,2/6,4/5}{(13)(26)(45)} &
\FanCatalogue{6}{1/4,2/3,5/6}{(14)(23)(56)} &
\FanCatalogue{6}{1/4,2/5,3/6}{(14)(25)(36)} &
\FanCatalogue{6}{1/4,2/6,3/5}{(14)(26)(35)} &
\FanCatalogue{6}{1/5,2/3,4/6}{(15)(23)(46)} \\[0.25cm]
\FanCatalogue{6}{1/5,2/4,3/6}{(15)(24)(36)} &
\FanCatalogue{6}{1/5,2/6,3/4}{(15)(26)(34)} &
\FanCatalogue{6}{1/6,2/3,4/5}{(16)(23)(45)} &
\FanCatalogue{6}{1/6,2/4,3/5}{(16)(24)(35)} &
\FanCatalogue{6}{1/6,2/5,3/4}{(16)(25)(34)}
\end{tabular}
\par\smallskip
{\small (b) $2n=6$\par}
\endgroup


\caption{All fan fronts $\T\varphi$ for $2n=4$ and $2n=6$, in lexicographic order of the matchings. Boundary points are labelled from top to bottom. Corners represent left cusps, as in Remark~\ref{rem:corner}.}\label{fig:fan-catalogue}\label{fig:fan4}
\end{figure}
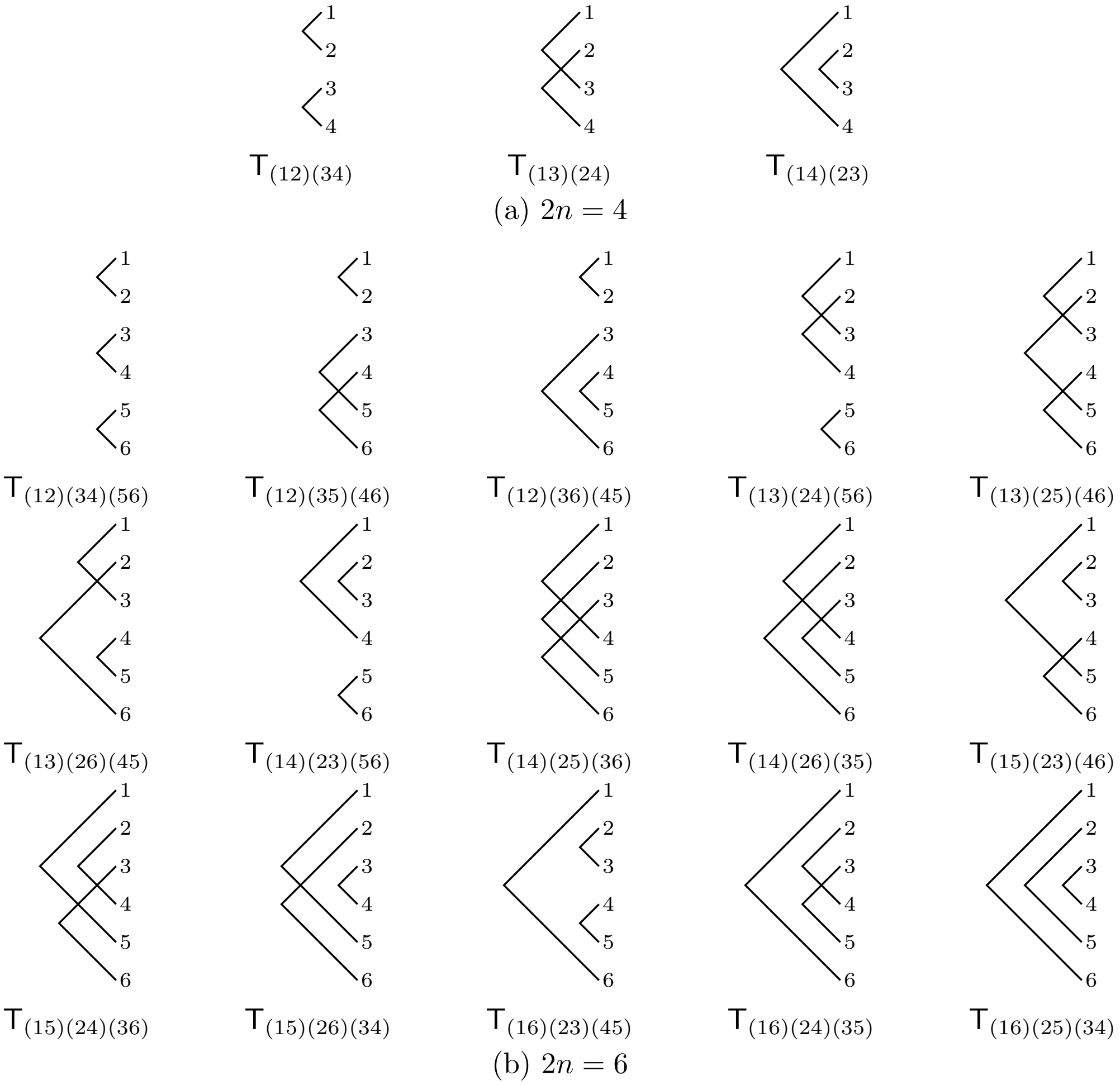

Each matching $\varphi$ determines a bordered Legendrian tangle $\T\varphi$, called its \emph{fan front}; the precise construction is given in Definition~\ref{def:fan}. Figure~\ref{fig:fan-catalogue} lists all such fronts for $2n=4$ and $2n=6$.

\subsection{Normal rulings and the ruling polynomial}\label{sec:rulings}
For a Legendrian link front $\LegL$, a \emph{normal ruling} (see \cite{ChP} and \cite[Sections~2.1--2.2 and Figure~3]{Fuchs}) is a decomposition of the front into eyes: a pairing of the strands at every generic $x$ such that the two strands born at a left cusp (resp.\ dying at a right cusp) are paired, and at every crossing the pairing either follows the strands (\emph{pass}) or exchanges partners along the positions (\emph{switch}); a switch is allowed only if the two paired eyes are not interlaced at the crossing (\emph{normality}), and a crossing of two strands of the same eye is forbidden. The ungraded ruling polynomial is
\[
\Rpoly^1(\LegL)=\sum_{\rho}z^{\sw(\rho)-\cuspR(\LegL)},
\]
the sum over all normal rulings $\rho$ of the closed front. Here $\sw(\rho)$ is the number of switches of the ruling, and $\cuspL(\LegT)$ and $\cuspR(\LegT)$ are the numbers of left and right cusps of a front $\LegT$, respectively. This agrees with the normalization of \cite[Definitions~3.6 and~3.7]{ABK22}. For a bordered resolution $\LegT$, the weight of $\rho$ is $z^{\sw(\rho)-(\cuspL(\LegT)+\cuspR(\LegT))/2}$, interpreted in $\ZZ[z^{\pm1/2}]$ when half-integral powers occur. When comparing a $(0,2n)$ vertex with its fan replacements, we suppress the common local factor $z^{-n/2}$; the resulting boundary-state vectors, the ruling matrices $\W$, and the fan coefficients $c_\varphi$ lie in $\ZZ[z]$. These auxiliary bordered weights do not change the topological coefficient ring $\BaseRing$. For closed fronts, \eqref{eq:rutherford} below holds.

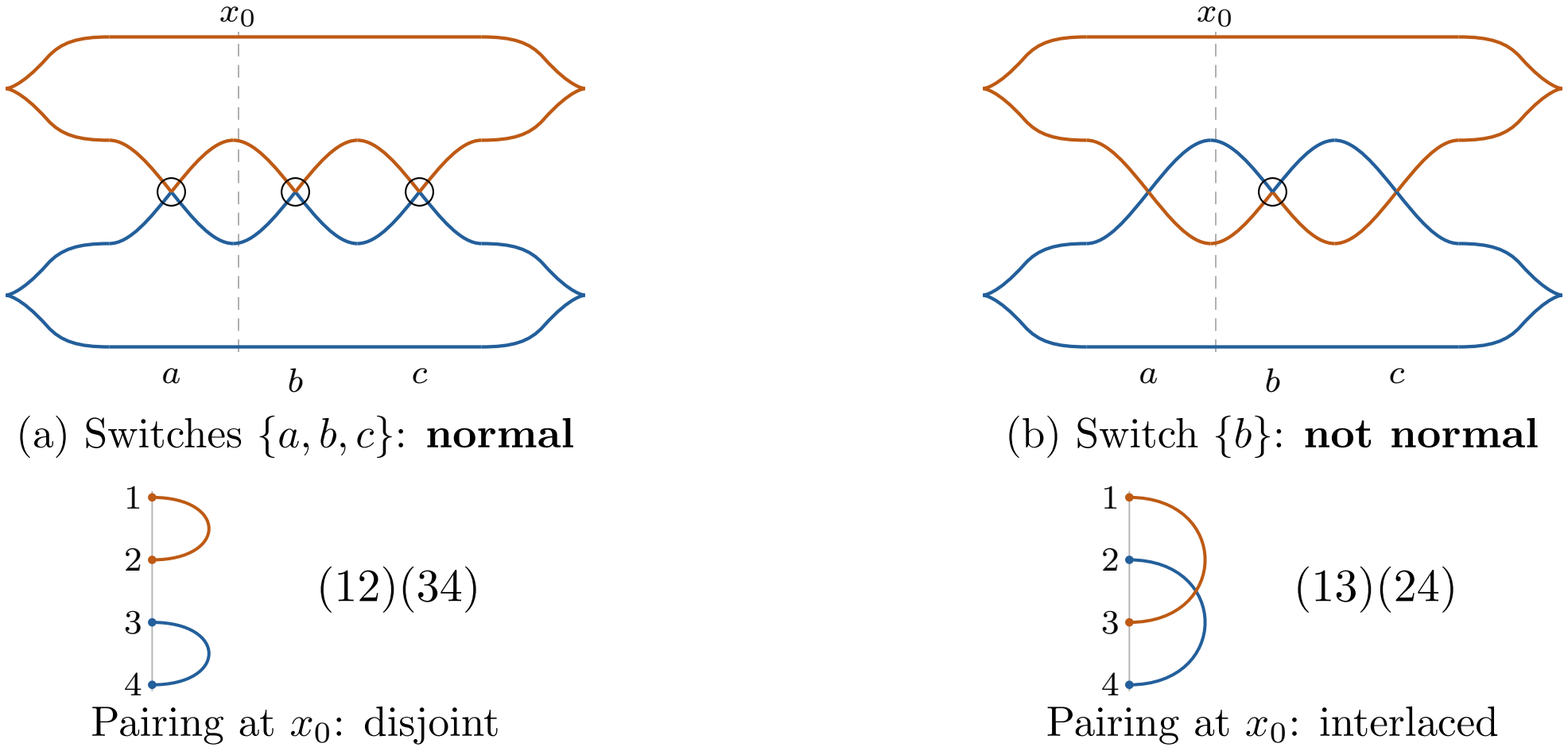
\begin{figure}[ht]\centering
\begingroup
\definecolor{trefoilblue}{RGB}{35,95,155}
\definecolor{trefoilorange}{RGB}{190,90,20}
\newcommand{\TrefoilCrossing}[4]{%
  \begin{scope}[shift={(#1,0)}]
    \draw[#2] (0,1) .. controls (0.2,1) and (0.4,1.25) .. (0.6,1.5);
    \draw[#3] (0,2) .. controls (0.2,2) and (0.4,1.75) .. (0.6,1.5);
    \ifnum#4=1\relax
      \draw[#2] (0.6,1.5) .. controls (0.8,1.25) and (1,1) .. (1.2,1);
      \draw[#3] (0.6,1.5) .. controls (0.8,1.75) and (1,2) .. (1.2,2);
      \draw[black,line width=0.4pt] (0.6,1.5) circle[radius=1.15mm];
    \else
      \draw[#2] (0.6,1.5) .. controls (0.8,1.75) and (1,2) .. (1.2,2);
      \draw[#3] (0.6,1.5) .. controls (0.8,1.25) and (1,1) .. (1.2,1);
    \fi
  \end{scope}%
}
\newcommand{\TrefoilCusp}[2]{%
  \draw[#2] (1.5,{#1-0.5})
    .. controls (1.2,{#1-0.5}) and (1.033333,{#1-0.45}) .. (0.9,{#1-0.3})
    .. controls (0.633333,{#1}) and (0.5,{#1}) .. (0.5,{#1})
    .. controls (0.5,{#1}) and (0.633333,{#1}) .. (0.9,{#1+0.3})
    .. controls (1.033333,{#1+0.45}) and (1.2,{#1+0.5}) .. (1.5,{#1+0.5});
}
\newcommand{\TrefoilRuling}[1]{%
  \begin{tikzpicture}[x=8.6mm,y=8.6mm,line width=0.8pt,
      baseline={([yshift=-0.5ex]current bounding box.center)}]
    \path[use as bounding box] (0.15,-0.6) rectangle (6.45,3.4);
    \draw[gray!65,densely dashed,line width=0.35pt] (2.75,-0.05)--(2.75,3.05);
    \node[font=\scriptsize,anchor=south,inner sep=1pt] at (2.75,3.05) {$x_0$};
    \TrefoilCusp{0.5}{trefoilblue}
    \TrefoilCusp{2.5}{trefoilorange}
    \draw[trefoilblue] (1.5,0)--(5.1,0);
    \draw[trefoilorange] (1.5,3)--(5.1,3);
    \ifnum#1=1\relax
      \TrefoilCrossing{1.5}{trefoilblue}{trefoilorange}{1}
      \TrefoilCrossing{2.7}{trefoilblue}{trefoilorange}{1}
      \TrefoilCrossing{3.9}{trefoilblue}{trefoilorange}{1}
    \else
      \TrefoilCrossing{1.5}{trefoilblue}{trefoilorange}{0}
      \TrefoilCrossing{2.7}{trefoilorange}{trefoilblue}{1}
      \TrefoilCrossing{3.9}{trefoilorange}{trefoilblue}{0}
    \fi
    \begin{scope}[xscale=-1,shift={(-6.6,0)}]
      \TrefoilCusp{0.5}{trefoilblue}
      \TrefoilCusp{2.5}{trefoilorange}
    \end{scope}
    \foreach \x/\name in {2.1/a,3.3/b,4.5/c}{%
      \node[font=\scriptsize,anchor=north,inner sep=1pt] at (\x,-0.15) {$\name$};
    }
  \end{tikzpicture}%
}
\newcommand{\TrefoilSlice}[1]{%
  \begin{tikzpicture}[x=7mm,y=5.2mm,line width=0.75pt,
      baseline={([yshift=-0.5ex]current bounding box.center)}]
    \path[use as bounding box] (-0.5,-0.2) rectangle (1.4,3.2);
    \draw[gray!60,line width=0.35pt] (0,-0.1)--(0,3.1);
    \foreach \i in {1,...,4}{%
      \node[anchor=east,font=\scriptsize,inner sep=2pt] at (0,{4-\i}) {$\i$};
    }
    \ifnum#1=1\relax
      \draw[trefoilblue] (0,0) .. controls (0.9,0) and (0.9,1) .. (0,1);
      \draw[trefoilorange] (0,2) .. controls (0.9,2) and (0.9,3) .. (0,3);
      \foreach \y in {0,1}{\fill[trefoilblue] (0,\y) circle[radius=1pt];}
      \foreach \y in {2,3}{\fill[trefoilorange] (0,\y) circle[radius=1pt];}
    \else
      \draw[trefoilblue] (0,0) .. controls (1.2,0) and (1.2,2) .. (0,2);
      \draw[trefoilorange] (0,1) .. controls (1.2,1) and (1.2,3) .. (0,3);
      \foreach \y in {0,2}{\fill[trefoilblue] (0,\y) circle[radius=1pt];}
      \foreach \y in {1,3}{\fill[trefoilorange] (0,\y) circle[radius=1pt];}
    \fi
  \end{tikzpicture}%
}
\setlength{\tabcolsep}{0pt}
\begin{tabular}{@{}>{\centering\arraybackslash}p{0.49\linewidth}
                    >{\centering\arraybackslash}p{0.49\linewidth}@{}}
  \TrefoilRuling{1} & \TrefoilRuling{0} \\[1pt]
  {\small (a) Switches $\{a,b,c\}$: \textbf{normal}} &
  {\small (b) Switch $\{b\}$: \textbf{not normal}} \\[5pt]
  $\TrefoilSlice{1}\quad (12)(34)$ &
  $\TrefoilSlice{0}\quad (13)(24)$ \\[2pt]
  {\small Pairing at $x_0$: disjoint} &
  {\small Pairing at $x_0$: interlaced}
\end{tabular}
\endgroup


\caption{A normal ruling and a nonnormal ruling candidate on the Legendrian trefoil. Strands of the same colour are paired, and circles mark switches. Crossings are labelled $a,b,c$ from left to right. The lower diagrams show the pairing at the dashed slice $x_0$, before crossing $b$, with positions numbered from top to bottom: it is disjoint in (a) and interlaced in (b).}\label{fig:trefoil-rulings}
\end{figure}

Figure~\ref{fig:trefoil-rulings} illustrates the normality condition on the standard Legendrian trefoil. Switching at all three crossings gives a normal ruling. Switching only at the middle crossing satisfies the cusp and eye conditions, but is not normal: just before that switch, the two eyes are interlaced.

For a Legendrian graph, \cite[Definitions~2.18 and~3.2]{ABK22} defines normal rulings by first \emph{resolving} each vertex: a ruling of a graph front consists of a choice, at each vertex $v$, of a perfect matching of the half-edges at $v$, together with a normal ruling of the resulting marked link front. Switches are forbidden at marked crossings \cite[Definition~3.1]{ABK22}. At the ungraded level all matchings are allowed, and each marked resolution enters with multiplicity one. For a $(0,2n)$ vertex, \cite[Lemma~3.4]{ABK22} gives exactly one ruling for each boundary matching. Suppressing the common factor $z^{-n/2}$ gives the following boundary-state rule.

\begin{definition}[vertex rule]\label{def:vertex}
The $(0,2n)$ vertex $\LegVertex_{2n}$ admits every boundary matching $\psi\in\M_{2n}$ with local weight $1$. After suppressing the common cusp factor $z^{-n/2}$, its \emph{boundary-state vector} is
\[
\sum_{\psi\in\M_{2n}}\psi\in\ZZ[z]\langle\M_{2n}\rangle,
\]
where $\ZZ[z]\langle\M_{2n}\rangle$ is the free module on boundary matchings. Its coordinate column in the matching basis is $\one$.
\end{definition}

Here $\psi$ is a matching basis state, distinct from the fan front $\T\psi$. A fan front can admit several boundary matchings; its boundary-state vector is recorded by the ruling matrix of Definition~\ref{def:W}. The corresponding replacement of the vertex by fan fronts uses the coefficients $c_\varphi$ in \eqref{eq:res}. The ruling polynomial of a Legendrian graph is invariant under the Reidemeister moves for Legendrian graphs \cite[Theorem~3.10]{ABK22}.

\begin{figure}[ht]\centering
\definecolor{exblue}{RGB}{35,95,155}
\definecolor{exorange}{RGB}{190,90,20}
\definecolor{eyeone}{RGB}{35,95,155}
\definecolor{eyetwo}{RGB}{190,90,20}
\definecolor{eyethree}{RGB}{40,140,60}
\definecolor{eyefour}{RGB}{130,60,160}
\definecolor{eyefive}{RGB}{110,110,110}
\begin{tikzpicture}[x=7mm,y=7mm,line width=0.75pt,line cap=round,line join=round]
\path[use as bounding box] (-0.8,-12.9) rectangle (12.6,3.0);
\begin{scope}[shift={(0,0)}]
\begin{scope}[scale=0.72]
\draw[eyeone] (0,1.75) -- (1.3,3.5) -- (1.8,3.5);
\draw[eyetwo] (0,1.75) -- (1.3,2.8) -- (1.8,2.8);
\draw[eyeone] (0,1.75) -- (1.3,2.1) -- (1.8,2.1);
\draw[eyetwo] (0,1.75) -- (1.3,1.4) -- (1.8,1.4);
\draw[eyethree] (0,1.75) -- (1.3,0.7) -- (1.8,0.7);
\draw[eyethree] (0,1.75) -- (1.3,0.0) -- (1.8,0.0);
\draw[eyefour] (0,-2.05) -- (1.3,-1.0) -- (1.8,-1.0);
\draw[eyefive] (0,-2.05) -- (1.3,-1.7) -- (1.8,-1.7);
\draw[eyefour] (0,-2.05) -- (1.3,-2.4) -- (1.8,-2.4);
\draw[eyefive] (0,-2.05) -- (1.3,-3.1) -- (1.8,-3.1);
\draw[eyeone] (1.8,3.5)--(2.6,3.5);
\draw[eyetwo] (1.8,1.4)--(2.6,1.4);
\draw[eyethree] (1.8,0.7)--(2.6,0.7);
\draw[eyethree] (1.8,0.0)--(2.6,0.0);
\draw[eyefour] (1.8,-1.0)--(2.6,-1.0);
\draw[eyefive] (1.8,-3.1)--(2.6,-3.1);
\draw[eyetwo] (1.800,2.800) .. controls (2.000,2.800) and (2.100,2.625) .. (2.200,2.450);
\draw[eyetwo] (2.200,2.450) .. controls (2.300,2.275) and (2.400,2.100) .. (2.600,2.100);
\draw[eyeone] (1.800,2.100) .. controls (2.000,2.100) and (2.100,2.275) .. (2.200,2.450);
\draw[eyeone] (2.200,2.450) .. controls (2.300,2.625) and (2.400,2.800) .. (2.600,2.800);
\draw[eyefive] (1.800,-1.700) .. controls (2.000,-1.700) and (2.100,-1.875) .. (2.200,-2.050);
\draw[eyefive] (2.200,-2.050) .. controls (2.300,-2.225) and (2.400,-2.400) .. (2.600,-2.400);
\draw[eyefour] (1.800,-2.400) .. controls (2.000,-2.400) and (2.100,-2.225) .. (2.200,-2.050);
\draw[eyefour] (2.200,-2.050) .. controls (2.300,-1.875) and (2.400,-1.700) .. (2.600,-1.700);
\draw[eyeone] (2.6,3.5)--(3.1,3.5);
\draw[eyetwo] (2.6,2.1)--(3.1,2.1);
\draw[eyeone] (2.6,2.8)--(3.1,2.8);
\draw[eyetwo] (2.6,1.4)--(3.1,1.4);
\draw[eyethree] (2.6,0.7)--(3.1,0.7);
\draw[eyethree] (2.6,0.0)--(3.1,0.0);
\draw[eyefour] (2.6,-1.0)--(3.1,-1.0);
\draw[eyefive] (2.6,-2.4)--(3.1,-2.4);
\draw[eyefour] (2.6,-1.7)--(3.1,-1.7);
\draw[eyefive] (2.6,-3.1)--(3.1,-3.1);
\draw[eyeone] (3.1,3.5)--(3.9,3.5);
\draw[eyetwo] (3.1,2.1)--(3.9,2.1);
\draw[eyeone] (3.1,2.8)--(3.9,2.8);
\draw[eyetwo] (3.1,1.4)--(3.9,1.4);
\draw[eyethree] (3.1,0.7)--(3.9,0.7);
\draw[eyefive] (3.1,-2.4)--(3.9,-2.4);
\draw[eyefour] (3.1,-1.7)--(3.9,-1.7);
\draw[eyefive] (3.1,-3.1)--(3.9,-3.1);
\draw[eyethree] (3.100,0.000) .. controls (3.300,0.000) and (3.400,-0.250) .. (3.500,-0.500);
\draw[eyefour] (3.500,-0.500) .. controls (3.600,-0.750) and (3.700,-1.000) .. (3.900,-1.000);
\draw[eyefour] (3.100,-1.000) .. controls (3.300,-1.000) and (3.400,-0.750) .. (3.500,-0.500);
\draw[eyethree] (3.500,-0.500) .. controls (3.600,-0.250) and (3.700,0.000) .. (3.900,0.000);
\draw[fill=white,line width=0.6pt] (3.50,-0.50) circle[radius=2.3pt];
\draw[eyeone] (3.9,3.5)--(4.7,3.5);
\draw[eyeone] (3.9,2.8)--(4.7,2.8);
\draw[eyetwo] (3.9,2.1)--(4.7,2.1);
\draw[eyetwo] (3.9,1.4)--(4.7,1.4);
\draw[eyethree] (3.9,0.7)--(4.7,0.7);
\draw[eyethree] (3.9,0.0)--(4.7,0.0);
\draw[eyefour] (3.9,-1.0)--(4.7,-1.0);
\draw[eyefour] (3.9,-1.7)--(4.7,-1.7);
\draw[eyefive] (3.9,-2.4)--(4.7,-2.4);
\draw[eyefive] (3.9,-3.1)--(4.7,-3.1);
\draw[eyeone] (4.70,2.80)--(5.05,3.15)--(4.70,3.50);
\draw[eyetwo] (4.70,1.40)--(5.05,1.75)--(4.70,2.10);
\draw[eyethree] (4.70,0.00)--(5.05,0.35)--(4.70,0.70);
\draw[eyefour] (4.70,-1.70)--(5.05,-1.35)--(4.70,-1.00);
\draw[eyefive] (4.70,-3.10)--(5.05,-2.75)--(4.70,-2.40);
\fill (0,1.75) circle[radius=1.6pt];
\fill (0,-2.05) circle[radius=1.6pt];
\end{scope}
\node[font=\small,align=center] at (2.2,-3.45) {$\rho_{1}$: switches at $c_{6}$, weight $z$\\[1pt] $\varphi_v=(13)(24)(56)$\\[1pt] $\varphi_w=(79)(8\,10)$};
\end{scope}
\begin{scope}[shift={(7.9,0)}]
\begin{scope}[scale=0.72]
\draw[eyeone] (0,1.75) -- (1.3,3.5) -- (1.8,3.5);
\draw[eyetwo] (0,1.75) -- (1.3,2.8) -- (1.8,2.8);
\draw[eyeone] (0,1.75) -- (1.3,2.1) -- (1.8,2.1);
\draw[eyetwo] (0,1.75) -- (1.3,1.4) -- (1.8,1.4);
\draw[eyethree] (0,1.75) -- (1.3,0.7) -- (1.8,0.7);
\draw[eyethree] (0,1.75) -- (1.3,0.0) -- (1.8,0.0);
\draw[eyefour] (0,-2.05) -- (1.3,-1.0) -- (1.8,-1.0);
\draw[eyefour] (0,-2.05) -- (1.3,-1.7) -- (1.8,-1.7);
\draw[eyefive] (0,-2.05) -- (1.3,-2.4) -- (1.8,-2.4);
\draw[eyefive] (0,-2.05) -- (1.3,-3.1) -- (1.8,-3.1);
\draw[eyeone] (1.8,3.5)--(2.6,3.5);
\draw[eyetwo] (1.8,1.4)--(2.6,1.4);
\draw[eyethree] (1.8,0.7)--(2.6,0.7);
\draw[eyethree] (1.8,0.0)--(2.6,0.0);
\draw[eyefour] (1.8,-1.0)--(2.6,-1.0);
\draw[eyefive] (1.8,-3.1)--(2.6,-3.1);
\draw[eyetwo] (1.800,2.800) .. controls (2.000,2.800) and (2.100,2.625) .. (2.200,2.450);
\draw[eyetwo] (2.200,2.450) .. controls (2.300,2.275) and (2.400,2.100) .. (2.600,2.100);
\draw[eyeone] (1.800,2.100) .. controls (2.000,2.100) and (2.100,2.275) .. (2.200,2.450);
\draw[eyeone] (2.200,2.450) .. controls (2.300,2.625) and (2.400,2.800) .. (2.600,2.800);
\draw[eyefour] (1.800,-1.700) .. controls (2.000,-1.700) and (2.100,-1.875) .. (2.200,-2.050);
\draw[eyefive] (2.200,-2.050) .. controls (2.300,-2.225) and (2.400,-2.400) .. (2.600,-2.400);
\draw[eyefive] (1.800,-2.400) .. controls (2.000,-2.400) and (2.100,-2.225) .. (2.200,-2.050);
\draw[eyefour] (2.200,-2.050) .. controls (2.300,-1.875) and (2.400,-1.700) .. (2.600,-1.700);
\draw[fill=white,line width=0.6pt] (2.20,-2.05) circle[radius=2.3pt];
\draw[eyeone] (2.6,3.5)--(3.1,3.5);
\draw[eyetwo] (2.6,2.1)--(3.1,2.1);
\draw[eyeone] (2.6,2.8)--(3.1,2.8);
\draw[eyetwo] (2.6,1.4)--(3.1,1.4);
\draw[eyethree] (2.6,0.7)--(3.1,0.7);
\draw[eyethree] (2.6,0.0)--(3.1,0.0);
\draw[eyefour] (2.6,-1.0)--(3.1,-1.0);
\draw[eyefive] (2.6,-2.4)--(3.1,-2.4);
\draw[eyefour] (2.6,-1.7)--(3.1,-1.7);
\draw[eyefive] (2.6,-3.1)--(3.1,-3.1);
\draw[eyeone] (3.1,3.5)--(3.9,3.5);
\draw[eyetwo] (3.1,2.1)--(3.9,2.1);
\draw[eyeone] (3.1,2.8)--(3.9,2.8);
\draw[eyetwo] (3.1,1.4)--(3.9,1.4);
\draw[eyethree] (3.1,0.7)--(3.9,0.7);
\draw[eyefive] (3.1,-2.4)--(3.9,-2.4);
\draw[eyefour] (3.1,-1.7)--(3.9,-1.7);
\draw[eyefive] (3.1,-3.1)--(3.9,-3.1);
\draw[eyethree] (3.100,0.000) .. controls (3.300,0.000) and (3.400,-0.250) .. (3.500,-0.500);
\draw[eyefour] (3.500,-0.500) .. controls (3.600,-0.750) and (3.700,-1.000) .. (3.900,-1.000);
\draw[eyefour] (3.100,-1.000) .. controls (3.300,-1.000) and (3.400,-0.750) .. (3.500,-0.500);
\draw[eyethree] (3.500,-0.500) .. controls (3.600,-0.250) and (3.700,0.000) .. (3.900,0.000);
\draw[fill=white,line width=0.6pt] (3.50,-0.50) circle[radius=2.3pt];
\draw[eyeone] (3.9,3.5)--(4.7,3.5);
\draw[eyeone] (3.9,2.8)--(4.7,2.8);
\draw[eyetwo] (3.9,2.1)--(4.7,2.1);
\draw[eyetwo] (3.9,1.4)--(4.7,1.4);
\draw[eyethree] (3.9,0.7)--(4.7,0.7);
\draw[eyethree] (3.9,0.0)--(4.7,0.0);
\draw[eyefour] (3.9,-1.0)--(4.7,-1.0);
\draw[eyefour] (3.9,-1.7)--(4.7,-1.7);
\draw[eyefive] (3.9,-2.4)--(4.7,-2.4);
\draw[eyefive] (3.9,-3.1)--(4.7,-3.1);
\draw[eyeone] (4.70,2.80)--(5.05,3.15)--(4.70,3.50);
\draw[eyetwo] (4.70,1.40)--(5.05,1.75)--(4.70,2.10);
\draw[eyethree] (4.70,0.00)--(5.05,0.35)--(4.70,0.70);
\draw[eyefour] (4.70,-1.70)--(5.05,-1.35)--(4.70,-1.00);
\draw[eyefive] (4.70,-3.10)--(5.05,-2.75)--(4.70,-2.40);
\fill (0,1.75) circle[radius=1.6pt];
\fill (0,-2.05) circle[radius=1.6pt];
\end{scope}
\node[font=\small,align=center] at (2.2,-3.45) {$\rho_{2}$: switches at $c_{6}, c_{8}$, weight $z^{2}$\\[1pt] $\varphi_v=(13)(24)(56)$\\[1pt] $\varphi_w=(78)(9\,10)$};
\end{scope}
\begin{scope}[shift={(0,-8.6)}]
\begin{scope}[scale=0.72]
\draw[eyeone] (0,1.75) -- (1.3,3.5) -- (1.8,3.5);
\draw[eyeone] (0,1.75) -- (1.3,2.8) -- (1.8,2.8);
\draw[eyetwo] (0,1.75) -- (1.3,2.1) -- (1.8,2.1);
\draw[eyetwo] (0,1.75) -- (1.3,1.4) -- (1.8,1.4);
\draw[eyethree] (0,1.75) -- (1.3,0.7) -- (1.8,0.7);
\draw[eyethree] (0,1.75) -- (1.3,0.0) -- (1.8,0.0);
\draw[eyefour] (0,-2.05) -- (1.3,-1.0) -- (1.8,-1.0);
\draw[eyefive] (0,-2.05) -- (1.3,-1.7) -- (1.8,-1.7);
\draw[eyefour] (0,-2.05) -- (1.3,-2.4) -- (1.8,-2.4);
\draw[eyefive] (0,-2.05) -- (1.3,-3.1) -- (1.8,-3.1);
\draw[eyeone] (1.8,3.5)--(2.6,3.5);
\draw[eyetwo] (1.8,1.4)--(2.6,1.4);
\draw[eyethree] (1.8,0.7)--(2.6,0.7);
\draw[eyethree] (1.8,0.0)--(2.6,0.0);
\draw[eyefour] (1.8,-1.0)--(2.6,-1.0);
\draw[eyefive] (1.8,-3.1)--(2.6,-3.1);
\draw[eyeone] (1.800,2.800) .. controls (2.000,2.800) and (2.100,2.625) .. (2.200,2.450);
\draw[eyetwo] (2.200,2.450) .. controls (2.300,2.275) and (2.400,2.100) .. (2.600,2.100);
\draw[eyetwo] (1.800,2.100) .. controls (2.000,2.100) and (2.100,2.275) .. (2.200,2.450);
\draw[eyeone] (2.200,2.450) .. controls (2.300,2.625) and (2.400,2.800) .. (2.600,2.800);
\draw[fill=white,line width=0.6pt] (2.20,2.45) circle[radius=2.3pt];
\draw[eyefive] (1.800,-1.700) .. controls (2.000,-1.700) and (2.100,-1.875) .. (2.200,-2.050);
\draw[eyefive] (2.200,-2.050) .. controls (2.300,-2.225) and (2.400,-2.400) .. (2.600,-2.400);
\draw[eyefour] (1.800,-2.400) .. controls (2.000,-2.400) and (2.100,-2.225) .. (2.200,-2.050);
\draw[eyefour] (2.200,-2.050) .. controls (2.300,-1.875) and (2.400,-1.700) .. (2.600,-1.700);
\draw[eyeone] (2.6,3.5)--(3.1,3.5);
\draw[eyetwo] (2.6,2.1)--(3.1,2.1);
\draw[eyeone] (2.6,2.8)--(3.1,2.8);
\draw[eyetwo] (2.6,1.4)--(3.1,1.4);
\draw[eyethree] (2.6,0.7)--(3.1,0.7);
\draw[eyethree] (2.6,0.0)--(3.1,0.0);
\draw[eyefour] (2.6,-1.0)--(3.1,-1.0);
\draw[eyefive] (2.6,-2.4)--(3.1,-2.4);
\draw[eyefour] (2.6,-1.7)--(3.1,-1.7);
\draw[eyefive] (2.6,-3.1)--(3.1,-3.1);
\draw[eyeone] (3.1,3.5)--(3.9,3.5);
\draw[eyetwo] (3.1,2.1)--(3.9,2.1);
\draw[eyeone] (3.1,2.8)--(3.9,2.8);
\draw[eyetwo] (3.1,1.4)--(3.9,1.4);
\draw[eyethree] (3.1,0.7)--(3.9,0.7);
\draw[eyefive] (3.1,-2.4)--(3.9,-2.4);
\draw[eyefour] (3.1,-1.7)--(3.9,-1.7);
\draw[eyefive] (3.1,-3.1)--(3.9,-3.1);
\draw[eyethree] (3.100,0.000) .. controls (3.300,0.000) and (3.400,-0.250) .. (3.500,-0.500);
\draw[eyefour] (3.500,-0.500) .. controls (3.600,-0.750) and (3.700,-1.000) .. (3.900,-1.000);
\draw[eyefour] (3.100,-1.000) .. controls (3.300,-1.000) and (3.400,-0.750) .. (3.500,-0.500);
\draw[eyethree] (3.500,-0.500) .. controls (3.600,-0.250) and (3.700,0.000) .. (3.900,0.000);
\draw[fill=white,line width=0.6pt] (3.50,-0.50) circle[radius=2.3pt];
\draw[eyeone] (3.9,3.5)--(4.7,3.5);
\draw[eyeone] (3.9,2.8)--(4.7,2.8);
\draw[eyetwo] (3.9,2.1)--(4.7,2.1);
\draw[eyetwo] (3.9,1.4)--(4.7,1.4);
\draw[eyethree] (3.9,0.7)--(4.7,0.7);
\draw[eyethree] (3.9,0.0)--(4.7,0.0);
\draw[eyefour] (3.9,-1.0)--(4.7,-1.0);
\draw[eyefour] (3.9,-1.7)--(4.7,-1.7);
\draw[eyefive] (3.9,-2.4)--(4.7,-2.4);
\draw[eyefive] (3.9,-3.1)--(4.7,-3.1);
\draw[eyeone] (4.70,2.80)--(5.05,3.15)--(4.70,3.50);
\draw[eyetwo] (4.70,1.40)--(5.05,1.75)--(4.70,2.10);
\draw[eyethree] (4.70,0.00)--(5.05,0.35)--(4.70,0.70);
\draw[eyefour] (4.70,-1.70)--(5.05,-1.35)--(4.70,-1.00);
\draw[eyefive] (4.70,-3.10)--(5.05,-2.75)--(4.70,-2.40);
\fill (0,1.75) circle[radius=1.6pt];
\fill (0,-2.05) circle[radius=1.6pt];
\end{scope}
\node[font=\small,align=center] at (2.2,-3.45) {$\rho_{3}$: switches at $c_{2}, c_{6}$, weight $z^{2}$\\[1pt] $\varphi_v=(12)(34)(56)$\\[1pt] $\varphi_w=(79)(8\,10)$};
\end{scope}
\begin{scope}[shift={(7.9,-8.6)}]
\begin{scope}[scale=0.72]
\draw[eyeone] (0,1.75) -- (1.3,3.5) -- (1.8,3.5);
\draw[eyeone] (0,1.75) -- (1.3,2.8) -- (1.8,2.8);
\draw[eyetwo] (0,1.75) -- (1.3,2.1) -- (1.8,2.1);
\draw[eyetwo] (0,1.75) -- (1.3,1.4) -- (1.8,1.4);
\draw[eyethree] (0,1.75) -- (1.3,0.7) -- (1.8,0.7);
\draw[eyethree] (0,1.75) -- (1.3,0.0) -- (1.8,0.0);
\draw[eyefour] (0,-2.05) -- (1.3,-1.0) -- (1.8,-1.0);
\draw[eyefour] (0,-2.05) -- (1.3,-1.7) -- (1.8,-1.7);
\draw[eyefive] (0,-2.05) -- (1.3,-2.4) -- (1.8,-2.4);
\draw[eyefive] (0,-2.05) -- (1.3,-3.1) -- (1.8,-3.1);
\draw[eyeone] (1.8,3.5)--(2.6,3.5);
\draw[eyetwo] (1.8,1.4)--(2.6,1.4);
\draw[eyethree] (1.8,0.7)--(2.6,0.7);
\draw[eyethree] (1.8,0.0)--(2.6,0.0);
\draw[eyefour] (1.8,-1.0)--(2.6,-1.0);
\draw[eyefive] (1.8,-3.1)--(2.6,-3.1);
\draw[eyeone] (1.800,2.800) .. controls (2.000,2.800) and (2.100,2.625) .. (2.200,2.450);
\draw[eyetwo] (2.200,2.450) .. controls (2.300,2.275) and (2.400,2.100) .. (2.600,2.100);
\draw[eyetwo] (1.800,2.100) .. controls (2.000,2.100) and (2.100,2.275) .. (2.200,2.450);
\draw[eyeone] (2.200,2.450) .. controls (2.300,2.625) and (2.400,2.800) .. (2.600,2.800);
\draw[fill=white,line width=0.6pt] (2.20,2.45) circle[radius=2.3pt];
\draw[eyefour] (1.800,-1.700) .. controls (2.000,-1.700) and (2.100,-1.875) .. (2.200,-2.050);
\draw[eyefive] (2.200,-2.050) .. controls (2.300,-2.225) and (2.400,-2.400) .. (2.600,-2.400);
\draw[eyefive] (1.800,-2.400) .. controls (2.000,-2.400) and (2.100,-2.225) .. (2.200,-2.050);
\draw[eyefour] (2.200,-2.050) .. controls (2.300,-1.875) and (2.400,-1.700) .. (2.600,-1.700);
\draw[fill=white,line width=0.6pt] (2.20,-2.05) circle[radius=2.3pt];
\draw[eyeone] (2.6,3.5)--(3.1,3.5);
\draw[eyetwo] (2.6,2.1)--(3.1,2.1);
\draw[eyeone] (2.6,2.8)--(3.1,2.8);
\draw[eyetwo] (2.6,1.4)--(3.1,1.4);
\draw[eyethree] (2.6,0.7)--(3.1,0.7);
\draw[eyethree] (2.6,0.0)--(3.1,0.0);
\draw[eyefour] (2.6,-1.0)--(3.1,-1.0);
\draw[eyefive] (2.6,-2.4)--(3.1,-2.4);
\draw[eyefour] (2.6,-1.7)--(3.1,-1.7);
\draw[eyefive] (2.6,-3.1)--(3.1,-3.1);
\draw[eyeone] (3.1,3.5)--(3.9,3.5);
\draw[eyetwo] (3.1,2.1)--(3.9,2.1);
\draw[eyeone] (3.1,2.8)--(3.9,2.8);
\draw[eyetwo] (3.1,1.4)--(3.9,1.4);
\draw[eyethree] (3.1,0.7)--(3.9,0.7);
\draw[eyefive] (3.1,-2.4)--(3.9,-2.4);
\draw[eyefour] (3.1,-1.7)--(3.9,-1.7);
\draw[eyefive] (3.1,-3.1)--(3.9,-3.1);
\draw[eyethree] (3.100,0.000) .. controls (3.300,0.000) and (3.400,-0.250) .. (3.500,-0.500);
\draw[eyefour] (3.500,-0.500) .. controls (3.600,-0.750) and (3.700,-1.000) .. (3.900,-1.000);
\draw[eyefour] (3.100,-1.000) .. controls (3.300,-1.000) and (3.400,-0.750) .. (3.500,-0.500);
\draw[eyethree] (3.500,-0.500) .. controls (3.600,-0.250) and (3.700,0.000) .. (3.900,0.000);
\draw[fill=white,line width=0.6pt] (3.50,-0.50) circle[radius=2.3pt];
\draw[eyeone] (3.9,3.5)--(4.7,3.5);
\draw[eyeone] (3.9,2.8)--(4.7,2.8);
\draw[eyetwo] (3.9,2.1)--(4.7,2.1);
\draw[eyetwo] (3.9,1.4)--(4.7,1.4);
\draw[eyethree] (3.9,0.7)--(4.7,0.7);
\draw[eyethree] (3.9,0.0)--(4.7,0.0);
\draw[eyefour] (3.9,-1.0)--(4.7,-1.0);
\draw[eyefour] (3.9,-1.7)--(4.7,-1.7);
\draw[eyefive] (3.9,-2.4)--(4.7,-2.4);
\draw[eyefive] (3.9,-3.1)--(4.7,-3.1);
\draw[eyeone] (4.70,2.80)--(5.05,3.15)--(4.70,3.50);
\draw[eyetwo] (4.70,1.40)--(5.05,1.75)--(4.70,2.10);
\draw[eyethree] (4.70,0.00)--(5.05,0.35)--(4.70,0.70);
\draw[eyefour] (4.70,-1.70)--(5.05,-1.35)--(4.70,-1.00);
\draw[eyefive] (4.70,-3.10)--(5.05,-2.75)--(4.70,-2.40);
\fill (0,1.75) circle[radius=1.6pt];
\fill (0,-2.05) circle[radius=1.6pt];
\end{scope}
\node[font=\small,align=center] at (2.2,-3.45) {$\rho_{4}$: switches at $c_{2}, c_{6}, c_{8}$, weight $z^{3}$\\[1pt] $\varphi_v=(12)(34)(56)$\\[1pt] $\varphi_w=(78)(9\,10)$};
\end{scope}
\end{tikzpicture}
\caption{The four normal rulings of the running example $\LegL$. Strands of the same colour are paired at every vertical slice, open circles mark switches, and the colours exchange branches there. Below each ruling are its switches, its weight $z^{\sw(\rho)}$ and the matchings it induces at $v$ and $w$.}\label{fig:ex-rulings}
\end{figure}
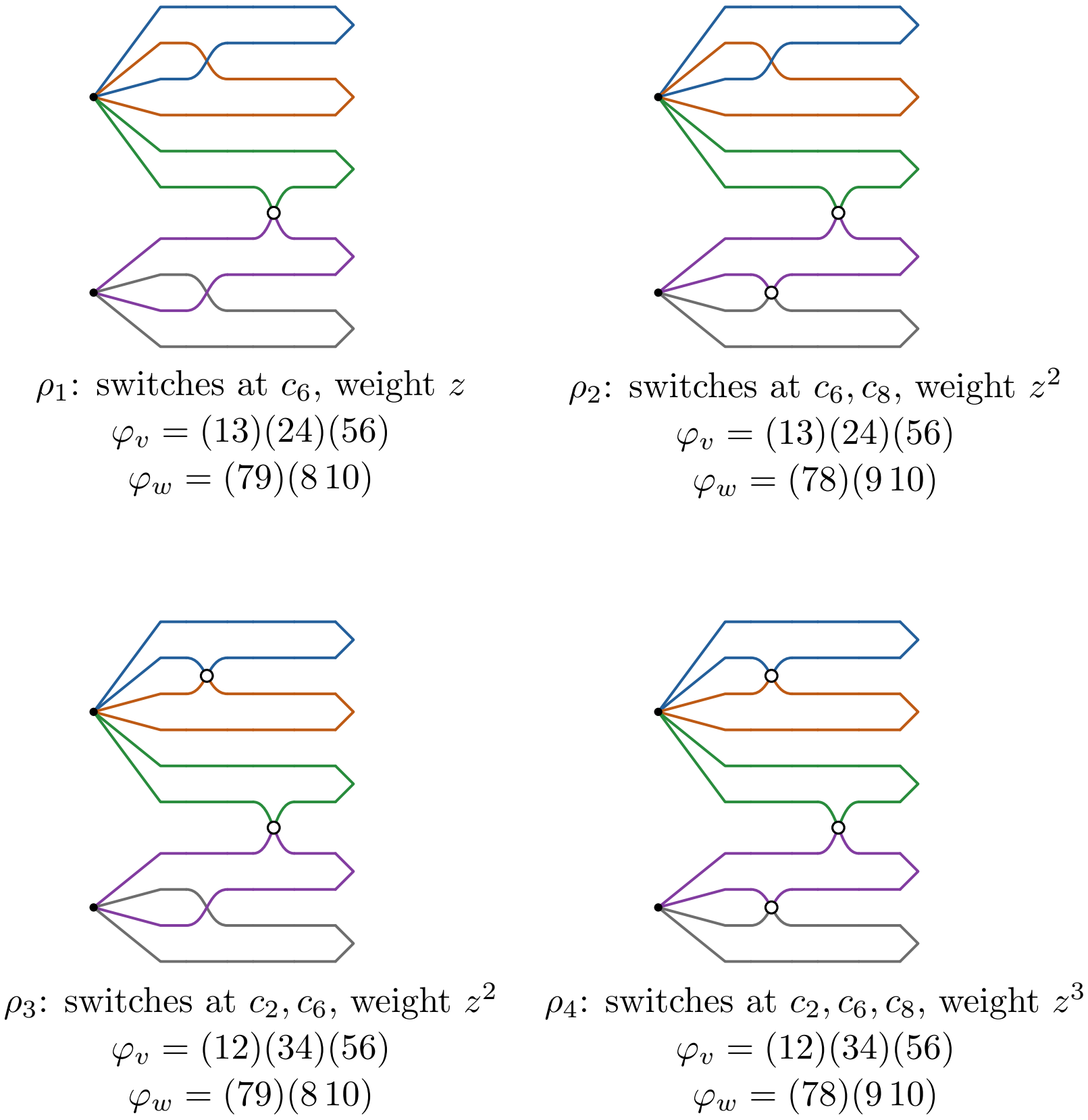

\begin{example}[rulings of the running example]\label{ex:rulings}
The front $\LegL$ of Figure~\ref{fig:ex-front} has exactly four normal rulings, shown in Figure~\ref{fig:ex-rulings}. Reading from the right, the five right cusps force the pairing of the strands in adjacent positions, and each crossing may be passed or switched. The crossing $c_6$ must be switched: strands $6$ and $7$ belong to different vertices, and a pass at $c_6$ would pair strand $7$ of $w$ with strand $5$ of $v$ at the vertices, which the vertex rule forbids. At $c_2$ and $c_8$ both choices are possible, and normality holds at every switch because the two eyes involved are always disjoint. The matchings chosen at the vertices are $\varphi_v\in\{(13)(24)(56),(12)(34)(56)\}$ and $\varphi_w\in\{(79)(8\,10),(78)(9\,10)\}$, and with $\cuspR(\LegL)=5$,
\[
\Rpoly^1(\LegL)=z^{-5}\bigl(z+2z^2+z^3\bigr)=z^{-4}(1+z)^2 .
\]
\end{example}

\subsection{Ng's resolution and the coefficient theorem}\label{sec:Ng}
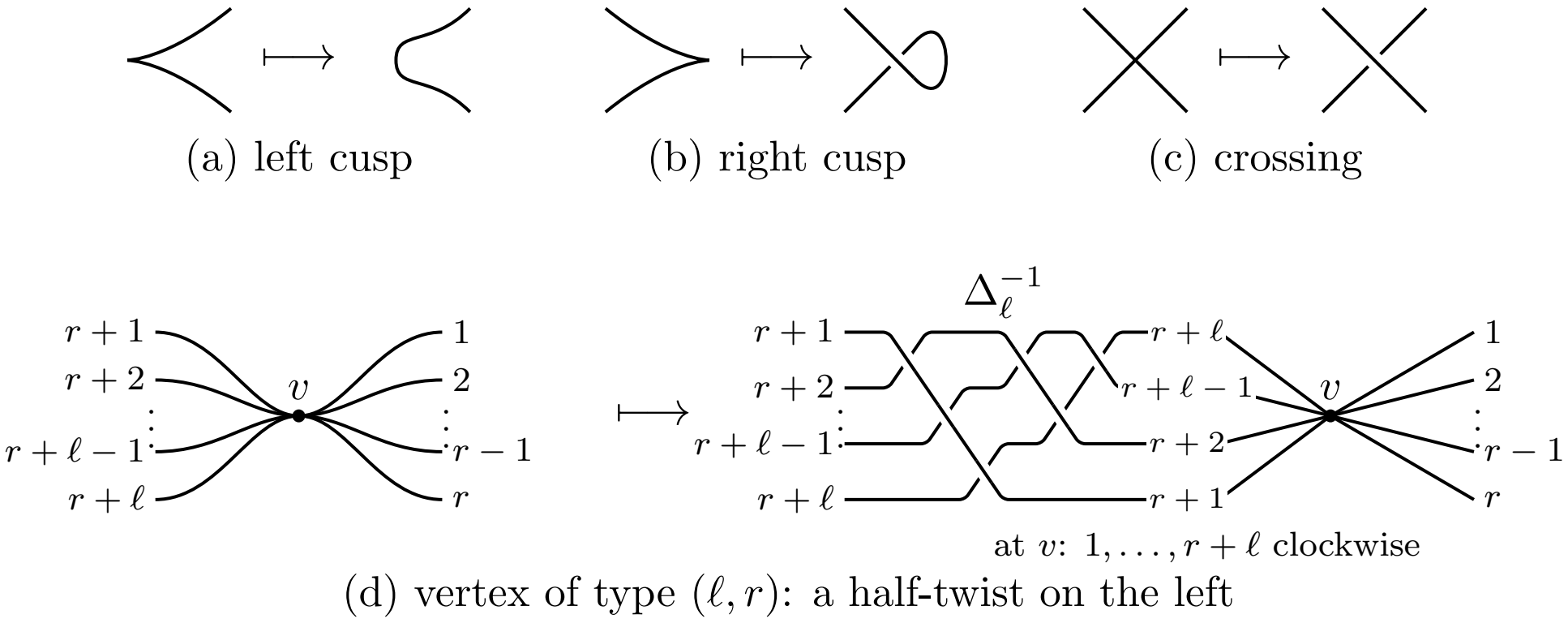
\begin{figure}[ht]\centering
\begingroup
\begin{tikzpicture}[x=6.5mm,y=6.5mm,line width=0.75pt,
    baseline=(current bounding box.center)]
  \draw (0.65,0.65)
    .. controls (-0.15,0) and (-0.65,0) .. (-0.65,0)
    .. controls (-0.65,0) and (-0.15,0) .. (0.65,-0.65);
  \node at (1.5,0) {$\longmapsto$};
  \begin{scope}[xshift=19.5mm]
    \draw (0.65,0.65)
      .. controls (0.15,0.15) and (-0.28,0.4) .. (-0.28,0)
      .. controls (-0.28,-0.4) and (0.15,-0.15) .. (0.65,-0.65);
  \end{scope}
  \node[font=\small] at (1.5,-1.25) {(a) left cusp};

  \begin{scope}[xshift=39mm]
    \draw (-0.65,0.65)
      .. controls (0.15,0) and (0.65,0) .. (0.65,0)
      .. controls (0.65,0) and (0.15,0) .. (-0.65,-0.65);
    \node at (1.5,0) {$\longmapsto$};
    \begin{scope}[xshift=19.5mm,rotate=90]
      \draw (-0.65,0.65)--(0.25,-0.25)
        .. controls (0.75,-0.75) and (-0.75,-0.75) .. (-0.25,-0.25)
        --(0.65,0.65);
      \draw[white,line width=4pt] (-0.22,-0.22)--(0.22,0.22);
      \draw (-0.22,-0.22)--(0.22,0.22);
    \end{scope}
    \node[font=\small] at (1.5,-1.25) {(b) right cusp};
  \end{scope}

  \begin{scope}[xshift=78mm]
    \draw (-0.65,-0.65)--(0.65,0.65)
          (-0.65,0.65)--(0.65,-0.65);
    \node at (1.5,0) {$\longmapsto$};
    \begin{scope}[xshift=19.5mm]
      \draw (-0.65,-0.65)--(0.65,0.65)
            (-0.65,0.65)--(0.65,-0.65);
      \draw[white,line width=4pt] (-0.22,0.22)--(0.22,-0.22);
      \draw (-0.22,0.22)--(0.22,-0.22);
    \end{scope}
    \node[font=\small] at (1.5,-1.25) {(c) crossing};
  \end{scope}

  \begin{scope}[yshift=-29mm]
    \foreach \h in {1.05,0.45,-0.45,-1.05}{%
      \draw (-0.3,\h) .. controls (0.5,\h) and (0.9,0) .. (1.5,0);
      \draw (1.5,0) .. controls (2.1,0) and (2.5,\h) .. (3.3,\h);
    }
    \foreach \h/\lab in {1.05/{r+1},0.45/{r+2},-0.45/{r+\ell-1},-1.05/{r+\ell}}{%
      \node[left,font=\scriptsize,inner sep=2pt] at (-0.3,\h) {$\lab$};
    }
    \foreach \h/\lab in {1.05/1,0.45/2,-0.45/{r-1},-1.05/r}{%
      \node[right,font=\scriptsize,inner sep=2pt] at (3.3,\h) {$\lab$};
    }
    \node[font=\scriptsize] at (-0.35,0) {$\vdots$};
    \node[font=\scriptsize] at (3.35,0) {$\vdots$};
    \fill (1.5,0) circle[radius=1.5pt];
    \node[above,font=\small,inner sep=2pt] at (1.5,0.08) {$v$};
    \node at (5.95,0) {$\longmapsto$};

    \begin{scope}[xshift=11.7mm]
      \foreach \h/\lab in {1.05/{r+1},0.35/{r+2},-0.35/{r+\ell-1},-1.05/{r+\ell}}{%
        \node[left,font=\scriptsize,inner sep=2pt] at (6.55,\h) {$\lab$};
      }
      \begin{scope}[rounded corners=0.45mm]
        \draw (6.55,1.05)--(7.1,1.05)--(8.54,-1.05)--(11.25,-1.05);
        \draw (6.55,0.35)--(7.1,0.35)--(7.58,1.05)
          --(8.54,1.05)--(9.50,-0.35)--(11.25,-0.35);
        \draw (6.55,-0.35)--(7.58,-0.35)--(8.06,0.35)
          --(8.54,0.35)--(9.02,1.05)--(9.50,1.05)
          --(9.98,0.35)--(11.25,0.35);
        \draw (6.55,-1.05)--(8.06,-1.05)--(8.54,-0.35)
          --(9.02,-0.35)--(9.98,1.05)--(11.25,1.05);
      \end{scope}
      \foreach \step/\position in {0/0,1/1,2/2,3/0,4/1,5/0}{%
        \pgfmathsetmacro{\cx}{7.34+0.48*\step}
        \pgfmathsetmacro{\cy}{0.70-0.70*\position}
        \draw[white,line width=3.6pt,line cap=butt]
          ({\cx-0.095},{\cy+0.13854})--({\cx+0.095},{\cy-0.13854});
        \draw ({\cx-0.095},{\cy+0.13854})--({\cx+0.095},{\cy-0.13854});
      }
      \node[font=\small] at (8.55,1.55) {$\Delta_\ell^{-1}$};
      \node[font=\scriptsize] at (6.5,0) {$\vdots$};
      \foreach \h/\lab in {1.05/{r+\ell},0.35/{r+\ell-1},-0.35/{r+2},-1.05/{r+1}}{%
        \draw (11.25,\h)--(12.65,0);
        \node[font=\tiny,fill=white,inner sep=0.5pt] at (10.85,\h) {$\lab$};
      }
      \foreach \h/\lab in {1.05/1,0.45/2,-0.45/{r-1},-1.05/r}{%
        \draw (12.65,0)--(14.45,\h);
        \node[right,font=\scriptsize,inner sep=2pt] at (14.45,\h) {$\lab$};
      }
      \node[font=\scriptsize] at (14.5,0) {$\vdots$};
      \fill (12.65,0) circle[radius=1.5pt];
      \node[above,font=\small,inner sep=2pt] at (12.65,0.08) {$v$};
      \node[font=\scriptsize] at (11.1,-1.65)
        {at $v$: $1,\ldots,r+\ell$ clockwise};
    \end{scope}
    \node[font=\small] at (7.65,-2.25)
      {(d) vertex of type $(\ell,r)$: a half-twist on the left};
  \end{scope}

\end{tikzpicture}
\endgroup


\caption{Ng's resolution: (a) a left cusp is smoothed; (b) a right cusp becomes a negative kink (writhe $-1$, curl factor $a^{-1}$); (c) the strand of smaller slope passes over; (d) a vertex of type $(\ell,r)$ acquires the displayed left half-twist $\Delta_\ell^{-1}$, using the convention of Figure~\ref{fig:one-sided-turnover}(b). The labels follow the strands; the twist reverses their order between the left boundary and the vertex. Near the resolved vertex the edges are radial segments with distinct tangent directions. The cyclic order is clockwise, starting at the uppermost right half-edge. For $(0,2n)$ no vertex twist is inserted.}\label{fig:ng-local-rules}
\end{figure}

Ng's resolution connects the front diagrams and ruling polynomials of the preceding two subsections with the topological diagrams and polynomials of Sections~\ref{sec:spatial} and~\ref{sec:kauffman-prelim}.
Ng's resolution $\Ng$ \cite[Definition~2.1 and Figure~2]{Ng01} converts a front into a topological diagram, which is a link diagram when the front is vertex-free: left cusps become arcs, right cusps become negative kinks, and at a crossing the strand of smaller slope passes over. For a vertex of type $(\ell,r)$, it also inserts the half-twist on the $\ell$ left half-edges shown in Figure~\ref{fig:ng-local-rules}(d), following \cite[Definition~4.2]{ABK22}. The external labels are retained, but their order on the left is reversed as the strands enter the vertex. Consequently the incident half-edges are cyclically ordered clockwise at the resolved vertex. The clockwise order starts with the uppermost right half-edge, as in \cite{ABK22}. For $(0,2n)$, the left block is empty and the local vertex resolution is trivial.

Figure~\ref{fig:ng-catalogue} shows the Ng resolutions of all the fan fronts in Figure~\ref{fig:fan-catalogue}, in the same order. These fronts have only left cusps, so their resolutions have no cusp-induced kinks.

\begin{figure}[ht]\centering
\begingroup
\newcommand{\NgCatalogue}[3]{%
  \begin{tikzpicture}[scale=0.45,baseline=(current bounding box.center)]
    \path[use as bounding box] ({1.3-#1/2},{-#1-1.6}) rectangle (1.65,-0.6);
    \foreach \i/\j in {#2}{%
      \draw[black,line width=0.65pt,rounded corners=1.7pt]
        (1,{-\i}) -- ({1-(\j-\i)/2},{-(\i+\j)/2}) -- (1,{-\j});
    }
    \foreach \i/\j in {#2}{%
      \foreach \k/\l in {#2}{%
        \pgfmathtruncatemacro{\NgCrossing}{(\i<\k)*(\k<\j)*(\j<\l)}
        \ifnum\NgCrossing=1\relax
          \draw[white,line width=2.5pt]
            ({1-(\j-\k)/2-0.14},{-(\j+\k)/2+0.14}) --
            ({1-(\j-\k)/2+0.14},{-(\j+\k)/2-0.14});
          \draw[black,line width=0.65pt]
            ({1-(\j-\k)/2-0.14},{-(\j+\k)/2+0.14}) --
            ({1-(\j-\k)/2+0.14},{-(\j+\k)/2-0.14});
        \fi
      }
    }
    \foreach \i in {1,...,#1}{%
      \node[anchor=west,font=\fontsize{7}{8}\selectfont,inner sep=1pt]
        at (1,{-\i}) {\i};
    }
    \node[anchor=center,font=\small,inner sep=0pt]
      at ({1.475-#1/4},{-#1-1.15}) {$\TopT{#3}$};
  \end{tikzpicture}%
}
\centering
\begin{tabular}{@{}c@{\hspace{2cm}}c@{\hspace{2cm}}c@{}}
\NgCatalogue{4}{1/2,3/4}{(12)(34)} &
\NgCatalogue{4}{1/3,2/4}{(13)(24)} &
\NgCatalogue{4}{1/4,2/3}{(14)(23)}
\end{tabular}
\par\smallskip
{\small (a) $2n=4$\par}
\medskip
\begin{tabular}{@{}c@{\hspace{1.35cm}}c@{\hspace{1.35cm}}c@{\hspace{1.35cm}}c@{\hspace{1.35cm}}c@{}}
\NgCatalogue{6}{1/2,3/4,5/6}{(12)(34)(56)} &
\NgCatalogue{6}{1/2,3/5,4/6}{(12)(35)(46)} &
\NgCatalogue{6}{1/2,3/6,4/5}{(12)(36)(45)} &
\NgCatalogue{6}{1/3,2/4,5/6}{(13)(24)(56)} &
\NgCatalogue{6}{1/3,2/5,4/6}{(13)(25)(46)} \\[0.25cm]
\NgCatalogue{6}{1/3,2/6,4/5}{(13)(26)(45)} &
\NgCatalogue{6}{1/4,2/3,5/6}{(14)(23)(56)} &
\NgCatalogue{6}{1/4,2/5,3/6}{(14)(25)(36)} &
\NgCatalogue{6}{1/4,2/6,3/5}{(14)(26)(35)} &
\NgCatalogue{6}{1/5,2/3,4/6}{(15)(23)(46)} \\[0.25cm]
\NgCatalogue{6}{1/5,2/4,3/6}{(15)(24)(36)} &
\NgCatalogue{6}{1/5,2/6,3/4}{(15)(26)(34)} &
\NgCatalogue{6}{1/6,2/3,4/5}{(16)(23)(45)} &
\NgCatalogue{6}{1/6,2/4,3/5}{(16)(24)(35)} &
\NgCatalogue{6}{1/6,2/5,3/4}{(16)(25)(34)}
\end{tabular}
\par\smallskip
{\small (b) $2n=6$\par}
\endgroup


\caption{The Ng resolutions $\TopT\varphi$ corresponding to Figure~\ref{fig:fan-catalogue}. Each left cusp is replaced by a smooth arc. At every crossing the branch of slope $-1$ passes over the branch of slope $+1$; a gap in the latter indicates the underpass.}\label{fig:ng-catalogue}
\end{figure}

\begin{example}[Ng's resolution of the running example]\label{ex:ng}
Apply $\Ng$ to the front $\LegL$ of Figure~\ref{fig:ex-front}. At each crossing the descending branch, of slope $-1$, passes over the ascending branch: strand $2$ over $3$ at $c_2$, $6$ over $7$ at $c_6$ and $8$ over $9$ at $c_8$. Each right cusp $\kappa_i$ becomes a negative kink, and there are no left cusps and no vertex twists, since both vertices have type $(0,2n)$. Thus $\Ng(\LegL)=D$, the diagram of Figure~\ref{fig:ex-spatial}, and $\tb(\LegL)=w(\Ng(\LegL))=-5$ by Example~\ref{ex:writhe}. Theorem~\ref{thm:topcoeff} will therefore give $\deg_aF(\LegL)\le4$ and $[a^{4}]F(\LegL)=\Rpoly^1(\LegL)=z^{-4}(1+z)^2$ for the invariant constructed below. Since this coefficient is nonzero, the degree is exactly $4$.
\end{example}

For a Legendrian link $\LegL$, we use the component-wise convention $\tb(\LegL)=\sum_i\tb(\LegL_i)$ and the normalization of \cite[Definition~4.17 and Remarks~4.20 and~4.22]{ABK22}. Rutherford uses the ruling exponent $\sw(\rho)-\cuspL(\LegL)+1$, so his polynomial satisfies $\Rpoly_{\mathrm{Rut}}(\LegL)=z\Rpoly^1(\LegL)$. For any choice of orientations on the components, put $\Lambda(\LegL)=\sum_{i<j}\operatorname{lk}(\LegL_i,\LegL_j)$. Rutherford's total oriented writhe convention then gives
\[
\tb_{\mathrm{tot}}(\LegL)=\tb(\LegL)+2\Lambda(\LegL),\qquad
F_{\mathrm{Rut}}(\LegL)=a^{-2\Lambda(\LegL)}F_{\rm K}(\Ng(\LegL)).
\]
Thus the polynomial and the coefficient index shift together. Rutherford's coefficient theorem \cite[Theorem~3.1]{Rut06} and the degree bound \cite[Lemma~2.2]{Rut06}, both valid for links, become
\begin{equation}\label{eq:rutherford}
\deg_a z^{-1}F_{\rm K}(\Ng(\LegL))\le -1-\tb(\LegL),\qquad
[a^{-1-\tb(\LegL)}]\,z^{-1}F_{\rm K}(\Ng(\LegL))=\Rpoly^1(\LegL).
\end{equation}
We also use the \emph{kink-free resolution} $\Ng_0$, which follows the same local rules as $\Ng$ except that each right cusp is replaced by a smooth cap instead of a negative kink. Put $w_{\Ng}(\LegL)=w(\Ng(\LegL))=\tb(\LegL)$ and $w_0(\LegL)=w(\Ng_0(\LegL))$. Then
\[
w_{\Ng}(\LegL)=w_0(\LegL)-\cuspR(\LegL),\qquad
[\Ng(\LegL)]=a^{-\cuspR(\LegL)}[\Ng_0(\LegL)].
\]
Consequently \eqref{eq:rutherford} is equivalent to
\[
\deg_a z^{-1}[\Ng_0(\LegL)]\le-1+\cuspR(\LegL),\qquad
[a^{-1+\cuspR(\LegL)}]z^{-1}[\Ng_0(\LegL)]=\Rpoly^1(\LegL).
\]
We use this kink-free form without changing the meaning of $w_{\Ng}$.

For graph fronts, the virtual resolution and self-writhe are those of Definition~\ref{def:virtual-writhe}; in particular, $w(\Ng(\LegL))$ includes the right-cusp kinks. For four-valent graphs, this agrees with \cite[Definition~4.25]{ABK22}, and \cite[Theorem~4.29]{ABK22} extends the coefficient identity to the Kauffman--Vogel specialization of Section~\ref{sec:kauffman-prelim}. The shifted invariant is $z^{-1}F_{\rm KV}(\Ng(\LegL))$, with the same component-wise convention. Sections~\ref{sec:fan} and~\ref{sec:edgeformula} develop the ruling resolution. Section~\ref{sec:top} sets up the general skein construction, and Section~\ref{sec:fan-skein} constructs the corresponding topological invariant.

\section{Fan fronts and the ruling matrix}\label{sec:fan}

\subsection{Fan fronts}

We associate a concrete Legendrian tangle to each perfect matching by joining every paired pair of endpoints through a left cusp. The resulting fan fronts provide the local pieces used to replace a vertex. Their uniform geometry makes both their crossings and their ruling expansions accessible directly from the matching.

\begin{definition}[fan front]\label{def:fan}
For $\varphi\in\M_{2n}$ the \emph{fan front} $\T\varphi$ is the bordered front consisting, for each pair $(i,j)\in\varphi$, of a left cusp at $\bigl(1-\tfrac{j-i}2,-\tfrac{i+j}2\bigr)$ from which two straight branches go to the endpoints $(1,-i)$ and $(1,-j)$. Thus endpoint labels increase from top to bottom. The branch ending at $i$ is the \emph{upper arc}, the one ending at $j$ the \emph{lower arc} of the pair. We write $\upstrand{i}$ and $\downstrand{j}$ for these branches of slopes $+1$ and $-1$ in the front. This notation is independent of tangle orientation and is retained when a ruling switch changes the pairing.
Its Ng resolution is the topological tangle diagram $\TopT\varphi:=\Ng(\T\varphi)$.
\end{definition}

\begin{remark}[on the pictures of cusps]\label{rem:corner}
With this choice of cusp positions the upper and lower arcs of every pair have slopes $+1$ and $-1$ (Lemma~\ref{lem:geom}), so the two branches leave the cusp perpendicularly and, in the fan-front figures, we draw each left cusp simply as the corner of a right angle. Strictly speaking a front has a semicubical cusp with a horizontal tangent there; the genuine front is obtained from our picture by rounding each corner inside an arbitrarily small neighbourhood, which introduces no crossing and changes neither the Legendrian isotopy class nor the combinatorics of normal rulings (a ruling pairs the two strands born at the cusp in either picture). We therefore never distinguish between the corner and the rounded cusp.
\end{remark}

Thus $\T\varphi$ has $n$ left cusps, no right cusps, no strands leaving to the left, and $2n$ endpoints on $x=1$. Figure~\ref{fig:fan-catalogue} lists all fan fronts for $2n=4,6$.

\begin{lemma}[geometry of fan fronts]\label{lem:geom}
In $\T\varphi$ every upper arc has slope $+1$ and every lower arc slope $-1$: the upper arc of $(i,j)$ is $y=-i-(1-x)$ and the lower arc is $y=-j+(1-x)$, for $1-\tfrac{j-i}2\le x\le1$. Consequently:
\begin{enumerate}
\item two upper arcs, or two lower arcs, never meet;
\item the lower arc of $(i,j)$ and the upper arc of $(k,l)$ meet if and only if $i<k<j<l$, and then exactly once, at $\bigl(1-\tfrac{j-k}2,-\tfrac{j+k}2\bigr)$;
\item the crossings of $\T\varphi$ are in bijection with the interlaced pairs of $\varphi$; in particular $\T\varphi$ has exactly $\crs(\varphi)$ crossings, each between the lower arc of the higher cusp and the upper arc of the lower cusp.
\end{enumerate}
\end{lemma}
\begin{proof}
The slope from the cusp $(x_0,h)=(1-\tfrac{j-i}2,-\tfrac{i+j}2)$ to $(1,-i)$ is $\frac{-i-h}{1-x_0}=\frac{(j-i)/2}{(j-i)/2}=1$, and similarly $-1$ towards $(1,-j)$; (a) is parallelism. For (b), $-j+(1-x)=-k-(1-x)$ gives $x=1-\tfrac{j-k}2$, which lies in both domains iff $0<j-k<j-i$ and $j-k<l-k$, i.e.\ $i<k<j<l$. (c) follows from (b) and its mirror image.
\end{proof}

\subsection{The ruling matrix}

A ruling of a fan front may induce a boundary pairing different from the matching used to construct the front. We record all these boundary pairings, weighted by the number of switches, in a matrix $\W$: its columns index the fan fronts and its rows index the boundary states. This matrix translates a linear combination of fan fronts into the data seen by an exterior tangle.

\begin{definition}[normal rulings of a bordered front]\label{def:ruling}
Let $\LegT$ be a bordered front with left cusps, crossings and $2n$ endpoints on $x=1$, and no right cusps. A \emph{normal ruling} $\rho$ of $\LegT$ is a pairing of the strands at every generic $x$, continuous in $x$ away from cusps and crossings, such that (i) the two strands born at a left cusp are paired; (ii) at a crossing of strands $s$ (above) and $t$ (below), $s$ and $t$ are not paired with each other, and either the pairing follows the strands (\emph{pass}) or the strand now in the upper position is paired with the former partner of $s$ and the one in the lower position with the former partner of $t$ (\emph{switch}); a switch is allowed only if, just before the crossing, the partners $s',t'$ of $s,t$ are positioned so that the eyes $[s,s']$ and $[t,t']$ are not interlaced (\emph{normality}). The \emph{boundary pairing} $\partial\rho\in\M_{2n}$ is the pairing at $x=1$ read in terms of endpoint labels, and the weight of $\rho$ is $z^{\sw(\rho)}$. We denote the set of ungraded normal rulings of $\LegT$ by $\Rul^1(\LegT)$.
\end{definition}

Each fan front $\T\varphi$ has $n$ left cusps and no right cusps, so its normalized local ruling weight is $z^{-n/2}z^{\sw(\rho)}$. As in Definition~\ref{def:vertex}, we suppress the common factor $z^{-n/2}$ on both sides of the boundary-state comparison underlying \eqref{eq:res} and use the weights $z^{\sw(\rho)}$. The closed ruling polynomials in \eqref{eq:res} retain their full normalization.

\begin{definition}[ruling matrix]\label{def:W}
For $\varphi,\psi\in\M_{2n}$ put
\[
w_{\psi\varphi}(z):=\sum_{\substack{\rho\in\Rul^1(\T\varphi)\\ \partial\rho=\psi}}z^{\sw(\rho)}\in\mathbb N[z],
\]
and let $\W=\W_{2n}=(w_{\psi\varphi})_{\psi,\varphi\in\M_{2n}}$. The boundary-state vector of $\T\varphi$ is $\sum_{\psi\in\M_{2n}}w_{\psi\varphi}\psi$, whose coordinate column is the $\varphi$-column of $\W$.
\end{definition}

\begin{figure}[ht]\centering
\begingroup
\definecolor{rulingblue}{RGB}{35,95,155}
\definecolor{rulingorange}{RGB}{190,90,20}
\newcommand{\FourRuling}[1]{%
  \begin{tikzpicture}[x=6.5mm,y=6.5mm,yscale=-1,
      baseline={([yshift=-0.55ex]current bounding box.center)},line width=0.8pt]
    \path[use as bounding box] (-0.75,0.65) rectangle (1.65,4.35);
    \ifcase#1\relax
      \draw[rulingblue] (1,1)--(0.5,1.5)--(1,2);
      \draw[rulingorange] (1,3)--(0.5,3.5)--(1,4);
    \or
      \draw[rulingblue] (1,1)--(0,2)--(1,3);
      \draw[rulingorange] (1,2)--(0,3)--(1,4);
    \or
      \draw[rulingblue] (1,1)--(0,2)--(0.5,2.5)--(1,2);
      \draw[rulingorange] (1,4)--(0,3)--(0.5,2.5)--(1,3);
      \draw[black,line width=0.4pt] (0.5,2.5) circle[radius=1.25mm];
    \or
      \draw[rulingblue] (1,1)--(-0.5,2.5)--(1,4);
      \draw[rulingorange] (1,2)--(0.5,2.5)--(1,3);
    \or
      \draw[rulingblue] (1,1)--(0,2)--(0.3,2.3)
        .. controls ({13/30},{73/30}) and ({17/30},{73/30})
        .. (0.7,2.3)--(1,2);
      \draw[rulingorange] (1,4)--(0,3)--(0.3,2.7)
        .. controls ({13/30},{77/30}) and ({17/30},{77/30})
        .. (0.7,2.7)--(1,3);
    \fi
    \foreach \i in {1,...,4}{%
      \node[anchor=west,font=\fontsize{7}{8.5}\selectfont,inner sep=1.5pt]
        at (1,\i) {\i};
    }
  \end{tikzpicture}%
}
\setlength{\tabcolsep}{0pt}
\begin{tabular}{@{}
  >{\centering\arraybackslash}p{0.20\linewidth}
  >{\centering\arraybackslash}p{0.20\linewidth}
  >{\centering\arraybackslash}p{0.38\linewidth}
  >{\centering\arraybackslash}p{0.20\linewidth}@{}}
  $\T{(12)(34)}$ & $\T{(13)(24)}$ & $\T{(13)(24)}$ & $\T{(14)(23)}$ \\[2pt]
  {\small no crossings} & {\small pass} & {\small switch} & {\small no crossings} \\[3pt]
  \FourRuling{0} & \FourRuling{1} &
  $\FourRuling{2}=z\,\FourRuling{4}$ & \FourRuling{3} \\[3pt]
  $\partial\rho=(12)(34)$ & $\partial\rho=(13)(24)$ & $\partial\rho=(12)(34)$ & $\partial\rho=(14)(23)$ \\[2pt]
  {\small weight $1$} & {\small weight $1$} & {\small weight $z$} & {\small weight $1$}
\end{tabular}
\endgroup


\caption{All normal rulings of the three four-ended fan fronts in Example~\ref{ex:1324}. At every regular vertical slice, strands of the same colour are paired. The open circle marks the unique switch; the colours exchange branches there. In the switch panel, the equality expresses the contribution of that ruling as $z$ times its local resolution, whose boundary pairing is $(12)(34)$. The boundary pairing and transfer weight $z^{\sw(\rho)}$ are displayed below each ruling. These are front diagrams, with no over/under gaps.}\label{fig:rulings4}
\end{figure}
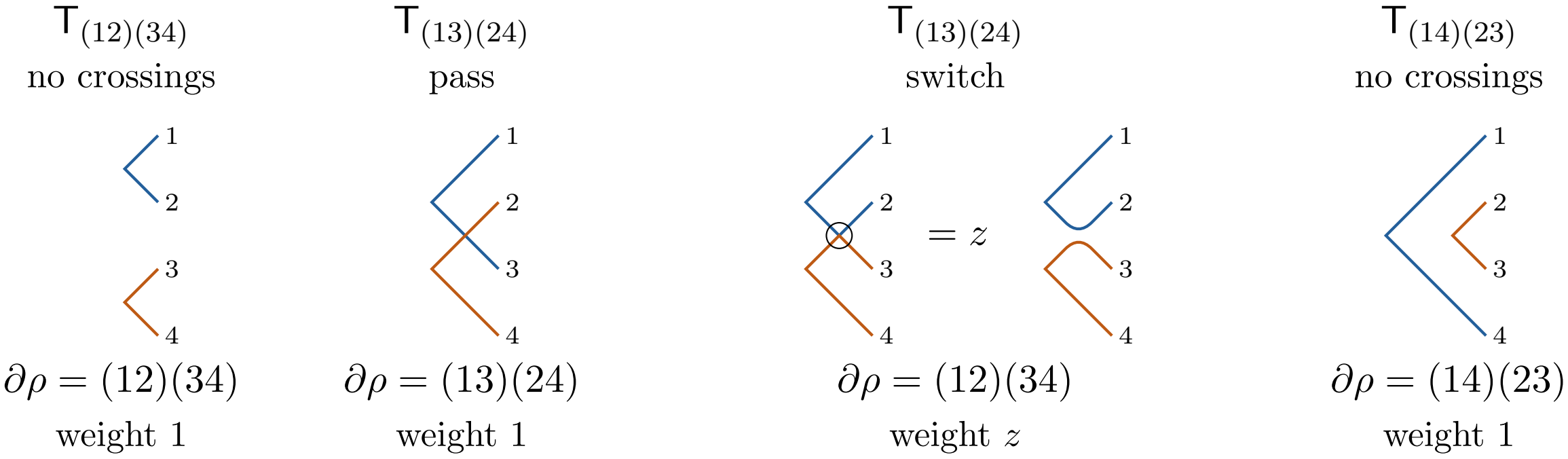

\begin{example}\label{ex:1324}
Figure~\ref{fig:rulings4} shows all normal rulings for the three matchings in $\M_4$. The front $\T{(13)(24)}$ has one crossing, between the lower arc $\downstrand{3}$ of $(1,3)$ and the upper arc $\upstrand{2}$ of $(2,4)$. Just before it the partners $\upstrand{1}$ and $\downstrand{4}$ are the highest and the lowest strand, so normality holds. A pass gives $\partial\rho=(13)(24)$ with weight $1$; a switch pairs $\downstrand{3}$ with $\downstrand{4}$ and $\upstrand{2}$ with $\upstrand{1}$, giving $\partial\rho=(12)(34)$ with weight $z$. Thus the boundary-state vector of $\T{(13)(24)}$ is $(13)(24)+z(12)(34)$, whereas those of $\T{(12)(34)}$ and $\T{(14)(23)}$ are $(12)(34)$ and $(14)(23)$, respectively. In the order $(12)(34),\ (13)(24),\ (14)(23)$, we obtain
\[
\W_4=\begin{pmatrix}1&z&0\\0&1&0\\0&0&1\end{pmatrix},\qquad \cvec=\W_4^{-1}\one=(1-z,\ 1,\ 1),
\]
so the resulting resolution recovers the skein relation of \cite[Lemma~4.16]{ABK22}.
\end{example}

\begin{lemma}\label{lem:W}
$w_{\varphi\varphi}\in1+z\ZZ[z]$ and $w_{\psi\varphi}\in z\ZZ[z]$ for $\psi\ne\varphi$; i.e.\ $\W\equiv \mathsf{I}\pmod z$.
\end{lemma}
\begin{proof}
The ruling without switches is unique (pass at every crossing) and has $\partial\rho=\varphi$ since the pairing follows the strands from the cusps.
\end{proof}

\subsection{The vertex condition}

The vertex $\LegVertex_{2n}$ admits every boundary pairing with weight $1$. To replace it without changing ruling polynomials after gluing to any exterior front, we therefore seek a combination of fan fronts whose boundary-state vector is $\one$. The gluing argument below turns this requirement into $\W\cvec=\one$, and triangularity will give existence and uniqueness of its solution.

\begin{proposition}[gluing]\label{prop:glue}
Suppose $\cvec=(c_\varphi)$ satisfies
\begin{equation}\label{eq:linear}
\W\cvec=\one,\qquad\text{i.e.}\qquad \sum_{\varphi}w_{\psi\varphi}c_\varphi=1\quad\text{for all }\psi\in\M_{2n}.
\end{equation}
Then for every bordered Legendrian graph $\LegL$ containing a $(0,2n)$ vertex $v$, the ruling polynomial of $\LegL$ equals $\sum_\varphi c_\varphi \Rpoly^1(\LegL_\varphi)$, where $\LegL_\varphi$ is obtained by replacing $v$ by $\T\varphi$.
\end{proposition}
\begin{proof}
Choose a disk $D$ around $v$ meeting $\LegL$ only in $v$ and its $2n$ half-edges, with right boundary $x=1$; no strand of $\LegL$ enters $D$ from outside. For $\LegT=\T\varphi$ or $\LegT=\LegVertex_{2n}$, every strand of $\LegT$ is born inside $D$, so the pairing of the strands of $\LegT$ is closed within $\LegT$ for all $x\le1$. Hence normal rulings of the front obtained by gluing $\LegT$ to the exterior correspond bijectively to pairs (normal ruling $\rho$ of $\LegT$, normal ruling $\sigma$ of the exterior with boundary condition $\partial\rho$), and whether $\sigma$ is admissible and its number of switches depend only on $\partial\rho$, since normality at exterior crossings only involves the pairing at that $x$. Writing $b_\psi$ for the weighted count of exterior rulings with boundary pairing $\psi$, including the common local cusp-normalization factor $z^{-n/2}$,
\[
\Rpoly^1(\LegL_\varphi)=\sum_\psi w_{\psi\varphi}b_\psi,\qquad \Rpoly^1(\LegL)=\sum_\psi b_\psi
\]
by Definition~\ref{def:vertex}, and $\sum_\varphi c_\varphi \Rpoly^1(\LegL_\varphi)=\sum_\psi(\sum_\varphi w_{\psi\varphi}c_\varphi)b_\psi=\Rpoly^1(\LegL)$.
\end{proof}

\begin{proposition}[triangularity]\label{prop:tri}
For all $\varphi,\psi\in\M_{2n}$, the following statements hold.
\begin{enumerate}[beginpenalty=10000]
\item for every normal ruling $\rho$ of $\T\varphi$, $\crs(\partial\rho)\le\crs(\varphi)-\sw(\rho)$, with equality modulo $2$;
\item if $\psi\ne\varphi$ and $w_{\psi\varphi}\ne0$ then $\crs(\psi)<\crs(\varphi)$, $\deg_zw_{\psi\varphi}\le\crs(\varphi)-\crs(\psi)$, all monomials of $w_{\psi\varphi}$ have exponent $\equiv\crs(\varphi)-\crs(\psi)\pmod2$, and $w_{\varphi\varphi}=1$;
\item ordering $\M_{2n}$ by non-decreasing $\crs$, $\W$ is upper unitriangular. Hence $\det\W=1$, $\W^{-1}\in\mathrm{GL}(\ZZ[z])$, and $\cvec:=\W^{-1}\one\in\ZZ[z]^{\M_{2n}}$ is the unique solution of \eqref{eq:linear}.
\end{enumerate}
\end{proposition}
\begin{proof}
(a) At generic $x$ number the strands by position from the top, regard the pairing as a perfect matching $P(x)$ of positions, and let $I(x)$ be its number of interlaced pairs. At $x=1$ positions are endpoint labels, so $I(1)=\crs(\partial\rho)$; before the first cusp $I=0$. A left cusp inserts an adjacent paired pair of positions and leaves $I$ unchanged. A pass exchanges the positions $p,p+1$ of two strands which are not paired with each other, $\{p,a\},\{p+1,b\}\mapsto\{p+1,a\},\{p,b\}$; the interlacing of these two pairs with all others is unchanged (treat $p,p+1$ as one block) and exactly one of the two configurations has the two pairs interlaced, so $I$ changes by $\pm1$. A switch leaves $P(x)$ unchanged. The number of passes is $\crs(\varphi)-\sw(\rho)$ by Lemma~\ref{lem:geom}(c); with $u$ passes raising and $d$ lowering $I$ we get $\crs(\partial\rho)=u-d$ and $u+d=\crs(\varphi)-\sw(\rho)$, whence $\crs(\varphi)-\crs(\partial\rho)-\sw(\rho)=2d\ge0$.
(b) If $\psi\ne\varphi$ every ruling with $\partial\rho=\psi$ has a switch (Lemma~\ref{lem:W}), so (a) gives $\crs(\psi)\le\crs(\varphi)-1$; the degree and parity statements are (a) applied termwise; rulings with a switch have $\partial\rho\ne\varphi$, so only the switch-free ruling contributes to $w_{\varphi\varphi}$.
(c) follows from (b).
\end{proof}

\begin{corollary}[recursion]\label{cor:rec}
With $\Nmat:=(\W-\mathsf{I})/z$, which is nilpotent, $\cvec=\sum_{k\ge0}(-z)^k\Nmat^k\one$, i.e.
\[
c_\psi=1-\sum_{\varphi:\ \crs(\varphi)>\crs(\psi)}w_{\psi\varphi}c_\varphi,\qquad c_{\psi_0}=\sum_{k\ge0}(-1)^k\!\!\sum_{\crs(\psi_0)<\crs(\psi_1)<\dots<\crs(\psi_k)}\!w_{\psi_0\psi_1}\cdots w_{\psi_{k-1}\psi_k}.
\]
In particular $c_{\varphi_{\max}}=1$ for the unique matching of maximal $\crs$,
\[
\varphi_{\max}=(1\,\,n{+}1)(2\,\,n{+}2)\cdots(n\,\,2n),\qquad \crs(\varphi_{\max})=\binom n2.
\]
\end{corollary}

\begin{proposition}[independence of the layout]\label{prop:inv}
If two vertex-free bordered fronts $\LegT,\LegT'$ with the same $2n$ endpoints on $x=1$, no strands leaving to the left and no right cusps are related by Legendrian Reidemeister moves in the interior, then their weighted ruling counts $\sum_{\partial\rho=\psi}z^{\sw(\rho)}$ agree for every boundary pairing $\psi$. In particular $\W$ does not depend on the positions of the cusps of $\T\varphi$, as long as the branches stay straight.
\end{proposition}
\begin{proof}
Both fronts have exactly $n$ left cusps, since they have $2n$ right endpoints, no left endpoints and no right cusps. Their normalized bordered ruling polynomials are therefore $z^{-n/2}$ times the stated weighted counts. These normalized polynomials, with prescribed boundary pairing, are invariant under interior Legendrian Reidemeister moves by \cite[Theorem~3.10]{ABK22} in the vertex-free case. Removing the common factor $z^{-n/2}$ proves the assertion. Moving the existing cusps of $\T\varphi$ continuously with straight branches keeps the cusp counts fixed; apart from changes in the order of independent events, the generic changes are the Legendrian front moves $\mathsf{II}$ (a cusp passing a strand) and $\mathsf{III}$ (a strand passing the crossing of two other strands).
\end{proof}

This completes the proof of Theorem~\ref{thm:A}(a).

\section{Skein modules and vertex resolutions}\label{sec:top}

This section develops a general construction of Kauffman-type invariants from rotation-symmetric vertex resolutions. Annular gluing defines the local skein quotients, and the classical Kauffman tangle module has a basis indexed by boundary matchings. Replacing vertices by compatible elements of this module identifies the quotients for different valency bounds and gives framed graph evaluations. We then treat rigid turnovers using a two-sided rule and virtual self-writhe; flip symmetry makes the resulting invariant independent of chosen vertex faces. The diagram conventions are those of Section~\ref{sec:spatial}. Section~\ref{sec:fan-skein} supplies the distinguished fan-front resolutions and proves that their invariants recover the ruling polynomial.

\subsection{Diagram modules and local skein relations}\label{sec:annular-skein}
We formalize the local diagram relations of Sections~\ref{sec:spatial} and~\ref{sec:kauffman-prelim} over $\BaseRing=\ZZ[a^{\pm1},z^{\pm1}]$. Use the marked disks of \eqref{eq:marked-points} and present every vertex from a chosen face. No unweighted RV relation is imposed at this stage; Section~\ref{sec:vertex-turnovers} handles the two visible faces and writhe normalization. Annular gluing distinguishes the number of boundary endpoints from vertex valency and gives comparison maps as the allowed valency increases.

\begin{definition}[diagram modules]\label{def:diagram-modules}
Let $\mathcal F_{2n}$ be the free $\BaseRing$-module generated by unoriented tangle diagrams in $D^2$ with precisely these boundary endpoints, up to planar isotopy fixing $\partial D^2$ pointwise and insertion or removal of unlabelled bivalent vertices away from the boundary. The local bivalent-subdivision convention is
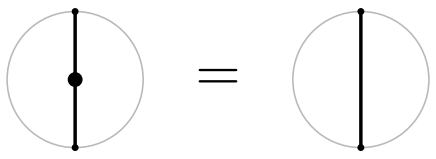
\[
\begin{tikzpicture}[x=4.5mm,y=4.5mm,line width=0.65pt,
    baseline={([yshift=-0.55ex]current bounding box.center)}]
  \foreach \diskshift in {0,4.2}{
    \begin{scope}[shift={(\diskshift,0)}]
      \draw[gray!55,line width=0.3pt] (0,0) circle[radius=1];
      \draw (0,-1)--(0,1);
      \fill (0,-1) circle[radius=0.65pt];
      \fill (0,1) circle[radius=0.65pt];
    \end{scope}
  }
  \fill (0,0) circle[radius=1.4pt];
  \node at (2.1,0) {$=$};
\end{tikzpicture}
\]
This identification is part of the definition of a diagram.

Interior graph vertices may have arbitrary positive even valency; they carry the cyclic order of their incident half-edges, as rigid vertices do. Each vertex is presented with a chosen face, which the planar isotopies preserve; in Section~\ref{sec:vertex-turnovers} this face is recorded by a face bit $\varepsilon\in\{+,-\}$ attached to the vertex, and the modules $\mathcal F^{\pm}_{2n}$, $\mathcal F^{\pm}_{2n,2m}$ generated by such diagrams are defined in the same way, the face bits being carried along by gluing. A crossing, with its over/under information, is not a graph vertex. Bivalent vertices are suppressed before any face bits are assigned; face bits decorate only vertices of valency at least four. Isolated vertices of valency zero are excluded. Closed components are allowed, as is the empty diagram when $n=0$.

Let $\mathcal F_{2n,2m}$ be the analogous free module for the annulus
\[
\mathbb A=D^2\setminus\operatorname{int}\bigl(\tfrac12D^2\bigr),
\]
with outer marked points $p_i^{(2n)}$ and inner marked points $\tfrac12p_j^{(2m)}$. Thus both boundary sets are equally spaced and labelled clockwise in the plane. Planar isotopies fix both boundary circles pointwise. Boundary parametrizations and collars are fixed, with the strands transverse to the boundary and no crossing or vertex in a collar.
\end{definition}

Filling the inner disk and matching equally labelled endpoints defines the $\BaseRing$-bilinear gluing map
\begin{equation}\label{eq:annular-gluing}
\operatorname{Glue}_{n,m}\colon
\mathcal F_{2n,2m}\otimes_{\BaseRing}\mathcal F_{2m}
\longrightarrow\mathcal F_{2n},\qquad C\otimes U\longmapsto C(U).
\end{equation}
The collars make the joining unambiguous. The inner circle has the opposite induced boundary orientation from the disk being inserted. The graph vertices of $C(U)$ are precisely those already present in $C$ and $U$. Matched boundary endpoints are joined into edges and are not retained as bivalent vertices.

\begin{definition}[skein relations and quotient]\label{def:skein-quotient}
A \emph{set of skein relations} is a subset
\[
\mathrm{SR}\subseteq\bigsqcup_{m\ge0}\mathcal F_{2m}.
\]
The disjoint union records the boundary size of each relation. An element ${R}=\sum_i\alpha_iU_i\in\mathcal F_{2m}$ is a formal linear combination of diagrams with the same boundary endpoints. Define
\begin{equation}\label{eq:relation-submodule}
\begin{aligned}
\mathcal J_{2n}(\mathrm{SR})
&:=\sum_{m\ge0}\ \sum_{{R}\in\mathrm{SR}\cap\mathcal F_{2m}}
\operatorname{im}\!\left(
\mathcal F_{2n,2m}\otimes_{\BaseRing}\BaseRing\langle{R}\rangle
\xrightarrow{\ \operatorname{Glue}_{n,m}\ }\mathcal F_{2n}\right),\\
\Skein_{2n}(\mathrm{SR})&:=\mathcal F_{2n}/\mathcal J_{2n}(\mathrm{SR}).
\end{aligned}
\end{equation}
Here $\BaseRing\langle{R}\rangle$ is the cyclic submodule spanned by ${R}$. We write $[D]$ for the image of a diagram and extend this notation linearly. Thus the imposed relations are exactly
\begin{equation}\label{eq:local-insertion}
[C({R})]=\sum_i\alpha_i[C(U_i)]=0
\qquad\text{in }\Skein_{2n}(\mathrm{SR}).
\end{equation}
\end{definition}

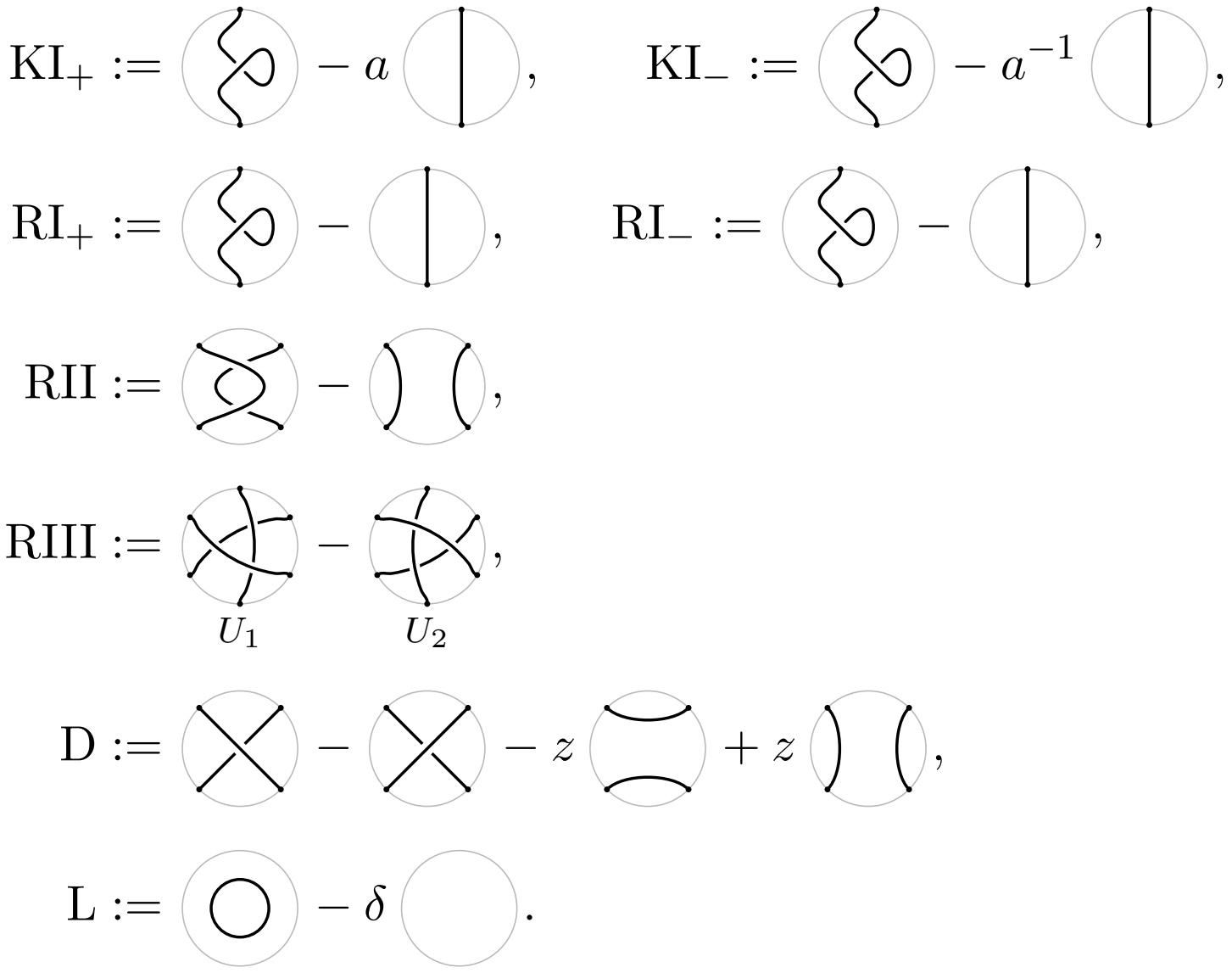
\begin{figure}[ht]\centering
\begingroup
\newcommand{\LocalRelationDisk}[2]{%
  \begin{tikzpicture}[x=4.5mm,y=4.5mm,line width=0.65pt,
      line cap=round,line join=round,
      baseline={([yshift=-0.55ex]current bounding box.center)}]
    \path[use as bounding box] (-1.1,-1.1) rectangle (1.1,1.1);
    #2
    \draw[gray!55,line width=0.3pt] (0,0) circle[radius=1];
    \ifnum#1>0\relax
      \foreach \j in {1,...,#1}{%
        \pgfmathsetmacro{\endpointangle}{180-(2*\j-1)*180/#1}%
        \fill (\endpointangle:1) circle[radius=0.65pt];
      }
    \fi
  \end{tikzpicture}%
}
\newcommand{\LocalRelationRI}[1]{\LocalRelationDisk{2}{%
  \ifnum#1=1\relax
    \draw (0,1)--(0,0.94)
      .. controls (0,0.75) and (-0.55,0.55) .. (-0.3,0.3)
      --(-0.09,0.09);
    \draw (0.09,-0.09)--(0.2,-0.2)
      .. controls (0.7,-0.7) and (0.7,0.7) .. (0.2,0.2)
      --(-0.3,-0.3)
      .. controls (-0.55,-0.55) and (0,-0.75) .. (0,-0.94)
      --(0,-1);
  \else
    \draw (0,1)--(0,0.94)
      .. controls (0,0.75) and (-0.55,0.55) .. (-0.3,0.3)
      --(0.2,-0.2)
      .. controls (0.7,-0.7) and (0.7,0.7) .. (0.2,0.2)
      --(0.09,0.09);
    \draw (-0.09,-0.09)--(-0.3,-0.3)
      .. controls (-0.55,-0.55) and (0,-0.75) .. (0,-0.94)
      --(0,-1);
  \fi
}}
\newcommand{\LocalRelationArc}{\LocalRelationDisk{2}{%
  \draw (0,1)--(0,-1);
}}
\newcommand{\LocalRelationRII}[1]{\LocalRelationDisk{4}{%
  \ifnum#1=1\relax
    \draw (0.707106781,0.707106781)--(0.65,0.65)
      .. controls (0.55,0.55) and (-0.42,0.35) .. (-0.42,0)
      .. controls (-0.42,-0.35) and (0.55,-0.55) .. (0.65,-0.65)
      --(0.707106781,-0.707106781);
    \draw[preaction={draw=white,line width=3.0pt,line cap=butt}]
      (-0.707106781,0.707106781)--(-0.65,0.65)
      .. controls (-0.55,0.55) and (0.42,0.35) .. (0.42,0)
      .. controls (0.42,-0.35) and (-0.55,-0.55) .. (-0.65,-0.65)
      --(-0.707106781,-0.707106781);
  \else
    \foreach \sign in {-1,1}{%
      \draw (\sign*0.707106781,0.707106781)--(\sign*0.65,0.65)
        .. controls (\sign*0.4,0.4) and (\sign*0.4,-0.4)
        .. (\sign*0.65,-0.65)--(\sign*0.707106781,-0.707106781);
    }
  \fi
}}
\newcommand{\LocalRelationRIII}[1]{%
  \begingroup
  \renewcommand{\SmoothRIIIGapWidth}{2.4pt}%
  \LocalRelationDisk{6}{\SmoothRIIIPaths{#1}}%
  \endgroup
}
\newcommand{\LocalRelationX}[1]{\LocalRelationDisk{4}{%
  \draw (-0.707106781,-0.707106781)--(0.707106781,0.707106781)
    (-0.707106781,0.707106781)--(0.707106781,-0.707106781);
  \ifnum#1=1\relax
    \draw[preaction={draw=white,line width=3.0pt,line cap=butt}]
      (-0.2,0.2)--(0.2,-0.2);
  \else
    \draw[preaction={draw=white,line width=3.0pt,line cap=butt}]
      (-0.2,-0.2)--(0.2,0.2);
  \fi
}}
\newcommand{\LocalRelationI}{\LocalRelationDisk{4}{%
  \foreach \sign in {-1,1}{%
    \draw (-0.707106781,\sign*0.707106781)
      .. controls (-0.424264069,\sign*0.424264069)
        and (0.424264069,\sign*0.424264069)
      .. (0.707106781,\sign*0.707106781);
  }
}}
\newcommand{\LocalRelationH}{\LocalRelationDisk{4}{%
  \foreach \sign in {-1,1}{%
    \draw (\sign*0.707106781,-0.707106781)
      .. controls (\sign*0.424264069,-0.424264069)
        and (\sign*0.424264069,0.424264069)
      .. (\sign*0.707106781,0.707106781);
  }
}}
\newcommand{\LocalRelationLoop}[1]{\LocalRelationDisk{0}{%
  \ifnum#1=1\relax
    \draw (0,0) circle[radius=0.5];
  \fi
}}
\[
\begin{aligned}
\mathrm{KI}_{+}&:=\LocalRelationRI{1}-a\,\LocalRelationArc,
  \qquad
  \mathrm{KI}_{-}:=\LocalRelationRI{0}-a^{-1}\,\LocalRelationArc,\\[3pt]
\mathrm{RI}_{+}&:=\LocalRelationRI{1}-\LocalRelationArc,
  \qquad
  \mathrm{RI}_{-}:=\LocalRelationRI{0}-\LocalRelationArc,\\[3pt]
\mathrm{RII}&:=\LocalRelationRII{1}-\LocalRelationRII{0},\\[3pt]
\mathrm{RIII}&:=\underset{U_1}{\LocalRelationRIII{1}}-\underset{U_2}{\LocalRelationRIII{2}},\\[3pt]
\mathrm{D}&:=\LocalRelationX{1}-\LocalRelationX{0}
  -z\,\LocalRelationI+z\,\LocalRelationH,\\[3pt]
\mathrm{L}&:=\LocalRelationLoop{1}-\delta\,\LocalRelationLoop{0}.
\end{aligned}
\]
\endgroup


\caption{Local skein-relation generators, drawn in disks with equally spaced marked endpoints.}\label{fig:local-relation-generators}
\end{figure}

The boundary sizes $2n$ and $2m$ are independent: one global component may enter the inserted disk several times. The familiar local generators have types
\[
\mathrm L\in\mathcal F_0,\qquad
\mathrm{KI}_{\pm},\mathrm{RI}_{\pm}\in\mathcal F_2,\qquad
\mathrm{RII},\mathrm D\in\mathcal F_4,\qquad
\mathrm{RIII}\in\mathcal F_6.
\]
The formal combinations in Figure~\ref{fig:local-relation-generators} use the local moves of Figure~\ref{fig:spatial-moves} and the polynomial conventions of Section~\ref{sec:kauffman-prelim}. The Kauffman kink generators $\mathrm{KI}_{\pm}$ include the factors $a^{\pm1}$ of \eqref{eq:dubrovnik}, whereas the unweighted Reidemeister generators $\mathrm{RI}_{\pm}$ are the differences between a curl and a straight arc. Pale grey circles indicate local disk boundaries; the empty disk in $\mathrm L$ contains no strand. The generators $\mathrm{RII}$ and $\mathrm{RIII}$ are the unweighted differences for Reidemeister moves II and III, respectively; their notation includes all local versions of these moves.

For the vertex moves of Figure~\ref{fig:spatial-riv}, let $U_\pm$ and $U'_\pm$ denote the two diagrams in an over- or under-passage across a $(2m-2)$-valent vertex. Their formal differences are
\[
\mathrm{RIV}^{(2m-2)}_{\pm}:=U_\pm-U'_\pm\in\mathcal F_{2m}\quad(m\ge3).
\]
The signs record over/under passage, as in Section~\ref{sec:spatial}, and the notation includes all local versions of the move. The chosen vertex faces are preserved; RV is excluded from these initial relation systems.

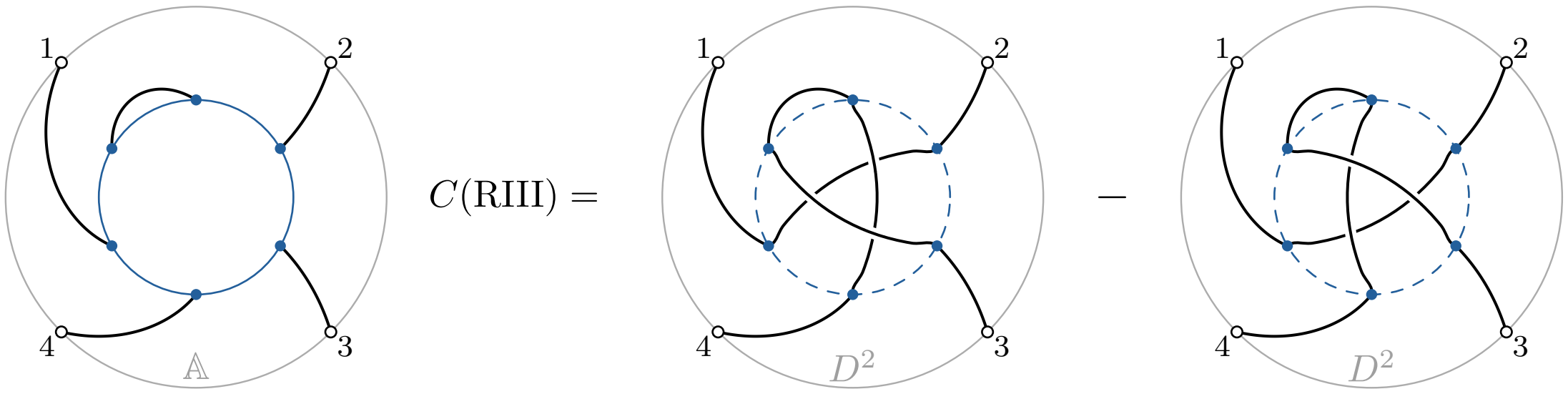
\begin{figure}[ht]\centering
\begingroup
\definecolor{localskeinblue}{RGB}{35,95,155}
\newcommand{\LocalSkeinExterior}[1]{%
  \draw[gray!65,line width=0.45pt] (0,0) circle[radius=2.35];
  \ifnum#1=0\relax
    \draw[localskeinblue,line width=0.5pt] (0,0) circle[radius=1.20];
    \node[gray!75,inner sep=0pt] at (0,-2.08) {$\mathbb A$};
  \else
    \draw[localskeinblue,dashed,line width=0.5pt] (0,0) circle[radius=1.20];
    \node[gray!75,inner sep=0pt] at (0,-2.08) {$D^2$};
  \fi
  \draw plot[smooth,domain=0:1,samples=41,variable=\t]
    ({(1.20+0.25*sin(180*\t))*cos(150-60*\t)},
     {(1.20+0.25*sin(180*\t))*sin(150-60*\t)});
  \foreach \start/\turn in {30/15,-30/-15,-90/-45,-150/-75}{%
    \draw plot[smooth,domain=0:1,samples=41,variable=\t]
      ({(1.20+1.15*\t)*cos(\start+\turn*\t)},
       {(1.20+1.15*\t)*sin(\start+\turn*\t)});
  }
}
\newcommand{\LocalSkeinInterior}[1]{%
  \begin{scope}[scale=1.20]
    \SmoothRIIIPaths{#1}
  \end{scope}
}
\newcommand{\LocalSkeinEnds}{%
  \foreach \ang in {150,90,30,-30,-90,-150}{%
    \fill[localskeinblue] (\ang:1.20) circle[radius=1.45pt];
  }
  \foreach \ang/\lab in {135/1,45/2,-45/3,-135/4}{%
    \filldraw[fill=white,draw=black,line width=0.5pt]
      (\ang:2.35) circle[radius=1.45pt];
    \node[inner sep=0pt,font=\scriptsize] at (\ang:2.60) {$\lab$};
  }
}
\begin{tikzpicture}[x=7.5mm,y=7.5mm,line width=0.75pt,
    line cap=round,line join=round,every node/.style={font=\small}]
  \path[use as bounding box] (-2.65,-3.02) rectangle (17.25,2.65);
  \begin{scope}
    \LocalSkeinExterior{0}
    \LocalSkeinEnds
    \node[below,inner sep=1pt] at (0,-2.65) {(a) $C$};
  \end{scope}
  \node at (3.92,0) {$C(\mathrm{RIII})=$};
  \begin{scope}[shift={(8.1,0)}]
    \LocalSkeinExterior{1}
    \LocalSkeinInterior{1}
    \LocalSkeinEnds
    \node[below,inner sep=1pt] at (0,-2.65) {(b) $C(U_1)$};
  \end{scope}
  \node[font=\large] at (11.3,0) {$-$};
  \begin{scope}[shift={(14.5,0)}]
    \LocalSkeinExterior{1}
    \LocalSkeinInterior{2}
    \LocalSkeinEnds
    \node[below,inner sep=1pt] at (0,-2.65) {(c) $C(U_2)$};
  \end{scope}
\end{tikzpicture}
\endgroup


\caption{Annular insertion of $\mathrm{RIII}=U_1-U_2$. Panel (a) is the exterior $C\in\mathcal F_{4,6}$ in the annulus $\mathbb A$; panels (b) and (c) are the two terms of $C(\mathrm{RIII})\in\mathcal F_4$. Each boundary has equally spaced marked points. The class of this difference vanishes by \eqref{eq:local-insertion}.}\label{fig:local-skein}
\end{figure}

Figure~\ref{fig:local-skein} illustrates $C(\mathrm{RIII})=C(U_1)-C(U_2)$ with four outer and six inner endpoints. The exterior cap joins two local arcs, leaving two global arcs. Whenever $\mathrm{RIII}\in\mathrm{SR}$, its class is zero in $\Skein_4(\mathrm{SR})$.

\subsection{The Kauffman tangle module and minimal-diagram bases}\label{sec:classical-tangle-module}
Let $\mathcal F_{2n}^{(0)}$ and $\mathcal F_{2n,2m}^{(0)}$ denote the submodules spanned by vertex-free diagrams in the disk and annulus. The classical relation set is
\[
\mathrm{SR}_{\rm K}:=\{\mathrm{KI}_{+},\mathrm{KI}_{-},\mathrm{RII},
\mathrm{RIII},\mathrm D,\mathrm L\}.
\]
It uses the weighted kink relations $\mathrm{KI}_{\pm}$; the unweighted generators $\mathrm{RI}_{\pm}$ are not included. Apply Definition~\ref{def:skein-quotient} using only vertex-free diagrams and vertex-free annular exteriors:
\[
\begin{aligned}
\mathcal J_{2n}^{(0)}
&:=\sum_{m\ge0}\ \sum_{{R}\in\mathrm{SR}_{\rm K}\cap\mathcal F_{2m}^{(0)}}
\operatorname{Glue}_{n,m}\bigl(\mathcal F_{2n,2m}^{(0)}\otimes_{\BaseRing}\BaseRing\langle{R}\rangle\bigr),\\
\Skein_{2n}&:=\mathcal F_{2n}^{(0)}/\mathcal J_{2n}^{(0)}.
\end{aligned}
\]
This is the vertex-free Kauffman tangle module. The restriction to vertex-free exteriors is part of its definition. Here $\M_0=\{\varnothing\}$ and $(-1)!!=1$.

For $n=0$, disjoint union makes $\Skein_0$ a $\BaseRing$-algebra with unit $[\varnothing]$. The classical evaluation is an isomorphism
\[
\epsilon_0\colon \Skein_0\xrightarrow{\ \cong\ }\BaseRing,\qquad
\epsilon_0([\varnothing])=1,\qquad\epsilon_0([\bigcirc])=\delta.
\]
For a nonempty link this evaluation equals $E(L)=\delta[L]$ in the scalar normalization of Section~\ref{sec:kauffman-prelim}; brackets in a skein module denote classes, whereas that scalar $[L]$ has $[\bigcirc]=1$.

In this vertex-free setting a closed component is a circle component without boundary endpoints, possibly with crossings in its diagram. The loop relation deletes an isolated crossing-free circle with factor $\delta$; it does not delete an arbitrary closed component. The following basis theorem identifies the module with a free module on boundary matchings.


For a diagram $D$, let $\varphi(D)\in\M_{2n}$ be its boundary matching. A diagram is \emph{minimal} if it has no closed components and has exactly $\crs(\varphi(D))$ crossings, one for each interlaced pair and no self-crossings. The exclusion of closed components is essential.

\begin{lemma}[basis]\label{lem:basis}
Choose a minimal diagram $D_\varphi$ for every $\varphi\in\M_{2n}$. Then $\{[D_\varphi]\}$ is a $\BaseRing$-basis of $\Skein_{2n}$. If $\mathcal C_c$ denotes the span of diagrams with at most $c$ crossings, with $\mathcal C_{-1}=0$, then
\[
\mathcal C_c=\operatorname{span}_{\BaseRing}\{[D_\varphi]:\crs(\varphi)\le c\}.
\]
More generally, if $D$ is any vertex-free diagram with $c$ crossings and $b(D)$ closed components, then
\[
[D]-\delta^{b(D)}[D_{\varphi(D)}]\in\mathcal C_{c-1}.
\]
In particular, $[D]-[D_{\varphi(D)}]\in\mathcal C_{c-1}$ whenever $D$ has no closed components, without a minimality assumption on $D$.
\end{lemma}
\begin{proof}
Identify the marked disk with the standard $(n,n)$-tangle rectangle by a fixed boundary reparametrization. Here $(n,n)$ counts the top and bottom endpoints; all matchings, including caps and cups, are allowed. For each matching, use the standard arc ordering and starting endpoints of \cite[Definition~5.3]{GH06} throughout the descending reduction, and choose a minimal descending diagram $E_\varphi$. Descending-diagram reduction never increases the crossing count: changing a crossing contributes $z$ times smoothings with fewer crossings. Each descending terminal diagram $Q$ has skein class $a^k\delta^b[E_\psi]$, where $\psi:=\varphi(Q)\in\M_{2n}$ is its boundary matching and $\crs(\psi)$ is no greater than the crossing count of $Q$. Smoothings may change this matching from that of the original diagram. Hence $\mathcal C_c$ is spanned by the classes $[E_\psi]$ with $\psi\in\M_{2n}$ and $\crs(\psi)\le c$.

To prove independence, apply \cite[Theorem~5.8 and Corollary~5.9]{GH06} over $\BaseRing[\delta^{-1}]$, with their parameters $(\lambda,z,\delta)$ specialized to $(a,-z,\delta)$ to match our crossing convention. Their Definition~2.6 assumes that $\delta$ is invertible, and the images of the $[E_\varphi]$ form a basis over this localized ring. Any $\BaseRing$-linear relation among the $[E_\varphi]$ therefore has all coefficients zero in $\BaseRing[\delta^{-1}]$. Since $\BaseRing$ is an integral domain and $\delta\ne0$, the map $\BaseRing\to\BaseRing[\delta^{-1}]$ is injective, so these coefficients already vanish in $\BaseRing$. Together with the preceding spanning argument, this proves that the $[E_\varphi]$ form a $\BaseRing$-basis, without adjoining $\delta^{-1}$ to our coefficient ring.

For a minimal $D$, the branch of descending reduction using only crossing changes yields a minimal descending diagram $D^\downarrow$ with matching $\varphi(D)$. Both $D^\downarrow$ and $E_{\varphi(D)}$ are descending with the same choices and have no self-crossings, so they are regularly isotopic by \cite[Proposition~5.7]{GH06}. Thus they are related by planar isotopy and RII/RIII, and $[D^\downarrow]=[E_{\varphi(D)}]$ with no kink factor. Every other branch contains a smoothing and lies in $\mathcal C_{c-1}$. Thus the transition matrix from any choice of minimal diagrams to the descending basis is unitriangular when matchings are ordered by $\crs$, and preserves the filtration $\mathcal C_c$. This proves the basis and filtration assertions, as well as the congruence for minimal diagrams. In particular, spanning alone is not being used to infer independence.

For an arbitrary $D$, put $d=\crs(\varphi(D))\le c$. If $c=d$, all crossings are the required crossings between interlaced open arcs. Thus the closed components are crossing-free circles disjoint from the open arcs; removing them from the innermost outward contributes $\delta^{b(D)}$ and leaves a minimal diagram. The desired congruence follows from the minimal case. If $c>d$, the branch of descending reduction using only crossing changes has class $a^j\delta^{b(D)}[E_{\varphi(D)}]\in\mathcal C_{c-1}$, and every smoothing branch also lies in $\mathcal C_{c-1}$. Hence both $[D]$ and $\delta^{b(D)}[D_{\varphi(D)}]$ belong to $\mathcal C_{c-1}$. This proves the filtration statement over $\BaseRing$, where $z$ is a unit. Polynomial $z$-divisibility for rotated fans is proved separately over $\ZZ[z]$ in Theorem~\ref{thm:Mr}.
\end{proof}

In particular, Lemma~\ref{lem:basis} gives
\[
\operatorname{rank}_{\BaseRing}\Skein_{2n}=|\M_{2n}|=(2n-1)!!.
\]

For $n\ge1$, the clockwise rotation $\rot$ through $2\pi/(2n)$ sends $p_i$ to $p_{i+1}$, with indices taken modulo $2n$, and acts $\BaseRing$-linearly on $\Skein_{2n}$. This symmetry permutes the marked boundary points and is distinct from planar isotopy fixing the boundary pointwise.

\subsection{Compatible vertex resolutions and graph invariants}\label{sec:valency-filtration}\label{sec:rigid-resolutions}
We use the blackboard framing and rigid vertex disks of Section~\ref{sec:spatial}. Initially we work with chosen-face diagrams and moves RII--RIV; the weighted relations $\mathrm{KI}_{\pm}$ record the framing change under RI. The treatment of RV is deferred to Section~\ref{sec:vertex-turnovers}. A vertex has no distinguished first edge, so cyclic relabelling must preserve its resolution.

Let $\mathcal F_{2n}^{(2k)}\subseteq\mathcal F_{2n}$ and $\mathcal F_{2n,2m}^{(2k)}\subseteq\mathcal F_{2n,2m}$ be spanned by diagrams all of whose graph vertices have valency at most $2k$. The superscript bounds vertex valency, not boundary size. Since bivalent vertices are suppressed, the levels $(0)$ and $(2)$ both consist of vertex-free diagrams. Gluing respects the larger of the two valency bounds. Thus $\mathcal F^{(2)}=\mathcal F^{(0)}$ in both the disk and the annulus.

Starting with $\mathrm{SR}^{(0)}=\mathrm{SR}^{(2)}=\mathrm{SR}_{\rm K}$, choose nested relation sets
\[
\mathrm{SR}^{(0)}\subseteq\mathrm{SR}^{(2)}\subseteq\mathrm{SR}^{(4)}\subseteq\cdots,
\qquad
\mathrm{SR}^{(2k)}\subseteq\bigsqcup_{m\ge0}\mathcal F_{2m}^{(2k)}.
\]
Using only exteriors of valency at most $2k$, define
\begin{equation}\label{eq:valency-quotient}
\begin{aligned}
\mathcal J_{2n}^{(2k)}
&:=\sum_{m\ge0}\ \sum_{{R}\in\mathrm{SR}^{(2k)}\cap\mathcal F_{2m}^{(2k)}}
\operatorname{Glue}_{n,m}\bigl(\mathcal F_{2n,2m}^{(2k)}\otimes_{\BaseRing}\BaseRing\langle{R}\rangle\bigr),\\
\Skein_{2n}^{(2k)}&:=\mathcal F_{2n}^{(2k)}/\mathcal J_{2n}^{(2k)}.
\end{aligned}
\end{equation}
At the initial levels this gives $\Skein_{2n}^{(0)}=\Skein_{2n}^{(2)}=\Skein_{2n}$. In particular, $\mathrm{RIII}$ belongs to level $(0)$ despite having six boundary endpoints.

Inclusions of diagrams induce maps $\Skein_{2n}^{(2k')}\to \Skein_{2n}^{(2k)}$ for $k'<k$. These maps are injective precisely when
\begin{equation}\label{eq:valency-intersection}
\mathcal J_{2n}^{(2k)}\cap\mathcal F_{2n}^{(2k')}
=\mathcal J_{2n}^{(2k')}.
\end{equation}
This condition must be proved; nested relation sets alone do not imply it. In the full quotient for $\mathrm{SR}=\bigcup_k\mathrm{SR}^{(2k)}$, the images of the $\mathcal F_{2n}^{(2k)}$ always form a filtration. Every relation and exterior has finite valency, so this full quotient is the direct limit of the levelwise quotients. Its image filtration identifies with \eqref{eq:valency-quotient} when the comparison maps are injective.

The desired extension therefore has the form
\begin{equation}\label{eq:valency-goal}
\Skein_{2n}^{(2k)}\cong \Skein_{2n},\qquad
\operatorname{rank}_{\BaseRing}\Skein_{2n}^{(2k)}=|\M_{2n}|,
\qquad \Skein_0^{(2k)}\cong\BaseRing,
\end{equation}
with injective comparison maps for every $k'<k$. For positive boundary size the comparison is one of modules. The closed case also carries the disjoint-union algebra structure.

\begin{samepage}
Recall the radial vertex diagram $V_{2n}$ introduced in Section~\ref{sec:intro}. For $n\ge2$ it is a generator of $\mathcal F_{2n}$; the central dot denotes its graph vertex. The first examples are
\begingroup
\newcommand{\RadialVertexDisk}[1]{%
  \begin{tikzpicture}[x=7.5mm,y=7.5mm,line width=0.65pt,
      line cap=round,line join=round,
      baseline={([yshift=-0.55ex]current bounding box.center)}]
    \path[use as bounding box] (-1.30,-1.30) rectangle (1.30,1.30);
    \draw[gray!55,line width=0.3pt] (0,0) circle[radius=1];
    \foreach \j in {1,...,#1}{%
      \pgfmathsetmacro{\VertexAngle}{180-(2*\j-1)*180/#1}%
      \draw (0,0)--(\VertexAngle:1);
      \fill (\VertexAngle:1) circle[radius=0.65pt];
      \node[font=\scriptsize,inner sep=0pt] at (\VertexAngle:1.20) {$\j$};
    }
    \fill (0,0) circle[radius=1.35pt];
  \end{tikzpicture}%
}
\[
V_4=\RadialVertexDisk{4},\qquad
V_6=\RadialVertexDisk{6},\qquad
V_8=\RadialVertexDisk{8}.
\]
\endgroup


\end{samepage}

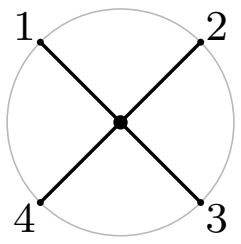
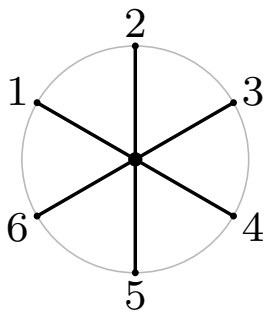
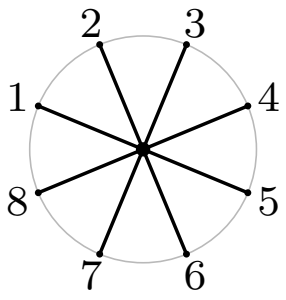
\begin{definition}[rotation-symmetric resolution]\label{def:rotsym}
A set $\mathcal T_{2n}$ of vertex-free tangle diagrams (up to planar isotopy) in $D^2$ with endpoints $1,\dots,2n$ is \emph{rotation-closed} if $\rot\mathcal T_{2n}=\mathcal T_{2n}$; it is then a union of $\ZZ_{2n}$-orbits. The subscript records the number of boundary points, not the cardinality of the set.

Let $\BaseRing'$ be a commutative ring containing $\BaseRing=\ZZ[a^{\pm1},z^{\pm1}]$ as a unital subring. It is the ring in which the resolution coefficients are chosen. Examples are $\BaseRing$ itself, $\BaseRing[1/2]$, and $\QQ(a,z)$; the latter two allow the coefficients $1/2$ occurring in Appendix~\ref{app:six-calculations}. A \emph{rotation-symmetric resolution} is an element
\[
v_{2n}\in \Skein_{2n}\otimes_{\BaseRing}\BaseRing'\qquad\text{such that}\qquad \rot v_{2n}=v_{2n}.
\]
Choose a representative $\widetilde v_{2n}\in\mathcal F_{2n}^{(0)}\otimes_{\BaseRing}\BaseRing'$. Rotation invariance is required of the skein class $v_{2n}$, not of this representative.

One construction uses a rotation-closed generating set $\mathcal T_{2n}$ of $\Skein_{2n}$ and finitely supported coefficients $x\colon\mathcal T_{2n}\to\BaseRing'$ constant on orbits, $x_{\rot T}=x_T$:
\[
v_{2n}=\sum_{T\in\mathcal T_{2n}}x_T\,[T],
\qquad
\widetilde v_{2n}=\sum_{T\in\mathcal T_{2n}}x_TT.
\]
Here $[T]$ denotes $[T]\otimes1$ after scalar extension. This construction gives $\rot v_{2n}=v_{2n}$ without any condition on the coefficient ring beyond those above.

For a family $v=(v_{2n})_{n\ge2}$ of such resolutions, the \emph{vertex-resolving skein relation set} and the full relation set are
\[
\begin{aligned}
\mathrm{VR}_v&:=\{V_{2n}-\widetilde v_{2n}:n\ge2\},\\
\mathrm{SR}_v&:=\mathrm{SR}_{\rm K}\cup\mathrm{VR}_v
=\{\mathrm{KI}_{\pm},\mathrm{RII},\mathrm{RIII},\mathrm D,\mathrm L\}
\cup\mathrm{VR}_v.
\end{aligned}
\]
All diagram modules and annular insertions are taken over $\BaseRing'$; write $\Skein_{2m}(\mathrm{SR}_v;\BaseRing')$ for the resulting quotient. If only valencies at most $2k$ are allowed, restrict the family and the vertex relations to $2\le n\le k$. Different representatives of the same $v_{2n}$ give the same quotient, since their difference is already a consequence of the classical relations.
\end{definition}

Each vertex disk is replaced by its chosen resolution, attaching the boundary points in cyclic order. Since $\rot v_{2n}=v_{2n}$, the result is independent of the choice of first edge.

\begin{proposition}[compatible vertex resolutions]\label{prop:valency-resolution}
For each $2\le j\le k$, choose a vertex-free element $v_{2j}\in \Skein_{2j}$ invariant under cyclic rotation of its boundary points. Let $\widetilde v_{2j}\in\mathcal F_{2j}^{(0)}$ represent it. Set
\[
\mathrm{SR}^{(2k)}=\mathrm{SR}_{\rm K}\cup
\{V_{2j}-\widetilde v_{2j}:2\le j\le k\}.
\]
Then the inclusion of vertex-free diagrams induces an isomorphism
\[
\Skein_{2n}\xrightarrow{\ \cong\ }\Skein_{2n}^{(2k)}
\]
for every $n\ge0$. These isomorphisms are compatible as $k$ increases, so all the comparison maps are isomorphisms, in particular embeddings. The conclusion is unchanged if further relations are added whose complete vertex resolutions vanish in the corresponding vertex-free modules. For a full family over a coefficient ring $\BaseRing'$ as in Definition~\ref{def:rotsym}, the same construction gives
\[
\Skein_{2n}(\mathrm{SR}_v;\BaseRing')\cong \Skein_{2n}\otimes_{\BaseRing}\BaseRing'.
\]
\end{proposition}
\begin{proof}
Replace each $2j$-valent vertex by $v_{2j}$. Rotation invariance makes the result independent of which incident half-edge is labelled first; a change of representative changes it only by classical skein relations. Replacements in disjoint vertex disks commute, so they define a $\BaseRing$-linear map $\mathcal F_{2n}^{(2k)}\to \Skein_{2n}$. This map kills every defining relation, including its insertion into an exterior containing other vertices: first resolve those exterior vertices and then apply the corresponding vertex-free relation. Hence it descends to $\Skein_{2n}^{(2k)}\to \Skein_{2n}$ and is the identity on vertex-free diagrams. Conversely, the vertex relations express every class as a combination of vertex-free classes. The two maps are inverse. Using the same resolutions at successive levels gives compatibility. For $n=0$ the maps preserve disjoint union and the empty diagram, so they are algebra isomorphisms. The same inverse maps work over any coefficient extension $\BaseRing'$, and for the full family of valencies because every diagram has finitely many vertices. No flatness assumption is needed.
\end{proof}

For the four-valent case, choose $A,B\in\BaseRing$ with $A-B=z$. Denote the \emph{Kauffman--Vogel relation generator} by
\[
\mathrm{KV}_{A,B}:=V_4-X+AI+BH\in\mathcal F_4,
\qquad
\mathrm{SR}^{(4)}=\mathrm{SR}_{\rm K}\cup\{\mathrm{KV}_{A,B}\}.
\]
This is \eqref{eq:KV} written as a relation generator; $\mathrm D$ continues to denote the vertex-free Dubrovnik generator. The specialization used in this paper is $\mathrm{KV}_{z-1,-1}$. This is one choice of the four-valent vertex relation; no separate Kauffman--Vogel relation is required for an arbitrary choice of $v_4$. The Dubrovnik relation gives
\[
\rot([X]-A[I]-B[H])-([X]-A[I]-B[H])
=(A-B-z)([I]-[H])=0,
\]
so Proposition~\ref{prop:valency-resolution} applies. Consequently
\[
\Skein_{2n}^{(4)}\cong \Skein_{2n},\qquad
\Skein_0^{(0)}=\Skein_0^{(2)}\lhook\joinrel\longrightarrow \Skein_0^{(4)}\cong\BaseRing.
\]
The closed evaluation is the Kauffman--Vogel extension of the Dubrovnik evaluation, with empty diagram $1$. On nonempty graphs it is $\delta$ times the scalar evaluation of \eqref{eq:KV}. The RIV relations may also be included, since after vertex resolution they follow from RII and RIII, as proved below in Proposition~\ref{prop:complete}.

\begin{proposition}[framed evaluation and writhe normalization]\label{prop:complete}
Let $v=(v_{2n})_{n\ge2}$ and $\mathrm{SR}_v$ be as in Definition~\ref{def:rotsym}. The vertex-resolution isomorphism, followed by the classical closed evaluation, defines
\[
\epsilon_v\colon \Skein_0(\mathrm{SR}_v;\BaseRing')\xrightarrow{\ \cong\ }\BaseRing',
\]
where $\epsilon_v([\varnothing])=1$ and $\epsilon_v([\bigcirc])=\delta$. Put $E_v(D):=\epsilon_v([D])$.

For a nonempty closed graph diagram $D$, define $[D]_v\in\BaseRing'$ by resolving every vertex and applying the circle-normalized closed-link evaluation $[\bigcirc]=1$ term by term, extended $\BaseRing'$-linearly. Then
\[
E_v(D)=\delta[D]_v.
\]
Here $[D]_v$ is a scalar evaluation, whereas $[D]$ in $\epsilon_v([D])$ is a skein class. Both $E_v(D)$ and $[D]_v$ are invariant under RII, RIII, and RIV, and acquire the factor $a^{\pm1}$ under RI$_\pm$. Consequently
\[
F_v(D)=a^{-w(D)}[D]_v,
\]
where $w(D)$ is the virtual self-writhe of Definition~\ref{def:virtual-writhe}, is invariant under RI--RIV in this diagram category. Section~\ref{sec:vertex-turnovers} extends the construction through RV by resolving the two visible faces appropriately. On nonempty links $F_v$ restricts to $F_{\rm K}$.
\end{proposition}
\begin{proof}
Compose the isomorphism of Proposition~\ref{prop:valency-resolution}, in its full-family version over $\BaseRing'$, with $\epsilon_0$ to obtain $\epsilon_v$.

Every term obtained by completely resolving a nonempty closed graph is a nonempty closed link. Its circle-normalized evaluation respects local skein replacements in a nonempty exterior, so resolution and linear extension define $[D]_v$ over $\BaseRing'$. Termwise comparison of the two link normalizations gives $E_v(D)=\delta[D]_v$. This identity does not define $[D]_v$ by division, nor extend the circle normalization to the empty diagram; $\delta$ need not be invertible or cancellable in $\BaseRing'$.

RII and RIII preserve both evaluations and the virtual self-writhe. Under RIV, the passing strand slides over or under each resolving tangle by RII and RIII. Thus the RIV differences already vanish modulo $\mathrm{SR}_v$ and need not be added as generators. The two branches of each opposite pair in the virtual resolution have opposite orientations, so their signed-crossing contributions with the passing strand cancel; hence $w$ is also unchanged. Finally $\rot v_{2n}=v_{2n}$ makes the choice of first half-edge irrelevant. These are all the moves in the specified framed category. Under RI the evaluation is multiplied by $a^{\pm1}$ and $w$ changes by $\pm1$, which cancel in $F_v$.
\end{proof}

\begin{remark}
The unweighted relations $\mathrm{RI}_{\pm}$ and the weighted relations $\mathrm{KI}_{\pm}$ impose different conditions. If both $\mathrm{RI}_{+}$ and $\mathrm{KI}_{+}$ are imposed, close their two endpoints by an exterior arc. The same positively curled circle then has class $[\bigcirc]$ by $\mathrm{RI}_{+}$ and $a[\bigcirc]$ by $\mathrm{KI}_{+}$. Consequently
\[
(a-1)[\bigcirc]=0.
\]
The negative pair gives the equivalent relation $(a^{-1}-1)[\bigcirc]=0$. These are skein classes: with the empty-diagram normalization, $[\bigcirc]=\delta[\varnothing]$, so the displayed relation is $(a-1)\delta[\varnothing]=0$. No cancellation of $\delta$ is used. Thus the classical relation set $\mathrm{SR}_{\rm K}$ includes $\mathrm{KI}_{\pm}$ and does not impose $\mathrm{RI}_{\pm}$. Writhe normalization produces RI-invariant scalar evaluations from these weighted relations without adding an unweighted RI relation to the skein module. The RV argument in Section~\ref{sec:vertex-turnovers} will likewise retain the appropriate framing factors.

\end{remark}

We next account for the change of visible vertex face under RV and complete the writhe-normalized construction.


\subsection{Vertex turnovers and unframed invariants}\label{sec:vertex-turnovers}

Cyclic invariance removes the choice of a first incident edge. To remove the choice of a vertex face, we also examine a spatial half-turn of its disk. The distinction between turning over an entire resolving tangle and applying the resolution rule again is essential: the former turns the tangle over with the disk, whereas an unmarked vertex must receive the same resolution on either face.

Let $\flip$ be the spatial half-turn about the horizontal diameter of the thickened disk,
\[
\flip(x,y,h)=(x,-y,-h).
\]
Its planar picture reflects across the horizontal axis and exchanges every over- and under-crossing. These two operations together preserve curl signs and blackboard framing, so $\flip$ acts $\BaseRing$-linearly on $\Skein_{2n}$. In the equally spaced boundary model, it induces the reversal
\[
\tau(i)=2n+1-i.
\]

We write the actions of $\rot$ and $\flip$ by juxtaposition, retaining parentheses when needed to clarify the scope of an argument.

\begin{lemma}\label{lem:flip-rotation}
The operators satisfy $\flip^2=1$ and $\flip\rot \flip=\rot^{-1}$. In particular, $\flip v$ is rotation-invariant whenever $v$ is.
\end{lemma}
\begin{proof}
These are identities of the corresponding spatial symmetries of the thickened disk. Thus $\rot \flip v=\flip(\rot^{-1}v)=\flip v$ if $\rot v=v$.
\end{proof}

\begin{figure}[ht]\centering
\begingroup
\definecolor{rotationred}{RGB}{180,55,55}
\definecolor{rotationblue}{RGB}{35,95,165}
\newcommand{\RotationFlipDisk}{%
  \draw[gray!55,line width=0.4pt] (0,0) circle[radius=1];
  \foreach \ang/\lab in {135/1,45/2,-45/3,-135/4}{%
    \fill (\ang:1) circle[radius=1.05pt];
    \node[inner sep=0pt] at (\ang:1.25) {$\lab$};
  }
}
\begin{tikzpicture}[x=9mm,y=9mm,line width=0.85pt,
  line cap=round,line join=round,every node/.style={font=\small}]
  \begin{scope}
    \RotationFlipDisk
    \draw[rotationred] (-0.707107,0.707107)
      .. controls (-0.42,0.30) and (0.42,0.30) .. (0.707107,0.707107);
    \draw[rotationblue] (-0.707107,-0.707107)
      .. controls (-0.42,-0.30) and (0.42,-0.30) .. (0.707107,-0.707107);
  \end{scope}
  \draw[->,line width=0.6pt] (1.35,0)--(2.75,0)
    node[midway,above=3pt] {$\rot$}
    node[midway,below=3pt] {$\pi/2$};
  \begin{scope}[shift={(4.1,0)}]
    \RotationFlipDisk
    \begin{scope}[rotate=-90]
      \draw[rotationred] (-0.707107,0.707107)
        .. controls (-0.42,0.30) and (0.42,0.30) .. (0.707107,0.707107);
      \draw[rotationblue] (-0.707107,-0.707107)
        .. controls (-0.42,-0.30) and (0.42,-0.30) .. (0.707107,-0.707107);
    \end{scope}
  \end{scope}
  \node at (2.05,-1.55) {(a) Clockwise rotation $\rot$};

  \begin{scope}[shift={(8.6,0)}]
    \RotationFlipDisk
    \draw[gray!60,dashed,line width=0.4pt] (-1.08,0)--(1.08,0);
    \draw[rotationblue] (0.707107,0.707107)--(-0.707107,-0.707107);
    \draw[white,line width=3.5pt] (-0.11,0.11)--(0.11,-0.11);
    \draw[rotationred] (-0.707107,0.707107)--(0.707107,-0.707107);
  \end{scope}
  \draw[->,line width=0.6pt] (9.95,0)--(11.35,0)
    node[midway,above=3pt] {$\flip$}
    node[midway,below=3pt] {$\pi$};
  \begin{scope}[shift={(12.7,0)}]
    \RotationFlipDisk
    \draw[gray!60,dashed,line width=0.4pt] (-1.08,0)--(1.08,0);
    \draw[rotationred] (-0.707107,-0.707107)--(0.707107,0.707107);
    \draw[white,line width=3.5pt] (-0.11,0.11)--(0.11,-0.11);
    \draw[rotationblue] (0.707107,-0.707107)--(-0.707107,0.707107);
  \end{scope}
  \node at (10.65,-1.55) {(b) Horizontal spatial flip $\flip$};
\end{tikzpicture}
\endgroup


\caption{Examples for $2n=4$. The numbered boundary positions remain fixed, while colors track the arcs. (a) The clockwise quarter-turn sends $i$ to $i+1$. (b) The spatial half-turn about the dashed horizontal axis reflects the projection and exchanges over- and under-crossings.}\label{fig:rotation-flip}
\end{figure}
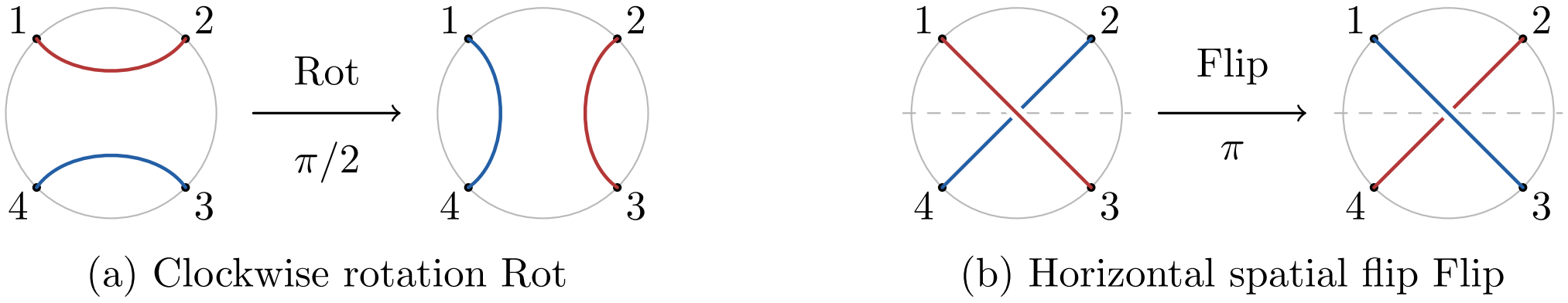

The rigid turnover and vertex co-orientation are defined in Section~\ref{sec:spatial}; Figure~\ref{fig:one-sided-turnover} shows the one-sided local picture. We first justify why this picture suffices for the invariance proof.

\begin{lemma}[reduction to a one-sided turnover]\label{lem:one-sided-RV}
To prove that an invariant under planar isotopy and RI--RIV respects every rigid turnover, it is enough to check the one-sided presentation, in which all $2n$ incident strands leave the vertex coupon on its right side in cyclic order.
\end{lemma}
\begin{proof}
Work inside a ball supporting the turnover and containing no other graph vertex, keeping its exterior endpoints fixed. Bend the strands meeting the other sides into a collar around the vertex coupon, so that the inner cut meets them all on the right. Make these bends in their cyclic order; the attachment sites on the rigid disk are neither permuted nor slid around its boundary. The bent strand stays attached to the rigid disk and is routed through a collar of the coupon boundary. Its moving subarc is disjoint from the attachment sites and may pass in front of or behind the other incident strands and, when necessary, over or under the chosen vertex disk itself. A generic projection of this transport consists of RII and RIII when the moving subarc passes strands, RIV when it passes that vertex disk, and RI if a curl is introduced or straightened.

Perform this collar change before the turnover and undo it on the turned side afterwards. The middle motion is the same spatial half-turn viewed through the one-sided collar. All additional motions keep the vertex face fixed and use only the moves just listed. Thus the two diagrams of the original turnover are compared by the one-sided turnover and RI--RIV. The one-sided condition concerns the boundary of the auxiliary coupon, not a change of the rigid disk's cyclic attachment data.
\end{proof}

Use a rectangular presentation of the marked disk with all $2n$ boundary points on its right side, labelled from top to bottom, chosen symmetrically so that $\flip$ is still the horizontal spatial half-turn. Let $\Delta=\Delta_{2n}$ be the half-twist braid on these $2n$ strands. We use the same symbol for the operator on $\Skein_{2n}$ obtained by attaching its input ends to all boundary ends of a tangle. Thus $n$ counts the open arcs of a matching tangle, whereas $2n$ counts the strands of the attached braid.

Throughout, $s\in\{+1,-1\}$ and $\Delta^{-1}$ is the inverse half twist. Both half twists reverse the endpoint order. Calibrate the sign so that $\Delta^s \flip$ sends a two-ended cap to a cap with a kink of sign $s$. In $\Delta^s\flip T$ the flip is performed first, and the braid is then attached; the two reversals restore every original boundary label.

Figure~\ref{fig:one-sided-turnover} uses this cap-calibrated convention.

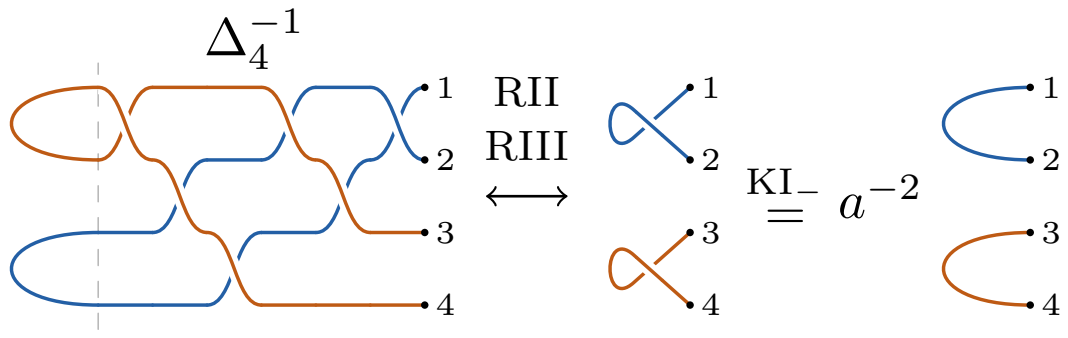
\begin{figure}[ht]\centering
\begingroup
\definecolor{couponblue}{RGB}{35,95,165}
\definecolor{couponorange}{RGB}{190,90,20}
\newcommand{\CouponExampleEnds}[1]{%
  \foreach \lev in {1,2,3,4}{%
    \pgfmathsetmacro{\yy}{1.5-0.6*\lev}%
    \fill (#1,\yy) circle[radius=0.7pt];
    \node[anchor=west,inner sep=1pt,font=\fontsize{6}{7}\selectfont]
      at (#1+0.03,\yy) {$\lev$};
  }
}
\newcommand{\CouponExampleCaps}[2]{%
  \draw[#1] (0,0.9) .. controls (-0.85,0.9) and (-0.85,0.3) .. (0,0.3);
  \draw[#2] (0,-0.3) .. controls (-0.85,-0.3) and (-0.85,-0.9) .. (0,-0.9);
}
\newcommand{\CouponExampleColumn}[7]{%
  \pgfmathsetmacro{\ytop}{1.5-0.6*#2}%
  \pgfmathsetmacro{\ybot}{\ytop-0.6}%
  \ifcase#2\or
    \def\ctop{#4}\def\cbot{#5}%
  \or\def\ctop{#5}\def\cbot{#6}%
  \or\def\ctop{#6}\def\cbot{#7}%
  \fi
  \foreach \lev/\col in {1/#4,2/#5,3/#6,4/#7}{%
    \ifnum\lev=#2\relax\else\ifnum\lev=\numexpr#2+1\relax\else
      \pgfmathsetmacro{\yy}{1.5-0.6*\lev}%
      \draw[\col] (#1,\yy)--(#1+0.4,\yy);
    \fi\fi
  }
  \ifnum#3=1\relax
    \draw[\ctop] (#1,\ytop)
      .. controls (#1+0.2,\ytop) and (#1+0.2,\ybot) .. (#1+0.4,\ybot);
    \draw[\cbot,preaction={draw=white,line width=2.6pt,line cap=butt}]
      (#1,\ybot) .. controls (#1+0.2,\ybot) and (#1+0.2,\ytop) .. (#1+0.4,\ytop);
  \else
    \draw[\cbot] (#1,\ybot)
      .. controls (#1+0.2,\ybot) and (#1+0.2,\ytop) .. (#1+0.4,\ytop);
    \draw[\ctop,preaction={draw=white,line width=2.6pt,line cap=butt}]
      (#1,\ytop) .. controls (#1+0.2,\ytop) and (#1+0.2,\ybot) .. (#1+0.4,\ybot);
  \fi
}
\newcommand{\CouponExampleBraid}[1]{%
  \draw[gray!55,dashed,line width=0.3pt] (0,-1.1)--(0,1.1);
  \CouponExampleCaps{couponorange}{couponblue}
  \CouponExampleColumn{0}{1}{#1}{couponorange}{couponorange}{couponblue}{couponblue}
  \CouponExampleColumn{0.4}{2}{#1}{couponorange}{couponorange}{couponblue}{couponblue}
  \CouponExampleColumn{0.8}{3}{#1}{couponorange}{couponblue}{couponorange}{couponblue}
  \CouponExampleColumn{1.2}{1}{#1}{couponorange}{couponblue}{couponblue}{couponorange}
  \CouponExampleColumn{1.6}{2}{#1}{couponblue}{couponorange}{couponblue}{couponorange}
  \CouponExampleColumn{2.0}{1}{#1}{couponblue}{couponblue}{couponorange}{couponorange}
  \CouponExampleEnds{2.4}
}
\newcommand{\CouponExampleKinks}[1]{%
  \foreach \yc/\col in {0.6/couponblue,-0.6/couponorange}{%
    \begin{scope}[shift={(-0.3,\yc)},scale=0.461538]
      \draw[\col] (0.65,0.65)--(-0.25,-0.25)
        .. controls (-0.75,-0.75) and (-0.75,0.75) .. (-0.25,0.25)
        --(0.65,-0.65);
      \ifnum#1=1\relax
        \draw[white,line width=2.6pt,line cap=butt] (-0.2,-0.2)--(0.2,0.2);
        \draw[\col] (-0.2,-0.2)--(0.2,0.2);
      \else
        \draw[white,line width=2.6pt,line cap=butt] (-0.2,0.2)--(0.2,-0.2);
        \draw[\col] (-0.2,0.2)--(0.2,-0.2);
      \fi
    \end{scope}
  }
  \CouponExampleEnds{0}
}
\newcommand{\CouponExampleReduction}[2]{%
  \CouponExampleBraid{#1}
  \ifnum#1=1\relax
    \node at (1.15,1.3) {$\Delta_4$};
  \else
    \node at (1.15,1.3) {$\Delta_4^{-1}$};
  \fi
  \draw[<->,line width=0.5pt] (2.85,0)--(3.45,0)
    node[midway,above=3pt,font=\scriptsize,align=center] {RII\\RIII};
  \begin{scope}[shift={(4.35,0)}]\CouponExampleKinks{#1}\end{scope}
  \node at (5.05,0) {$\overset{\mathrm{KI}_{#2}}{=}$};
  \ifnum#1=1\relax
    \node at (5.75,0) {$a^2$};
  \else
    \node at (5.75,0) {$a^{-2}$};
  \fi
  \begin{scope}[shift={(6.85,0)}]
    \CouponExampleCaps{couponblue}{couponorange}\CouponExampleEnds{0}
  \end{scope}
}
\begin{tikzpicture}[x=9mm,y=8mm,line width=0.65pt,
    line cap=round,line join=round,every node/.style={font=\small}]
  \begin{scope}[shift={(6.2,0)}]
    \CouponExampleCaps{couponblue}{couponorange}\CouponExampleEnds{0}
    \node at (-0.25,-1.25) {$u=[T]$};
  \end{scope}
  \draw[->,line width=0.5pt] (6.85,0)--(8.8,0)
    node[midway,above=3pt] {$\flip$};
  \begin{scope}[shift={(9.9,0)}]
    \CouponExampleCaps{couponorange}{couponblue}\CouponExampleEnds{0}
    \node at (-0.25,-1.25) {$\flip u$};
  \end{scope}
  \node at (7.9,-1.85) {(a) The spatial flip swaps the two caps.};
  \begin{scope}[shift={(0.75,-4.05)}]
    \CouponExampleReduction{1}{+}
    \node at (3.25,-1.55) {(b) $s=+1$: $\Delta_4 \flip u=a^2u$.};
  \end{scope}
  \begin{scope}[shift={(9.4,-4.05)}]
    \CouponExampleReduction{0}{-}
    \node at (3.25,-1.55) {(c) $s=-1$: $\Delta_4^{-1}\flip u=a^{-2}u$.};
  \end{scope}
\end{tikzpicture}
\endgroup
\caption{The coupon identity for two disjoint caps in a rectangular
presentation. Colors follow the caps, while endpoint labels remain fixed.
In (b) and (c), the half twist is attached to $\flip T$ at the dashed seam.
Planar isotopy and moves RII and RIII leave one kink of sign $s$ on
each cap; applying $\mathrm{KI}_s$ twice gives the factor $a^{2s}$.
The equalities are in $\Skein_4$.}\label{fig:coupon-identity-example}
\end{figure}

For a concrete example, let $u=[T]\in \Skein_4$, where $T$ consists of the two
disjoint caps $(12)(34)$. Figure~\ref{fig:coupon-identity-example} follows
the two caps through $\flip$ and then $\Delta_4^s$. Planar isotopy and moves
RII and RIII remove the crossings between the caps, leaving one kink of sign $s$
on each cap. The two kink relations then give $\Delta_4^s\flip u=a^{2s}u$.

\FloatBarrier

\begin{lemma}[the one-sided coupon identity]\label{thm:flipauto}
For every $u\in \Skein_{2n}$ and $s=\pm1$,
\[
\Delta^s\flip u=a^{sn}u.
\]
\end{lemma}
\begin{proof}
First let $u=[T]$ for a tangle diagram $T$. Rotate the entire coupon containing $T$ through a half-turn, dragging a collar of its endpoint strands while fixing the exterior endpoints. Its interior becomes $\flip T$ and its collar becomes $\Delta^s$. Undoing this motion identifies $\Delta^s\flip T$ with $T$ as an unframed tangle relative to the boundary.

The discrepancy between the two blackboard framings is confined to the endpoint collars. Orient an open arc. Its two endpoint legs point in opposite directions, and the half twist makes these two legs cross exactly once, with sign $s$ by the cap calibration. The flip preserves the signs of the original self-crossings, while crossings between distinct arcs do not change their individual framings. Thus each open arc acquires one framing twist of sign $s$, including when it is knotted or linked with other components. Closed components have no endpoint collars and acquire no framing change. There are $n$ open arcs, so the kink relation contributes $a^{sn}$. Extend linearly to obtain the identity for every $u$.
\end{proof}

\begin{definition}[two-sided resolution rule]\label{def:twosided}
For a family of rotation-invariant elements $v=(v_{2n})_{n\ge2}$ as in Definition~\ref{def:rotsym}, resolve a vertex shown from the front by $v_{2n}$, and one shown from the back by $\flip v_{2n}$. In each case the current incident boundary labels specify the attachments. This is the \emph{two-sided rule}. In the language of Definition~\ref{def:rotsym}, it replaces $\mathrm{VR}_v$ by the relation set $\{V^{+}_{2n}-\widetilde v_{2n},\ V^{-}_{2n}-\flip \widetilde v_{2n}:n\ge2\}$ on the face-bit modules $\mathcal F^{\pm}$, where $V^{\pm}_{2n}$ is the radial vertex diagram with face bit $\pm$.
\end{definition}

Lemma~\ref{lem:flip-rotation} makes both rules independent of the first incident edge. Replacements in disjoint vertex disks commute and respect the classical skein relations, exactly as in Proposition~\ref{prop:valency-resolution}. Thus the same vertex-resolution isomorphisms and the two closed evaluations $E_v$ and $[\,\cdot\,]_v$ apply to diagrams with face bits. No unweighted RV relation is imposed in these framed skein quotients.

\begin{theorem}[writhe normalization and rigid turnovers]\label{thm:RV}
Use the two-sided rule, and let a nonempty closed diagram $D'$ be obtained from $D$ by a one-sided turnover of sign $s$ at a $2n$-valent vertex. Then
\[
[D']_v=a^{sn}[D]_v,\qquad w(D')-w(D)=sn.
\]
The same factor multiplies $E_v$. Consequently $F_v(D)=a^{-w(D)}[D]_v$ is an invariant of co-oriented rigid-vertex spatial graphs under all of RI--RV.
\end{theorem}
\begin{proof}
Before the move the local resolution is $u=v_{2n}$ or $u=\flip v_{2n}$. Afterwards the two-sided rule inserts $\flip u$, and the collar contributes $\Delta^s$. Lemma~\ref{thm:flipauto} gives $\Delta^s\flip u=a^{sn}u$. Linearity of insertion into the unchanged exterior proves the evaluation identity in either closed normalization.

For the writhe, the antipodal virtual pairing is preserved by reversal. The collar reversal cancels the reversal of the interior endpoint order, so the two diagrams have the same pairing of exterior endpoints and corresponding global virtual components. Orient each component consistently along the unchanged exterior. If a component $C$ has $2m_C$ incident legs, assign $\epsilon_i=+1$ or $-1$ according as its $i$th leg leaves or enters the vertex. Each local virtual pair has one entering and one leaving leg, hence $\sum_i\epsilon_i=0$.

Every two legs cross once in the half twist. By the cap calibration, the sign for two parallel outward-oriented legs is $-s$. Reversing one leg reverses the crossing sign, so the crossing between legs $i$ and $j$ has sign $-s\epsilon_i\epsilon_j$. Since $\epsilon_i^2=1$,
\[
0=\left(\sum_{i=1}^{2m_C}\epsilon_i\right)^2
=2m_C+2\sum_{i<j}\epsilon_i\epsilon_j.
\]
Thus all new self-crossings of $C$ contribute
\[
\Delta w_C=-s\sum_{i<j}\epsilon_i\epsilon_j
=-\frac{s}{2}\left(\left(\sum_i\epsilon_i\right)^2-2m_C\right)
=sm_C.
\]
This includes crossings between distinct local virtual pairs on the same global component. Crossings between different global components are omitted. Since $\sum_Cm_C=n$, the writhe changes by $sn$, cancelling the evaluation factor in $F_v$.

Proposition~\ref{prop:complete} handles RI--RIV for either face rule. Lemma~\ref{lem:one-sided-RV} now extends the one-sided verification to every rigid turnover.
\end{proof}

\begin{corollary}[vertices without distinguished faces]\label{cor:flipsym}
If $\flip v_{2n}=v_{2n}$ for every allowed valency, then $F_v$ is independent of the face bits and is an invariant of rigid-vertex spatial graphs without co-orientations under RI--RV.
\end{corollary}
\begin{proof}
The front and back rules coincide, so Theorem~\ref{thm:RV} applies after choosing arbitrary distinguished faces.
\end{proof}

Thus dihedral invariance of the vertex elements suffices for an unmarked rigid-vertex invariant. The raw evaluation retains the factor $a^{sn}$ in the one-sided model, so an unweighted one-sided turnover relation must not be imposed on the framed quotient.


\section{Fan resolutions and the ruling polynomial}\label{sec:fan-skein}
We apply the general construction of Section~\ref{sec:top} to the prescribed fan values $[V_{2n}]$, taking $v_{2n}=[V_{2n}]$ and $\widetilde v_{2n}=\widetilde V_{2n}$ in Definition~\ref{def:rotsym}. The subscript $\mathbf{V}$ on evaluations and invariants refers to the family $\mathbf{V}=([V_{2n}])_{n\ge2}$ of Theorem~\ref{thm:topcoeff}. The main step is to identify the entire skein rotation with permutation of matching states. Polynomiality of the rotation matrix and the leading term of a reflected closure pairing give this identification over $\ZZ[z]$. Reflection of fan fronts supplies flip symmetry, completing the graph invariant and its ruling-coefficient identity. Only the unitriangular matrix $\W$, its boundary-state interpretation, and $\cvec=\W^{-1}\one$ from Section~\ref{sec:fan} are needed here. The explicit formula for $c_\varphi$ is proved afterwards in Section~\ref{sec:edgeformula}.

\subsection{The fan basis and polynomiality of rotation}\label{sec:rotation-polynomiality}

\begin{definition}[fan basis]\label{def:fanbasis}
For $\varphi\in\M_{2n}$, let $[\TopT\varphi]\in\Skein_{2n}$ denote the skein class of the resolved fan diagram $\TopT\varphi$. The \emph{fan basis} of $\Skein_{2n}$ is
\[
\bigl\{[\TopT\varphi]\bigr\}_{\varphi\in\M_{2n}}.
\]
It is a $\BaseRing$-basis by Lemmas~\ref{lem:geom} and~\ref{lem:basis}.

Write $\mathsf{M}_{\mathrm{rot}}$ for the matrix of the clockwise rotation $\rot$ in the fan basis, with the input matching indexing the row:
\[
\rot[\TopT\varphi]=\sum_\psi(\mathsf{M}_{\mathrm{rot}})_{\varphi\psi}[\TopT\psi].
\]
\end{definition}

\begin{theorem}[polynomiality of rotation]\label{thm:Mr}
For every $n\ge1$, the matrix $\mathsf{M}_{\mathrm{rot}}$ of the rotation in the fan basis has entries in $\ZZ[z]$. More precisely, for every integer $j$ and every $\varphi\in\M_{2n}$,
\[
\rot^j[\TopT\varphi]-[\TopT{\rot^j\varphi}]
\in z\,\operatorname{span}_{\ZZ[z]}
\bigl\{[\TopT\psi]:\crs(\psi)<\crs(\varphi)\bigr\}.
\]
\end{theorem}
\begin{proof}
Call a vertex-free diagram \emph{totally ordered} if it has no closed components or self-crossings and its arcs admit a linear order in which each earlier arc passes over each later arc at every crossing between them. With any choice of starting endpoints, such a diagram is totally descending. Two such diagrams with the same boundary matching and the same arc order are regularly isotopic by \cite[Proposition~5.7]{GH06}. In particular, each can be replaced, without a kink factor, by a minimal diagram with the same matching and order.

The fan diagram $\TopT\varphi$ is totally ordered by increasing smaller endpoint of each pair: if $i<k<j<l$, the branch of slope $-1$ from $(i,j)$ passes over the branch of slope $+1$ from $(k,l)$. We prove by induction on $c$ that every minimal totally ordered diagram $D$ with $c$ crossings satisfies
\begin{equation}\label{eq:ordered-fan-expansion}
[D]-[\TopT{\varphi(D)}]
\in z\,\operatorname{span}_{\ZZ[z]}
\bigl\{[\TopT\psi]:\crs(\psi)<c\bigr\}.
\end{equation}
For $c=0$, this follows from regular isotopy of crossing-free diagrams with the same matching.

For the inductive step, keep the minimal shadow of $D$ and change its arc order into increasing smaller-endpoint order by adjacent transpositions. An adjacent transposition changes no crossing if the two arcs do not meet. Otherwise, minimality implies that they meet exactly once. Reversing that crossing gives the new ordered diagram $D'$. Let $D_I$ and $D_H$ be obtained from $D$ by replacing the chosen crossing with $I$ and $H$, respectively, leaving the rest of the diagram unchanged. The Dubrovnik relation gives
\[
[D]-[D']=\pm z\bigl([D_I]-[D_H]\bigr).
\]
Each smoothing consists again of open arcs with no self-crossings: it reconnects two distinct open arcs at their only intersection, and the two resulting arcs are disjoint from each other. Every other arc was above both of the transposed arcs or below both, because they were adjacent in the order. Thus each smoothed diagram is totally ordered, with its two new arcs occupying the adjacent positions in either order. It has $c-1$ crossings, so its matching has crossing number at most $c-1$. It need not be minimal, since a new arc may meet a third arc twice; but it is totally descending without self-crossings, so by \cite[Proposition~5.7]{GH06} it is regularly isotopic to a minimal diagram with the same matching and induced order. Replace it by that diagram, and apply the induction hypothesis. Its fan coordinates lie in $\ZZ[z]$ and involve only matchings with fewer than $c$ crossings. Summing over the adjacent transpositions proves \eqref{eq:ordered-fan-expansion}, since the final diagram is regularly isotopic to $\TopT{\varphi(D)}$. Only the Dubrovnik relation and regular isotopy were used; no loop or kink factors occur.

Finally, $\rot^j\TopT\varphi$ is minimal and retains the total arc order transported from the original fan. Its matching is $\rot^j\varphi$ and its crossing number is $\crs(\varphi)$. Applying \eqref{eq:ordered-fan-expansion} proves the assertion.
\end{proof}

An arbitrary minimal diagram need not admit a total arc order; the proof uses this additional property of the rotated fans. The matrix for $2n=6$ is displayed in Appendix~\ref{app:six-calculations}.

\subsection{The reflected pairing and cyclic equivariance}\label{sec:rotation-pairing}

Fix $n\ge1$. We use a reflected copy of the disk to close two tangles with the same endpoint labels. Choose local coordinates $(x,y)$ in the diagram plane and let $h$ be the perpendicular coordinate recording over/under information. Let $J$ be the spatial half-turn
\[
(x,y,h)\longmapsto(-x,y,-h).
\]
Place the two disks on opposite sides of the attachment line $x=0$ and transport the endpoint labels under $J$. In the planar picture, $J$ reflects the diagram and reverses every over/under crossing. These two operations together preserve the signs of curls and the blackboard framing, so $J$ is $\BaseRing$-linear on skein classes.

\begin{figure}[ht]\centering
\begin{tikzpicture}[x=8.1mm,y=8.1mm,line width=0.7pt,
    line cap=round,line join=round]
  \begin{scope}[shift={(2,0)},xscale=-1]
    \foreach \i/\j in {1/4,2/6,3/5}{%
      \draw (0,{3.5-\i})--({(\j-\i)/2},{3.5-(\i+\j)/2})
        --(0,{3.5-\j});
    }
    \foreach \lab in {1,...,6}{%
      \node[anchor=west,font=\scriptsize,inner sep=2pt]
        at (0,{3.5-\lab}) {$\lab$};
    }
  \end{scope}
  \node[font=\small] at (1,-3.15) {(a) $\T\varphi$};
  \draw[->,line width=0.5pt] (2.75,0)--(4.25,0)
    node[midway,above=3pt,font=\scriptsize,align=center]
      {reflection\\$x\mapsto -x$};

  \begin{scope}[shift={(5,0)}]
    \foreach \i/\j in {1/4,2/6,3/5}{%
      \draw (0,{3.5-\i})--({(\j-\i)/2},{3.5-(\i+\j)/2})
        --(0,{3.5-\j});
    }
    \foreach \lab in {1,...,6}{%
      \node[anchor=east,font=\scriptsize,inner sep=2pt]
        at (0,{3.5-\lab}) {$\lab$};
    }
    \node[font=\small] at (1,-3.15) {(b) $\overline{\LegT}_\varphi$};
  \end{scope}
  \draw[->,line width=0.5pt] (7.65,0)--(9.35,0)
    node[midway,above=3pt] {$\Ng_0$};

  \begin{scope}[shift={(10,0)}]
    \foreach \i/\j in {1/4,2/6,3/5}{%
      \draw[rounded corners=2.5pt]
        (0,{3.5-\i})--({(\j-\i)/2},{3.5-(\i+\j)/2})
        --(0,{3.5-\j});
    }
    \foreach \crossx/\crossy in {1/0.5,0.5/0}{%
      \draw[white,line width=3.2pt,line cap=butt]
        ({\crossx-0.14},{\crossy+0.14})--({\crossx+0.14},{\crossy-0.14});
      \draw ({\crossx-0.14},{\crossy+0.14})--({\crossx+0.14},{\crossy-0.14});
    }
    \foreach \lab in {1,...,6}{%
      \node[anchor=east,font=\scriptsize,inner sep=2pt]
        at (0,{3.5-\lab}) {$\lab$};
    }
    \node[font=\small] at (1,-3.15)
      {(c) $\Ng_0(\overline{\LegT}_\varphi)=J(\TopT\varphi)$};
  \end{scope}
  \draw[->,line width=0.5pt] (12.65,0)--(14.35,0)
    node[midway,above=3pt,font=\scriptsize,align=center]
      {insert three\\kinks};

  \begin{scope}[shift={(15,0)}]
    \foreach \i/\j in {1/4,2/6,3/5}{%
      \pgfmathsetmacro{\cuspx}{(\j-\i)/2}
      \pgfmathsetmacro{\cuspy}{3.5-(\i+\j)/2}
      \draw (0,{3.5-\i})--({\cuspx+0.10},{\cuspy-0.10})
        .. controls ({\cuspx+0.30},{\cuspy-0.30})
                    and ({\cuspx+0.30},{\cuspy+0.30})
        .. ({\cuspx+0.10},{\cuspy+0.10})--(0,{3.5-\j});
      \draw[white,line width=3.2pt,line cap=butt]
        ({\cuspx-0.08},{\cuspy+0.08})--({\cuspx+0.08},{\cuspy-0.08});
      \draw ({\cuspx-0.08},{\cuspy+0.08})--({\cuspx+0.08},{\cuspy-0.08});
    }
    \foreach \crossx/\crossy in {1/0.5,0.5/0}{%
      \draw[white,line width=3.2pt,line cap=butt]
        ({\crossx-0.14},{\crossy+0.14})--({\crossx+0.14},{\crossy-0.14});
      \draw ({\crossx-0.14},{\crossy+0.14})--({\crossx+0.14},{\crossy-0.14});
    }
    \foreach \lab in {1,...,6}{%
      \node[anchor=east,font=\scriptsize,inner sep=2pt]
        at (0,{3.5-\lab}) {$\lab$};
    }
    \node[font=\small] at (1,-3.15) {(d) $\Ng(\overline{\LegT}_\varphi)$};
  \end{scope}
\end{tikzpicture}
\caption{Reflection and resolutions for $\varphi=(14)(26)(35)$.
The left cusps of (a) become the right cusps of (b), with endpoint labels transported unchanged.
These right cusps become smooth caps in (c) and negative kinks in (d).
Both resolutions put the smaller-slope strand over at the two original crossings.
Each additional kink contributes $a^{-1}$, so
$[\Ng(\overline{\LegT}_\varphi)]=a^{-3}[\Ng_0(\overline{\LegT}_\varphi)]$.}
\label{fig:reflected-fan-res0}
\end{figure}
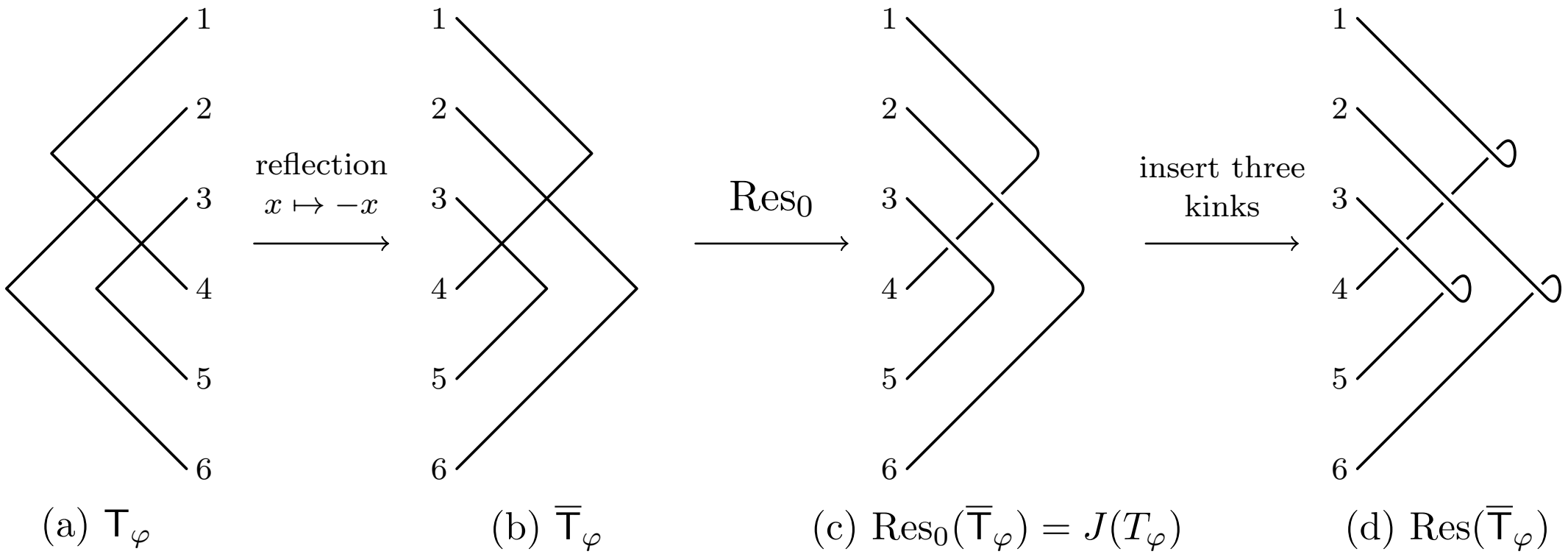

Let $\overline{\LegT}_\varphi$ be the reflection of $\T\varphi$ across the attachment line, with the endpoint labels transported by the reflection. It has $n$ right cusps, which $\Ng_0$ replaces by smooth caps. Thus, up to planar isotopy,
\[
\Ng_0(\overline{\LegT}_\varphi)=J(\TopT\varphi),\qquad
[\Ng(\overline{\LegT}_\varphi)]=a^{-n}[J(\TopT\varphi)].
\]
Figure~\ref{fig:reflected-fan-res0} shows the reflection and the two resolutions for $\varphi=(14)(26)(35)$.

For diagram representatives $u,v$, write $u\circ J(v)$ for the closed diagram obtained by placing $J(v)$ to the right of $u$ and gluing all corresponding endpoint labels, as in Section~\ref{sec:intro}. Evaluating this closure with the empty-diagram normalization $E(\varnothing)=1$, $E(\bigcirc)=\delta$ and extending $\BaseRing$-bilinearly defines the pairing
\[
\langle u,v\rangle:=E\bigl(u\circ J(v)\bigr),\qquad
\mathsf{G}_{\varphi\psi}:=\langle [\TopT\varphi],[\TopT\psi]\rangle.
\]
Thus $\mathsf{G}$ is a matrix over $\BaseRing$. The reflected disks have opposite boundary orientations; simultaneous cyclic relabeling of the two inputs preserves the gluing.

\begin{lemma}[leading coefficient of the reflected pairing]\label{lem:rotation-gram}
The columns of $\mathsf{M}_{\mathrm{rot}}^{t}$ are the fan coordinates of the rotated fan basis elements. We have
\[
\mathsf{M}_{\mathrm{rot}}\mathsf{G} \mathsf{M}_{\mathrm{rot}}^{t}=\mathsf{G},\qquad
\deg_a\mathsf{G}_{\varphi\psi}\le n,\qquad
[a^n]\mathsf{G}=z^{-n}\W^{t}\W.
\]
Moreover, if $d=|\M_{2n}|$, then $[a^{nd}]\det\mathsf{G}=z^{-nd}$; in particular, $\mathsf{G}$ is nonsingular over the fraction field $\Kfield:=\operatorname{Frac}(\BaseRing)=\QQ(a,z)$.
\end{lemma}
\begin{proof}
View the closure on a sphere obtained by identifying the marked boundaries of the two disks. The rotation of the first input and its $J$-transport on the reflected disk agree along this common boundary. They therefore fit together to a rotation of the sphere. This isotopy transports all crossings and the blackboard framing and preserves the closed evaluation. Hence
\[
\langle \rot u,\rot v\rangle=\langle u,v\rangle,
\]
which gives the first matrix identity.

The closed front $\LegL_{\varphi\psi}:=\LegT_\varphi\circ\overline{\LegT}_\psi$ has exactly $n$ right cusps. Reflection gives a weight-preserving bijection between rulings of $\LegT_\psi$ and those of $\overline{\LegT}_\psi$, with the same transported boundary state. A ruling of $\LegL_{\varphi\psi}$ is a pair of rulings of the two halves with the same boundary state. Its cusp factor is $z^{-n}$, so
\[
\Rpoly^1(\LegL_{\varphi\psi})
=z^{-n}\sum_{\sigma\in\M_{2n}}w_{\sigma\varphi}w_{\sigma\psi}.
\]
The kink-free Rutherford formula gives
\[
\deg_a[\Ng_0(\LegL_{\varphi\psi})]\le n-1,\qquad
[a^{n-1}][\Ng_0(\LegL_{\varphi\psi})]
=z\Rpoly^1(\LegL_{\varphi\psi}).
\]
These closed diagrams are nonempty, and therefore
$\mathsf{G}_{\varphi\psi}=\delta[\Ng_0(\LegL_{\varphi\psi})]$.
The highest $a$-term of $\delta=1+(a-a^{-1})/z$ is $a/z$. Multiplication by $\delta$ proves the degree bound and gives
\[
[a^n]\mathsf{G}_{\varphi\psi}
=\Rpoly^1(\LegL_{\varphi\psi})
=z^{-n}(\W^{t}\W)_{\varphi\psi}.
\]
No cancellation or inversion of $\delta$ is involved.
Finally, the entrywise degree bound implies
\[
[a^{nd}]\det\mathsf{G}
=\det([a^n]\mathsf{G})
=z^{-nd}(\det\W)^2=z^{-nd},
\]
so the pairing is nondegenerate over $\Kfield$.
\end{proof}

\begin{theorem}[cyclic equivariance of the state basis]\label{thm:state-rotation}
For every $n\ge1$, let $\mathsf{P}_{\mathrm{rot}}$ be the permutation matrix on matching coordinates defined by $\mathsf{P}_{\mathrm{rot}}\varepsilon_\varphi=\varepsilon_{\rot\varphi}$, where $\varepsilon_\varphi$ is the standard coordinate column. Then
\begin{equation}\label{eq:state-rotation}
\mathsf{M}_{\mathrm{rot}}^{t}=\W^{-1}\mathsf{P}_{\mathrm{rot}}\W.
\end{equation}
In particular, the state basis
\[
e_\psi:=\sum_{\varphi\in\M_{2n}}(\W^{-1})_{\varphi\psi}[\TopT\varphi]
\]
satisfies $\rot e_\psi=e_{\rot\psi}$. Consequently the prescribed fan value
\[
[V_{2n}]=\sum_{\psi\in\M_{2n}}e_\psi
=\sum_{\varphi\in\M_{2n}}c_\varphi [\TopT\varphi]
\quad\text{satisfies}\quad \rot [V_{2n}]=[V_{2n}]
\]
over $\BaseRing$ in every even valency.
\end{theorem}
\begin{proof}
Theorem~\ref{thm:Mr} gives $\mathsf{M}_{\mathrm{rot}}\in\operatorname{Mat}_{|\M_{2n}|}(\ZZ[z])$. In particular, this matrix is independent of $a$, so taking the coefficient of $a^n$ in the first identity of Lemma~\ref{lem:rotation-gram} gives
\[
\mathsf{M}_{\mathrm{rot}}\bigl([a^n]\mathsf{G}\bigr)\mathsf{M}_{\mathrm{rot}}^{t}
=[a^n]\mathsf{G}.
\]
Substituting $[a^n]\mathsf{G}=z^{-n}\W^{t}\W$ and cancelling the common factor $z^{-n}$ yields
\[
\mathsf{M}_{\mathrm{rot}}\W^{t}\W\mathsf{M}_{\mathrm{rot}}^{t}=\W^{t}\W.
\]
By Proposition~\ref{prop:tri}(c), $\W$ is upper unitriangular over $\ZZ[z]$ and its inverse has entries in $\ZZ[z]$. Hence the matrix
\[
\mathsf{Q}:=\W\mathsf{M}_{\mathrm{rot}}^{t}\W^{-1}
\]
also has entries in $\ZZ[z]$, and the preceding identity says $\mathsf{Q}^{t}\mathsf{Q}=\mathsf{I}$.

A polynomial matrix over $\mathbb R[z]$ satisfying this identity is constant. Indeed, each of its columns satisfies $\sum_i q_i(z)^2=1$. If the largest degree in that column were $d>0$, the coefficient of $z^{2d}$ would be the positive sum of the squares of the leading coefficients of its degree-$d$ entries, a contradiction. Hence $\mathsf{Q}$ is constant.

Lemma~\ref{lem:W} gives $\W\equiv \mathsf{I}\pmod z$, since the unique switch-free ruling of $\LegT_\varphi$ has boundary matching $\varphi$. By Theorem~\ref{thm:Mr} with $j=1$, $\rot [\TopT\varphi]-[\TopT{\rot\varphi}]$ is a $z\ZZ[z]$-linear combination of fan basis elements. Since the $\varphi$-column of $\mathsf{M}_{\mathrm{rot}}^{t}$ consists of the fan coordinates of $\rot [\TopT\varphi]$ (Definition~\ref{def:fanbasis}), we have $\mathsf{M}_{\mathrm{rot}}^{t}\varepsilon_\varphi\equiv\varepsilon_{\rot\varphi}\pmod z$ for every $\varphi$, hence $\mathsf{M}_{\mathrm{rot}}^{t}\equiv\mathsf{P}_{\mathrm{rot}}\pmod z$. Therefore $\W(0)=\mathsf{I}$ and $\mathsf{M}_{\mathrm{rot}}^{t}(0)=\mathsf{P}_{\mathrm{rot}}$, so
\[
\mathsf{Q}(0)
=\W(0)\mathsf{M}_{\mathrm{rot}}^{t}(0)\W(0)^{-1}
=\mathsf{P}_{\mathrm{rot}}.
\]
Since $\mathsf{Q}$ is constant, $\mathsf{Q}=\mathsf{P}_{\mathrm{rot}}$. Here evaluation at $z=0$ is performed only in the polynomial ring $\ZZ[z]$ containing these matrices; it is not a specialization of $\BaseRing$, where $z$ is invertible. This proves \eqref{eq:state-rotation}.

By definition, the fan-coordinate column of $e_\psi$ is $\W^{-1}\varepsilon_\psi$. Hence the fan-coordinate column of $\rot e_\psi$ is
\[
\mathsf{M}_{\mathrm{rot}}^{t}\W^{-1}\varepsilon_\psi
=\W^{-1}\mathsf{P}_{\mathrm{rot}}\varepsilon_\psi
=\W^{-1}\varepsilon_{\rot\psi},
\]
which is the fan-coordinate column of $e_{\rot\psi}$. Thus $\rot e_\psi=e_{\rot\psi}$. Moreover, the fan-coordinate column of $\sum_\psi e_\psi$ is
\[
\sum_\psi\W^{-1}\varepsilon_\psi=\W^{-1}\one=\cvec,
\]
so $[V_{2n}]=\sum_\psi e_\psi$. Since $\rot$ permutes $\M_{2n}$, this sum is fixed by $\rot$.
\end{proof}

Thus the fan-front resolutions define rotation-symmetric vertex elements over $\BaseRing$ without averaging or enlarging the coefficient ring.


\subsection{The graph invariant and ruling recovery}\label{sec:fan-symmetry}\label{sec:ruling-recovery}\label{sec:coefficient-uniqueness}
The cyclic invariance of $[V_{2n}]$ was proved in Section~\ref{sec:rotation-pairing}. We now show that the spatial flip $\flip$ of Section~\ref{sec:vertex-turnovers} also fixes $[V_{2n}]$, completing the construction of the graph invariant without distinguished vertex faces. We then recover the ruling polynomial from its shifted evaluation and characterize $[V_{2n}]$ by this coefficient condition.

Recall from Section~\ref{sec:vertex-turnovers} that $\tau(i)=2n+1-i$; the matching $\tau\varphi$ is obtained by applying $\tau$ to both endpoints of every pair of $\varphi$.

\begin{proposition}[flip symmetry of the fan-front resolution]\label{prop:fanflip}
For every $n\ge1$,
\[
\flip[\TopT\varphi]=[\TopT{\tau\varphi}],
\qquad
w_{\tau\psi,\tau\varphi}=w_{\psi\varphi},
\qquad
c_{\tau\varphi}=c_\varphi.
\]
Consequently $\flip [V_{2n}]=[V_{2n}]$. The Kauffman--Vogel element $[X]-A[I]-B[H]$ is also fixed by $\flip$, for any $A,B$.
\end{proposition}
\begin{proof}
In the fan coordinates of Definition~\ref{def:fan}, reflect the front by $y\mapsto-(2n+1)-y$. The cusp for $(i,j)$ goes to the cusp for $(2n+1-j,2n+1-i)$, with the same horizontal coordinate, and the boundary labels are reversed. Thus the reflected front is $\T{\tau\varphi}$. Reflection negates slopes. Since Ng's resolution puts the smaller-slope strand over, its resolution is the reflected original resolution with all crossings exchanged, exactly the spatial flip $\flip$. The fan fronts have no right-cusp kinks, so no framing factor appears.

Reversing the vertical order preserves the normality condition and gives a bijection of normal rulings, with the same switch number and reversed boundary pairing. This proves the identity for the entries of $\W$. Let $\mathsf{P}_{\mathrm{flip}}$ be the permutation matrix on matching coordinates induced by $\tau(i)=2n+1-i$, so $\mathsf{P}_{\mathrm{flip}}\varepsilon_\varphi=\varepsilon_{\tau\varphi}$. The identity says $\mathsf{P}_{\mathrm{flip}}\W=\W \mathsf{P}_{\mathrm{flip}}$. Since $\mathsf{P}_{\mathrm{flip}}\one=\one$,
\[
\mathsf{P}_{\mathrm{flip}}\cvec=\mathsf{P}_{\mathrm{flip}}\W^{-1}\one
=\W^{-1}\mathsf{P}_{\mathrm{flip}}\one=\cvec.
\]
Reindexing the fan expansion now gives $\flip [V_{2n}]=[V_{2n}]$. For four endpoints, $\flip$ fixes each of $I,H,X$: reflection preserves the smoothing pairings, and its exchange of the two diagonals of $X$ is undone by exchanging over and under.
\end{proof}

\begin{corollary}\label{cor:V0-RV}
The family $\mathbf{V}=([V_{2n}])_{n\ge2}$ of prescribed fan values defines an invariant $F_{\mathbf{V}}$ of rigid-vertex spatial graphs of arbitrary even valencies, without distinguished vertex faces, under RI--RV.
\end{corollary}
\begin{proof}
Theorem~\ref{thm:state-rotation} proves cyclic invariance in every even valency, and Proposition~\ref{prop:fanflip} proves flip invariance. Apply Corollary~\ref{cor:flipsym}.
\end{proof}


To recover the ruling polynomial in our normalization, recall that $\Rpoly_{\mathrm{Rut}}(\LegL)=z\Rpoly^1(\LegL)$ for Legendrian links. Accordingly, as in~\eqref{eq:rutherford}, we use the shifted invariant from Theorem~\ref{thm:topcoeff},
\[
\widehat F_{\mathbf{V}}(D)=z^{-1}F_{\mathbf{V}}(D)=a^{-w(D)}z^{-1}[D]_{\mathbf{V}}.
\]
The factor $z^{-1}$ matches the ruling normalization; $F_{\mathbf{V}}$ itself is already invariant under RI--RV.

\begin{proof}[Proof of Theorem~\ref{thm:topcoeff}]
By Corollary~\ref{cor:V0-RV}, the scalar normalization $\widehat F_{\mathbf{V}}$ is also invariant under RI--RV, with no choice of vertex faces.

Let each vertex $v$ of $\LegL$ have type $(0,2n_v)$, and let $\LegL_{\underline\varphi}$ be the Legendrian link obtained by replacing it by $\T{\varphi_v}$ with $\varphi_v\in\M_{2n_v}$. Put $c_{\underline\varphi}=\prod_vc_{\varphi_v}$. The gluing formula gives
\[
\Rpoly^1(\LegL)=\sum_{\underline\varphi}c_{\underline\varphi}\Rpoly^1(\LegL_{\underline\varphi}).
\]
There are no new right cusps, so $\cuspR(\LegL_{\underline\varphi})=\cuspR(\LegL)$. Define
\[
B_\LegL=\sum_{\underline\varphi}c_{\underline\varphi}
             z^{-1}[\Ng_0(\LegL_{\underline\varphi})].
\]
The kink-free Rutherford formula gives $\deg_a B_\LegL\le-1+\cuspR(\LegL)$ and
$[a^{-1+\cuspR(\LegL)}]B_\LegL=\Rpoly^1(\LegL)$, since every $c_{\underline\varphi}$ is independent of $a$.
Here $w_{\Ng}(\LegL)$ is the virtual self-writhe of the original Ng-resolved graph, including its right-cusp kinks, and $\tb(\LegL)=w_{\Ng}(\LegL)$. Thus
\[
F(\LegL)=\widehat F_{\mathbf{V}}(\Ng(\LegL))=a^{-w_{\Ng}(\LegL)-\cuspR(\LegL)}B_\LegL,
\]
whose degree is at most $-1-w_{\Ng}(\LegL)=-1-\tb(\LegL)$, with the stated coefficient. This proves the theorem.
\end{proof}

\begin{remark}[vertex types and the degree bound]\label{rem:vertex-types-degree}
For a closed Legendrian graph front $\LegL$ with even-valent vertices of mixed types, the following gives a procedure for recovering its ruling polynomial. Use the Legendrian vertex move $\mathsf V$ of \cite[Figure~1]{ABK22} to choose a Legendrian-isotopic front $\LegL^+$ whose vertices all have types $(0,2n_v)$. Compute the virtual self-writhe on the Ng resolution of this chosen front, including its right-cusp kinks. The ruling invariance of \cite[Theorem~3.10]{ABK22} and Theorem~\ref{thm:topcoeff} give
\[
\Rpoly^1(\LegL)=\Rpoly^1(\LegL^+)
=\bigl[a^{-1-w(\Ng(\LegL^+))}\bigr]\,
  \widehat F_{\mathbf{V}}(\Ng(\LegL^+)).
\]
The extracted value is independent of the chosen one-sided representative because it equals $\Rpoly^1(\LegL)$. This procedure does not identify $\widehat F_{\mathbf{V}}(\Ng(\LegL^+))$ with the evaluation on the original mixed-type diagram, or replace its degree index by $-1-w(\Ng(\LegL))$. Such a direct formula would require the additional local Ng-resolution bookkeeping. In particular, the writhe without right-cusp kinks is not the Ng-resolved writhe.

The phrase ``coefficient at the degree bound'' allows this coefficient to vanish. If $\Rpoly^1(\LegL)=0$, the actual highest $a$-degree can be strictly smaller than the bound. The identity $\rot [V_{2n}]=[V_{2n}]$ is an equality in the full tangle module; it is established in Theorem~\ref{thm:state-rotation} by the reflected closure pairing.
\end{remark}

The same closure calculation gives a characterization of $[V_{2n}]$ among elements with $a$-independent fan coordinates. It expresses the vertex equation $\W\cvec=\one$ in terms of topological coefficients and does not require a rotation-invariance hypothesis.

\begin{theorem}[uniqueness]\label{thm:unique}
Let $v=\sum_{\varphi\in\M_{2n}}x_\varphi[\TopT\varphi]\in \Skein_{2n}\otimes\QQ(a,z)$ have fan-basis coordinates independent of $a$, $x_\varphi\in\QQ(z)$, and suppose that for every vertex-free Legendrian closure $\LegC$ with these $2n$ endpoints on its left and no other boundary endpoints (so that $\LegVertex_{2n}\circ\LegC$ is a closed Legendrian graph)
\[
\bigl[a^{-1+\cuspR(\LegC)}\bigr]\,z^{-1}[v\circ\Ng_0(\LegC)]=\Rpoly^1(\LegVertex_{2n}\circ\LegC).
\]
Then $x=\cvec$, i.e.\ $v=[V_{2n}]$. It suffices to impose the coefficient condition for the $|\M_{2n}|$ reflected fan closures $\LegC=\overline{\LegT}_\psi$, $\psi\in\M_{2n}$.
\end{theorem}
\begin{proof}
Assume the coefficient condition for $\LegC=\overline{\LegT}_\psi$, for each $\psi\in\M_{2n}$. This closure has $n$ right cusps. Since the coordinates $x_\varphi$ are independent of $a$, the kink-free Rutherford formula turns the coefficient condition into
\[
\sum_{\varphi\in\M_{2n}}x_\varphi \Rpoly^1(\LegT_\varphi\circ\overline{\LegT}_\psi)
=\Rpoly^1(\LegVertex_{2n}\circ\overline{\LegT}_\psi).
\]
The reflected-fan calculation in the proof of Lemma~\ref{lem:rotation-gram} gives the first of the identities
\[
\Rpoly^1(\LegT_\varphi\circ\overline{\LegT}_\psi)
=z^{-n}(\W^{t}\W)_{\psi\varphi},\qquad
\Rpoly^1(\LegVertex_{2n}\circ\overline{\LegT}_\psi)
=z^{-n}(\W^{t}\one)_\psi;
\]
the second follows from the same gluing formula and the vertex boundary vector $\one$. Thus
\[
z^{-n}\W^{t}\W x=z^{-n}\W^{t}\one.
\]
The matrix $z^{-n}\W^{t}$ is invertible over $\QQ(z)$, so $\W x=\one$ and $x=\cvec$.
\end{proof}

\begin{remark}
Without the hypothesis of $a$-independent fan coordinates uniqueness fails: if $u$ is any rotation-invariant element with $a$-free fan coordinates then $v+a^{-1}u$ satisfies the same top-coefficient condition, since it changes only lower $a$-degrees. Already for $2n=4$ the resolutions $[X]+(1-z+a^{-1}t)[I]+(1+a^{-1}t)[H]$, $t\in\ZZ[z]$, all have the same coefficient at the Rutherford degree bound; the specialization $(A,B)=(z-1,-1)$ used in \cite{ABK22} is, by Theorem~\ref{thm:unique}, the unique one with $a$-independent fan coordinates satisfying this coefficient condition.
\end{remark}

\subsection{The spaces of cyclic- and dihedral-invariant resolutions}\label{sec:invariant-resolutions}
Having constructed and characterized $[V_{2n}]$, we describe rotation-symmetric resolutions and the additional flip symmetry that makes the two-sided rule independent of vertex faces. The state basis makes both spaces explicit.

\begin{proposition}[degrees of freedom]\label{prop:dof}
The invariant subspace has dimension
\[
\dim_\Kfield\bigl(\Skein_{2n}\otimes \Kfield\bigr)^{\ZZ_{2n}}=\bigl|\M_{2n}/\ZZ_{2n}\bigr| .
\]
For $2n=4,6,8,10,12$ the number of orbits is $2,5,18,105,902$.
\end{proposition}
\begin{proof}
By Theorem~\ref{thm:state-rotation}, $\rot$ permutes the state basis by $\rot e_\varphi=e_{\rot\varphi}$. A vector is invariant precisely when its coefficients are constant on matching orbits. Consequently
\[
\left\{\sum_{\varphi\in O}e_\varphi:
O\in\M_{2n}/\ZZ_{2n}\right\}
\]
is a $\BaseRing$-basis of $\Skein_{2n}^{\ZZ_{2n}}$, and after extending scalars to $\Kfield$ it gives the asserted dimension. The same permutation basis also gives, for every integer $j$,
\begin{equation}\label{eq:rotationtrace}
\operatorname{tr}(\rot^j\mid \Skein_{2n}\otimes \Kfield)
=\bigl|\{\varphi\in\M_{2n}:\rot^j\varphi=\varphi\}\bigr|.
\end{equation}

For an explicit count, put $N=2n$. For each divisor $q$ of $N$, let $b_{N,q}$ be the number of matchings fixed by the order-$q$ rotation $\rot^{N/q}$, and put $d=N/q$. A pairing between two distinct endpoint cycles is determined by one endpoint's partner and has $q$ choices. A pairing within a single cycle is invariant only when $q$ is even, and is then the unique antipodal pairing on that cycle. Hence
\[
b_{N,q}=\begin{cases}
(d-1)!!\,q^{d/2},&q\text{ odd},\\[2pt]
\displaystyle\sum_{j=0}^{\lfloor d/2\rfloor}
\frac{d!\,q^j}{(d-2j)!\,2^j j!},&q\text{ even}.
\end{cases}
\]
In the first case $d$ is even because $N$ is even. In the second, choose $2j$ cycles to be paired with one another; each remaining cycle uses its internal antipodal pairing. If $\operatorname{tot}(q)$ is Euler's totient function, counting the elements of order $q$ and applying Burnside's lemma gives
\[
\bigl|\M_N/\ZZ_N\bigr|=\frac1N\sum_{q\mid N}\operatorname{tot}(q)\,b_{N,q}.
\]
The required small values are
\[
\begin{array}{c|l|l|r}
N&q\mid N& b_{N,q}\text{ in the same order}&|\M_N/\ZZ_N|\\\hline
4&1,2,4&3,3,1&2\\
6&1,2,3,6&15,7,3,1&5\\
8&1,2,4,8&105,25,5,1&18\\
10&1,2,5,10&945,81,5,1&105\\
12&1,2,3,4,6,12&10395,331,27,13,7,1&902
\end{array}
\]
For example, the last numerator is
$10395+331+2\cdot27+2\cdot13+2\cdot7+4\cdot1=10824$, and $10824/12=902$.
\end{proof}

For $2n=4$, the invariant subspace over $\Kfield$ is spanned by $[I]+[H]$ and $[X]+[X']$.

\begin{corollary}[dihedral equivariance of the state basis]\label{cor:flipstate}
Let $\tau(i)=2n+1-i$. Then $\flip e_\psi=e_{\tau\psi}$. For a cyclic matching orbit $O$, put $E_O:=\sum_{\psi\in O}e_\psi$. The flip sends $E_O$ to $E_{\tau O}$, and a rotation-symmetric element $\sum_Ox_OE_O$ is flip-symmetric if and only if $x_{\tau O}=x_O$ for every $O$.
Thus the sums of state-basis elements over the matching orbits of $\langle \rot,\flip\rangle$ form a $\BaseRing$-basis of the dihedral-invariant submodule. In valencies $4,6,8$ its dimensions over $\Kfield$ are $2,5,17$.
\end{corollary}
\begin{proof}
By Proposition~\ref{prop:fanflip}, $\flip$ permutes the fan basis by $\varphi\mapsto\tau\varphi$, and its permutation matrix commutes with $\W^{-1}$. Applying this to the defining expansion of $e_\psi$ gives $\flip e_\psi=e_{\tau\psi}$. Together with $\rot e_\psi=e_{\rot\psi}$ this proves the orbit-sum assertions, by independence of the state basis. The dimensions can be calculated from the fixed-matching counts $b_{N,q}$ in the preceding proof. Of the $2n$ reflections, $n$ fix no endpoints and $n$ fix two. In the first case there are $n$ transposed endpoint pairs, giving $b_{2n,2}$ fixed matchings. In the second case the two fixed endpoints must be paired together, leaving $b_{2n-2,2}$ choices; set $b_{0,2}=1$. Burnside's lemma therefore gives
\[
\bigl|\M_{2n}/\langle\rot,\tau\rangle\bigr|
=\frac{\displaystyle\sum_{q\mid2n}\operatorname{tot}(q)b_{2n,q}
       +n\bigl(b_{2n,2}+b_{2n-2,2}\bigr)}{4n}.
\]
For $2n=4,6,8$, the rotation sums are $8,30,144$ and the two reflection counts are $(3,1),(7,3),(25,7)$, respectively. Thus the dimensions are
\[
\frac{8+2(3+1)}8=2,\qquad
\frac{30+3(7+3)}{12}=5,\qquad
\frac{144+4(25+7)}{16}=17.\qedhere
\]
\end{proof}

\begin{remark}
For $2n=4,6$, every cyclic matching orbit is stable under $\tau$, so every rotation-symmetric resolution is flip-symmetric. In particular, this applies to all members of the four-parameter family in Appendix~\ref{sec:six-generators}. In valency eight the cyclic orbits represented by
\[
(12)(36)(48)(57),\qquad (12)(37)(46)(58)
\]
are distinct and exchanged by $\tau$. The state sum over either orbit is therefore rotation-invariant but not flip-invariant. Its two-sided rule assigns different skein classes to the two visible faces. This explains why cyclic symmetry alone does not make a resolution rule independent of vertex co-orientations.
\end{remark}

The state-basis orbit sums need not be classes of individual diagrams. On a rotation-closed generating set of diagrams, every rotation-symmetric resolution admits an orbit-constant expansion as soon as $2n$ is invertible in the coefficient ring: average any expansion over $\ZZ_{2n}$. Thus over $\Kfield$, Proposition~\ref{prop:dof} counts the degrees of freedom of rotation-symmetric resolutions, projectively one less.

\section{Fan coefficients from admissible edge subsets}\label{sec:edgeformula}
Section~\ref{sec:fan} characterizes the fan coefficient vector by $\W\cvec=\one$. We give a combinatorial description of its entries using the disjoint relations among the pairs of a fixed matching $\varphi$. A test based on endpoint order selects admissible subsets $\mathcal{E}$ of these relations, each contributing $(-z)^{|\mathcal{E}|}$ to $c_\varphi$. The resulting formula yields bounds on its coefficients and degree, together with an exact leading term when no pairs of $\varphi$ are nested.

\subsection{The formula and its consequences}\label{sec:edgeformula-statement}
Write the original pairs of $\varphi$ as $P_i=(a_i,b_i)$, with $a_i<b_i$ and $a_1<\cdots<a_n$. Let $\mathcal D(\varphi)$ be the set of ordered pairs $(P_i,P_j)$ for which $P_i$ lies entirely to the left of $P_j$:
\[
\mathcal D(\varphi)=\bigl\{(P_i,P_j):b_i<a_j\bigr\}.
\]
The \emph{directed disjointness graph} $G_{\mathrm d}(\varphi)$ has one vertex for each pair of $\varphi$ and a directed edge $P_i\to P_j$ for each $(P_i,P_j)\in\mathcal D(\varphi)$. Thus
\[
V(G_{\mathrm d}(\varphi))=\{P_1,\dots,P_n\},\qquad
E(G_{\mathrm d}(\varphi))=\mathcal D(\varphi).
\]
Every edge has $i<j$, so the graph is acyclic, with one directed edge for each disjoint relation. In the following test, we refer to the fixed vertex $P_i$ by its index $i$, which is a pair name rather than an endpoint label. The graph, its edge directions and these names remain fixed; only the endpoint data attached to each vertex may change.

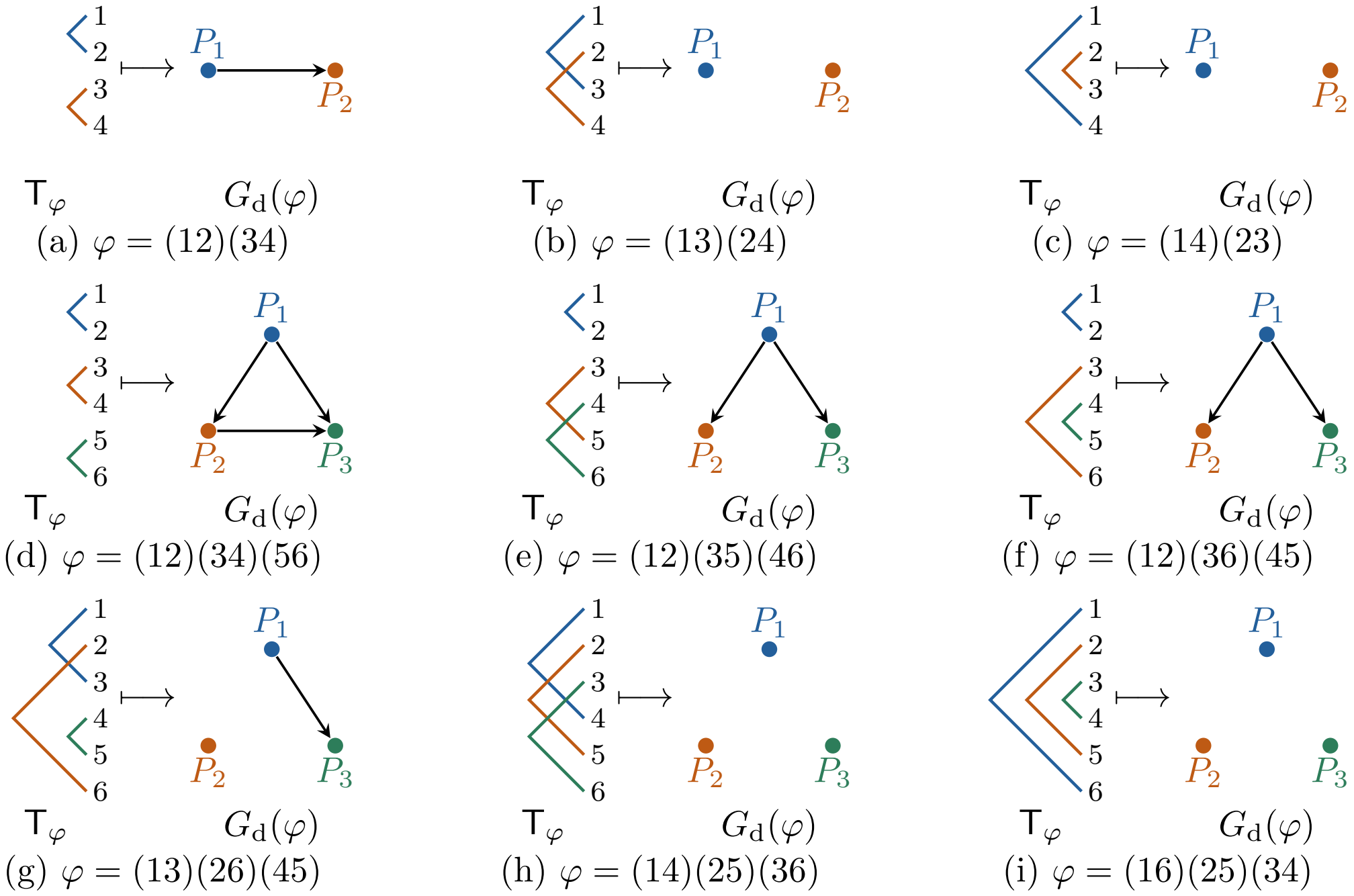
\begin{figure}[ht]\centering
\begingroup
\definecolor{DGpair1}{RGB}{35,95,155}
\definecolor{DGpair2}{RGB}{190,90,20}
\definecolor{DGpair3}{RGB}{45,125,90}
\newcommand{\DisjointGraphPanel}[5]{%
  \begin{tikzpicture}[x=1cm,y=1cm,line width=0.7pt,
      baseline=(current bounding box.center)]
    \path[use as bounding box] (0,-1.95) rectangle (4.6,1.15);
    \pgfmathtruncatemacro{\DGendcount}{2*#1}
    \foreach \i/\j [count=\p] in {#2}{%
      \draw[DGpair\p,line width=0.85pt]
        (1.55,{0.36*((\DGendcount+1)/2-\i)})
        --({1.55-0.18*(\j-\i)},{0.36*((\DGendcount+1-\i-\j)/2)})
        --(1.55,{0.36*((\DGendcount+1)/2-\j)});
    }
    \foreach \i in {1,...,\DGendcount}{%
      \node[anchor=west,font=\scriptsize,inner sep=1.5pt]
        at (1.55,{0.36*((\DGendcount+1)/2-\i)}) {$\i$};
    }
    \node[font=\small] at (2.15,0) {$\longmapsto$};
    \ifnum#1=2\relax
      \coordinate (DGv1) at (2.75,0);
      \coordinate (DGv2) at (4,0);
    \else
      \coordinate (DGv1) at (3.375,0.5);
      \coordinate (DGv2) at (2.75,-0.45);
      \coordinate (DGv3) at (4,-0.45);
    \fi
    \if\relax\detokenize{#3}\relax\else
      \foreach \i/\j in {#3}{%
        \draw[->,>=stealth,shorten <=2.5pt,shorten >=2.5pt]
          (DGv\i)--(DGv\j);
      }
    \fi
    \foreach \i in {1,...,#1}{%
      \fill[DGpair\i] (DGv\i) circle[radius=2.2pt];
      \ifnum\i=1\relax
        \node[above,text=DGpair\i,font=\small,inner sep=3pt]
          at (DGv\i) {$P_\i$};
      \else
        \node[below,text=DGpair\i,font=\small,inner sep=3pt]
          at (DGv\i) {$P_\i$};
      \fi
    }
    \node[font=\small,inner sep=0pt] at (1.15,-1.25) {$\T\varphi$};
    \node[font=\small,inner sep=0pt] at (3.375,-1.25) {$G_{\mathrm d}(\varphi)$};
    \node[font=\small,inner sep=0pt] at (2.3,-1.7)
      {(#5) $\varphi=#4$};
  \end{tikzpicture}%
}
\begin{tabular}{@{}c@{\hspace{3mm}}c@{\hspace{3mm}}c@{}}
\DisjointGraphPanel{2}{1/2,3/4}{1/2}{(12)(34)}{a} &
\DisjointGraphPanel{2}{1/3,2/4}{}{(13)(24)}{b} &
\DisjointGraphPanel{2}{1/4,2/3}{}{(14)(23)}{c} \\[2mm]
\DisjointGraphPanel{3}{1/2,3/4,5/6}{1/2,1/3,2/3}{(12)(34)(56)}{d} &
\DisjointGraphPanel{3}{1/2,3/5,4/6}{1/2,1/3}{(12)(35)(46)}{e} &
\DisjointGraphPanel{3}{1/2,3/6,4/5}{1/2,1/3}{(12)(36)(45)}{f} \\[2mm]
\DisjointGraphPanel{3}{1/3,2/6,4/5}{1/3}{(13)(26)(45)}{g} &
\DisjointGraphPanel{3}{1/4,2/5,3/6}{}{(14)(25)(36)}{h} &
\DisjointGraphPanel{3}{1/6,2/5,3/4}{}{(16)(25)(34)}{i}
\end{tabular}
\endgroup
\caption{Fan fronts and their directed disjointness graphs: (a)--(c) have $2n=4$, and (d)--(i) have $2n=6$. Each panel shows $\T\varphi$ on the left and $G_{\mathrm d}(\varphi)$ on the right. The fronts use the corner convention of Figure~\ref{fig:rulings4}, with endpoint labels increasing from top to bottom and no over/under gaps. The pair $P_i$ is the $i$th pair in the displayed matching, ordered by its smaller endpoint; its cusp pair and graph vertex have the same colour. An edge $P_i\to P_j$ means $b_i<a_j$ in the endpoint order. Panels (e) and (f) have the same labelled directed graph, although $P_2,P_3$ are interlaced in (e) and nested in (f); see Example~\ref{ex:edgeorder}.}\label{fig:disjointness-examples}
\end{figure}

Figure~\ref{fig:disjointness-examples} shows all three matchings on four endpoints and six examples on six endpoints, together with their disjointness graphs.

Fix $\mathcal{E}\subseteq\mathcal D(\varphi)$ and separate its outgoing edges by their source:
\[
\mathcal{E}_i=\{P_i\to P_j\in \mathcal{E}\},\qquad
\mathcal{E}=\bigsqcup_{i=1}^n\mathcal{E}_i.
\]
Start with the ordered matching $\Phi_n=(P_1,\dots,P_n)$. During the procedure, some pairs change, but their positions in the list remain fixed. We call the current ordered matching a \emph{labelled state}, denoted $\Phi=(Q_1,\dots,Q_n)$. Its $j$th entry $Q_j$ records the current pair corresponding to the original $P_j$; entries are never reordered by their endpoints. The sources are processed in the order $n,n-1,\dots,1$.

\begin{definition}[preadmissibility and admissibility]\label{def:admissibleedges}
For the edge set $\mathcal{E}$ and labelled states above, we use the following terminology and update rule.
\begin{enumerate}[label=\textup{(\alph*)},leftmargin=*]
\item \emph{Local condition.}
At a labelled state $\Phi$ with $Q_i=(a_i,b_i)$, write
\[
\mathcal{E}_i=\{P_i\to P_{j_1},\dots,P_i\to P_{j_m}\},\qquad
Q_{j_r}=(x_r,y_r),
\]
where $x_r<y_r$ and the targets are listed by their current left endpoints, so $x_1<\cdots<x_m$.
We call $\mathcal{E}_i$ \emph{preadmissible at $\Phi$} if
\begin{equation}\label{eq:edgeadmissibility}
b_i<x_1<\cdots<x_m,\qquad y_1<\cdots<y_m.
\end{equation}
The empty set is preadmissible at every such state.

\item \emph{Update.}
We also use $\mathcal{E}_i$ for the partial update operator determined by this outgoing edge set.
When $\mathcal{E}_i$ is preadmissible at $\Phi$, define
$\mathcal{E}_i(\Phi)=(\widehat Q_1,\dots,\widehat Q_n)$. For $m>0$, set simultaneously
\begin{equation}\label{eq:edgeupdate}
\begin{aligned}
\widehat Q_i&=(a_i,x_m),\\
\widehat Q_{j_1}&=(b_i,y_1),\qquad
\widehat Q_{j_r}=(x_{r-1},y_r)\quad(2\le r\le m),
\end{aligned}
\end{equation}
with $\widehat Q_j=Q_j$ for all other names. If $\mathcal{E}_i=\varnothing$, set $\mathcal{E}_i(\Phi)=\Phi$. If preadmissibility fails, the update is undefined.

\item \emph{Admissibility.}
Starting from the initial state $\Phi_n$ above, form the successive states
\[
\Phi_{i-1}=\mathcal{E}_i(\Phi_i),\qquad i=n,n-1,\dots,1.
\]
We call $\mathcal{E}$ \emph{admissible} if every update is defined, or equivalently if each $\mathcal{E}_i$ is preadmissible at the state $\Phi_i$ reached after processing $\mathcal{E}_n,\dots,\mathcal{E}_{i+1}$. Write $\mathbf A(\varphi)$ for the family of admissible subsets.
\end{enumerate}
\end{definition}

At the turn of source $i$, its entry is still $Q_i=P_i=(a_i,b_i)$. Indeed, an earlier update at source $h>i$ changes only entry $h$ and target entries $j>h$. Thus the condition $Q_i=(a_i,b_i)$ in part~\textup{(a)} holds automatically along the procedure.

One can perform \eqref{eq:edgeupdate} one selected edge at a time, in the order $j_1,\dots,j_m$:
\[
(p,t)_i,\ (a,b)_j\quad\longmapsto\quad(p,a)_i,\ (t,b)_j,
\qquad p<t<a<b.
\]
Each elementary update has weight $-z$; its interpretation as an inverse-hook move is proved in Section~\ref{sec:edgeproof}. Both labelled intervals expand: $[p,t]\subset[p,a]$ and $[a,b]\subset[t,b]$.

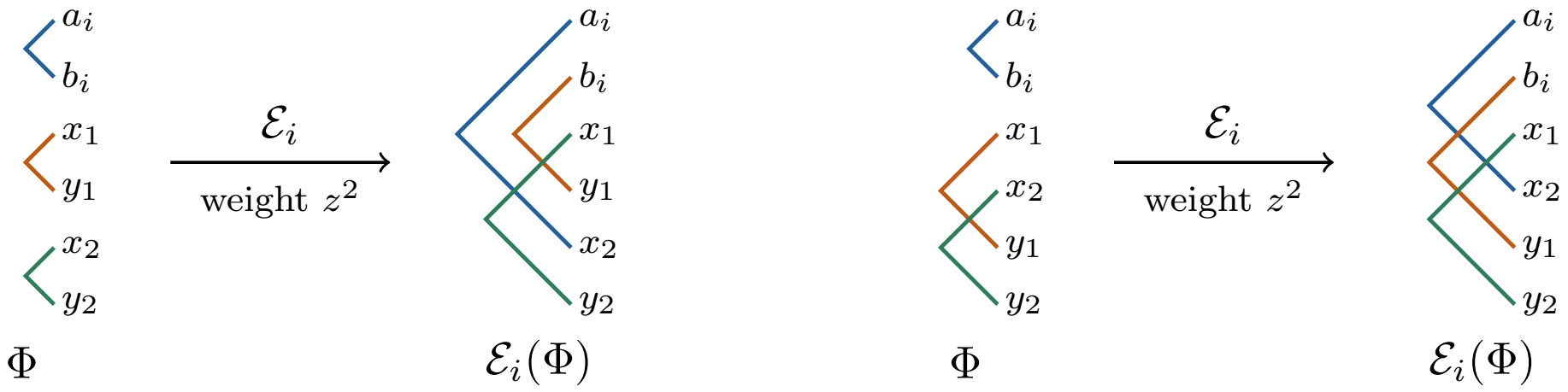
\begin{figure}[ht]\centering
\begingroup
\definecolor{PGpair1}{RGB}{35,95,155}
\definecolor{PGpair2}{RGB}{190,90,20}
\definecolor{PGpair3}{RGB}{45,125,90}
\newcommand{\PreadmissibleFan}[3]{%
  \begin{scope}[xshift=#1cm]
    \foreach \a/\b [count=\j] in {#2}{%
      \draw[PGpair\j,line width=0.9pt]
        (1.3,{0.44*(3.5-\a)})
        --({1.3-0.22*(\b-\a)},{0.22*(7-\a-\b)})
        --(1.3,{0.44*(3.5-\b)});
    }
    \foreach \p/\lab in {#3}{%
      \node[anchor=west,font=\scriptsize,inner sep=1.5pt]
        at (1.3,{0.44*(3.5-\p)}) {$\lab$};
    }
  \end{scope}%
}
\begin{tikzpicture}[x=1cm,y=1cm,font=\small]
\path[use as bounding box] (-0.2,-5.1) rectangle (14.2,1.4);
\PreadmissibleFan{0}{1/2,3/4,5/6}
  {1/a_i,2/b_i,3/x_1,4/y_1,5/x_2,6/y_2}
\PreadmissibleFan{4}{1/5,2/4,3/6}
  {1/a_i,2/b_i,3/x_1,4/y_1,5/x_2,6/y_2}
\PreadmissibleFan{7.3}{1/2,3/5,4/6}
  {1/a_i,2/b_i,3/x_1,4/x_2,5/y_1,6/y_2}
\PreadmissibleFan{11.3}{1/4,2/5,3/6}
  {1/a_i,2/b_i,3/x_1,4/x_2,5/y_1,6/y_2}
\foreach \offset in {0,7.3}{%
  \begin{scope}[xshift=\offset cm]
    \draw[->,line width=0.7pt] (2.2,0)--(3.9,0)
      node[midway,above] {$\mathcal{E}_i$}
      node[midway,below,font=\scriptsize] {weight $z^2$};
    \node at (1.05,-1.55) {$\Phi$};
    \node at (5.05,-1.55) {$\mathcal{E}_i(\Phi)$};
  \end{scope}
}
\node at (3.3,-2.1) {(a) Disjoint targets};
\node at (10.6,-2.1) {(b) Interlaced targets};
\node[font=\scriptsize] at (3.3,-2.55)
  {$b_i<x_1<y_1<x_2<y_2$};
\node[font=\scriptsize] at (10.6,-2.55)
  {$b_i<x_1<x_2<y_1<y_2$};
\node[font=\scriptsize] at (3.3,-3)
  {$\widehat Q_{j_1}$ is nested inside $\widehat Q_i$};
\node[font=\scriptsize] at (10.6,-3)
  {all three updated pairs are interlaced};
\node[PGpair1,font=\small] at (7,-3.7)
  {$Q_i=(a_i,b_i)\ \longmapsto\ \widehat Q_i=(a_i,x_2)$};
\node[PGpair2,font=\small] at (7,-4.25)
  {$Q_{j_1}=(x_1,y_1)\ \longmapsto\ \widehat Q_{j_1}=(b_i,y_1)$};
\node[PGpair3,font=\small] at (7,-4.8)
  {$Q_{j_2}=(x_2,y_2)\ \longmapsto\ \widehat Q_{j_2}=(x_1,y_2)$};
\end{tikzpicture}
\endgroup

\caption{The local action of $\mathcal{E}_i$ for $m=2$, showing only the source $Q_i$ and its selected targets $Q_{j_1},Q_{j_2}$. Both inputs are preadmissible: the targets are disjoint in (a) and interlaced in (b). Colours track the three pair labels through the update, as listed below the diagrams. In (a), $\widehat Q_{j_1}$ is nested inside $\widehat Q_i$; in (b), the three updated pairs are pairwise interlaced. The fans use the convention of Figure~\ref{fig:rulings4}; unselected pairs are omitted.}\label{fig:c-move}
\end{figure}

In the fan picture, the boundary labels increase downwards, so $b_i<x_1<\cdots<x_m$ places all selected targets below $Q_i=(a_i,b_i)$. Since $y_1<\cdots<y_m$, any two targets with $r<s$ are either disjoint ($x_r<y_r<x_s<y_s$) or interlaced ($x_r<x_s<y_r<y_s$); only nesting is excluded. The order of their right endpoints must be checked \emph{before} the block of moves is performed. For the update, put $x_0=b_i$. Then $\widehat Q_i=(a_i,x_m)$ and $\widehat Q_{j_r}=(x_{r-1},y_r)$ for $1\le r\le m$: each target keeps its endpoint $y_r$, while the endpoints $b_i,x_1,\dots,x_m$ are reassigned along the selected list. Figure~\ref{fig:c-move} shows both possible relations between two targets and their different outputs. In particular, an updated target can be nested inside $\widehat Q_i$.

\begin{figure}[ht]\centering
\begingroup
\definecolor{AHpair1}{RGB}{35,95,155}
\definecolor{AHpair2}{RGB}{190,90,20}
\definecolor{AHpair3}{RGB}{45,125,90}
\definecolor{AHpair4}{RGB}{130,75,160}
\newcommand{\AdmissibleHistoryState}[4]{%
  \begin{scope}[xshift=#1cm]
    \foreach \a/\b [count=\j] in {#2}{%
      \draw[AHpair\j,line width=0.9pt]
        (1.4,{0.4*(4.5-\a)})
        --({1.4-0.2*(\b-\a)},{0.2*(9-\a-\b)})
        --(1.4,{0.4*(4.5-\b)});
    }
    \foreach \j in {1,...,8}{%
      \node[anchor=west,font=\scriptsize,inner sep=1.5pt]
        at (1.4,{0.4*(4.5-\j)}) {\j};
    }
    \node[font=\small] at (0.9,-1.85) {#3};
    \node[font=\scriptsize] at (0.9,-2.3) {$#4$};
  \end{scope}%
}
\begin{tikzpicture}[x=1cm,y=1cm,font=\small]
\path[use as bounding box] (-0.8,-4) rectangle (14,1.65);
\AdmissibleHistoryState{0}{1/2,3/4,5/8,6/7}
  {$\Phi_4=\Phi_3=\Phi_2$}{((12),(34),(58),(67))}
\AdmissibleHistoryState{3.8}{1/2,3/6,5/8,4/7}
  {$\Phi_1$}{((12),(36),(58),(47))}
\AdmissibleHistoryState{7.6}{1/4,3/6,5/8,2/7}
  {intermediate}{((14),(36),(58),(27))}
\AdmissibleHistoryState{11.4}{1/5,3/6,4/8,2/7}
  {$\Phi_0$}{((15),(36),(48),(27))}
\draw[->,line width=0.7pt] (2,0)--(3.6,0)
  node[midway,above,font=\scriptsize] {$P_2\to P_4$}
  node[midway,below,font=\scriptsize] {$\mathcal{E}_2,\ -z$};
\draw[->,line width=0.7pt] (5.8,0)--(7.4,0)
  node[midway,above,font=\scriptsize] {$P_1\to P_4$}
  node[midway,below,font=\scriptsize] {$-z$};
\draw[->,line width=0.7pt] (9.6,0)--(11.2,0)
  node[midway,above,font=\scriptsize] {$P_1\to P_3$}
  node[midway,below,font=\scriptsize] {$-z$};
\node[font=\scriptsize] at (0.9,-2.95)
  {$\mathcal{E}_4=\mathcal{E}_3=\varnothing$};
\draw[gray!75,line width=0.5pt]
  (4.7,-2.7)--(4.7,-2.85)--(12.3,-2.85)--(12.3,-2.7);
\node[font=\scriptsize] at (8.5,-3.15)
  {the two elementary moves in $\mathcal{E}_1$ (weight $z^2$)};
\node[font=\scriptsize] at (6.6,-3.75)
  {fixed position colours:
   \textcolor{AHpair1}{$Q_1$}\quad
   \textcolor{AHpair2}{$Q_2$}\quad
   \textcolor{AHpair3}{$Q_3$}\quad
   \textcolor{AHpair4}{$Q_4$}};
\end{tikzpicture}
\endgroup
\caption{The admissible subset of Example~\ref{ex:admissible-history}. The empty turns at sources $4$ and $3$ leave the initial state unchanged. Each arrow then applies one elementary reverse move. The last two arrows factor the single update $\mathcal{E}_1$, whose targets are ordered $P_4,P_3$ at $\Phi_1$. At source $1$, the orange pair $Q_2=(36)$ is unselected and remains unchanged; in the final state it is nested inside the purple pair $Q_4=(27)$. Colours and tuple positions retain the original pair names throughout; the fronts use the convention of Figure~\ref{fig:rulings4}.}\label{fig:admissible-history}
\end{figure}
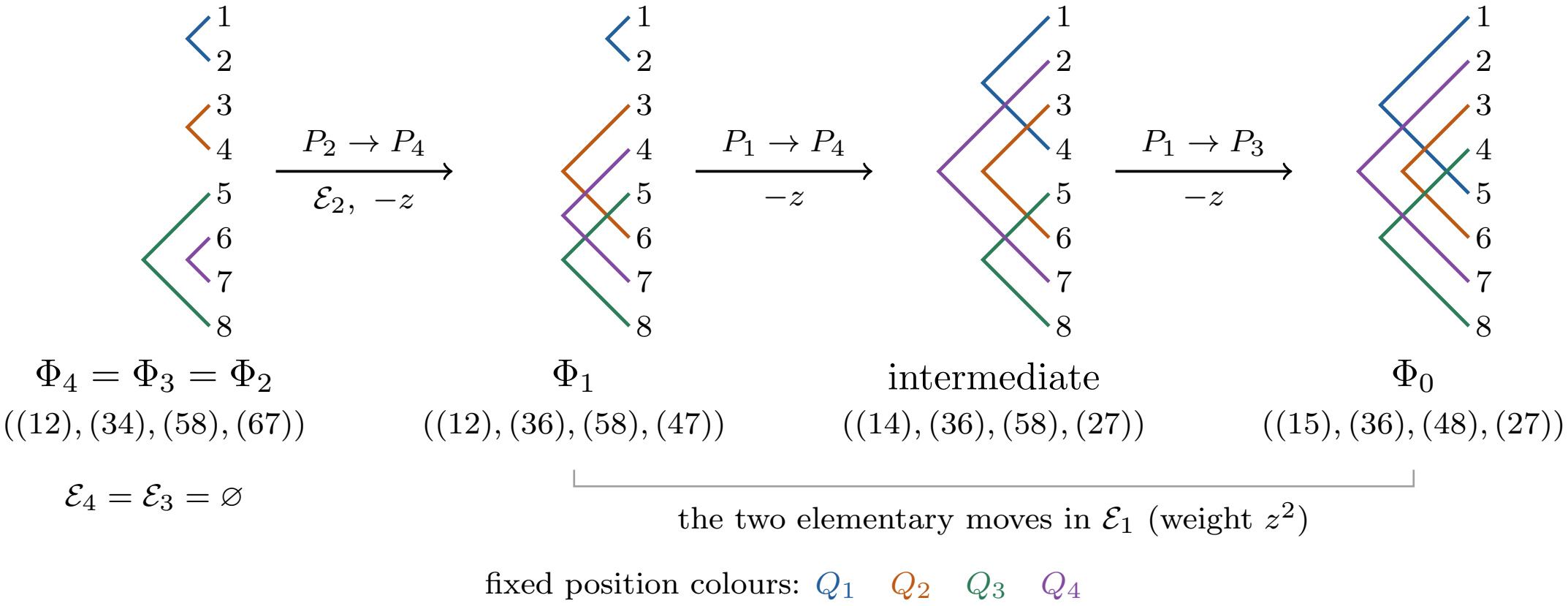

\begin{example}[an admissible subset, step by step]\label{ex:admissible-history}
Take $\varphi=(12)(34)(58)(67)$, with $P_1,\dots,P_4$ named in the written order, and choose
\[
\mathcal{E}=\{P_1\to P_3,P_1\to P_4,P_2\to P_4\}.
\]
Thus $\mathcal{E}_4=\mathcal{E}_3=\varnothing$,
$\mathcal{E}_2=\{P_2\to P_4\}$ and
$\mathcal{E}_1=\{P_1\to P_3,P_1\to P_4\}$.
The initial labelled state is $\Phi_4=((12),(34),(58),(67))$.
\begin{enumerate}[label=\textup{(\roman*)},leftmargin=*]
\item \emph{Source $4$.} Since $\mathcal{E}_4=\varnothing$, it is preadmissible and
$\Phi_3=\mathcal{E}_4(\Phi_4)=\Phi_4$.
\item \emph{Source $3$.} Likewise, $\mathcal{E}_3=\varnothing$, so
$\Phi_2=\mathcal{E}_3(\Phi_3)=\Phi_3$.
\item \emph{Source $2$.} The current source pair is $Q_2=(3,4)$ and its only target is $Q_4=(6,7)$. The condition is $b_2=4<6=x_1$; the right-endpoint condition is automatic for one target. The update replaces $Q_2,Q_4$ by $(3,6),(4,7)$, giving
\[
\Phi_1=\mathcal{E}_2(\Phi_2)=((12),(36),(58),(47)).
\]
\item \emph{Source $1$.} The source pair is still $Q_1=(1,2)$. The selected targets are now $Q_3=(5,8)$ and $Q_4=(4,7)$, so their current left endpoints put them in the order $P_4,P_3$. Thus $(j_1,j_2)=(4,3)$, with $(x_1,y_1)=(4,7)$ and $(x_2,y_2)=(5,8)$. Both conditions hold:
\[
b_1=2<4<5,\qquad 7<8.
\]
The simultaneous replacements are $Q_1\mapsto(1,5)$, $Q_4\mapsto(2,7)$ and $Q_3\mapsto(4,8)$; $Q_2=(3,6)$ is unchanged. Hence
\[
\Phi_0=\mathcal{E}_1(\Phi_1)=((15),(36),(48),(27)).
\]
\end{enumerate}
Every update is defined, so $\mathcal{E}$ is admissible. Figure~\ref{fig:admissible-history} shows the three elementary moves, whose total weight is $(-z)^3=-z^3$. In the last turn, preadmissibility is checked at $\Phi_1$ before either of its two elementary moves. The final matching, written without pair names, is $(15)(27)(36)(48)$; the tuple $\Phi_0$ keeps the original position labels.
\end{example}

\begin{theorem}[formula by edge subsets]\label{thm:edgeformula}
For every matching $\varphi$,
\begin{equation}\label{eq:edgeformula}
c_\varphi(z)=\sum_{\mathcal{E}\in\mathbf A(\varphi)}(-z)^{|\mathcal{E}|}.
\end{equation}
Equivalently, $(-1)^k[z^k]c_\varphi$ is the number of admissible $k$-edge subsets of the disjoint relations of $\varphi$. In particular, if $d=\dsj(\varphi)$, then
\begin{equation}\label{eq:edgecoefficientbound}
0\le(-1)^k[z^k]c_\varphi\le\binom dk,\qquad
\deg_zc_\varphi\le d.
\end{equation}
The coefficient of $z^d$ is $(-1)^d$ if the full set $\mathcal D(\varphi)$ is admissible, and is $0$ otherwise.
\end{theorem}
The proof is given in Section~\ref{sec:edgeproof}; it uses two local transfer lemmas proved there.

\begin{example}[why endpoint order matters]\label{ex:edgeorder}
For $\varphi_X=(12)(35)(46)$ and $\varphi_N=(12)(36)(45)$ name the pairs $A,B,C$ in the written order. Both disjointness graphs have just the edges $A\to B,A\to C$. The empty set and either singleton are admissible in both cases. For $\mathcal{E}=\{A\to B,A\to C\}$, the two targets at the turn of $A$ have increasing right endpoints in $\varphi_X$, but decreasing right endpoints in $\varphi_N$. Hence
\[
c_{\varphi_X}=1-2z+z^2,\qquad c_{\varphi_N}=1-2z.
\]
The graph alone does not determine $c_\varphi$: the endpoint data in Definition~\ref{def:admissibleedges} distinguish these examples. Although the two elementary moves can be performed separately in the nested case, their union $\mathcal{E}_1$ is not preadmissible at the initial state.
\end{example}

\begin{figure}[ht]\centering
\begingroup
\definecolor{cablue}{RGB}{35,95,155}
\definecolor{caorange}{RGB}{190,90,20}
\definecolor{cagreen}{RGB}{45,125,90}
\newcommand{\CAFanPair}[4]{%
  \draw[#3,line width=0.85pt]
    (1.65,{0.4*(3.5-#1)})
    --({1.65-0.2*(#2-#1)},{0.2*(7-#1-#2)})
    --(1.65,{0.4*(3.5-#2)});
  \node[#3,anchor=east,font=\scriptsize,inner sep=2pt]
    at ({1.65-0.2*(#2-#1)},{0.2*(7-#1-#2)}) {$#4$};
}
\begin{tikzpicture}[x=1cm,y=1cm,font=\small]
\path[use as bounding box] (0,-2.85) rectangle (13.3,1.2);
\foreach \offset in {0,7}{%
  \begin{scope}[xshift=\offset cm]
  \foreach \i in {1,...,6}{%
    \node[anchor=west,font=\scriptsize,inner sep=1.5pt]
      at (1.65,{0.4*(3.5-\i)}) {\i};
  }
  \CAFanPair{1}{2}{cablue}{A}
  \node at (2.5,0) {$\longmapsto$};
  \draw[->,>=stealth,cablue,line width=0.9pt,shorten <=6pt,shorten >=6pt]
    (3.3,0)--(4.9,0.55);
  \draw[->,>=stealth,cablue,line width=0.9pt,shorten <=6pt,shorten >=6pt]
    (3.3,0)--(4.9,-0.55);
  \node[circle,draw=cablue,text=cablue,fill=white,inner sep=2pt,font=\scriptsize]
    at (3.3,0) {$A$};
  \node[circle,draw=caorange,text=caorange,fill=white,inner sep=2pt,font=\scriptsize]
    at (4.9,0.55) {$B$};
  \node[circle,draw=cagreen,text=cagreen,fill=white,inner sep=2pt,font=\scriptsize]
    at (4.9,-0.55) {$C$};
  \node[font=\scriptsize] at (4.15,-1.45) {$\mathcal{E}=\{A\to B,A\to C\}$};
  \end{scope}
}
\CAFanPair{3}{5}{caorange}{B}
\CAFanPair{4}{6}{cagreen}{C}
\begin{scope}[xshift=7cm]
  \CAFanPair{3}{6}{caorange}{B}
  \CAFanPair{4}{5}{cagreen}{C}
\end{scope}
\node at (1.25,-1.45) {$(12)(35)(46)$};
\node at (8.25,-1.45) {$(12)(36)(45)$};
\node[cagreen] at (2.95,-2.1) {$3<4,\quad 5<6$: allowed};
\node[caorange] at (9.95,-2.1) {$3<4,\quad 6>5$: rejected};
\node at (2.95,-2.65) {$c=1-2z+z^2$};
\node at (9.95,-2.65) {$c=1-2z$};
\end{tikzpicture}
\endgroup


\caption{The same selected edges $\mathcal{E}=\{A\to B,A\to C\}$, with different endpoint orders. The fan fronts follow Figure~\ref{fig:disjointness-examples}(e),(f); colours identify the pairs $A,B,C$ and their graph vertices. Left: the targets $(35),(46)$ satisfy $3<4$ and $5<6$, so $\mathcal{E}$ contributes $z^2$. Right: the targets $(36),(45)$ have $3<4$ but $6>5$, so the whole selected subset is rejected. The failure is the admissibility condition, not the existence of either individual reverse move.}\label{fig:c-admissibility}
\end{figure}
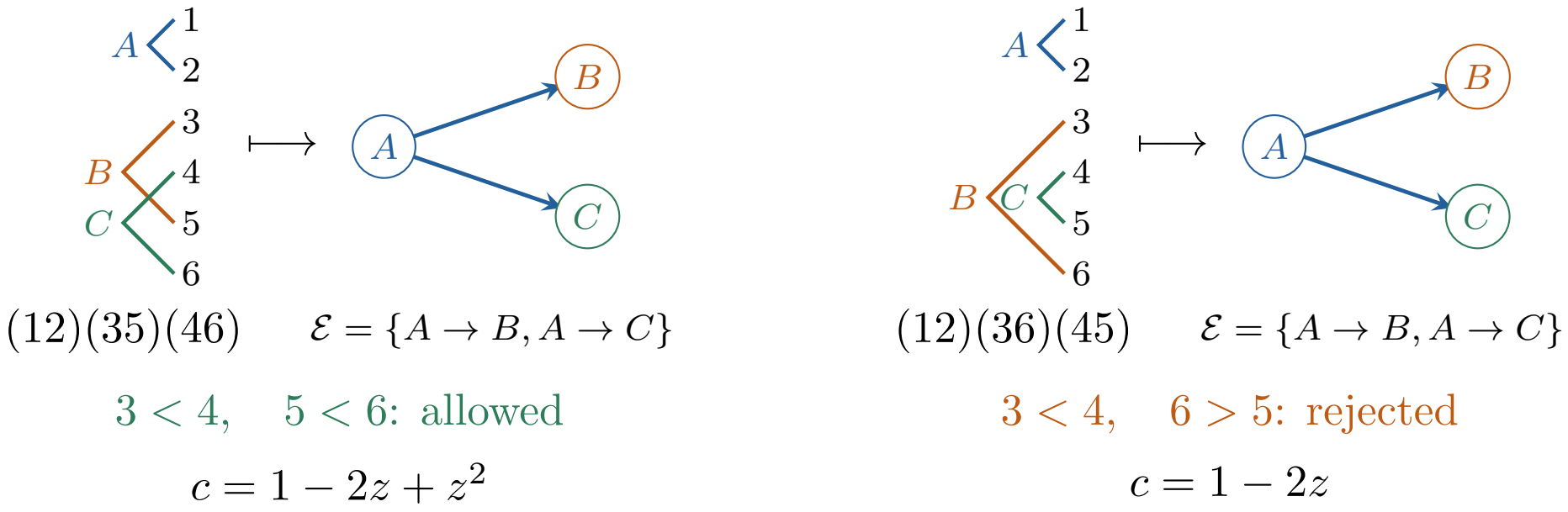

\begin{corollary}[matchings with no nested pairs]\label{cor:nonnesteddegree}
If $\varphi$ has no nested pairs and $d=\dsj(\varphi)$, then
\[
\deg_zc_\varphi=d,\qquad [z^d]c_\varphi=(-1)^d.
\]
\end{corollary}
\begin{proof}
Here $a_1<\cdots<a_n$ and $b_1<\cdots<b_n$. We show that the full edge set passes the test. Write $x_j$ for the current left endpoint of name $j$. Just before turn $i$, the current left and right endpoints of the processed names $i+1,\dots,n$ are increasing by name. Every current left endpoint is at most its original value. A selected target $j$ has $a_j>b_i$; any earlier change of its left endpoint, at a turn $h>i$, assigned either $b_h>b_i$ or a target left endpoint $>b_h$. Thus its current left endpoint is still $>b_i$.

Turn $n$ is empty, establishing the base case. For $i<n$, the targets form a suffix $q,\dots,n$, so they satisfy \eqref{eq:edgeadmissibility}. Their new left endpoints are $b_i,x_q,\dots,x_{n-1}$, still increasing; the preceding unselected left endpoint, if present, is at most $a_{q-1}<b_i$. The new left endpoint $a_i$ precedes all processed left endpoints: their original values exceed $a_i$, and every previous update at a turn $h>i$ assigned a value at least $b_h>a_i$. The new right endpoint of $i$ is $x_n$ if there are targets. If turn $i+1$ had targets, it included $n$, set its own right endpoint to the then-current $x_n$, and strictly decreased the left endpoint of $n$. If it had none, $x_n\le a_n<b_{i+1}$. In either case the new right endpoint of $i$ is less than that of $i+1$. When turn $i$ has no targets, its unchanged $b_i<b_{i+1}$ also precedes the current right endpoint of $i+1$, which can only have increased. This proves the invariant by descending induction and makes the full set admissible. Apply Theorem~\ref{thm:edgeformula}.
\end{proof}

\begin{figure}[ht]\centering
\begingroup
\definecolor{cfblue}{RGB}{35,95,155}
\definecolor{cfred}{RGB}{160,55,40}
\newcommand{\CFGraph}[1]{%
  \coordinate (A) at (0,1.65);
  \coordinate (B) at (1.65,1.65);
  \coordinate (C) at (0,0);
  \coordinate (D) at (1.65,0);
  \foreach \u/\v in {A/B,A/C,A/D,B/C,B/D,C/D}
    \draw[->,>=stealth,gray!35,dashed,line width=0.4pt,
      shorten <=6pt,shorten >=6pt] (\u)--(\v);
  \foreach \u/\v in {#1}
    \draw[->,>=stealth,cfblue,line width=1.1pt,
      shorten <=6pt,shorten >=6pt] (\u)--(\v);
  \foreach \u in {A,B,C,D}
    \node[circle,fill=white,draw=black!65,line width=0.4pt,
      inner sep=1.6pt,font=\scriptsize] at (\u) {$\u$};
}
\newcommand{\CFBar}[5]{%
  \node[anchor=east,inner sep=2pt,text=#5] at (0.22,#4) {$#1$};
  \draw[#5,line width=1.15pt] ({0.43*#2},#4)--({0.43*#3},#4);
  \fill[#5] ({0.43*#2},#4) circle[radius=1.1pt];
  \fill[#5] ({0.43*#3},#4) circle[radius=1.1pt];
}
\newcommand{\CFIntervals}[2]{%
  \foreach \k in {1,...,8}{%
    \draw[gray!17,line width=0.3pt] ({0.43*\k},-0.1)--({0.43*\k},1.65);
    \node[below,inner sep=2pt,font=\tiny] at ({0.43*\k},-0.1) {$\k$};
  }
  \CFBar{A}{1}{2}{1.5}{gray!50}
  \CFBar{B}{3}{7}{1.0}{#1}
  \CFBar{C}{5}{6}{0.5}{cfblue}
  \CFBar{D}{4}{8}{0.0}{#2}
}
\begin{tikzpicture}[x=1cm,y=1cm,every node/.style={font=\small},
    line cap=round,line join=round]
  \path[use as bounding box] (-1.3,-4.1) rectangle (13.95,3.25);
  \node[align=center] at (6.75,3.0)
    {$\varphi=(12)(34)(56)(78)$,\quad
     $A=(12),\ B=(34),\ C=(56),\ D=(78)$};
  \node[align=center] at (6.75,2.48)
    {common first move: $B\to D$,\quad
     $(34),(78)\longmapsto (37),(48)$};

  \begin{scope}[shift={(0,0)}]
    \CFGraph{A/B,A/C,B/D}
    \node[below,inner sep=2pt,font=\scriptsize] at (0.825,-0.32)
      {$\mathcal{E}^{(1)}=\{A\to B,A\to C,B\to D\}$};
  \end{scope}
  \draw[->,black!65,line width=0.6pt] (2.15,0.85)--(3.65,0.85)
    node[midway,above,font=\scriptsize] {$B\to D$};
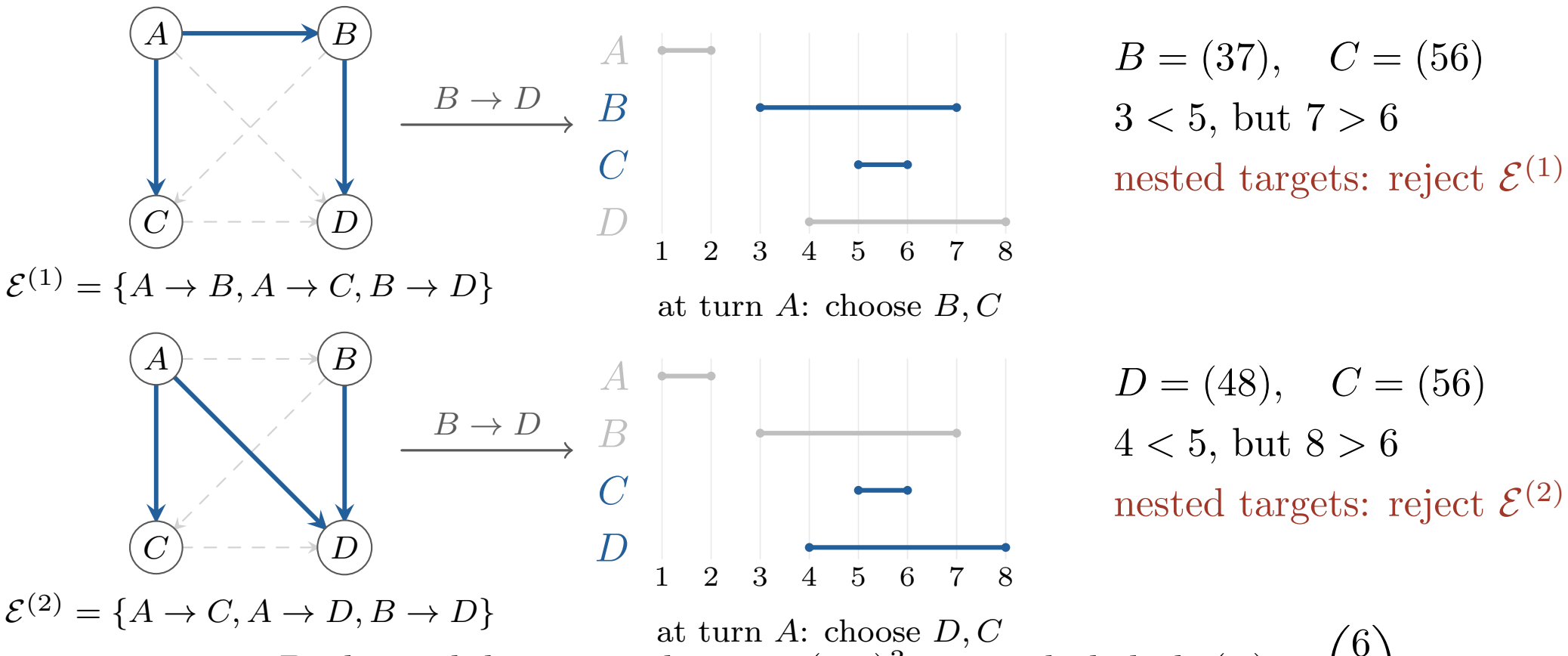
  \begin{scope}[shift={(4.0,0)}]
    \CFIntervals{cfblue}{gray!50}
    \node[below,inner sep=2pt,font=\scriptsize] at (1.9,-0.55)
      {at turn $A$: choose $B,C$};
  \end{scope}
  \node[anchor=west,align=left] at (8.25,0.9)
    {$B=(37),\quad C=(56)$\\[3pt]
     $3<5$, but $7>6$\\[3pt]
     \textcolor{cfred}{nested targets: reject $\mathcal{E}^{(1)}$}};

  \begin{scope}[shift={(0,-2.85)}]
    \CFGraph{A/C,A/D,B/D}
    \node[below,inner sep=2pt,font=\scriptsize] at (0.825,-0.32)
      {$\mathcal{E}^{(2)}=\{A\to C,A\to D,B\to D\}$};
  \end{scope}
  \draw[->,black!65,line width=0.6pt] (2.15,-2.0)--(3.65,-2.0)
    node[midway,above,font=\scriptsize] {$B\to D$};
  \begin{scope}[shift={(4.0,-2.85)}]
    \CFIntervals{gray!50}{cfblue}
    \node[below,inner sep=2pt,font=\scriptsize] at (1.9,-0.55)
      {at turn $A$: choose $D,C$};
  \end{scope}
  \node[anchor=west,align=left] at (8.25,-1.95)
    {$D=(48),\quad C=(56)$\\[3pt]
     $4<5$, but $8>6$\\[3pt]
     \textcolor{cfred}{nested targets: reject $\mathcal{E}^{(2)}$}};
  \node[align=center] at (6.75,-3.95)
    {Both candidate contributions $(-z)^3$ are excluded:
     $\displaystyle h_3(\varphi)=\binom63-2=18$.};
\end{tikzpicture}
\endgroup


\caption{The two rejected three-edge subsets for $\psi_4$. Blue graph edges are selected. The edge $B\to D$ is processed first, changing the intervals seen later by $A$; the blue interval bars mark its two nested targets. This accounts for the correction $20-2=18$ in the cubic coefficient.}\label{fig:c-forbidden}
\end{figure}

\begin{example}[the first restrictions in degree three]\label{ex:forbiddenedges}
For $\psi_4=(12)(34)(56)(78)$, name the pairs $A,B,C,D$. Its disjointness graph is the acyclic orientation of $K_4$ in which every edge points from the earlier to the later name in $A<B<C<D$. Exactly two of the $\binom63=20$ three-edge subsets fail the test:
\[
\{A\to B,A\to C,B\to D\},\qquad
\{A\to C,A\to D,B\to D\}.
\]
In each, the first selected move is $B\to D$, leaving the labelled pairs $A=(12)$, $B=(37)$, $C=(56)$, $D=(48)$. At the turn of $A$ the selected targets are nested: $B,C$ in the first case, and $C,D$ in the second (Figure~\ref{fig:c-forbidden}). Thus $[z^3]c_{\psi_4}=-18$.

To compute all coefficients, write $AB$ for the directed edge $A\to B$, and similarly for the other edges. First process the selected edges among $BC,BD,CD$. All eight choices pass these turns. The table lists the resulting pairs, with their names retained, and the nested pairs among the three possible targets at the turn of $A$:
\[
\begin{array}{c|c|c}
\text{selected edges} & (Q_B,Q_C,Q_D) & \text{nested target pairs}\\\hline
\varnothing & ((34),(56),(78)) & \text{none}\\
\{BC\} & ((35),(46),(78)) & \text{none}\\
\{BD\} & ((37),(56),(48)) & \{B,C\},\ \{C,D\}\\
\{CD\} & ((34),(57),(68)) & \text{none}\\
\{BC,BD\} & ((37),(46),(58)) & \{B,C\}\\
\{BC,CD\} & ((35),(47),(68)) & \text{none}\\
\{BD,CD\} & ((36),(57),(48)) & \{C,D\}\\
\{BC,BD,CD\} & ((36),(47),(58)) & \text{none}
\end{array}
\]
Every target has current left endpoint greater than $2$, so the turn of $A$ fails precisely when its selected targets contain a nested pair in the last column. The $\{BD\}$ row excludes two choices of two targets and one choice of three; each of the $\{BC,BD\}$ and $\{BD,CD\}$ rows excludes one choice of each size. Thus there are exactly $2,3,2$ rejected edge subsets of total sizes $3,4,5$, respectively, and none of the other sizes. Subtracting their weights from the generating polynomial $(1-z)^6$ for all subsets gives
\[
\begin{aligned}
c_{\psi_4}&=(1-z)^6+2z^3-3z^4+2z^5\\
&=1-6z+15z^2-18z^3+12z^4-4z^5+z^6.
\end{aligned}
\]
Admissibility is not preserved by deleting edges: the full directed edge set is admissible, although the two three-edge subsets displayed above are not. Formula~\eqref{eq:edgeformula} is therefore not an independence-set formula for a graph or a simplicial complex.
\end{example}

\subsection{Proof of the coefficient formula}\label{sec:edgeproof}
We prove Theorem~\ref{thm:edgeformula} by factoring the ruling matrix into local transfers and computing their inverses. Two lemmas supply the required facts; the final step identifies the terms of the inverse expansion with the admissible edge subsets.

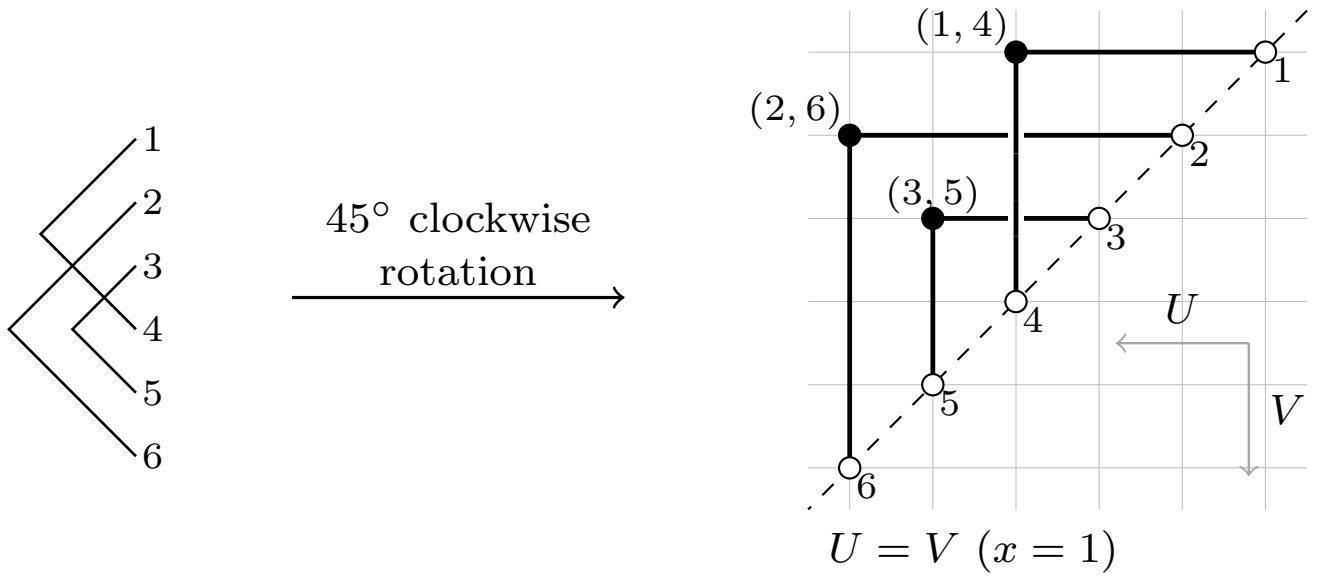
\begin{figure}[ht]\centering
\begin{tikzpicture}[scale=0.42,yscale=-1,baseline=(current bounding box.center)]
\path (-1.6,0.5) rectangle (1.6,6.5);
\draw[line width=0.5pt] (1,1) -- (-0.5,2.5) -- (1,4);
\draw[line width=0.5pt] (1,2) -- (-1.0,4.0) -- (1,6);
\draw[line width=0.5pt] (1,3) -- (0.0,4.0) -- (1,5);
\node[right,font=\tiny,inner sep=1pt] at (1,1) {1};
\node[right,font=\tiny,inner sep=1pt] at (1,2) {2};
\node[right,font=\tiny,inner sep=1pt] at (1,3) {3};
\node[right,font=\tiny,inner sep=1pt] at (1,4) {4};
\node[right,font=\tiny,inner sep=1pt] at (1,5) {5};
\node[right,font=\tiny,inner sep=1pt] at (1,6) {6};
\end{tikzpicture}\qquad
\begin{tikzpicture}[baseline=0pt]
  \draw[->,line width=0.6pt] (0,0)--(2.2,0)
    node[midway,above,align=center,font=\scriptsize,inner sep=2pt]
      {$45^\circ$ clockwise\\rotation};
\end{tikzpicture}\qquad
\begin{tikzpicture}[x={(0cm,-0.55cm)},y={(-0.55cm,0cm)},baseline=(current bounding box.center)]
\foreach \gridline in {1,...,6}{%
  \draw[gray!50,very thin] (\gridline,0.5)--(\gridline,6.5);
  \draw[gray!50,very thin] (0.5,\gridline)--(6.5,\gridline);
}
\draw[dashed] (0.5,0.5) -- (6.5,6.5);
\node[below right,font=\scriptsize] at (6.5,6.5) {$U=V$ ($x=1$)};
\draw[->,gray!70,line width=0.45pt] (4.5,1.2)--(6.1,1.2)
  node[midway,right,font=\scriptsize,text=black] {$V$};
\draw[->,gray!70,line width=0.45pt] (4.5,1.2)--(4.5,2.8)
  node[midway,above,font=\scriptsize,text=black] {$U$};
\draw[line width=0.9pt] (4,4) -- (1,4) -- (1,1);
\fill (1,4) circle (2.2pt);
\node[above left,font=\tiny,inner sep=1pt] at (1,4) {$(1,4)$};
\draw[line width=0.9pt] (6,6) -- (2,6) -- (2,2);
\fill (2,6) circle (2.2pt);
\node[above left,font=\tiny,inner sep=1pt] at (2,6) {$(2,6)$};
\draw[line width=0.9pt] (5,5) -- (3,5) -- (3,3);
\fill (3,5) circle (2.2pt);
\node[above,font=\tiny,inner sep=0.7pt] at (3,5) {$(3,5)$};
\fill[white] (1,1) circle (2pt); \draw (1,1) circle (2pt);
\node[below right,font=\tiny,inner sep=1pt] at (1,1) {1};
\fill[white] (2,2) circle (2pt); \draw (2,2) circle (2pt);
\node[below right,font=\tiny,inner sep=1pt] at (2,2) {2};
\fill[white] (3,3) circle (2pt); \draw (3,3) circle (2pt);
\node[below right,font=\tiny,inner sep=1pt] at (3,3) {3};
\fill[white] (4,4) circle (2pt); \draw (4,4) circle (2pt);
\node[below right,font=\tiny,inner sep=1pt] at (4,4) {4};
\fill[white] (5,5) circle (2pt); \draw (5,5) circle (2pt);
\node[below right,font=\tiny,inner sep=1pt] at (5,5) {5};
\fill[white] (6,6) circle (2pt); \draw (6,6) circle (2pt);
\node[below right,font=\tiny,inner sep=1pt] at (6,6) {6};
\foreach \crossing in {2,3}{%
  \draw[white,line width=3.0pt] ({\crossing-0.22},4)--({\crossing+0.22},4);
  \draw[line width=0.9pt] ({\crossing-0.22},4)--({\crossing+0.22},4);
}

\end{tikzpicture}

\caption{Left: the fan front $\T{(14)(26)(35)}$, with corners representing cusps as in Remark~\ref{rem:corner}. Right: its grid picture after a clockwise $45^\circ$ rotation and rescaling, with $U$ increasing leftward and $V$ downward. Each pair $(i,j)$ has corner $(V,U)=(i,j)$ and endpoints on $U=V$.}\label{fig:fan6}
\end{figure}

For the local transfers, use the grid coordinates $V=-y+x-1$, $U=-y-x+1$, drawn with $U$ increasing leftward and $V$ downward. Up to translation and uniform scaling, the displayed picture is the fan front rotated clockwise by $45^\circ$. The branches of slope $-1$ become vertical, so Ng's crossing convention makes every vertical strand pass over the horizontal strand; see Figure~\ref{fig:fan6}.

In these $(V,U)$-coordinates, a pair $(i,j)$ is the path $(i,i)\to(i,j)\to(j,j)$, called a \emph{hook}. Its horizontal and vertical arms represent the upper and lower branches of the fan front, respectively. We distinguish the vertical arm of the hook being processed by a star $\star$. A pass has weight $1$, while a normal switch exchanges the partners of the crossing strands and has weight $z$.

For $1\le p\le2n-1$ define a linear map $\Hk^{(p)}$ on the matching basis as follows. If $p$ is a right endpoint of $\chi$, put $\Hk^{(p)}\chi=\chi$. Otherwise write $(p,k)\in\chi$, with $p<k$. The empty chain contributes $\chi$ with weight $1$. Each nonempty chain of pairs $(t_1,s_1),\dots,(t_m,s_m)$ of $\chi$, with $m\ge1$, satisfying
\begin{equation}\label{eq:proofnestedchain}
p<t_1<\cdots<t_m<k<s_m<\cdots<s_1
\end{equation}
contributes $z^m$ times the matching obtained by replacing these pairs and $(p,k)$ by
\begin{equation}\label{eq:proofnestedoutput}
(p,t_1),\ (t_2,s_1),\dots,(t_m,s_{m-1}),\ (k,s_m).
\end{equation}
All other pairs are fixed. In particular, pairs whose left endpoints are smaller than $p$ are frozen: the transfer acts on the ordered set left after deleting those pairs. Figure~\ref{fig:nested-hook-transfer} shows one contribution for $p=1$.

\begin{figure}[ht]\centering
\begingroup
\definecolor{chainblue}{RGB}{35,95,155}
\definecolor{chainorange}{RGB}{190,90,20}
\newcommand{\NestedHookGrid}{%
  \foreach \gridline in {1,...,14}{%
    \draw[gray!20,very thin] (\gridline,0.6)--(\gridline,14.3);
    \draw[gray!20,very thin] (0.6,\gridline)--(14.3,\gridline);
  }
  \draw[gray!55,dashed,line width=0.35pt] (0.6,0.6)--(14.3,14.3);
  \draw[->,gray!70,line width=0.4pt] (10.5,1.5)--(13,1.5)
    node[midway,right,font=\scriptsize,text=black] {$V$};
  \draw[->,gray!70,line width=0.4pt] (10.5,1.5)--(10.5,4)
    node[midway,above,font=\scriptsize,text=black] {$U$};
}
\newcommand{\NestedHookEnds}{%
  \foreach \pos/\lab in {1/1,2.2/t_1,3.4/t_2,5.6/t_{m-1},6.8/t_m,
                         8/k,9.2/s_m,10.4/s_{m-1},12.6/s_2,13.8/s_1}{%
    \filldraw[fill=white,draw=black,line width=0.4pt]
      (\pos,\pos) circle[radius=1.35pt];
    \node[below right,inner sep=1pt,font=\scriptsize]
      at (\pos,\pos) {$\lab$};
  }
  \foreach \pos in {4.5,11.5}{%
    \node[rotate=45,fill=white,inner sep=0.5pt,font=\small]
      at (\pos,\pos) {$\cdots$};
  }
  \foreach \left/\right in {2.2/13.8,3.4/12.6,5.6/10.4,6.8/9.2}{%
    \fill[black!65] (\left,\right) circle[radius=1.45pt];
  }
  \fill[chainblue] (1,8) circle[radius=1.45pt];
  \node[black!65,rotate=-45,fill=white,inner sep=0.5pt] at (4.5,11.5) {$\cdots$};
}
\newcommand{\NestedHookSmooth}[1]{%
  \fill[white] ({#1-0.30},7.70) rectangle ({#1+0.30},8.30);
  \draw[chainorange] ({#1-0.30},8)
    .. controls ({#1-0.13},8) and (#1,7.87) .. (#1,7.70);
  \draw[black!65] (#1,8.30)
    .. controls (#1,8.13) and ({#1+0.13},8) .. ({#1+0.30},8);
}
\newcommand{\NestedHookState}[1]{%
  \NestedHookGrid
  \foreach \left/\right in {2.2/13.8,3.4/12.6,5.6/10.4,6.8/9.2}{%
    \draw[black!65] (\left,\left)--(\left,\right)--(\right,\right);
  }
  \draw[chainblue] (1,1)--(1,8);
  \draw[chainorange] (1,8)--(8,8);
  \ifnum#1=1\relax
    \foreach \crossing in {2.2,3.4,5.6,6.8}{\NestedHookSmooth{\crossing}}
  \else
    \foreach \crossing in {2.2,3.4,5.6,6.8}{%
      \draw[white,line width=3.0pt] ({\crossing-0.22},8)--({\crossing+0.22},8);
      \draw[chainorange] ({\crossing-0.22},8)--({\crossing+0.22},8);
      \draw[black,line width=0.35pt] (\crossing,8) circle[radius=0.8mm];
    }
  \fi
  \fill[white] (4.02,7.72) rectangle (4.98,8.28);
  \node[chainorange,rotate=90,fill=white,inner sep=0.2pt] at (4.5,8) {$\cdots$};
  \NestedHookEnds
  \node[chainorange,right,inner sep=1pt] at (7.35,7.70) {$\star$};
}
\begin{tikzpicture}[x=3.8mm,y=3.8mm,line width=0.8pt,
    every node/.style={font=\small}]
  \path[use as bounding box] (0,-17.5) rectangle (36.5,0.3);
  \begin{scope}[shift={(14.5,0)},x={(0mm,-3.8mm)},y={(-3.8mm,0mm)}]
    \NestedHookState{0}
  \end{scope}
  \node[below,inner sep=1pt] at (7.25,-15.2)
    {(a) $(1,k)$ and the nested hooks};
  \draw[->,line width=0.65pt] (14.6,-7.7)--(18.0,-7.7)
    node[midway,above,align=center,font=\scriptsize,inner sep=2pt]
      {switch at\\$t_1,\ldots,t_m$};
  \node[font=\large] at (19.5,-7.7) {$z^m$};
  \begin{scope}[shift={(35.5,0)},x={(0mm,-3.8mm)},y={(-3.8mm,0mm)}]
    \NestedHookState{1}
  \end{scope}
  \node[below,inner sep=1pt] at (28.25,-15.2) {(b) resolved state};
  \node[font=\small,inner sep=1pt] at (18,-17.0)
    {$(1,t_1),\quad (t_2,s_1),\quad\ldots,\quad
      (t_m,s_{m-1}),\quad (k,s_m)$};
\end{tikzpicture}
\endgroup


\caption{One nested-chain contribution to $\Hk^{(1)}\chi$, with the grid convention of Figure~\ref{fig:fan6}. Blue and orange mark the horizontal upper and vertical lower branches of $(1,k)$, with the star $\star$ in orange. Vertical strands pass over horizontal strands. Grey hooks form the selected nested chain. Resolving its $m$ crossings gives $z^m$ times the state listed below the diagrams. Dots and gaps represent intermediate hooks and their resolutions; colours track the original geometric branches.}\label{fig:nested-hook-transfer}
\end{figure}

\begin{lemma}[factorization into hook transfers]\label{lem:edgehookfactor}
The ruling matrix satisfies
\begin{equation}\label{eq:proofhookproduct}
\W_{2n}=\Hk^{(1)}\Hk^{(2)}\cdots\Hk^{(2n-1)}.
\end{equation}
Thus the factor with larger $p$ acts first on a matching column.
\end{lemma}
\begin{proof}
Work first on an ordered endpoint set whose least label is $p$, and write the input matching as $(p,k)\cup\chi'$. Draw the fan of $\chi'$ first and move the cusp of $(p,k)$ close to the right boundary, just below endpoint $p$ and to the right of the smaller fan's cusps and crossings. Its upper branch meets no strand, and its lower branch $\star$ meets exactly the active strands with labels $p<t<k$, in increasing order. The auxiliary front need not have slopes $\pm1$ or the original crossing pattern; Proposition~\ref{prop:inv} identifies only their weighted ruling counts, via interior moves creating no right cusps. Cutting immediately before this cusp and applying the boundary-state gluing argument in the proof of Proposition~\ref{prop:glue}, a ruling is a ruling of the smaller fan followed by a sequence of passes and switches along $\star$.

Keep labels attached to strands. Just before $\star$ crosses $t$, it lies immediately above $t$, and all other active strands occur in increasing label order. Let $q$ be the current partner of $\star$ and $s$ the partner of $t$. A surviving prefix has $q=p$ or $q>t$; if $q=t$, the state dies. If $s<t$, the two ruling intervals are interlaced and a switch is forbidden. If $s>t$, normality allows a switch precisely when $q=p$ (disjoint intervals) or $q>s$ (nested intervals). After a switch, $q$ becomes $s$. Thus the selected $t$'s increase and their partners $s$ decrease. After a switch, if $p<q<k$, the branch eventually meets its own partner and dies: every further switch only decreases $q$ while keeping it ahead of the current strand. Hence a surviving sequence has every $s>k$, exactly as in \eqref{eq:proofnestedchain}. Each new pair other than the star pair has a processed endpoint and, in a surviving sequence, its other endpoint is $p$ or exceeds $k$. It therefore cannot supply a later switch, so the selected pairs belong to the input matching of this local transfer. Their final partners are \eqref{eq:proofnestedoutput}. This proves that the local transfer is $\Hk^{(p)}$.

Apply this decomposition recursively to the smaller fan. Previously removed pairs remain fixed, and endpoints that are right endpoints of those pairs contribute identity factors. The first hook transfer acts after all transfers in the smaller fan, giving \eqref{eq:proofhookproduct}.
\end{proof}

\begin{lemma}[rows of the inverse hook transfer]\label{lem:edgehookinverse}
Fix a row matching $\psi$. If $p$ is a right endpoint of $\psi$, row $\psi$ of $(\Hk^{(p)})^{-1}$ has only its diagonal entry $1$. Otherwise let $(p,t)\in\psi$, with $p<t$. In addition to the diagonal entry, choose pairs $(x_1,y_1),\dots,(x_m,y_m)$ of $\psi$, $m\ge1$, such that
\begin{equation}\label{eq:proofinverserow}
t<x_1<\cdots<x_m,\qquad y_1<\cdots<y_m.
\end{equation}
Replace these pairs and $(p,t)$ by
\begin{equation}\label{eq:proofinverseoutput}
(p,x_m),\ (t,y_1),\ (x_1,y_2),\dots,(x_{m-1},y_m),
\end{equation}
and call the resulting matching $\chi$. Then
\[
\bigl((\Hk^{(p)})^{-1}\bigr)_{\psi\chi}=(-z)^m.
\]
These are all the nonzero entries in row $\psi$, and the chosen pairs are determined by $(\psi,\chi)$.
\end{lemma}
\begin{proof}
A \emph{single forward move} replaces $(p,k),(u,v)$ by $(p,u),(k,v)$ when $p<u<k<v$. It strictly decreases the partner of $p$. A nested-chain term of $\Hk^{(p)}$ is the composition of its single moves, starting with the innermost pair. More generally, in any sequence of such moves, write $(u_i,v_i)$ for the pair used at step $i$. The left endpoints $u_i$ strictly decrease, with
\[
u_{i+1}<u_i<v_{i+1}.
\]
The nonhook pairs created earlier have left endpoint greater than the current partner of $p$, so they cannot be used again. The sequence forms one nested-chain term precisely when $v_1<\cdots<v_m$.

Put $\Nmat_p=\Hk^{(p)}-\mathsf{I}$. Since every nonidentity term decreases the partner of $p$, $\Nmat_p$ is nilpotent and
\[
(\Hk^{(p)})^{-1}=\sum_{j\ge0}(-1)^j\Nmat_p^j.
\]
Fix a sequence of $m$ single moves in this expansion. Its contributions correspond to divisions into nonempty consecutive blocks, each with increasing $v$'s; a division into $j$ blocks has weight $(-1)^jz^m$. A cut is forced at every descent of $v$. Within an increasing run of length $L$, the sum over all divisions is
\[
\sum_{b=1}^L\binom{L-1}{b-1}(-1)^b=-(1-1)^{L-1}.
\]
Thus all sequences cancel except those with $v_1>\cdots>v_m$, and each surviving sequence has weight $(-z)^m$.

Read such a sequence backwards from its final matching $\psi$. Its created pairs, in reverse order, have increasing left endpoints $x_1<\cdots<x_m$ and increasing right endpoints $y_1<\cdots<y_m$, all to the right of the final partner $t$ of $p$. Reversing the moves gives exactly \eqref{eq:proofinverserow} and \eqref{eq:proofinverseoutput}. Conversely, pairs satisfying \eqref{eq:proofinverserow} give a valid decreasing-$v$ sequence when the replacements are reversed. Finally, from $\psi$ and $\chi$, the partner of $p$ in $\chi$ gives $x_m$, the partner of $x_m$ in $\psi$ gives $y_m$, the partner of $y_m$ in $\chi$ gives $x_{m-1}$, and so on, ending at $t$. This recovers the chosen pairs uniquely. If $p$ is a right endpoint, no nonidentity term enters or leaves that matching, giving the stated diagonal row.
\end{proof}

\begin{proof}[Proof of Theorem~\ref{thm:edgeformula}]
By Lemma~\ref{lem:edgehookfactor} and $\W\cvec=\one$,
\[
\cvec=(\Hk^{(2n-1)})^{-1}\cdots(\Hk^{(1)})^{-1}\one.
\]
To compute $c_\varphi$, expand row $\varphi$ of this product from left to right. Thus the endpoint $p$ decreases from $2n-1$ to $1$. At each step choose an entry from Lemma~\ref{lem:edgehookinverse}, including the diagonal entry; the terminal entry of $\one$ is $1$. Call such a sequence a \emph{reduced history}, with weight $(-z)^m$ when its total number of chosen target pairs is $m$.

Give every original pair of $\varphi$ its name $i$ and carry the names through each reverse move as in Figure~\ref{fig:c-move}. Each labelled interval only expands. Consequently, two pairs used by a move were disjoint already in the original matching. Record their relation as the directed edge from the smaller original pair name to the larger. After that move their intervals overlap and remain overlapping, so the same edge cannot be used again. A history therefore determines an edge subset $\mathcal{E}\subseteq\mathcal D(\varphi)$, with one edge per move.

The hook with original left endpoint $a_i$ is untouched until its own turn. Indeed, inductively, an earlier hook has original left endpoint $p>a_i$; any pair it uses has current left endpoint $>p$, and hence original left endpoint $>p$, since left endpoints only decrease. It cannot use the pair named $i$. Moreover, the new left endpoint $t>p$ created by a reverse move has already been passed by the decreasing sweep, so it creates no additional hook turn. Thus the only nonempty turns are turns of the original pair names.

At turn $i$, the outgoing subset $\mathcal{E}_i$ specifies exactly the target names. Their current left endpoints force the order of elementary moves. Lemma~\ref{lem:edgehookinverse}, with $(p,t)=(a_i,b_i)$, says that these targets form one allowed inverse term exactly when $\mathcal{E}_i$ is preadmissible at $\Phi_i$, and its output is $\mathcal{E}_i(\Phi_i)=\Phi_{i-1}$. Thus $\mathcal{E}$ reconstructs the entire history uniquely. Conversely, the updates for an admissible $\mathcal{E}$ construct such a history, inserting diagonal terms at all other endpoints. This is a weight-preserving bijection, proving \eqref{eq:edgeformula}. The bounds follow by counting subsets of a $d$-element set, and the coefficient of $z^d$ is determined by whether the full edge set is admissible.
\end{proof}



\section{Closed graph examples and six-valent coefficients}\label{sec:examples}
We first apply the coefficient theorem to a family of closed graphs in arbitrary even valency. We then list the six-valent fan coefficients; the longer skein calculations are kept in Appendix~\ref{app:six-calculations}.

\subsection{Bouquets and sharpness of the degree bound}\label{sec:global-examples}
The following closed graphs have vertices of arbitrarily high even valency. Their leading coefficients can be computed by counting rulings directly, without expanding their full Kauffman evaluations.

\begin{example}[bouquets with a sharp degree bound]\label{ex:bouquet-sharpness}
Let $n\ge2$ and $0\le q\le\lfloor n/2\rfloor$, and put
\[
\varphi_{n,q}
=\prod_{j=0}^{q-1}(4j+1\,\,4j+3)(4j+2\,\,4j+4)
 \prod_{j=2q+1}^{n}(2j-1\,\,2j).
\]
An empty product contributes no pairs. Let
$\LegB_{n,q}=\LegVertex_{2n}\circ\overline{\LegT}_{\varphi_{n,q}}$ be the closed front obtained by joining the vertex to the reflected fan with the same endpoint labels and without adding crossings. It has one vertex of type $(0,2n)$, $n$ right cusps and $q$ crossings, and its underlying abstract graph is a bouquet of $n$ loops. Then
\begin{equation}\label{eq:bouquet-ruling}
\Rpoly^1(\LegB_{n,q})=z^{-n}(1+z)^q.
\end{equation}
In particular, with $d_{n,q}=-1-\tb(\LegB_{n,q})$,
\[
\deg_aF(\LegB_{n,q})=d_{n,q},\qquad
[a^{d_{n,q}}]F(\LegB_{n,q})=z^{-n}(1+z)^q.
\]
Thus the degree bound is sharp in every even valency at least four. For fixed $n$, the shifted invariants of the graphs $\Ng(\LegB_{n,q})$ are pairwise distinct as $q$ varies.

To compute the rulings, read the reflected fan from its right cusps towards the vertex. Each four-endpoint block is the reflection of $\LegT_{(13)(24)}$ from Example~\ref{ex:1324}: its crossing may be passed or switched, and the switch is normal. The blocks lie in disjoint horizontal bands, so these choices are independent. The remaining pairs have no crossings. Every resulting boundary pairing is admitted by the vertex rule, and every ruling arises in this way. Choosing $s$ of the $q$ switches gives $\binom qs$ rulings, each of weight $z^{s-n}$, proving \eqref{eq:bouquet-ruling}. Since this polynomial is nonzero, Theorem~\ref{thm:topcoeff} proves sharpness. Different $q$ give different actual leading $a$-coefficients, so the full invariant polynomials differ as well.

The comparison varies the cyclic attachment pattern of the bouquet; it does not compare embeddings with a fixed rigid cyclic structure. Its purpose is to exhibit the coefficient theorem and sharp degree bounds on closed graphs in unbounded valency.
\end{example}

\begin{figure}[ht]\centering
\begin{tikzpicture}[x=12mm,y=6mm,line width=0.75pt,line cap=round,
    line join=round,every node/.style={font=\small}]
  \foreach \i in {1,2,5,6}{%
    \draw (0,-4.5) .. controls (0.65,-4.5) and (1.8,{-\i+0.2})
      .. (2,-\i);
  }
  \foreach \i in {3,4,7,8}{%
    \draw (0,-4.5) .. controls (0.65,-4.5) and (1.8,{-\i-0.2})
      .. (2,-\i);
  }
  \foreach \i/\j in {1/3,2/4,5/7,6/8}{%
    \draw (2,-\i)--({2+(\j-\i)/2},{-(\i+\j)/2})--(2,-\j);
  }
  \fill (0,-4.5) circle[radius=1.7pt];
  \node[left,inner sep=4pt] at (0,-4.5) {$\LegVertex_8$};
  \node[right,inner sep=6pt] at (3.2,-2.5) {$1+z$};
  \node[right,inner sep=6pt] at (3.2,-6.5) {$1+z$};
\end{tikzpicture}
\caption{The closed front $\LegB_{4,2}$, obtained by attaching the reflected fan for $(13)(24)(57)(68)$ to $\LegVertex_8$. Each of the two crossing blocks has a pass and a normal switch, contributing $1+z$. The four right cusps supply $z^{-4}$, so the four ruling weights are $z^{-4},z^{-3},z^{-3},z^{-2}$. As in the fan-front figures, the right-angle corners represent cusps; no over/under gaps are drawn in a front.}\label{fig:bouquet-sharpness}
\end{figure}
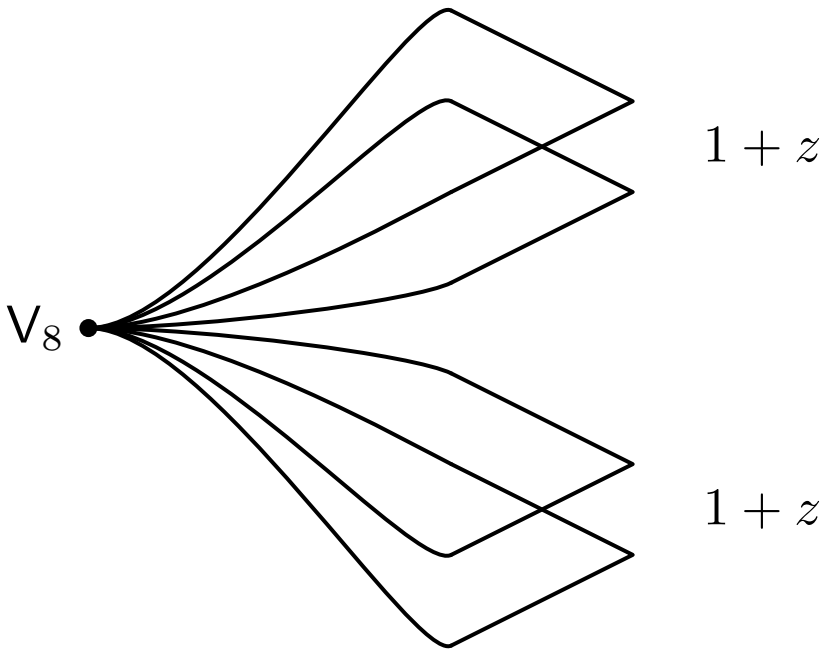

For eight endpoints the virtual self-writhe can also be computed directly. The three matchings are
\[
\varphi_{4,0}=(12)(34)(56)(78),\quad
\varphi_{4,1}=(13)(24)(56)(78),\quad
\varphi_{4,2}=(13)(24)(57)(68),
\]
and the virtual vertex pairing is $\nu=(15)(26)(37)(48)$. Each of the four right cusps contributes a negative self-crossing kink to Ng's resolution, for a total of $-4$.

For $q=0$ there are no other crossings. For $q=1$, alternating the exterior pairing and $\nu$ gives the single virtual component
\[
1\xrightarrow{\varphi}3\xrightarrow{\nu}7\xrightarrow{\varphi}8
\xrightarrow{\nu}4\xrightarrow{\varphi}2\xrightarrow{\nu}6
\xrightarrow{\varphi}5\xrightarrow{\nu}1.
\]
Orient it with half-edge $1$ pointing away from the vertex. At the unique crossing, branches $2$ and $3$ both point towards the vertex; branch $2$ has slope $-1$ and passes over branch $3$ of slope $+1$. Their oriented tangents point to the upper left and lower left, respectively, giving a positive self-crossing. Thus $w(\Ng(\LegB_{4,1}))=-3$. For $q=2$, the two virtual components have half-edge sets $\{1,3,5,7\}$ and $\{2,4,6,8\}$. Both crossings, between branches $2,3$ and between branches $6,7$, are mixed and do not enter the component-wise self-writhe. This proves every entry of Table~\ref{tab:bouquet-eight}.

\begin{table}[ht]\centering
\begin{tabular}{@{}cccc@{}}\toprule
$q$ & $\tb(\LegB_{4,q})$ & $\deg_aF(\LegB_{4,q})$ & leading $a$-coefficient\\\midrule
$0$ & $-4$ & $3$ & $z^{-4}$\\
$1$ & $-3$ & $2$ & $z^{-4}(1+z)$\\
$2$ & $-4$ & $3$ & $z^{-4}(1+z)^2$\\\bottomrule
\end{tabular}
\caption{Sharp degree bounds for the eight-valent bouquet fronts. The writhe includes the four right-cusp kinks in Ng's resolution.}\label{tab:bouquet-eight}
\end{table}

The same calculation illustrates the normal-form procedure of Remark~\ref{rem:vertex-types-degree}. If a Legendrian vertex move $\mathsf V$ changes the vertex of $\LegB_{n,q}$ to type $(1,2n-1)$, the resulting front has the same ruling polynomial. Returning to the one-sided representative $\LegB_{n,q}$ recovers it at degree $d_{n,q}$ as above. This does not assert a direct coefficient formula at the Ng-resolved writhe of the mixed-type front.

\subsection{Six-valent fan coefficients}\label{sec:six}
Theorem~\ref{thm:edgeformula} gives the coefficients in Table~\ref{tab:c6} directly from the matching. The two matchings with $\dsj=2$ and $c_\varphi=1-2z$, namely $(12)(36)(45)$ and $(14)(23)(56)$, have two disjoint relations sharing a pair whose other two pairs are nested. Their simultaneous selection is inadmissible. This explains why the coefficient differs from $(1-z)^2$ for the other matchings with two disjoint relations; see also Example~\ref{ex:edgeorder}.

\begin{table}[htbp]\centering
\begin{tabular}{@{}lccl@{}}\toprule
$\varphi$ & $\crs$ & $\dsj$ & $c_\varphi$\\\midrule
$(12)(34)(56)$ & 0 & 3 & $(1-z)^3$\\
$(12)(36)(45)$, $(14)(23)(56)$ & 0 & 2 & $1-2z$\\
$(16)(23)(45)$ & 0 & 1 & $1-z$\\
$(16)(25)(34)$ & 0 & 0 & $1$\\
$(12)(35)(46)$, $(13)(24)(56)$ & 1 & 2 & $(1-z)^2$\\
$(13)(26)(45)$, $(15)(23)(46)$ & 1 & 1 & $1-z$\\
$(15)(26)(34)$, $(16)(24)(35)$ & 1 & 0 & $1$\\
$(13)(25)(46)$ & 2 & 1 & $1-z$\\
$(14)(26)(35)$, $(15)(24)(36)$ & 2 & 0 & $1$\\
$(14)(25)(36)$ & 3 & 0 & $1$\\
\bottomrule
\end{tabular}
\caption{The fan-front resolution coefficients for $2n=6$.}\label{tab:c6}
\end{table}

Appendix~\ref{app:six-calculations} records $\W_6$, its rotation matrix and a rotation-closed family of sixteen minimal diagrams. It also converts the fan coefficients to orbit coordinates by a direct skein calculation. These computations illustrate the all-valency results; the proofs of rotation symmetry and ruling recovery do not depend on them.

\appendix

\section{Minimal rotation-closed diagram families}\label{sec:minimal-families}
This appendix studies rotation-closed families of individual minimal diagrams. The state basis in the main text already gives integral orbit-sum bases for invariant skein elements; the question here additionally requires diagram representatives for every matching. These results are not used in the construction of $[V_{2n}]$ or in ruling recovery.

\begin{lemma}[generation]\label{lem:gen}
A set $\mathcal T_{2n}$ of minimal diagrams generates $\Skein_{2n}$ over $\BaseRing$ if every matching occurs as $\varphi(T)$ for some $T\in\mathcal T_{2n}$.
\end{lemma}
\begin{proof}
Select one diagram for each matching and apply Lemma~\ref{lem:basis}.
\end{proof}

The converse fails over $\BaseRing$: $\{X,X',H\}$ generates $\Skein_4$ because
\[
[I]=[H]+z^{-1}([X]-[X']),
\]
although the matching of $I$ is absent. In particular, $z=0$ is not a specialization of $\BaseRing$. We therefore distinguish the condition of representing every matching from generation over $\BaseRing$.

A rotation-closed family representing every matching contains, for each matching orbit $O$, at least one diagram orbit with matchings in $O$. Its size is at least $(2n-1)!!$, with equality only if each matching orbit is represented by exactly one diagram orbit of the same size.

\begin{definition}[antipodal chords and rotational symmetry]\label{def:antipodal-chords}
For $n\ge1$ and $\varphi\in\M_{2n}$, an \emph{antipodal chord} is a pair $\{i,i+n\}\in\varphi$, where $1\le i\le n$. Define
\[
A(\varphi):=\#\bigl\{i\in\{1,\dots,n\}:\{i,i+n\}\in\varphi\bigr\}.
\]
The matching consisting of all $n$ antipodal chords is called the \emph{antipodal star}. The number $A(\varphi)$ is constant on the rotation orbit of $\varphi$. If that orbit has size $m$, put $q=2n/m$; its stabilizer is $\langle\rot^m\rangle$ and has order $q$.
A diagram $D$ with matching $\varphi$ is \emph{$\rot^{m'}$-symmetric} if $\rot^{m'}D$ is planar isotopic to $D$. Then $m\mid m'$, and the diagram orbit of $D$ has size dividing $m'$.
\end{definition}

\begin{proposition}[obstructions]\label{prop:obstruction}
Let $m'\mid2n$, let $D$ be an $\rot^{m'}$-symmetric minimal diagram with matching $\varphi$, and put $q'=2n/m'$. Then: (a$'$) if $4\mid q'$ then $A(\varphi)=0$; (b$'$) if $2\mid q'$ then $A(\varphi)\le2$.
\end{proposition}
\begin{proof}
The claims are vacuous if $q'=1$, so assume $q'>1$. The symmetry induces an orientation-preserving combinatorial automorphism $g$ of the embedded arc arrangement together with the boundary circle. Its order is $q'$: a power fixing all boundary points fixes each arc and its ordered crossing set, so is the identity as a combinatorial automorphism. Equivariantly subdivide the arrangement and cone each complementary disk face from a new interior vertex. Extending the action simplicially over these cones, including faces with nontrivial stabilizer, realizes it by disk homeomorphisms. The classification of periodic disk homeomorphisms \cite[Theorem~3.1]{CK94} conjugates this action to a rotation. Moreover, all nontrivial powers of its generator have the same unique interior fixed point \cite[Proposition~3.3(1)]{CK94}, so each nontrivial element fixes at most one crossing. A fixed crossing must preserve its over/under information. Finally, two arcs whose boundary pairs interlace have an odd number of intersections.
(a$'$) If $4\mid q'$, put $h=g^{q'/4}$. Its permutation of boundary labels is $\rot^{n/2}$, and that of $h^2$ is $\rot^n$. An antipodal chord $\alpha=\{i,i+n\}\in\varphi$ has $h\alpha=\{i+\tfrac n2,i+\tfrac{3n}2\}=:\beta\in\varphi$ and $h\beta=\alpha$; $\alpha,\beta$ are interlaced, $h$ acts on the odd set $\alpha\cap\beta$ with $h^4=1$, so some crossing $c\in\alpha\cap\beta$ is fixed by $h$; but $h$ interchanges $\alpha$ and $\beta$ at $c$, reversing over/under, a contradiction.
(b$'$) If $2\mid q'$, put $h=g^{q'/2}$. Its boundary-label permutation is $\rot^n$, so its invariant arcs are exactly those with antipodal endpoint pairs, any two of which are interlaced. For antipodal $\alpha,\beta\in\varphi$, $h$ acts as an involution on the odd set $\alpha\cap\beta$ and fixes a crossing $c_{\alpha\beta}$; since only one crossing is fixed, there is at most one such pair.
\end{proof}

\begin{proposition}[realization]\label{prop:realize}
If $m\mid m'\mid2n$ and $q'=2n/m'$ satisfies (a$'$) and (b$'$), then $\varphi$ has an $\rot^{m'}$-symmetric minimal diagram.
\end{proposition}
\begin{proof}
Draw the boundary points on a circle and join matched points by straight chords. This is a $\mathcal G$-invariant arrangement, where $\mathcal G=\langle \rot^{m'}\rangle$, and each interlaced pair meets once transversely. We first remove possible multiple intersections at the centre; these require separate treatment because their orbit is not free.

If $q'$ is odd, every orbit of antipodal chords admits a $\mathcal G$-equivariant orientation: no group element reverses such a chord. In a small disk about the centre, displace each oriented diameter a small distance in its normal direction, using the same signed distance on each orbit. For one orbit the resulting lines are tangent to a common small circle, so no three of them meet at a point. Choose the displacement distances for different orbits generically; this avoids triple intersections involving different orbits as well. Join the displaced segments to the original chords by equivariant small perturbations in the surrounding annulus. The perturbations can be chosen sufficiently small in $C^1$ that every previously transverse pair still meets exactly once and no new intersections appear.

If $q'$ is even, the half-turn belongs to $\mathcal G$. By (b$'$), at most two antipodal chords occur. Keep these diameters fixed; the centre is then at most a double crossing. If two such chords occur, (a$'$) ensures that no element of $\mathcal G$ interchanges them.

In either case, all noncentral multiple points have free $\mathcal G$-orbits, so they can now be removed by perturbing orbit representatives and transporting the perturbations. Again, smallness preserves the intersection count of each pair.

The resulting shadow is $\mathcal G$-invariant and minimal. Assign over/under information on representatives of crossing orbits and transport it by $\mathcal G$. Every noncentral crossing has trivial stabilizer. At a central double crossing each stabilizer element preserves the two strands individually, so either choice is consistent. This gives the required symmetric minimal diagram.
\end{proof}

\begin{theorem}[minimal size with every matching represented]\label{thm:min}
For a rotation orbit $O$ of matchings, let $m=|O|$, $q=2n/m$ and $A=A(\varphi)$ for $\varphi\in O$, as in Definition~\ref{def:antipodal-chords}. Put
\begin{equation}\label{eq:mprime}
m'(O)=\begin{cases}m\cdot2^{v_2(q)},&A\ge3,\\ m\cdot2^{v_2(q)-1},&1\le A\le2\text{ and }4\mid q,\\ m,&\text{otherwise},\end{cases}
\end{equation}
$v_2$ denoting the $2$-adic valuation. The minimal cardinality of a rotation-closed family of minimal diagrams representing every boundary matching is $\sum_{O\in\M_{2n}/\ZZ_{2n}}m'(O)$. Such a family generates $\Skein_{2n}$ over $\BaseRing$.
\end{theorem}
\begin{proof}
Each matching orbit must be represented by a diagram orbit. If its size is $d$, then $m\mid d\mid2n$ and the diagram is $\rot^d$-symmetric. By Proposition~\ref{prop:obstruction}, $q'=2n/d$ satisfies (a$'$) and (b$'$), so $d\ge m'(O)$. Conversely, Proposition~\ref{prop:realize} supplies an $\rot^{m'(O)}$-symmetric diagram for each $O$. Its orbit size $d$ divides $m'(O)$, while the preceding lower bound gives $d\ge m'(O)$; hence $d=m'(O)$. The union of these diagram orbits represents all matchings and generates by Lemma~\ref{lem:gen}.
\end{proof}

\begin{example}[minimum in small valencies]\label{ex:minimum-small}
The minima in Theorem~\ref{thm:min} can be calculated by adding only the increases in the exceptional orbits:
\[
\sum_{O\in\M_{2n}/\ZZ_{2n}}m'(O)
=(2n-1)!!+\sum_{O\in\M_{2n}/\ZZ_{2n}}\bigl(m'(O)-|O|\bigr).
\]
Only even $q$ can give a nonzero increase in \eqref{eq:mprime}. Such a stabilizer contains the half-turn $\rot^n$. In a matching fixed by this half-turn, the non-antipodal chords occur in pairs, so $A\equiv n\pmod2$. We also use the fact that the only matching of a single four-cycle fixed by its quarter-turn consists of the two antipodal chords: the other two matchings are exchanged by the quarter-turn.

For $2n=4,6$, only the antipodal star needs enlargement, from orbit size $1$ to $2$, giving $3+1=4$ and $15+1=16$.

\smallskip\noindent\emph{Eight endpoints.}
If $A\ge3$, the parity condition forces $A=4$, the antipodal star. The remaining possible exceptional case is $A=2$, $q=4$: $q=8$ already forces the star. Under a quarter-turn the two remaining antipodal endpoint pairs form one four-cycle, so an invariant matching on them would supply two further antipodal chords. Thus this case cannot occur. For the star, $m=1$ and $q=8$, so \eqref{eq:mprime} gives $m'=8$. The minimum is
\[
105+(8-1)=112.
\]

\smallskip\noindent\emph{Ten endpoints.}
The exceptional half-turn-invariant matchings have $A=3$ or $5$. For $A=3$, choose three of the five antipodal endpoint pairs as chords. The remaining four points have two non-antipodal matchings, both fixed by the half-turn. There are therefore $\binom53\cdot2=20$ such matchings. Their stabilizer has order exactly $2$, since the only larger even divisor of $10$ is $10$, which would force the star. Hence they form four orbits of size $5$, each enlarged to size $10$, contributing $20$ in total. The star has $q=10$ and is enlarged from size $1$ to $2$. Thus the minimum is
\[
945+20+(2-1)=966.
\]

\smallskip\noindent\emph{Twelve endpoints.}
The parity condition gives $A=0,2,4,6$, and $A=0$ contributes no increase. For $A=4$, the same choice of antipodal chords and the two remaining connections gives $\binom64\cdot2=30$ half-turn-invariant matchings. Their stabilizer has order exactly $2$. Indeed, an order-$6$ subgroup permutes the antipodal chord positions in cycles of length $3$, which is incompatible with $A=4$; this also excludes order $12$. For order $4$, the remaining four endpoints would form one four-cycle, forcing two additional antipodal chords. Thus these $30$ matchings form five orbits of size $6$, each enlarged to size $12$, for a total increase of $30$.

For $A=2$, enlargement requires $q=4$, since $4\mid q$ and $q=12$ would force the star. The quarter-turn $\rot^3$ has three four-cycles on the endpoints. Choose one of them to carry the two antipodal chords, in three ways. The other two cycles must be matched to one another. An equivariant pairing is determined by the partner of one endpoint in the first cycle, with four choices in the second. Hence there are $3\cdot4=12$ such matchings, forming four orbits of size $3$, each enlarged to size $6$. Their total increase is $12$.

Finally, $A=6$ is the star, with $m=1$ and $q=12$. Its orbit is enlarged to size $2^{v_2(12)}=4$, contributing $3$. Therefore the minimum is
\[
10395+30+12+(4-1)=10440.
\]
The results are summarized by
\[
\begin{array}{c|rrrrr}
2n&4&6&8&10&12\\\hline
|\M_{2n}|&3&15&105&945&10395\\
\text{minimum with all matchings}&4&16&112&966&10440
\end{array}
\]
\end{example}

The values in Example~\ref{ex:minimum-small} are upper bounds for the minimum size of an arbitrary rotation-closed generating family of minimal diagrams over $\BaseRing$. Equality without the requirement of representing every matching is established below for $2n=4,6$; it is not asserted here in higher valencies.

\begin{corollary}\label{cor:min46}
For $2n=4,6$, the minimum size of a rotation-closed generating family of minimal diagrams over $\BaseRing$ is $4,16$, respectively.
\end{corollary}
\begin{proof}
Theorem~\ref{thm:min} gives generating families of these sizes. The ranks of $\Skein_4$ and $\Skein_6$ are $3$ and $15$. A generating family of exactly the rank becomes a basis after extension to $\Kfield$; if rotation-closed, it is permuted by $\rot$ and its trace is the number of fixed diagrams.

The only matching fixed by $\rot$ is the antipodal star. Indeed, if $1$ is paired with $j$, rotation by $j-1$ shows $2(j-1)\equiv0\pmod{2n}$, hence $j=n+1$; rotating this pair determines all the others. For $2n=4$ and $6$, no minimal diagram with this matching is fixed by $\rot$: Proposition~\ref{prop:obstruction}(a$'$) applies when $q'=4$, $A=2$, and (b$'$) when $q'=6$, $A=3$. Thus a permuted basis of minimal diagrams would have trace zero. But \eqref{eq:rotationtrace} gives $\operatorname{tr}\rot=1$, a contradiction. At least one generator beyond the rank is therefore necessary, proving the claim.
\end{proof}

\section{Six-valent skein calculations}\label{app:six-calculations}
This appendix provides explicit coordinates for the six-valent construction. The fan coefficients are already given in Table~\ref{tab:c6}; here we record the ruling and rotation matrices, a minimal rotation-closed diagram family, and the conversion to its orbit coordinates.

\subsection{The ruling matrix}\label{sec:six-ruling-matrix}
For $2n=6$ the ruling matrix, with the $15$ matchings ordered by $\crs$ as in Table~\ref{tab:c6}, is
\[
\W_6=\left(\begin{smallmatrix}
1 & \cdot & \cdot & \cdot & \cdot & z & z & \cdot & \cdot & z & \cdot & z^{2} & \cdot & \cdot & \cdot \\
\cdot & 1 & \cdot & \cdot & \cdot & \cdot & \cdot & z & \cdot & \cdot & \cdot & \cdot & z^{2} & \cdot & z \\
\cdot & \cdot & 1 & \cdot & \cdot & \cdot & \cdot & \cdot & z & \cdot & \cdot & \cdot & \cdot & z^{2} & z \\
\cdot & \cdot & \cdot & 1 & \cdot & \cdot & \cdot & \cdot & \cdot & \cdot & z & \cdot & \cdot & \cdot & \cdot \\
\cdot & \cdot & \cdot & \cdot & 1 & \cdot & \cdot & \cdot & \cdot & \cdot & \cdot & \cdot & \cdot & \cdot & \cdot \\
\cdot & \cdot & \cdot & \cdot & \cdot & 1 & \cdot & \cdot & \cdot & \cdot & \cdot & z & z & \cdot & \cdot \\
\cdot & \cdot & \cdot & \cdot & \cdot & \cdot & 1 & \cdot & \cdot & \cdot & \cdot & z & \cdot & z & \cdot \\
\cdot & \cdot & \cdot & \cdot & \cdot & \cdot & \cdot & 1 & \cdot & \cdot & \cdot & \cdot & z & \cdot & \cdot \\
\cdot & \cdot & \cdot & \cdot & \cdot & \cdot & \cdot & \cdot & 1 & \cdot & \cdot & \cdot & \cdot & z & \cdot \\
\cdot & \cdot & \cdot & \cdot & \cdot & \cdot & \cdot & \cdot & \cdot & 1 & \cdot & \cdot & \cdot & \cdot & \cdot \\
\cdot & \cdot & \cdot & \cdot & \cdot & \cdot & \cdot & \cdot & \cdot & \cdot & 1 & \cdot & \cdot & \cdot & \cdot \\
\cdot & \cdot & \cdot & \cdot & \cdot & \cdot & \cdot & \cdot & \cdot & \cdot & \cdot & 1 & \cdot & \cdot & z \\
\cdot & \cdot & \cdot & \cdot & \cdot & \cdot & \cdot & \cdot & \cdot & \cdot & \cdot & \cdot & 1 & \cdot & \cdot \\
\cdot & \cdot & \cdot & \cdot & \cdot & \cdot & \cdot & \cdot & \cdot & \cdot & \cdot & \cdot & \cdot & 1 & \cdot \\
\cdot & \cdot & \cdot & \cdot & \cdot & \cdot & \cdot & \cdot & \cdot & \cdot & \cdot & \cdot & \cdot & \cdot & 1
\end{smallmatrix}\right),
\]
The coefficient vector $\cvec=\W_6^{-1}\one$ is the one listed in Table~\ref{tab:c6}.

To make the change of order explicit, number the matchings $1,\dots,15$ in the lexicographic order of Table~\ref{tab:Mr6}. The rows and columns of the displayed $\W_6$ are indexed by these numbers in the order
\[
(1,3,7,13,15,2,4,6,10,12,14,5,9,11,8).
\]
Thus, to express this matrix in lexicographic order, take both its rows and its columns in the following order of their original positions:
\[
(1,6,2,7,12,8,3,15,13,9,14,10,4,11,5).
\]
The entries of $\cvec$ are reordered by the same list of original positions. This simultaneous reordering is used when applying the rotation formula below.

\subsection{A minimal rotation-closed generating set}\label{sec:six-generators}
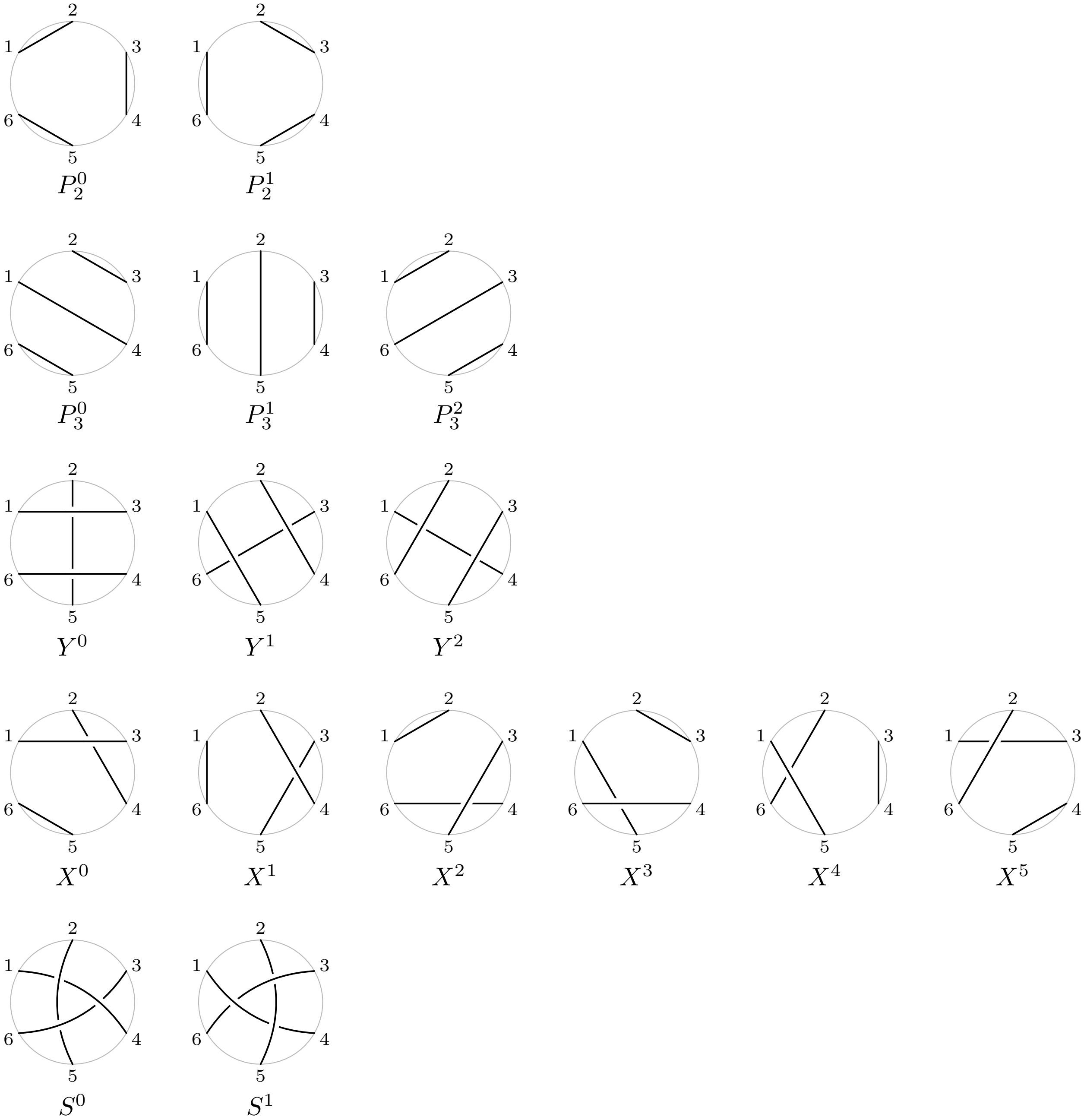
\begin{figure}[ht]\centering
\begingroup
\resizebox{\textwidth}{!}{%
\begin{tikzpicture}[x=8.5mm,y=8.5mm,line width=0.65pt,
  line cap=round,line join=round]
\begin{scope}[shift={(0.000,-0.000)}]
  \begin{scope}[rotate=60]
  \draw[gray!55,line width=0.35pt] (0,0) circle[radius=1];
  \node[font=\fontsize{7}{8}\selectfont,inner sep=0pt] at (0.000000,1.190000) {1};
  \node[font=\fontsize{7}{8}\selectfont,inner sep=0pt] at (1.030570,0.595000) {2};
  \node[font=\fontsize{7}{8}\selectfont,inner sep=0pt] at (1.030570,-0.595000) {3};
  \node[font=\fontsize{7}{8}\selectfont,inner sep=0pt] at (0.000000,-1.190000) {4};
  \node[font=\fontsize{7}{8}\selectfont,inner sep=0pt] at (-1.030570,-0.595000) {5};
  \node[font=\fontsize{7}{8}\selectfont,inner sep=0pt] at (-1.030570,0.595000) {6};
  \draw (0.000000,1.000000) .. controls (0.288675,0.833333) and (0.577350,0.666667) .. (0.866025,0.500000);
  \draw (0.866025,-0.500000) .. controls (0.577350,-0.666667) and (0.288675,-0.833333) .. (0.000000,-1.000000);
  \draw (-0.866025,-0.500000) .. controls (-0.866025,-0.166667) and (-0.866025,0.166667) .. (-0.866025,0.500000);
  \end{scope}
  \node[font=\small] at (0,-1.65) {$P_2^{0}$};
\end{scope}
\begin{scope}[shift={(3.030,-0.000)}]
  \begin{scope}[rotate=60]
  \draw[gray!55,line width=0.35pt] (0,0) circle[radius=1];
  \node[font=\fontsize{7}{8}\selectfont,inner sep=0pt] at (0.000000,1.190000) {1};
  \node[font=\fontsize{7}{8}\selectfont,inner sep=0pt] at (1.030570,0.595000) {2};
  \node[font=\fontsize{7}{8}\selectfont,inner sep=0pt] at (1.030570,-0.595000) {3};
  \node[font=\fontsize{7}{8}\selectfont,inner sep=0pt] at (0.000000,-1.190000) {4};
  \node[font=\fontsize{7}{8}\selectfont,inner sep=0pt] at (-1.030570,-0.595000) {5};
  \node[font=\fontsize{7}{8}\selectfont,inner sep=0pt] at (-1.030570,0.595000) {6};
  \draw (0.866025,0.500000) .. controls (0.866025,0.166667) and (0.866025,-0.166667) .. (0.866025,-0.500000);
  \draw (0.000000,-1.000000) .. controls (-0.288675,-0.833333) and (-0.577350,-0.666667) .. (-0.866025,-0.500000);
  \draw (-0.866025,0.500000) .. controls (-0.577350,0.666667) and (-0.288675,0.833333) .. (0.000000,1.000000);
  \end{scope}
  \node[font=\small] at (0,-1.65) {$P_2^{1}$};
\end{scope}
\begin{scope}[shift={(0.000,-3.700)}]
  \begin{scope}[rotate=60]
  \draw[gray!55,line width=0.35pt] (0,0) circle[radius=1];
  \node[font=\fontsize{7}{8}\selectfont,inner sep=0pt] at (0.000000,1.190000) {1};
  \node[font=\fontsize{7}{8}\selectfont,inner sep=0pt] at (1.030570,0.595000) {2};
  \node[font=\fontsize{7}{8}\selectfont,inner sep=0pt] at (1.030570,-0.595000) {3};
  \node[font=\fontsize{7}{8}\selectfont,inner sep=0pt] at (0.000000,-1.190000) {4};
  \node[font=\fontsize{7}{8}\selectfont,inner sep=0pt] at (-1.030570,-0.595000) {5};
  \node[font=\fontsize{7}{8}\selectfont,inner sep=0pt] at (-1.030570,0.595000) {6};
  \draw (0.000000,1.000000) .. controls (0.000000,0.333333) and (0.000000,-0.333333) .. (0.000000,-1.000000);
  \draw (0.866025,0.500000) .. controls (0.866025,0.166667) and (0.866025,-0.166667) .. (0.866025,-0.500000);
  \draw (-0.866025,-0.500000) .. controls (-0.866025,-0.166667) and (-0.866025,0.166667) .. (-0.866025,0.500000);
  \end{scope}
  \node[font=\small] at (0,-1.65) {$P_3^{0}$};
\end{scope}
\begin{scope}[shift={(3.030,-3.700)}]
  \begin{scope}[rotate=60]
  \draw[gray!55,line width=0.35pt] (0,0) circle[radius=1];
  \node[font=\fontsize{7}{8}\selectfont,inner sep=0pt] at (0.000000,1.190000) {1};
  \node[font=\fontsize{7}{8}\selectfont,inner sep=0pt] at (1.030570,0.595000) {2};
  \node[font=\fontsize{7}{8}\selectfont,inner sep=0pt] at (1.030570,-0.595000) {3};
  \node[font=\fontsize{7}{8}\selectfont,inner sep=0pt] at (0.000000,-1.190000) {4};
  \node[font=\fontsize{7}{8}\selectfont,inner sep=0pt] at (-1.030570,-0.595000) {5};
  \node[font=\fontsize{7}{8}\selectfont,inner sep=0pt] at (-1.030570,0.595000) {6};
  \draw (0.866025,0.500000) .. controls (0.288675,0.166667) and (-0.288675,-0.166667) .. (-0.866025,-0.500000);
  \draw (0.866025,-0.500000) .. controls (0.577350,-0.666667) and (0.288675,-0.833333) .. (0.000000,-1.000000);
  \draw (-0.866025,0.500000) .. controls (-0.577350,0.666667) and (-0.288675,0.833333) .. (0.000000,1.000000);
  \end{scope}
  \node[font=\small] at (0,-1.65) {$P_3^{1}$};
\end{scope}
\begin{scope}[shift={(6.060,-3.700)}]
  \begin{scope}[rotate=60]
  \draw[gray!55,line width=0.35pt] (0,0) circle[radius=1];
  \node[font=\fontsize{7}{8}\selectfont,inner sep=0pt] at (0.000000,1.190000) {1};
  \node[font=\fontsize{7}{8}\selectfont,inner sep=0pt] at (1.030570,0.595000) {2};
  \node[font=\fontsize{7}{8}\selectfont,inner sep=0pt] at (1.030570,-0.595000) {3};
  \node[font=\fontsize{7}{8}\selectfont,inner sep=0pt] at (0.000000,-1.190000) {4};
  \node[font=\fontsize{7}{8}\selectfont,inner sep=0pt] at (-1.030570,-0.595000) {5};
  \node[font=\fontsize{7}{8}\selectfont,inner sep=0pt] at (-1.030570,0.595000) {6};
  \draw (0.866025,-0.500000) .. controls (0.288675,-0.166667) and (-0.288675,0.166667) .. (-0.866025,0.500000);
  \draw (0.000000,-1.000000) .. controls (-0.288675,-0.833333) and (-0.577350,-0.666667) .. (-0.866025,-0.500000);
  \draw (-0.000000,1.000000) .. controls (0.288675,0.833333) and (0.577350,0.666667) .. (0.866025,0.500000);
  \end{scope}
  \node[font=\small] at (0,-1.65) {$P_3^{2}$};
\end{scope}
\begin{scope}[shift={(0.000,-7.400)}]
  \begin{scope}[rotate=60]
  \draw[gray!55,line width=0.35pt] (0,0) circle[radius=1];
  \node[font=\fontsize{7}{8}\selectfont,inner sep=0pt] at (0.000000,1.190000) {1};
  \node[font=\fontsize{7}{8}\selectfont,inner sep=0pt] at (1.030570,0.595000) {2};
  \node[font=\fontsize{7}{8}\selectfont,inner sep=0pt] at (1.030570,-0.595000) {3};
  \node[font=\fontsize{7}{8}\selectfont,inner sep=0pt] at (0.000000,-1.190000) {4};
  \node[font=\fontsize{7}{8}\selectfont,inner sep=0pt] at (-1.030570,-0.595000) {5};
  \node[font=\fontsize{7}{8}\selectfont,inner sep=0pt] at (-1.030570,0.595000) {6};
  \draw (0.000000,1.000000) .. controls (0.288675,0.500000) and (0.577350,0.000000) .. (0.866025,-0.500000);
  \draw (0.866025,0.500000) .. controls (0.288675,0.166667) and (-0.288675,-0.166667) .. (-0.866025,-0.500000);
  \draw (0.000000,-1.000000) .. controls (-0.288675,-0.500000) and (-0.577350,0.000000) .. (-0.866025,0.500000);
  \draw[white,line width=4pt,line cap=butt] (0.378013,0.345263) .. controls (0.414679,0.281754) and (0.451346,0.218246) .. (0.488013,0.154737);
  \draw (0.378013,0.345263) .. controls (0.414679,0.281754) and (0.451346,0.218246) .. (0.488013,0.154737);
  \draw[white,line width=4pt,line cap=butt] (-0.378013,-0.345263) .. controls (-0.414679,-0.281754) and (-0.451346,-0.218246) .. (-0.488013,-0.154737);
  \draw (-0.378013,-0.345263) .. controls (-0.414679,-0.281754) and (-0.451346,-0.218246) .. (-0.488013,-0.154737);
  \end{scope}
  \node[font=\small] at (0,-1.65) {$Y^{0}$};
\end{scope}
\begin{scope}[shift={(3.030,-7.400)}]
  \begin{scope}[rotate=60]
  \draw[gray!55,line width=0.35pt] (0,0) circle[radius=1];
  \node[font=\fontsize{7}{8}\selectfont,inner sep=0pt] at (0.000000,1.190000) {1};
  \node[font=\fontsize{7}{8}\selectfont,inner sep=0pt] at (1.030570,0.595000) {2};
  \node[font=\fontsize{7}{8}\selectfont,inner sep=0pt] at (1.030570,-0.595000) {3};
  \node[font=\fontsize{7}{8}\selectfont,inner sep=0pt] at (0.000000,-1.190000) {4};
  \node[font=\fontsize{7}{8}\selectfont,inner sep=0pt] at (-1.030570,-0.595000) {5};
  \node[font=\fontsize{7}{8}\selectfont,inner sep=0pt] at (-1.030570,0.595000) {6};
  \draw (0.866025,0.500000) .. controls (0.577350,0.000000) and (0.288675,-0.500000) .. (0.000000,-1.000000);
  \draw (0.866025,-0.500000) .. controls (0.288675,-0.166667) and (-0.288675,0.166667) .. (-0.866025,0.500000);
  \draw (-0.866025,-0.500000) .. controls (-0.577350,-0.000000) and (-0.288675,0.500000) .. (0.000000,1.000000);
  \draw[white,line width=4pt,line cap=butt] (0.488013,-0.154737) .. controls (0.451346,-0.218246) and (0.414679,-0.281754) .. (0.378013,-0.345263);
  \draw (0.488013,-0.154737) .. controls (0.451346,-0.218246) and (0.414679,-0.281754) .. (0.378013,-0.345263);
  \draw[white,line width=4pt,line cap=butt] (-0.488013,0.154737) .. controls (-0.451346,0.218246) and (-0.414679,0.281754) .. (-0.378013,0.345263);
  \draw (-0.488013,0.154737) .. controls (-0.451346,0.218246) and (-0.414679,0.281754) .. (-0.378013,0.345263);
  \end{scope}
  \node[font=\small] at (0,-1.65) {$Y^{1}$};
\end{scope}
\begin{scope}[shift={(6.060,-7.400)}]
  \begin{scope}[rotate=60]
  \draw[gray!55,line width=0.35pt] (0,0) circle[radius=1];
  \node[font=\fontsize{7}{8}\selectfont,inner sep=0pt] at (0.000000,1.190000) {1};
  \node[font=\fontsize{7}{8}\selectfont,inner sep=0pt] at (1.030570,0.595000) {2};
  \node[font=\fontsize{7}{8}\selectfont,inner sep=0pt] at (1.030570,-0.595000) {3};
  \node[font=\fontsize{7}{8}\selectfont,inner sep=0pt] at (0.000000,-1.190000) {4};
  \node[font=\fontsize{7}{8}\selectfont,inner sep=0pt] at (-1.030570,-0.595000) {5};
  \node[font=\fontsize{7}{8}\selectfont,inner sep=0pt] at (-1.030570,0.595000) {6};
  \draw (0.866025,-0.500000) .. controls (0.288675,-0.500000) and (-0.288675,-0.500000) .. (-0.866025,-0.500000);
  \draw (0.000000,-1.000000) .. controls (-0.000000,-0.333333) and (-0.000000,0.333333) .. (-0.000000,1.000000);
  \draw (-0.866025,0.500000) .. controls (-0.288675,0.500000) and (0.288675,0.500000) .. (0.866025,0.500000);
  \draw[white,line width=4pt,line cap=butt] (0.110000,-0.500000) .. controls (0.036667,-0.500000) and (-0.036667,-0.500000) .. (-0.110000,-0.500000);
  \draw (0.110000,-0.500000) .. controls (0.036667,-0.500000) and (-0.036667,-0.500000) .. (-0.110000,-0.500000);
  \draw[white,line width=4pt,line cap=butt] (-0.110000,0.500000) .. controls (-0.036667,0.500000) and (0.036667,0.500000) .. (0.110000,0.500000);
  \draw (-0.110000,0.500000) .. controls (-0.036667,0.500000) and (0.036667,0.500000) .. (0.110000,0.500000);
  \end{scope}
  \node[font=\small] at (0,-1.65) {$Y^{2}$};
\end{scope}
\begin{scope}[shift={(0.000,-11.100)}]
  \begin{scope}[rotate=60]
  \draw[gray!55,line width=0.35pt] (0,0) circle[radius=1];
  \node[font=\fontsize{7}{8}\selectfont,inner sep=0pt] at (0.000000,1.190000) {1};
  \node[font=\fontsize{7}{8}\selectfont,inner sep=0pt] at (1.030570,0.595000) {2};
  \node[font=\fontsize{7}{8}\selectfont,inner sep=0pt] at (1.030570,-0.595000) {3};
  \node[font=\fontsize{7}{8}\selectfont,inner sep=0pt] at (0.000000,-1.190000) {4};
  \node[font=\fontsize{7}{8}\selectfont,inner sep=0pt] at (-1.030570,-0.595000) {5};
  \node[font=\fontsize{7}{8}\selectfont,inner sep=0pt] at (-1.030570,0.595000) {6};
  \draw (0.000000,1.000000) .. controls (0.288675,0.500000) and (0.577350,0.000000) .. (0.866025,-0.500000);
  \draw (0.866025,0.500000) .. controls (0.577350,0.000000) and (0.288675,-0.500000) .. (0.000000,-1.000000);
  \draw (-0.866025,-0.500000) .. controls (-0.866025,-0.166667) and (-0.866025,0.166667) .. (-0.866025,0.500000);
  \draw[white,line width=4pt,line cap=butt] (0.522350,0.095263) .. controls (0.559017,0.031754) and (0.595684,-0.031754) .. (0.632350,-0.095263);
  \draw (0.522350,0.095263) .. controls (0.559017,0.031754) and (0.595684,-0.031754) .. (0.632350,-0.095263);
  \end{scope}
  \node[font=\small] at (0,-1.65) {$X^{0}$};
\end{scope}
\begin{scope}[shift={(3.030,-11.100)}]
  \begin{scope}[rotate=60]
  \draw[gray!55,line width=0.35pt] (0,0) circle[radius=1];
  \node[font=\fontsize{7}{8}\selectfont,inner sep=0pt] at (0.000000,1.190000) {1};
  \node[font=\fontsize{7}{8}\selectfont,inner sep=0pt] at (1.030570,0.595000) {2};
  \node[font=\fontsize{7}{8}\selectfont,inner sep=0pt] at (1.030570,-0.595000) {3};
  \node[font=\fontsize{7}{8}\selectfont,inner sep=0pt] at (0.000000,-1.190000) {4};
  \node[font=\fontsize{7}{8}\selectfont,inner sep=0pt] at (-1.030570,-0.595000) {5};
  \node[font=\fontsize{7}{8}\selectfont,inner sep=0pt] at (-1.030570,0.595000) {6};
  \draw (0.866025,0.500000) .. controls (0.577350,0.000000) and (0.288675,-0.500000) .. (0.000000,-1.000000);
  \draw (0.866025,-0.500000) .. controls (0.288675,-0.500000) and (-0.288675,-0.500000) .. (-0.866025,-0.500000);
  \draw (-0.866025,0.500000) .. controls (-0.577350,0.666667) and (-0.288675,0.833333) .. (0.000000,1.000000);
  \draw[white,line width=4pt,line cap=butt] (0.343675,-0.404737) .. controls (0.307008,-0.468246) and (0.270342,-0.531754) .. (0.233675,-0.595263);
  \draw (0.343675,-0.404737) .. controls (0.307008,-0.468246) and (0.270342,-0.531754) .. (0.233675,-0.595263);
  \end{scope}
  \node[font=\small] at (0,-1.65) {$X^{1}$};
\end{scope}
\begin{scope}[shift={(6.060,-11.100)}]
  \begin{scope}[rotate=60]
  \draw[gray!55,line width=0.35pt] (0,0) circle[radius=1];
  \node[font=\fontsize{7}{8}\selectfont,inner sep=0pt] at (0.000000,1.190000) {1};
  \node[font=\fontsize{7}{8}\selectfont,inner sep=0pt] at (1.030570,0.595000) {2};
  \node[font=\fontsize{7}{8}\selectfont,inner sep=0pt] at (1.030570,-0.595000) {3};
  \node[font=\fontsize{7}{8}\selectfont,inner sep=0pt] at (0.000000,-1.190000) {4};
  \node[font=\fontsize{7}{8}\selectfont,inner sep=0pt] at (-1.030570,-0.595000) {5};
  \node[font=\fontsize{7}{8}\selectfont,inner sep=0pt] at (-1.030570,0.595000) {6};
  \draw (0.866025,-0.500000) .. controls (0.288675,-0.500000) and (-0.288675,-0.500000) .. (-0.866025,-0.500000);
  \draw (0.000000,-1.000000) .. controls (-0.288675,-0.500000) and (-0.577350,-0.000000) .. (-0.866025,0.500000);
  \draw (-0.000000,1.000000) .. controls (0.288675,0.833333) and (0.577350,0.666667) .. (0.866025,0.500000);
  \draw[white,line width=4pt,line cap=butt] (-0.178675,-0.500000) .. controls (-0.252008,-0.500000) and (-0.325342,-0.500000) .. (-0.398675,-0.500000);
  \draw (-0.178675,-0.500000) .. controls (-0.252008,-0.500000) and (-0.325342,-0.500000) .. (-0.398675,-0.500000);
  \end{scope}
  \node[font=\small] at (0,-1.65) {$X^{2}$};
\end{scope}
\begin{scope}[shift={(9.090,-11.100)}]
  \begin{scope}[rotate=60]
  \draw[gray!55,line width=0.35pt] (0,0) circle[radius=1];
  \node[font=\fontsize{7}{8}\selectfont,inner sep=0pt] at (0.000000,1.190000) {1};
  \node[font=\fontsize{7}{8}\selectfont,inner sep=0pt] at (1.030570,0.595000) {2};
  \node[font=\fontsize{7}{8}\selectfont,inner sep=0pt] at (1.030570,-0.595000) {3};
  \node[font=\fontsize{7}{8}\selectfont,inner sep=0pt] at (0.000000,-1.190000) {4};
  \node[font=\fontsize{7}{8}\selectfont,inner sep=0pt] at (-1.030570,-0.595000) {5};
  \node[font=\fontsize{7}{8}\selectfont,inner sep=0pt] at (-1.030570,0.595000) {6};
  \draw (0.000000,-1.000000) .. controls (-0.288675,-0.500000) and (-0.577350,-0.000000) .. (-0.866025,0.500000);
  \draw (-0.866025,-0.500000) .. controls (-0.577350,-0.000000) and (-0.288675,0.500000) .. (-0.000000,1.000000);
  \draw (0.866025,0.500000) .. controls (0.866025,0.166667) and (0.866025,-0.166667) .. (0.866025,-0.500000);
  \draw[white,line width=4pt,line cap=butt] (-0.522350,-0.095263) .. controls (-0.559017,-0.031754) and (-0.595684,0.031754) .. (-0.632350,0.095263);
  \draw (-0.522350,-0.095263) .. controls (-0.559017,-0.031754) and (-0.595684,0.031754) .. (-0.632350,0.095263);
  \end{scope}
  \node[font=\small] at (0,-1.65) {$X^{3}$};
\end{scope}
\begin{scope}[shift={(12.120,-11.100)}]
  \begin{scope}[rotate=60]
  \draw[gray!55,line width=0.35pt] (0,0) circle[radius=1];
  \node[font=\fontsize{7}{8}\selectfont,inner sep=0pt] at (0.000000,1.190000) {1};
  \node[font=\fontsize{7}{8}\selectfont,inner sep=0pt] at (1.030570,0.595000) {2};
  \node[font=\fontsize{7}{8}\selectfont,inner sep=0pt] at (1.030570,-0.595000) {3};
  \node[font=\fontsize{7}{8}\selectfont,inner sep=0pt] at (0.000000,-1.190000) {4};
  \node[font=\fontsize{7}{8}\selectfont,inner sep=0pt] at (-1.030570,-0.595000) {5};
  \node[font=\fontsize{7}{8}\selectfont,inner sep=0pt] at (-1.030570,0.595000) {6};
  \draw (-0.866025,-0.500000) .. controls (-0.577350,-0.000000) and (-0.288675,0.500000) .. (-0.000000,1.000000);
  \draw (-0.866025,0.500000) .. controls (-0.288675,0.500000) and (0.288675,0.500000) .. (0.866025,0.500000);
  \draw (0.866025,-0.500000) .. controls (0.577350,-0.666667) and (0.288675,-0.833333) .. (0.000000,-1.000000);
  \draw[white,line width=4pt,line cap=butt] (-0.343675,0.404737) .. controls (-0.307008,0.468246) and (-0.270342,0.531754) .. (-0.233675,0.595263);
  \draw (-0.343675,0.404737) .. controls (-0.307008,0.468246) and (-0.270342,0.531754) .. (-0.233675,0.595263);
  \end{scope}
  \node[font=\small] at (0,-1.65) {$X^{4}$};
\end{scope}
\begin{scope}[shift={(15.150,-11.100)}]
  \begin{scope}[rotate=60]
  \draw[gray!55,line width=0.35pt] (0,0) circle[radius=1];
  \node[font=\fontsize{7}{8}\selectfont,inner sep=0pt] at (0.000000,1.190000) {1};
  \node[font=\fontsize{7}{8}\selectfont,inner sep=0pt] at (1.030570,0.595000) {2};
  \node[font=\fontsize{7}{8}\selectfont,inner sep=0pt] at (1.030570,-0.595000) {3};
  \node[font=\fontsize{7}{8}\selectfont,inner sep=0pt] at (0.000000,-1.190000) {4};
  \node[font=\fontsize{7}{8}\selectfont,inner sep=0pt] at (-1.030570,-0.595000) {5};
  \node[font=\fontsize{7}{8}\selectfont,inner sep=0pt] at (-1.030570,0.595000) {6};
  \draw (-0.866025,0.500000) .. controls (-0.288675,0.500000) and (0.288675,0.500000) .. (0.866025,0.500000);
  \draw (0.000000,1.000000) .. controls (0.288675,0.500000) and (0.577350,-0.000000) .. (0.866025,-0.500000);
  \draw (0.000000,-1.000000) .. controls (-0.288675,-0.833333) and (-0.577350,-0.666667) .. (-0.866025,-0.500000);
  \draw[white,line width=4pt,line cap=butt] (0.178675,0.500000) .. controls (0.252008,0.500000) and (0.325342,0.500000) .. (0.398675,0.500000);
  \draw (0.178675,0.500000) .. controls (0.252008,0.500000) and (0.325342,0.500000) .. (0.398675,0.500000);
  \end{scope}
  \node[font=\small] at (0,-1.65) {$X^{5}$};
\end{scope}
\begin{scope}[shift={(0.000,-14.800)}]
  \begin{scope}[rotate=60]
  \draw[gray!55,line width=0.35pt] (0,0) circle[radius=1];
  \node[font=\fontsize{7}{8}\selectfont,inner sep=0pt] at (0.000000,1.190000) {1};
  \node[font=\fontsize{7}{8}\selectfont,inner sep=0pt] at (1.030570,0.595000) {2};
  \node[font=\fontsize{7}{8}\selectfont,inner sep=0pt] at (1.030570,-0.595000) {3};
  \node[font=\fontsize{7}{8}\selectfont,inner sep=0pt] at (0.000000,-1.190000) {4};
  \node[font=\fontsize{7}{8}\selectfont,inner sep=0pt] at (-1.030570,-0.595000) {5};
  \node[font=\fontsize{7}{8}\selectfont,inner sep=0pt] at (-1.030570,0.595000) {6};
  \draw (0.000000,1.000000) .. controls (0.333333,0.333333) and (0.333333,-0.333333) .. (0.000000,-1.000000);
  \draw (0.866025,0.500000) .. controls (0.122008,0.455342) and (-0.455342,0.122008) .. (-0.866025,-0.500000);
  \draw (0.866025,-0.500000) .. controls (0.122008,-0.455342) and (-0.455342,-0.122008) .. (-0.866025,0.500000);
  \draw[white,line width=4pt,line cap=butt] (0.320441,0.406904) .. controls (0.249339,0.385872) and (0.180187,0.361465) .. (0.112984,0.333682);
  \draw (0.320441,0.406904) .. controls (0.249339,0.385872) and (0.180187,0.361465) .. (0.112984,0.333682);
  \draw[white,line width=4pt,line cap=butt] (0.232485,-0.264688) .. controls (0.222944,-0.336779) and (0.209506,-0.408870) .. (0.192169,-0.480962);
  \draw (0.232485,-0.264688) .. controls (0.222944,-0.336779) and (0.209506,-0.408870) .. (0.192169,-0.480962);
  \draw[white,line width=4pt,line cap=butt] (-0.345469,-0.068994) .. controls (-0.403131,-0.024686) and (-0.458845,0.022998) .. (-0.512610,0.074058);
  \draw (-0.345469,-0.068994) .. controls (-0.403131,-0.024686) and (-0.458845,0.022998) .. (-0.512610,0.074058);
  \end{scope}
  \node[font=\small] at (0,-1.65) {$S^{0}$};
\end{scope}
\begin{scope}[shift={(3.030,-14.800)}]
  \begin{scope}[rotate=60]
  \draw[gray!55,line width=0.35pt] (0,0) circle[radius=1];
  \node[font=\fontsize{7}{8}\selectfont,inner sep=0pt] at (0.000000,1.190000) {1};
  \node[font=\fontsize{7}{8}\selectfont,inner sep=0pt] at (1.030570,0.595000) {2};
  \node[font=\fontsize{7}{8}\selectfont,inner sep=0pt] at (1.030570,-0.595000) {3};
  \node[font=\fontsize{7}{8}\selectfont,inner sep=0pt] at (0.000000,-1.190000) {4};
  \node[font=\fontsize{7}{8}\selectfont,inner sep=0pt] at (-1.030570,-0.595000) {5};
  \node[font=\fontsize{7}{8}\selectfont,inner sep=0pt] at (-1.030570,0.595000) {6};
  \draw (0.866025,0.500000) .. controls (0.455342,-0.122008) and (-0.122008,-0.455342) .. (-0.866025,-0.500000);
  \draw (0.866025,-0.500000) .. controls (0.455342,0.122008) and (-0.122008,0.455342) .. (-0.866025,0.500000);
  \draw (0.000000,-1.000000) .. controls (-0.333333,-0.333333) and (-0.333333,0.333333) .. (0.000000,1.000000);
  \draw[white,line width=4pt,line cap=butt] (0.512610,-0.074058) .. controls (0.458845,-0.022998) and (0.403131,0.024686) .. (0.345469,0.068994);
  \draw (0.512610,-0.074058) .. controls (0.458845,-0.022998) and (0.403131,0.024686) .. (0.345469,0.068994);
  \draw[white,line width=4pt,line cap=butt] (-0.112984,-0.333682) .. controls (-0.180187,-0.361465) and (-0.249339,-0.385872) .. (-0.320441,-0.406904);
  \draw (-0.112984,-0.333682) .. controls (-0.180187,-0.361465) and (-0.249339,-0.385872) .. (-0.320441,-0.406904);
  \draw[white,line width=4pt,line cap=butt] (-0.232485,0.264688) .. controls (-0.222944,0.336779) and (-0.209506,0.408870) .. (-0.192169,0.480962);
  \draw (-0.232485,0.264688) .. controls (-0.222944,0.336779) and (-0.209506,0.408870) .. (-0.192169,0.480962);
  \end{scope}
  \node[font=\small] at (0,-1.65) {$S^{1}$};
\end{scope}
\end{tikzpicture}%
}
\endgroup


\caption{The rotation-closed generating set $\mathcal T_6$ of $\Skein_6$. Boundary points occupy the fixed positions in \eqref{eq:marked-points}, with labels increasing clockwise. The operator $\rot$ is the clockwise rotation by $60^\circ$; each row is an orbit, the first diagram being the representative and the others its rotations.}\label{fig:t16}
\end{figure}

By Corollary~\ref{cor:min46} a rotation-closed generating set of $\Skein_6$ consisting of minimal diagrams has at least $16$ elements. The five matching orbits have sizes $2,3,3,6,1$; the antipodal star $(14)(25)(36)$ (three pairwise interlaced chords, $q=6$, $A=3$) requires a diagram orbit of size $2$. Figure~\ref{fig:t16} shows a family $\mathcal T_6$ attaining the minimum, with orbit representatives
\begin{itemize}[nosep]
\item $P_2$: the planar diagram of $(12)(34)(56)$ (orbit size $2$);
\item $P_3$: the planar diagram of $(14)(23)(56)$ (orbit size $3$);
\item $Y$: $(13)(25)(46)$ with the antipodal chord $(25)$ passing under both others (orbit size $3$; $180^\circ$-symmetric);
\item $X$: $(13)(24)(56)$ with $(13)$ over $(24)$ (orbit size $6$);
\item $S$: the star $(14)(25)(36)$ with the cyclic tournament $(25)$ over $(14)$ over $(36)$ over $(25)$, drawn with a $120^\circ$-symmetric central triangle (orbit size $2$: the $60^\circ$ rotation reverses the chirality of the triangle, and no Reidemeister III move applies to a cyclic triple).
\end{itemize}

In the skein identities below, vertex-free diagram symbols also denote their classes in $\Skein_6\otimes\Kfield$. For a diagram $T$ with rotation orbit of size $d_T$, write $O_T:=\sum_{j=0}^{d_T-1}[\rot^jT]$. We retain the brackets in $[V_6]$ to distinguish the prescribed fan value from the vertex diagram $V_6$ and its formal resolution $\widetilde V_6$.

\begin{proposition}\label{prop:relation16}
$\mathcal T_6$ generates $\Skein_6$ and satisfies exactly one linear relation over $\QQ(a,z)$, namely
\[
S^{0}-S^{1}\;=\;z^{2}\Big[(2z+a^{-1})\,(P_2^{0}-P_2^{1})-\sum_{k=0}^{5}(-1)^{k}X^{k}\Big],\qquad T^{k}:=\rot^{k}T .
\]
Consequently the five orbit sums $O_{P_2},O_{P_3},O_Y,O_X,O_S$ are linearly independent, they form a basis of the rotation-invariant subspace of $\Skein_6\otimes\QQ(a,z)$, and every rotation-symmetric resolution built on $\mathcal T_6$ is $v_6=\sum_ic_iO_i$ with uniquely determined $(c_1,\dots,c_5)$.
\end{proposition}
\begin{proof}
Generation over $\BaseRing$ follows from Lemma~\ref{lem:gen}, since every matching occurs. Let $\mathcal U$ be the free $\Kfield$-vector space on the $16$ diagrams of $\mathcal T_6$. The natural map $\mathcal U\to \Skein_6\otimes \Kfield$ is a surjection from dimension $16$ to dimension $15$, so its kernel is one-dimensional. Averaging over $\langle \rot\rangle$ makes the induced map on invariant subspaces surjective. Both invariant subspaces have dimension $5$: the source has five diagram orbits, and Proposition~\ref{prop:dof} gives the target dimension. Thus the five orbit sums form a basis, independently of the explicit relation.

We now prove that relation directly from the local skein rules. Figures~\ref{fig:t16} and~\ref{fig:six-direct-skein} use the marked points of \eqref{eq:marked-points}: the upper endpoints are $1,2,3$ and the lower endpoints are $6,5,4$, both read from left to right. This arrangement displays the three-strand products in Figure~\ref{fig:six-direct-skein} stacked from top to bottom. Let $g_i$ be the crossing in which the left strand passes over the right strand in positions $i,i+1$, let $E_i$ be the corresponding cap--cup tangle, and let $1$ be the identity tangle. The Dubrovnik relation gives
\begin{equation}\label{eq:six-generator-skein}
g_i-g_i^{-1}=z(E_i-1),\qquad i=1,2.
\end{equation}
The diagrams in Figure~\ref{fig:t16} have the following presentations:
\begin{equation}\label{eq:six-word-identification}
\begin{gathered}
E_1=P_2^0,\qquad E_2=P_2^1,\qquad g_1=X^4,\qquad g_2=X^1,\\
g_2^{-1}E_1=X^0,\qquad E_1g_2^{-1}=X^2,\qquad
E_2g_1^{-1}=X^3,\qquad g_1^{-1}E_2=X^5,\\
S^0=g_1^{-1}g_2g_1^{-1},\qquad S^1=g_2^{-1}g_1g_2^{-1}.
\end{gathered}
\end{equation}
Straightening the cap--cup diagrams by planar isotopy and RII, and removing the negative kink by $\mathrm{KI}_{-}$, gives
\begin{equation}\label{eq:six-straightening}
\begin{gathered}
E_1g_2g_1=g_2g_1E_2=E_1E_2,\qquad
g_1g_2E_1=E_2g_1g_2=E_2E_1,\\
E_1g_2E_1=a^{-1}E_1,\qquad E_2g_1E_2=a^{-1}E_2.
\end{gathered}
\end{equation}
Representative straightening steps are drawn in Figure~\ref{fig:six-direct-skein}; rotating those pictures by $180^\circ$ in the diagram plane gives the remaining identities.

\begin{figure}[ht]
\centering
\begingroup
\newcommand{\DSBlock}[3]{%
  \pgfmathsetmacro{\DSTop}{#2}%
  \pgfmathsetmacro{\DSBot}{#3}%
  \pgfmathsetmacro{\DSH}{\DSTop-\DSBot}%
  \ifnum#1=1\relax\def\DSL{-0.866025}\def\DSR{0}\def\DSIdle{0.866025}\fi
  \ifnum#1=2\relax\def\DSL{0}\def\DSR{0.866025}\def\DSIdle{-0.866025}\fi
  \ifnum#1=3\relax\def\DSL{-0.866025}\def\DSR{0}\def\DSIdle{0.866025}\fi
  \ifnum#1=4\relax\def\DSL{0}\def\DSR{0.866025}\def\DSIdle{-0.866025}\fi
  \draw (\DSIdle,\DSTop)--(\DSIdle,\DSBot);
  \ifnum#1<3\relax
    \draw (\DSR,\DSTop)
      .. controls (\DSR,{\DSTop-.45*\DSH})
        and (\DSL,{\DSBot+.45*\DSH}) .. (\DSL,\DSBot);
    \pgfmathsetmacro{\DSMidX}{(\DSL+\DSR)/2}%
    \pgfmathsetmacro{\DSMidY}{(\DSTop+\DSBot)/2}%
    \pgfmathsetmacro{\DSGapY}{.0605*\DSH/(\DSR-\DSL)}%
    \draw[white,line width=2.8pt,line cap=butt]
      ({\DSMidX-.11},{\DSMidY+\DSGapY})
      --({\DSMidX+.11},{\DSMidY-\DSGapY});
    \draw (\DSL,\DSTop)
      .. controls (\DSL,{\DSTop-.45*\DSH})
        and (\DSR,{\DSBot+.45*\DSH}) .. (\DSR,\DSBot);
  \else
    \draw (\DSL,\DSTop)
      .. controls (\DSL,{\DSTop-.5*\DSH})
        and (\DSR,{\DSTop-.5*\DSH}) .. (\DSR,\DSTop);
    \draw (\DSL,\DSBot)
      .. controls (\DSL,{\DSBot+.5*\DSH})
        and (\DSR,{\DSBot+.5*\DSH}) .. (\DSR,\DSBot);
  \fi
}
\newcommand{\DSDisk}[5]{%
  \begin{scope}[shift={(#1,#2)}]
    \draw[gray!55,line width=.3pt] (0,0) circle[radius=1];
    \draw (0,1)--(0,.5);
    \draw (0,-.5)--(0,-1);
    \foreach \DScode [count=\DSj] in {#3}{%
      \pgfmathsetmacro{\DSyt}{.5-(\DSj-1)/#4}%
      \pgfmathsetmacro{\DSyb}{.5-\DSj/#4}%
      \DSBlock{\DScode}{\DSyt}{\DSyb}%
    }
    \foreach \DSangle/\DSlabel in {150/1,90/2,30/3,-30/4,-90/5,-150/6}{%
      \fill (\DSangle:1) circle[radius=.65pt];
      \node[font=\fontsize{6}{7}\selectfont,inner sep=0pt]
        at (\DSangle:1.17) {\DSlabel};
    }
    \node[font=\small,inner sep=1pt] at (0,-1.55) {$#5$};
  \end{scope}%
}
\begin{tikzpicture}[x=8mm,y=8mm,line width=.65pt,
  line cap=round,line join=round]
  \DSDisk{0}{0}{1}{1}{g_1}
  \DSDisk{3.6}{0}{2}{1}{g_2}
  \DSDisk{7.2}{0}{3}{1}{E_1}
  \DSDisk{10.8}{0}{4}{1}{E_2}
  \node[font=\small] at (5.4,-2.15) {(a) The generators.};

  \DSDisk{0}{-3.9}{3,2,1}{3}{E_1g_2g_1}
  \node at (1.75,-3.9) {$=$};
  \DSDisk{3.5}{-3.9}{3,4}{2}{E_1E_2}
  \DSDisk{7.3}{-3.9}{1,2,3}{3}{g_1g_2E_1}
  \node at (9.05,-3.9) {$=$};
  \DSDisk{10.8}{-3.9}{4,3}{2}{E_2E_1}
  \node[font=\small] at (5.4,-6.05) {(b) Straightening by RII.};

  \DSDisk{3.1}{-7.8}{3,2,3}{3}{E_1g_2E_1}
  \node at (5.35,-7.8) {$=a^{-1}$};
  \DSDisk{7.6}{-7.8}{3}{1}{E_1}
  \node[font=\small] at (5.4,-9.95) {(c) Removing a negative kink.};
\end{tikzpicture}
\endgroup

\caption{Three-strand presentations used in the direct skein calculation. Products are stacked from top to bottom, with the same fixed boundary positions as in Figure~\ref{fig:t16}. The diagrams in (b) differ by planar isotopy and RII, while (c) uses \(\mathrm{KI}_{-}\).}\label{fig:six-direct-skein}
\end{figure}

Substitute $g_i^{-1}=g_i+z(1-E_i)$ into the two expressions for $S^0,S^1$. The constant term cancels by RIII, $g_1g_2g_1=g_2g_1g_2$. The linear term is
\[
z(-E_1g_2g_1-g_1g_2E_1+E_2g_1g_2+g_2g_1E_2)=0
\]
by \eqref{eq:six-straightening}. The quadratic term therefore gives
\begin{equation}\label{eq:six-quadratic-difference}
S^0-S^1=z^2\bigl[g_2-g_1-E_1g_2-g_2E_1+E_2g_1+g_1E_2
+a^{-1}(E_1-E_2)\bigr].
\end{equation}
Finally, applying \eqref{eq:six-generator-skein} once to each two-factor product and using \eqref{eq:six-word-identification} yields
\[
\begin{aligned}
E_1g_2&=X^2+z(E_1E_2-E_1),&
g_2E_1&=X^0+z(E_2E_1-E_1),\\
E_2g_1&=X^3+z(E_2E_1-E_2),&
g_1E_2&=X^5+z(E_1E_2-E_2).
\end{aligned}
\]
The $E_1E_2$ and $E_2E_1$ terms cancel in \eqref{eq:six-quadratic-difference}, leaving precisely the asserted relation, already over $\BaseRing$. Its coefficient of $S^0$ is $1$, so it is nonzero and spans the one-dimensional kernel over $\Kfield$.

\end{proof}

The relation expresses the difference of the two diagrams of the antipodal matching in terms of alternating sums over the other even orbits. For $2n=6$ it plays the role that $[X]-[X']=z([I]-[H])$ plays for Kauffman--Vogel, turning a rotation condition on the coefficients into a skein identity.

Over $\Kfield$, fixing the coefficient of $O_S=S^0+S^1$ to be $c_S=\tfrac12$ leaves the other four orbit coefficients free. This normalization gives total coefficient $1$ on the antipodal matching, as for $[X]$ in the four-valent Kauffman--Vogel resolution. It defines a four-parameter family of six-valent resolutions. Every member is also flip-symmetric by Corollary~\ref{cor:flipstate}. After fixing a four-valent Kauffman--Vogel resolution, these choices therefore give a four-parameter family of invariants for graphs with four- and six-valent vertices.

\subsection{Rotation invariance of the fan-front resolution}

\begin{example}[rotation matrix]\label{thm:rot6}
For $2n=6$ the matrix of $\rot$ in the fan basis, with the matchings in the lexicographic order specified in the caption of Table~\ref{tab:Mr6}, is the matrix $\mathsf{M}_{\mathrm{rot}}$ of Table~\ref{tab:Mr6}. Its entries lie in $\ZZ[z]$, $\mathsf{M}_{\mathrm{rot}}^6=\mathsf{I}$, and
\[
\cvec^{t}\mathsf{M}_{\mathrm{rot}}=\cvec^{t},\qquad\text{i.e.}\qquad \rot [V_6]=[V_6]\ \text{ in }\Skein_6 .
\]

By Theorem~\ref{thm:state-rotation}, $\mathsf{M}_{\mathrm{rot}}^{t}=\W_6^{-1}\mathsf{P}_{\mathrm{rot}}\W_6$. Here $\W_6$ is first placed in lexicographic order by the simultaneous row and column reordering in Appendix~\ref{sec:six-ruling-matrix}, and $\mathsf{P}_{\mathrm{rot}}$ and $\cvec$ use that same order. Applying the formula then gives the displayed matrix. Since $\mathsf{P}_{\mathrm{rot}}^6=\mathsf{I}$ and $\mathsf{P}_{\mathrm{rot}}\one=\one$, the identities $\mathsf{M}_{\mathrm{rot}}^6=\mathsf{I}$ and $\cvec^{t}\mathsf{M}_{\mathrm{rot}}=\cvec^{t}$ follow.

\end{example}

\begin{table}[htbp]\centering
\[
\mathsf{M}_{\mathrm{rot}}=\left(\begin{smallmatrix}
\cdot&\cdot&\cdot&\cdot&\cdot&\cdot&\cdot&\cdot&\cdot&\cdot&\cdot&\cdot&1&\cdot&\cdot\\
\cdot&\cdot&\cdot&\cdot&\cdot&\cdot&-z&\cdot&\cdot&1&\cdot&\cdot&z&\cdot&\cdot\\
\cdot&\cdot&\cdot&\cdot&\cdot&\cdot&1&\cdot&\cdot&\cdot&\cdot&\cdot&\cdot&\cdot&\cdot\\
\cdot&\cdot&\cdot&\cdot&\cdot&\cdot&\cdot&\cdot&\cdot&\cdot&\cdot&\cdot&\cdot&1&\cdot\\
z^{2}&\cdot&\cdot&-z&\cdot&\cdot&-z^{2}&\cdot&\cdot&\cdot&1&\cdot&\cdot&z&\cdot\\
-z&\cdot&\cdot&1&\cdot&\cdot&z&\cdot&\cdot&\cdot&\cdot&\cdot&\cdot&\cdot&\cdot\\
\cdot&\cdot&\cdot&\cdot&\cdot&\cdot&\cdot&\cdot&\cdot&\cdot&\cdot&\cdot&\cdot&\cdot&1\\
\cdot&z^{2}&-z&\cdot&-z&\cdot&\cdot&1&\cdot&-z^{2}&z&\cdot&\cdot&\cdot&z\\
\cdot&-z&\cdot&\cdot&1&\cdot&\cdot&\cdot&\cdot&z&\cdot&\cdot&\cdot&\cdot&\cdot\\
-z&\cdot&\cdot&\cdot&\cdot&\cdot&\cdot&\cdot&\cdot&\cdot&\cdot&1&\cdot&\cdot&z\\
\cdot&-z&\cdot&\cdot&\cdot&-z&\cdot&\cdot&1&\cdot&\cdot&z&-z^{2}&z&z^{2}\\
\cdot&\cdot&-z&\cdot&\cdot&1&\cdot&\cdot&\cdot&\cdot&\cdot&\cdot&z&\cdot&\cdot\\
1&\cdot&\cdot&\cdot&\cdot&\cdot&\cdot&\cdot&\cdot&\cdot&\cdot&\cdot&\cdot&\cdot&\cdot\\
\cdot&1&\cdot&\cdot&\cdot&\cdot&\cdot&\cdot&\cdot&\cdot&\cdot&\cdot&\cdot&\cdot&\cdot\\
\cdot&\cdot&1&\cdot&\cdot&\cdot&\cdot&\cdot&\cdot&\cdot&\cdot&\cdot&\cdot&\cdot&\cdot
\end{smallmatrix}\right)
\]
\caption{The rotation matrix in the fan basis for $2n=6$; rows and columns are indexed by the matchings in the order $(12)(34)(56)$, $(12)(35)(46)$, $(12)(36)(45)$, $(13)(24)(56)$, $(13)(25)(46)$, $(13)(26)(45)$, $(14)(23)(56)$, $(14)(25)(36)$, $(14)(26)(35)$, $(15)(23)(46)$, $(15)(24)(36)$, $(15)(26)(34)$, $(16)(23)(45)$, $(16)(24)(35)$, $(16)(25)(34)$ (lexicographic), and $\rot[\TopT\varphi]=\sum_\psi(\mathsf{M}_{\mathrm{rot}})_{\varphi\psi}[\TopT\psi]$.}\label{tab:Mr6}
\end{table}

\subsection{Uniqueness of the orbit coefficients}
We apply Theorem~\ref{thm:unique} to the five orbit sums of the rotation-closed generating set $\mathcal T_6$.

\begin{corollary}\label{cor:unique6}
For $2n=6$, among the rotation-symmetric resolutions $v_6=\sum_ic_iO_i$ on $\mathcal T_6$ whose fan coordinates are independent of $a$, the one satisfying the hypothesis of Theorem~\ref{thm:unique} is unique, namely $[V_6]$, with
\[
c_S=\tfrac12,\quad c_X=\tfrac{z^2-2z+2}{2},\quad c_Y=1-z,\quad c_{P_3}=z^3-z^2+1,\quad c_{P_2}=-(2z-1)(z^2-z+1)-\tfrac{z^2}{2a}.
\]
In particular the normalization $c_S=\tfrac12$ (total coefficient $1$ on the antipodal matching, as for $[X]$ in \eqref{eq:KV}) is automatic. In the four-parameter family of Appendix~\ref{sec:six-generators}, $[V_6]$ is the unique member that both has $a$-independent fan coordinates and satisfies the coefficient condition of Theorem~\ref{thm:unique}.
\end{corollary}
\begin{proof}
Theorem~\ref{thm:unique} characterizes $[V_6]$, and Proposition~\ref{prop:relation16} makes its orbit coefficients unique. The direct skein calculation in Appendix~\ref{sec:orbit-calculation} gives the displayed values by averaging the fan expansion in Table~\ref{tab:c6}. The term $a^{-1}$ in $c_{P_2}$ comes from the negative kink in \eqref{eq:six-straightening}, while the fan coordinates of $[V_6]$ itself are independent of $a$.
\end{proof}

\subsection{A direct calculation of the orbit coefficients}\label{sec:orbit-calculation}
Work in $\Skein_6\otimes \Kfield$ with the three-strand notation of Proposition~\ref{prop:relation16}, and set
\[
\operatorname{Avg}(x)=\frac16\sum_{j=0}^{5}\rot^jx
\quad(x\in\Skein_6\otimes\Kfield),\qquad u=1-z.
\]
Since $\rot [V_6]=[V_6]$, we have $[V_6]=\operatorname{Avg}([V_6])$. The averages of $E_1,E_2$ are $O_{P_2}/2$, those of $1,E_1E_2,E_2E_1$ are $O_{P_3}/3$, and $\operatorname{Avg}(X^k)=O_X/6$.

Table~\ref{tab:six-fan-words} records the word for each of the fifteen fans, together with its coefficient from Table~\ref{tab:c6}. Products are stacked from top to bottom, with upper endpoints $1,2,3$ and lower endpoints $6,5,4$, both read from left to right, as in Figure~\ref{fig:six-direct-skein}. In particular, $[\TopT{(13)(26)(45)}]=g_1E_2$ and $[\TopT{(15)(23)(46)}]=E_2g_1$; the inverse-crossing words $g_1^{-1}E_2=X^5$ and $E_2g_1^{-1}=X^3$ in \eqref{eq:six-word-identification} have the same respective matchings but different crossings.

\begin{table}[ht]\centering
\renewcommand{\arraystretch}{1.15}
\begin{tabular}{@{}lcc@{}}\toprule
$\varphi$ & Word for $[\TopT\varphi]$ & $c_\varphi$\\\midrule
$(12)(34)(56)$ & $E_1$ & $u^3$\\
$(12)(35)(46)$ & $E_1g_2^{-1}=X^2$ & $u^2$\\
$(12)(36)(45)$ & $E_1E_2$ & $1-2z$\\
$(13)(24)(56)$ & $g_2^{-1}E_1=X^0$ & $u^2$\\
$(13)(25)(46)$ & $g_1E_2g_1$ & $u$\\
$(13)(26)(45)$ & $g_1E_2$ & $u$\\
$(14)(23)(56)$ & $E_2E_1$ & $1-2z$\\
$(14)(25)(36)$ & $g_1g_2g_1$ & $1$\\
$(14)(26)(35)$ & $g_1g_2$ & $1$\\
$(15)(23)(46)$ & $E_2g_1$ & $u$\\
$(15)(24)(36)$ & $g_2g_1$ & $1$\\
$(15)(26)(34)$ & $g_1=X^4$ & $1$\\
$(16)(23)(45)$ & $E_2$ & $u$\\
$(16)(24)(35)$ & $g_2=X^1$ & $1$\\
$(16)(25)(34)$ & $1$ & $1$\\
\bottomrule
\end{tabular}
\caption{The fifteen fans in lexicographic matching order, their three-strand words, and their coefficients, with $u=1-z$.}\label{tab:six-fan-words}
\end{table}

Collecting the entries of Table~\ref{tab:six-fan-words} by crossing count gives
\begin{equation}\label{eq:six-fan-word-expansion}
\begin{aligned}
{}[V_6]={}&u^3E_1+uE_2+(1-2z)(E_1E_2+E_2E_1)+1\\
&+u^2(X^0+X^2)+u(E_2g_1+g_1E_2)+g_1+g_2\\
&+ug_1E_2g_1+g_1g_2+g_2g_1+g_1g_2g_1.
\end{aligned}
\end{equation}
The three lines group the fans with zero, one, and at least two crossings.

To average the two-crossing terms, note that $Y^0=g_1E_2g_1^{-1}$, $Y^1=g_2g_1$, and $Y^2=g_1^{-1}g_2^{-1}$. Changing the final crossing of $g_1E_2g_1$ gives
\[
g_1E_2g_1-Y^0=z(X^0-g_1E_2),
\]
because the two smoothings are $g_1E_2E_1=X^0$ and $g_1E_2$. Similarly, changing the two crossings of $g_1g_2$ successively gives
\[
\begin{aligned}
g_1g_2-Y^2
&=z(E_1g_2-g_2+g_1^{-1}E_2-g_1^{-1})\\
&=z(X^2+X^5-X^1-X^4)+z^2(E_1E_2-1).
\end{aligned}
\]
The four $X$ terms average to zero, as does $E_1E_2-1$. Using also the two-factor expansions in the proof of Proposition~\ref{prop:relation16}, we obtain
\begin{equation}\label{eq:six-average-two}
\begin{aligned}
\operatorname{Avg}(g_1g_2)=\operatorname{Avg}(g_2g_1)&=\frac13O_Y,\\
\operatorname{Avg}(g_1E_2g_1)&=\frac13O_Y+z^2\left(\frac12O_{P_2}-\frac13O_{P_3}\right).
\end{aligned}
\end{equation}
For the three-crossing fan, the same inverse-crossing expansion used in Proposition~\ref{prop:relation16} reads
\[
S^0=g_1g_2g_1+z(g_1g_2+g_2g_1-E_1E_2-E_2E_1)
+z^2(g_2-E_1g_2-g_2E_1+a^{-1}E_1).
\]
Averaging and solving for the braid word gives
\begin{equation}\label{eq:six-average-three}
\begin{aligned}
\operatorname{Avg}(g_1g_2g_1)
={}&\frac12O_S-\frac{2z}{3}O_Y+\frac{z^2}{6}O_X\\
&+\frac{2z(1+z^2)}3O_{P_3}
-\left(z^3+\frac{z^2}{2a}\right)O_{P_2}.
\end{aligned}
\end{equation}

Applying these identities to \eqref{eq:six-fan-word-expansion} yields Table~\ref{tab:six-orbit-contributions}. Summing each column, with $u=1-z$, gives exactly the five coefficients in Corollary~\ref{cor:unique6}.
\begin{table}[ht]\centering
\renewcommand{\arraystretch}{1.65}
\begin{tabular}{@{}c@{\quad}ccccc@{}}\toprule
Fan crossings & $O_{P_2}$ & $O_{P_3}$ & $O_Y$ & $O_X$ & $O_S$\\\midrule
$0$ & $\tfrac{u^3+u}{2}$ & $\tfrac{3-4z}{3}$ & $0$ & $0$ & $0$\\
$1$ & $-zu$ & $\tfrac{2zu}{3}$ & $0$ & $\tfrac{u^2+u+1}{3}$ & $0$\\
$2$ & $\tfrac{z^2u}{2}$ & $-\tfrac{z^2u}{3}$ & $\tfrac{u+2}{3}$ & $0$ & $0$\\
$3$ & $-z^3-\tfrac{z^2}{2a}$ & $\tfrac{2z(1+z^2)}{3}$ & $-\tfrac{2z}{3}$ & $\tfrac{z^2}{6}$ & $\tfrac12$\\
\bottomrule
\end{tabular}\smallskip
\caption{Contributions to $\operatorname{Avg}([V_6])=[V_6]$, grouped by the crossing count of the original fan. Each row includes the fan coefficients in Table~\ref{tab:c6}, and $u=1-z$.}\label{tab:six-orbit-contributions}
\end{table}

\subsection*{Acknowledgements} The authors used ChatGPT (OpenAI) to assist with language editing and checking references.

\FloatBarrier

\end{document}